\PassOptionsToPackage{dvipsnames}{xcolor}
\documentclass[3p,times]{elsarticle}

\usepackage{amsmath}
\usepackage{amssymb}
\usepackage{amsthm}
\usepackage{graphicx}
\usepackage{tikz}
\usepackage{pgfplots}
\pgfplotsset{compat=1.17}%
\usepackage[dvipsnames]{xcolor}
\usepackage{hyperref}
\usepackage{comment}
\usepackage{placeins}%
\hypersetup{colorlinks=true, linkcolor=blue, citecolor=red, urlcolor=blue}

\theoremstyle{plain}
\newtheorem{lemma}{Lemma}[section]
\newtheorem{proposition}[lemma]{Proposition}
\newtheorem{theorem}[lemma]{Theorem}
\theoremstyle{definition}
\newtheorem{remark}[lemma]{Remark}

\journal{Journal of Computational Physics}

\begin{document}

\begin{frontmatter}

\title{A comparison of four variants of staggered semi-implicit CG-DG schemes for incompressible and weakly compressible flows}

\author[UniTN,SUSTech]{Michael Dumbser\corref{cor1}}
\ead{michael.dumbser@unitn.it}
\cortext[cor1]{Corresponding author}
\address[UniTN]{Laboratory of Applied Mathematics, DICAM, University of Trento, via Mesiano 77, 38123 Trento, Italy}
\address[SUSTech]{Department of Mathematics, Southern University of Science and Technology, Xueyuan Avenue 1088, 518055 Shenzhen, Guangdong, China}

\begin{abstract}
In this paper we present a systematic comparison of four different staggered semi-implicit continuous-discontinuous Galerkin (CG-DG) finite element schemes of arbitrary order of accuracy in space on unstructured triangular meshes for the incompressible Euler and Navier-Stokes equations, the weakly compressible Euler equations, the incompressible equations of magnetohydrodynamics (MHD) and the incompressible Godunov-Peshkov-Romenski (GPR) model of continuum mechanics. The four schemes use two different kinds of staggering. In the first two variants (V1 \& V2) the staggering lies in the choice of the ansatz spaces on one and the same mesh: in variant V1 the pressure is represented in a globally continuous finite element space of degree $N+1$, while the velocity is represented in a discontinuous Galerkin (DG) finite element space of degree $N$. In variant V2 the discrete pressure also lies in the continuous finite element space of degree $N+1$, while the velocity is represented twice: first, in a globally continuous finite element space of degree $N+1$ which carries momentum and kinetic energy, combined with a second discrete velocity that is represented in a DG space of degree $N$ and which carries the discrete mass fluxes. In the other two variants (V3 \& V4) the staggering lies in the mesh itself: in variant V3 the velocity is a DG function on an edge-based dual mesh, which is globally discontinuous, but continuous inside each dual cell, where it is a piecewise polynomial of degree $N$ on the two sub-triangles of the dual cell, combined with a globally continuous pressure in the finite element space of degree $N+1$ on the primary mesh. In variant V4 the discrete velocity is represented in the same manner as in V3, but the pressure is defined on the primary mesh in a DG space of approximation degree $N$. V1, V2 and V3 are new for the PDE systems under consideration, while V4, the staggered semi-implicit DG scheme of Tavelli and Dumbser, serves as a reference in this paper and is applied here for the first time to MHD and to the GPR model. In all four schemes the pressure system is derived at the fully discrete level, so that for the incompressible equations the velocity is exactly divergence-free in the discrete sense and the weakly compressible schemes are asymptotic preserving (AP) in the low Mach number limit, even for a fixed mesh and time step. The use of a pair of compatible discrete nabla operators makes the magnetic field pointwise locally exactly divergence-free with a continuous normal component across elements, and in the solid limit the distortion field exactly curl-free, for all four variants. For all four schemes we prove discrete energy estimates: the skew-symmetric convective operator of V2 conserves the kinetic energy on periodic meshes, while the convective operator of V1, V3 and V4 is provably energy stable only in the EMAC form, which our computations show to be necessary for V3 in several test problems. The four schemes are implemented in the same computer code and are compared on a large set of different test problems for all PDE systems mentioned above in terms of accuracy, preservation of the discrete structure and computational efficiency on the same machine.
\end{abstract}


\end{frontmatter}

\section{Introduction}
\label{sec.intro}

Semi-implicit pressure-based schemes on staggered grids are, since the pioneering work of Harlow and Welch~\cite{harlow1965numerical} and the projection method of Chorin~\cite{chorin1968numerical}, among the most successful numerical methods for the simulation of incompressible flows, see e.g.~\cite{bell1989second,Guer06} and references therein. Inspired by these methods, the well-known semi-implicit formulation of Casulli \textit{et al.} for compressible flows and for free-surface flows~\cite{casulli1984pressure,Casulli1990,Casulli1999,casulli2014semi,dumbser2016conservative} discretizes the nonlinear convective terms explicitly and the pressure terms implicitly, so that the pressure is the only unknown of a symmetric positive definite linear system, or of a mildly nonlinear one for general equations of state, while the time step is restricted only by the flow velocity and neither by the sound speed nor by the surface wave speed nor by the viscosity.

In the weakly compressible regime, the low Mach number limit of the compressible Euler equations is singular~\cite{klainerman1982compressible}, and classical explicit upwind schemes not only suffer from a time step restriction dictated by the sound speed, but also lose accuracy when the Mach number tends to zero~\cite{GuillardViozat1999}. Both difficulties are overcome by semi-implicit schemes that split the pressure into a constant background pressure and a small deviation, in the spirit of Klein, Munz and collaborators~\cite{klein1995semi,munz2003extension,park2005multiple}, and by asymptotic preserving (AP) schemes in the sense of Jin~\cite{Jin1999}, whose time step does not depend on the sound speed and which reduce to a consistent discretization of the incompressible equations as the Mach number tends to zero on a fixed mesh and with a fixed time step. Without pretending completeness, we refer the reader to~\cite{park2005multiple,cordier2012asymptotic,boscarino2018all,dumbser2016conservative,TavelliDumbser2017,ThomannZenkPuppoKlingenberg2020,ThomannPuppoKlingenberg2020,BoscheriPareschi2021,Busto2021allMach,zampa2025asymptotic} and references therein.

At high order of accuracy, an exactly divergence-free discrete velocity is a delicate matter. In mixed finite element methods the velocity and the pressure spaces must satisfy the inf-sup condition of Babu\v{s}ka and Brezzi~\cite{Babuska1973,Brezzi1974,BoffiBrezziFortin2013}, as for example the classical Taylor-Hood elements~\cite{taylor1973numerical}, but the resulting discrete velocity is in general only weakly divergence-free, with consequences for the accuracy of the velocity that have been discussed in detail in~\cite{JohnLinke2017}. Discontinuous Galerkin (DG) schemes for the incompressible Navier-Stokes equations have been proposed for example in~\cite{Shahbazi2007}, and exactly divergence-free DG and hybrid DG schemes based on $H(\mathrm{div})$-conforming velocity spaces in~\cite{CockburnKanschatSchotzau2007,LehrenfeldSchoberl2016}. A different route to high order is given by staggered meshes. In the staggered semi-implicit DG schemes of~\cite{DumbserCasulli2013,TavelliDumbser2014,Tavelli2015,TavelliDumbser2016,TavelliDumbser2017} the velocity is defined on an edge-based dual mesh and the pressure on the primary triangles, while in the hybrid finite volume / finite element (FV/FE) schemes of~\cite{Bermudez2014,Busto2018projection,Bermudez2020,Busto2021allMach} the momentum is evolved with an explicit finite volume scheme on an edge-based dual mesh and the pressure is a continuous $\mathbb{P}_1$ finite element function on the vertices of the primary mesh, which leads to a symmetric positive definite pressure system for incompressible flows as well as for compressible flows at all Mach numbers~\cite{Busto2021allMach}. A semi-implicit hybrid FV/FE scheme for the GPR model of continuum mechanics has been recently proposed in~\cite{Busto2025GPR}.

A second ingredient of the present paper is given by compatible discrete differential operators, which satisfy the vector calculus identities $\nabla \cdot \nabla \times \mathbf{a} = 0$ and $\nabla \times \nabla Z = 0$ exactly also at the discrete level, see e.g.~\cite{arnold2006finite} and references therein. With a continuous finite element space of degree $N+1$ and a DG space of degree $N$ on the same triangles, the gradient of a continuous function lies exactly in the DG space, and the pair of compatible discrete nabla operators of~\cite{abgrall2025simple,AbgrallDumbserMaireZampa2026} satisfies a discrete Schwarz theorem, from which both discrete vector calculus identities follow; for $N = 0$ these operators reduce to the corner-based operators of cell-centered Lagrangian schemes~\cite{Despres2005,Maire2007} and of the vertex-staggered semi-implicit schemes of~\cite{BernardelliGaburroDumbser2026,FourSplit,FourSplitUS}. Such operators are needed for the incompressible MHD equations, in which the magnetic field must remain divergence-free~\cite{BrackbillBarnes1980,BalsaraSpicer1999,Toth2000,HuMaXu2017,FAMBRI2023112493,zampa2024divergence}, and for the GPR model of continuum mechanics~\cite{GodunovRomenski1972,PeshRom2014,HPRmodel}, in which the distortion field must remain curl-free in the absence of source terms~\cite{boscheri2021structure,chiocchetti2023exactly,FourSplit}.

\begin{figure}[p]
	\centering
	\input{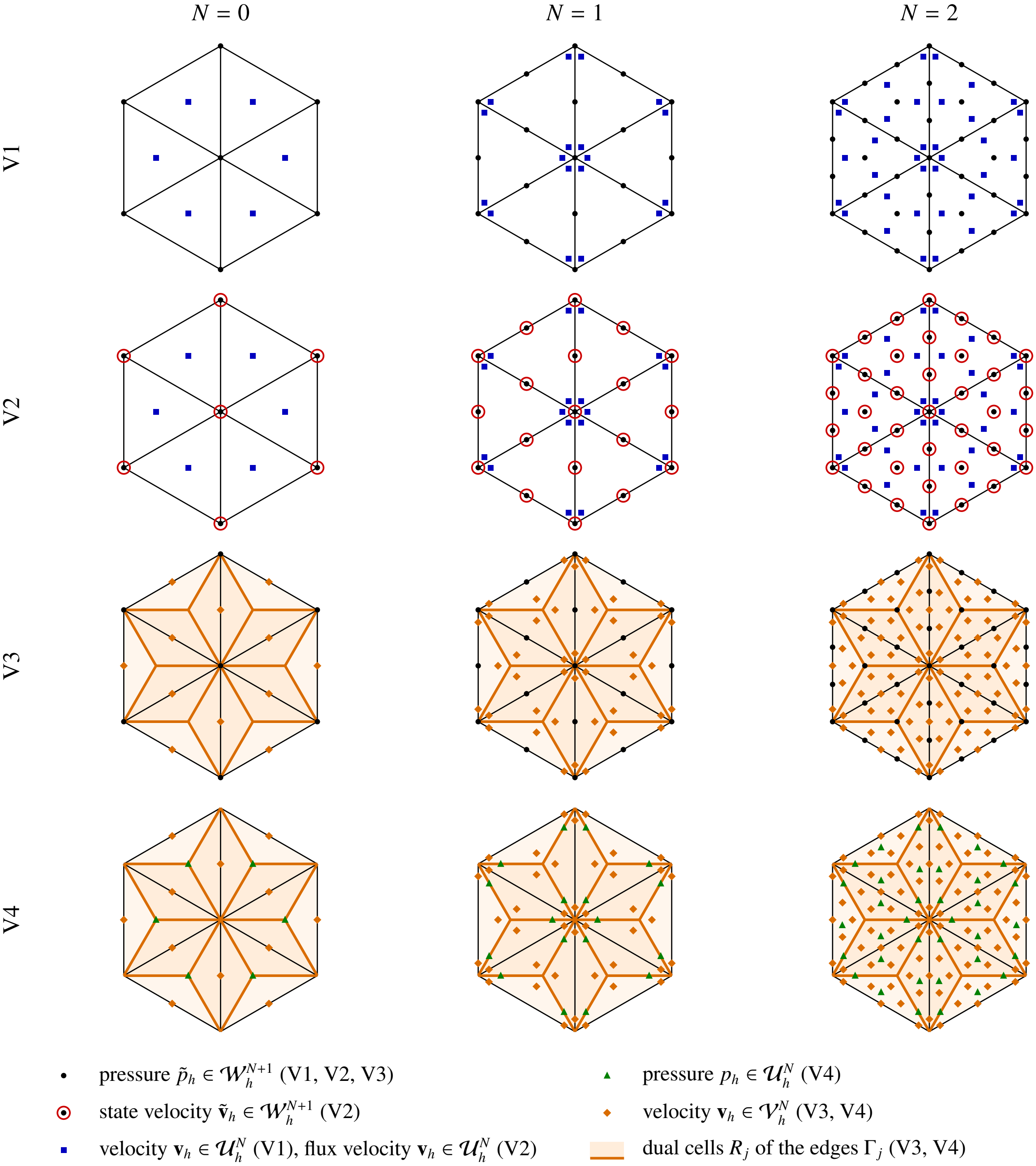}
	\caption{Location of the degrees of freedom of the four variants for $N = 0$, $1$ and $2$ (columns) on a patch of six triangles, V1 to V4 from top to bottom. V1: pressure $\tilde{p}_h$ in the continuous space $\mathcal{W}_h^{N+1}$ and velocity $\mathbf{v}_h$ in the DG space $\mathcal{U}_h^N$ of the triangles. V2: pressure and state velocity $\tilde{\mathbf{v}}_h$ in $\mathcal{W}_h^{N+1}$ and flux velocity $\mathbf{v}_h$ in $\mathcal{U}_h^N$. V3: pressure in $\mathcal{W}_h^{N+1}$ and velocity $\mathbf{v}_h$ in the space $\mathcal{V}_h^N$ of the edge-based dual cells $R_j$, which is continuous across the edge $\Gamma_j$ inside $R_j$. V4: velocity in $\mathcal{V}_h^N$ as in V3 and pressure $p_h$ in the DG space $\mathcal{U}_h^N$ of the triangles. The degrees of freedom of $\mathcal{W}_h^{N+1}$ are the Lagrange nodes of degree $N+1$, shared by the neighbouring triangles; those of $\mathcal{U}_h^N$ and $\mathcal{V}_h^N$ are drawn at the Lagrange points of degree $N$ of the triangles, respectively of the two sub-triangles of $R_j$, shifted slightly towards the barycentre of the triangle, respectively towards the midpoint of $\Gamma_j$, to indicate the cell they belong to; the pressure of V4 is shifted sideways where it would cover a velocity degree of freedom.}
	\label{fig.ho.staggering}
\end{figure}

In this paper we present and compare four different staggered semi-implicit CG-DG schemes, see Figure~\ref{fig.ho.staggering}. In the first two variants (V1 \& V2) the staggering lies in the ansatz spaces on one and the same mesh, while in the last two (V3 \& V4) the velocity is defined on an edge-based staggered dual mesh:
\begin{enumerate}
	\item V1 employs a DG velocity of degree $N$ and a continuous pressure of degree $N+1$ on the triangles. It extends the compatible DG scheme of~\cite{abgrall2025simple} for the incompressible Euler equations to the other PDE systems considered here, and the first order vertex-staggered scheme of~\cite{BernardelliGaburroDumbser2026} to arbitrary order of accuracy in space.
	\item V2 is new and employs \textit{two} different discrete velocities: a \textit{continuous state velocity} of degree $N+1$ that carries the momentum and the kinetic energy, and a \textit{discontinuous flux velocity} of degree $N$ that carries the mass fluxes and which is the only one on which the discrete divergence-free condition is imposed for the incompressible equations. Its skew-symmetric convective operator in the spirit of Temam~\cite{Temam1968} conserves momentum and kinetic energy at the same time on periodic meshes.
	\item V3 uses a DG velocity on an edge-based dual mesh, which is globally discontinuous, but continuous inside each dual cell, where it is a piecewise polynomial of degree $N$ on the two sub-triangles of the dual cell, combined with the continuous pressure of degree $N+1$ of V1 defined on the primary mesh. It extends the hybrid FV/FE schemes of~\cite{Bermudez2014,Bermudez2020,Busto2021allMach} to more general DG/FE discretizations and to arbitrary order of accuracy in space, with a pressure system that is derived at the fully discrete level and with the compatible spaces of V1 for MHD and for the GPR model. We note that exactly divergence-free hybrid FV/FE schemes for MHD have already been obtained by different means in~\cite{FAMBRI2023112493,zampa2024divergence}.
	\item V4 is the staggered semi-implicit DG scheme of Tavelli and Dumbser \cite{TavelliDumbser2014,Tavelli2015}, with the discontinuous velocity space of V3 on the dual mesh and a DG pressure of degree $N$ on the primary mesh. It serves as reference, since with the same convective form it differs from V3 only in the discrete pressure space. So far it has been applied to the incompressible Euler and Navier-Stokes equations and, in~\cite{TavelliDumbser2017}, to the compressible Euler and Navier-Stokes equations, but not yet to MHD and to the GPR model.
\end{enumerate}
All four schemes are applied to the incompressible Euler and Navier-Stokes equations, to the weakly compressible Euler equations, to the incompressible MHD equations and to the incompressible GPR model. In all of them the pressure system is derived at the fully discrete level, so that the new velocity is exactly divergence-free in the discrete sense, also on curved isoparametric meshes, and the weakly compressible schemes are shown to be asymptotic preserving (AP) on a fixed mesh and with a fixed time step. The magnetic field and the distortion field are updated with the exact curl and gradient of continuous fields, so that the magnetic field remains pointwise exactly divergence-free and, in the solid limit, the distortion field exactly curl-free, and the work of the Lorentz force and of the elastic force cancels exactly with the energy exchange in the induction and in the distortion equation, respectively.

For every scheme and for every PDE system we prove discrete conservation properties and energy estimates. In V1, V3 and V4 the standard DG convective operator produces energy terms without sign, which, with the quadrature rules used for $N \leq 3$, disappear in the energy, momentum and angular momentum conserving (EMAC) form of~\cite{Charnyi2017}, see also the fully conservative finite difference schemes of~\cite{Morinishi1998}. Our computations show that these estimates matter also in practice: in four of our test problems the energy of V3 does not always decrease with the standard form of the convective terms, while with the EMAC form it decreases in every time step up to round-off errors, and in one of them V3 with $N \geq 2$ converges on the finer meshes only with the EMAC form.

Time integration is carried out with classical implicit-explicit (IMEX) Runge-Kutta schemes~\cite{AscherRuuthSpiteri1997,PareschiRusso2005,BoscarinoPareschiRusso2013}, see also~\cite{BoscheriPareschi2021} for their use in pressure-based semi-implicit schemes. All four schemes are implemented in the same computer code and all computations are carried out on the same machine, so that the comparison of accuracy and computational efficiency on a large set of test problems with polynomial degrees up to $N = 3$ is as fair as possible.

The rest of this paper is organized as follows. In Section~\ref{sec.pde} we recall the governing PDE systems. In Section~\ref{sec.ho} we introduce the discrete spaces, the compatible operators and the four schemes for each PDE system, together with their properties and the IMEX time discretization. The numerical results are presented in Section~\ref{sec.results.ho}, and the conclusions are drawn in Section~\ref{sec.conclusions}. The proofs are given in Appendices~\ref{app.v1} to~\ref{app.v4}, one for each variant.

\section{Governing PDE systems}
\label{sec.pde}

We consider two-dimensional problems in the domain $\Omega \subset \mathbb{R}^2$. For the theoretical analysis of our schemes presented in the appendices we furthermore assume this domain to be periodic. All vector fields have three components: in-plane vectors such as the velocity $\mathbf{v} = (v_x, v_y, 0)$ and the magnetic field $\mathbf{B} = (B_x, B_y, 0)$ have a vanishing third component, while the electric field $\mathbf{E} = (0, 0, E_z)$ and the current density $\mathbf{j} = (0, 0, j_z)$ are normal to the plane.

\paragraph{Incompressible Euler equations} For a fluid with constant density $\rho$, velocity $\mathbf{v}$ and pressure $p$, the incompressible Euler equations read
\begin{subequations}
\label{eqn.pde.euler}
\begin{eqnarray}
	\frac{\partial (\rho \mathbf{v})}{\partial t} + \nabla \cdot \left( \rho \mathbf{v} \otimes \mathbf{v} \right) + \nabla p & = & 0, \label{eqn.pde.euler.mom} \\
	\nabla \cdot \mathbf{v} & = & 0, \label{eqn.pde.euler.div}
\end{eqnarray}
\end{subequations}
and smooth solutions satisfy the conservation of the kinetic energy
\begin{equation}
	\frac{\partial}{\partial t} \left( \frac{1}{2} \rho \left| \mathbf{v} \right|^2 \right) + \nabla \cdot \left( \left( \frac{1}{2} \rho \left| \mathbf{v} \right|^2 + p \right) \mathbf{v} \right) = 0.
	\label{eqn.pde.euler.energy}
\end{equation}

\paragraph{Incompressible Navier-Stokes equations} With the constant dynamic viscosity $\mu \geq 0$, the incompressible Navier-Stokes equations are obtained by adding the divergence of the viscous stress tensor $\boldsymbol{\sigma} = - \mu ( \nabla \mathbf{v} + \nabla \mathbf{v}^T - \frac{2}{3} (\nabla \cdot \mathbf{v}) \, \mathbf{I} )$ to the left-hand side of~\eqref{eqn.pde.euler.mom}. For $\nabla \cdot \mathbf{v} = 0$ this term reduces to $\nabla \cdot \boldsymbol{\sigma} = - \nabla \cdot ( \mu \nabla \mathbf{v} )$, and the incompressible Navier-Stokes equations then read
\begin{subequations}
	\label{eqn.pde.ns}
	\begin{eqnarray}
		\frac{\partial (\rho \mathbf{v})}{\partial t} + \nabla \cdot \left( \rho \mathbf{v} \otimes \mathbf{v} \right) + \nabla p & = & \nabla \cdot \left( \mu \nabla \mathbf{v} \right) , \label{eqn.pde.ns.mom} \\
		\nabla \cdot \mathbf{v} & = & 0, \label{eqn.pde.ns.div}
	\end{eqnarray}
\end{subequations}
and smooth solutions satisfy the kinetic energy equation
\begin{equation}
	\frac{\partial}{\partial t} \left( \frac{1}{2} \rho \left| \mathbf{v} \right|^2 \right) + \nabla \cdot \left( \left( \frac{1}{2} \rho \left| \mathbf{v} \right|^2 + p \right) \mathbf{v} \right) = \nabla \cdot \left( \mu \nabla \left( \frac{1}{2} \left| \mathbf{v} \right|^2 \right) \right) - \mu \, \nabla \mathbf{v} : \nabla \mathbf{v} ,
	\label{eqn.pde.ns.energy}
\end{equation}
whose last term is the viscous dissipation $\mu \, \nabla \mathbf{v} : \nabla \mathbf{v} \geq 0$.

\paragraph{Weakly compressible Euler equations} For a fluid with variable density $\rho$ and momentum $\mathbf{m} = \rho \mathbf{v}$, the inviscid compressible Euler equations of a barotropic fluid read
\begin{subequations}
\label{eqn.pde.wce}
\begin{eqnarray}
	\frac{\partial \rho}{\partial t} + \nabla \cdot \mathbf{m} & = & 0, \label{eqn.pde.wce.mass} \\
	\frac{\partial \mathbf{m}}{\partial t} + \nabla \cdot \left( \mathbf{m} \otimes \mathbf{v} \right) + \nabla p & = & 0, \label{eqn.pde.wce.mom}
\end{eqnarray}
\end{subequations}
with the pressure given by an equation of state $p = p(\rho)$. For simplicity, throughout this paper we use the isothermal equation of state $p = \rho c_0^2$ with the constant sound speed $c_0$, and the pressure is split into the constant background pressure $p_0 = \rho_0 c_0^2$ of a reference density $\rho_0$ and the deviation $p' = p - p_0$. With the Mach number $M = |\mathbf{v}| / c_0$, the relative deviation $p' / p_0$ is of the order $M^2$ for well-prepared data, while $p'$ itself is of the order $\rho_0 |\mathbf{v}|^2$, and for $M \to 0$ the system~\eqref{eqn.pde.wce} tends to the incompressible Euler equations~\eqref{eqn.pde.euler} with $\rho = \rho_0$.

\paragraph{Incompressible MHD equations} With the current density $\mathbf{j} = \nabla \times \mathbf{B}$, the incompressible resistive MHD equations with constant density can be written in the form
\begin{subequations}
\label{eqn.pde.mhd}
\begin{eqnarray}
	\frac{\partial (\rho \mathbf{v})}{\partial t} + \nabla \cdot \left( \rho \mathbf{v} \otimes \mathbf{v} \right) + \nabla p & = & \mathbf{j} \times \mathbf{B}, \label{eqn.pde.mhd.mom} \\
	\frac{\partial \mathbf{B}}{\partial t} + \nabla \times \mathbf{E} & = & 0, \qquad \mathbf{E} = - \mathbf{v} \times \mathbf{B} + \eta \, \mathbf{j}, \label{eqn.pde.mhd.ind} \\
	\nabla \cdot \mathbf{v} & = & 0, \label{eqn.pde.mhd.div}
\end{eqnarray}
\end{subequations}
with the physical resistivity $\eta \geq 0$. The involution $\nabla \cdot \mathbf{B} = 0$ holds for all times if it holds at $t = 0$, which is obvious given the structure of the induction equation. The total energy satisfies
\begin{equation}
	\frac{d}{dt} \int\limits_\Omega \left( \frac{1}{2} \rho |\mathbf{v}|^2 + \frac{1}{2} |\mathbf{B}|^2 \right) d\mathbf{x} = - \int\limits_\Omega \eta \, |\mathbf{j}|^2 \, d\mathbf{x} \leq 0,
	\label{eqn.pde.mhd.energy}
\end{equation}
because the work $\mathbf{v} \cdot (\mathbf{j} \times \mathbf{B})$ of the Lorentz force is the negative of the term $\mathbf{j} \cdot (\mathbf{v} \times \mathbf{B})$ that appears in the evolution of the magnetic energy.

\paragraph{Incompressible GPR model} The incompressible limit of the GPR model~\cite{PeshRom2014,HPRmodel} with constant density reads
\begin{subequations}
\label{eqn.pde.gpr}
\begin{eqnarray}
	\frac{\partial (\rho \mathbf{v})}{\partial t} + \nabla \cdot \left( \rho \mathbf{v} \otimes \mathbf{v} \right) + \nabla p + \nabla \cdot \boldsymbol{\sigma} & = & 0, \label{eqn.pde.gpr.mom} \\
	\frac{\partial A_{ik}}{\partial t} + \frac{\partial (A_{im} v_m)}{\partial x_k} + v_m \left( \frac{\partial A_{ik}}{\partial x_m} - \frac{\partial A_{im}}{\partial x_k} \right) & = & - \frac{\alpha_{ik}}{\theta_1}, \label{eqn.pde.gpr.A} \\
	\nabla \cdot \mathbf{v} & = & 0, \label{eqn.pde.gpr.div}
\end{eqnarray}
\end{subequations}
where $\mathbf{A}$ is the distortion field and $\theta_1 = \frac{1}{3} \rho \tau_1 c_s^2$, with the strain relaxation time $\tau_1 > 0$, is the relaxation function of~\cite{HPRmodel,boscheri2021structure} for $|\mathbf{A}| = 1$, i.e. for constant density. The elastic energy density, its derivative with respect to $\mathbf{A}$ and the stress tensor are
\begin{equation}
	\mathcal{E}_s(\mathbf{A}) = \frac{1}{4} \rho c_s^2 \, \operatorname{dev}(\mathbf{G}) : \operatorname{dev}(\mathbf{G}), \qquad
	\boldsymbol{\alpha} = \frac{\partial \mathcal{E}_s}{\partial \mathbf{A}} = \rho c_s^2 \, \mathbf{A} \operatorname{dev}(\mathbf{G}), \qquad
	\boldsymbol{\sigma} = \mathbf{A}^T \boldsymbol{\alpha},
	\label{eqn.pde.gpr.alpha}
\end{equation}
with the shear sound speed $c_s$, the metric tensor $\mathbf{G} = \mathbf{A}^T \mathbf{A}$, its trace-free part $\operatorname{dev}(\mathbf{G})$ and the notation $\mathbf{M} : \mathbf{N} = \operatorname{tr}(\mathbf{M}^T \mathbf{N})$. Taken row by row, the divergence of the stress tensor satisfies $\nabla \cdot \boldsymbol{\sigma} = \mathbf{A}^T (\nabla \cdot \boldsymbol{\alpha}) + \nabla \mathcal{E}_s + \mathbf{w}$ with $w_i = \alpha_{jk} ( \partial_k A_{ji} - \partial_i A_{jk} )$, and the gradient of the elastic energy density is absorbed into the pressure, which from now on denotes the modified pressure $p + \mathcal{E}_s$. The momentum equation then contains the elastic force $- \mathbf{A}^T (\nabla \cdot \boldsymbol{\alpha}) - \mathbf{w}$. The work $- \mathbf{v} \cdot \mathbf{A}^T (\nabla \cdot \boldsymbol{\alpha})$ cancels, after integration over $\Omega$, with the rate $- \boldsymbol{\alpha} : \nabla (\mathbf{A} \mathbf{v})$ of the elastic energy, and the work $- \mathbf{v} \cdot \mathbf{w}$ cancels pointwise with the rate $- \alpha_{ik} v_m ( \partial_m A_{ik} - \partial_k A_{im} )$ that comes from the last term on the left of~\eqref{eqn.pde.gpr.A}, so that the total energy satisfies
\begin{equation}
	\frac{d}{dt} \int\limits_\Omega \left( \frac{1}{2} \rho |\mathbf{v}|^2 + \mathcal{E}_s \right) d\mathbf{x} = - \int\limits_\Omega \frac{\boldsymbol{\alpha} : \boldsymbol{\alpha}}{\theta_1} \, d\mathbf{x} \leq 0 .
	\label{eqn.pde.gpr.energy}
\end{equation}
In the solid limit $\tau_1 \to \infty$ the source vanishes, a distortion field that is curl-free initially remains curl-free for all times, the last term on the left of~\eqref{eqn.pde.gpr.A} and the force $\mathbf{w}$ vanish, and the total energy is therefore conserved in this case. In the fluid limit $\tau_1 \to 0$ the stress tensor tends to the viscous stress of the Navier-Stokes equations $\boldsymbol{\sigma} = - \mu \left( \nabla \mathbf{v} + \nabla \mathbf{v}^T - \frac{2}{3} (\nabla \cdot \mathbf{v}) \, \mathbf{I} \right)$ with the dynamic viscosity $\mu = \frac{1}{6} \rho \tau_1 c_s^2$, i.e. for $\tau_1 \to 0$ the incompressible GPR model tends to the incompressible Navier-Stokes equations~\cite{HPRmodel,boscheri2021structure}.

\section{Four staggered CG-DG schemes}
\label{sec.ho}

In this section we describe the four different CG-DG schemes. In V1, V3 and V4 a time step consists of an explicit stage for the convective terms and the other non-stiff terms, an implicit viscous stage and a pressure stage, while in V2 the first two are combined into one transport-diffusion stage with explicit convective terms and implicit viscous terms, followed by the pressure stage. The discrete divergence-free condition is tested with the basis functions of the pressure space, and the pressure system is derived at the fully discrete level, so that the new velocity is exactly divergence-free in the discrete sense and the work of the pressure gradient cancels exactly in the discrete energy balance. The four variants differ in the staggering of the velocity with respect to the pressure, see Figure~\ref{fig.ho.staggering} and Table~\ref{tab.ho.spaces}: variants V1 and V2 are staggered in the ansatz spaces on the primary triangles, while variants V3 and V4 are staggered in the mesh. After the definition of the discrete spaces and operators in Section~\ref{sec.ho.spaces}, we present the four variants for the incompressible Euler and Navier-Stokes equations, the weakly compressible Euler equations, the incompressible MHD equations and the incompressible GPR model in Sections~\ref{sec.ho.euler} to~\ref{sec.ho.gpr}, followed by the time discretization in Section~\ref{sec.ho.imex} and a summary of the algorithm in Section~\ref{sec.ho.summary}. We use the notation of~\cite{abgrall2025simple} and the Einstein summation convention over repeated indices of the degrees of freedom.

\subsection{Discrete spaces and compatible operators}
\label{sec.ho.spaces}

The domain $\Omega$ is covered by a conforming mesh of non-overlapping triangles $T$, whose edges are denoted by $\Gamma_j$. On these triangles we define the DG space of piecewise polynomials of degree $N$ and the continuous finite element space of degree $N+1$,
\begin{equation}
	\mathcal{U}_h^N = \left\{ w_h \in L^2(\Omega) \, : \, w_h|_T \in \mathbb{P}_N(T) \textnormal{ for every triangle } T \right\}, \qquad
	\mathcal{W}_h^{N+1} = \mathcal{U}_h^{N+1} \cap C^0(\Omega),
	\label{eqn.ho.spaces}
\end{equation}
which are applied componentwise to vector and matrix fields. The basis functions of $\mathcal{U}_h^N$ are denoted by $\phi_c$ and those of $\mathcal{W}_h^{N+1}$, the nodal Lagrange basis functions of degree $N+1$ with equidistant nodes on the edges, by $\psi_p$. All volume integrals are computed with a quadrature rule that is exact for polynomials of degree $3N+3$, and all edge integrals with $N+2$ Gauss-Legendre points. The indices $a$, $c$ and $d$ refer to the degrees of freedom of the DG space and the indices $p$, $q$ and $r$ to those of the finite element space. Functions of the continuous finite element space are marked with a tilde,
\begin{equation}
	w_h = \phi_c \, w_c \in \mathcal{U}_h^N, \qquad \tilde{w}_h = \psi_p \, w_p \in \mathcal{W}_h^{N+1}.
	\label{eqn.ho.ansatz}
\end{equation}
For $N = 0$ the functions $\phi_c$ are the characteristic functions of the triangles and the functions $\psi_p$ the piecewise linear basis functions (hat functions) of the vertices, so that the degrees of freedom are the cell values and the vertex values. With the mass matrix of the DG space, the global mass matrix of the finite element space and the stiffness tensor
\begin{equation}
	D_{ac} = \int\limits_\Omega \phi_a \, \phi_c \, d\mathbf{x}, \qquad
	M_{pq} = \int\limits_\Omega \psi_p \, \psi_q \, d\mathbf{x}, \qquad
	\mathbf{K}_{cp} = \int\limits_\Omega \phi_c \, \nabla \psi_p \, d\mathbf{x},
	\label{eqn.ho.matrices}
\end{equation}
where $\mathbf{K}_{cp}$ is extended by a vanishing third component when it appears in a cross product, the discrete primary and dual nabla operators of~\cite{abgrall2025simple} read
\begin{equation}
	\nabla_c^p = D^{-1}_{ca} \, \mathbf{K}_{ap}, \qquad \tilde{\nabla}_p^c = - \mathbf{K}_{cp},
	\label{eqn.ho.operators}
\end{equation}
with $D^{-1}_{ca}$ the entries of the inverse of the block-diagonal matrix $\mathbb{D} = (D_{ac})$. Divergence and curl are obtained by replacing the product with the dot and the cross product; for a vector field $\mathbf{z}_q$ the primary gradient is the matrix $(\nabla_c^q \mathbf{z}_q)_{ik} = D^{-1}_{ca} K_{aqk} z_{iq}$, and for a matrix field $\mathbf{W}_c$ the dual divergence is taken row by row, $(\tilde{\nabla}_p^c \cdot \mathbf{W}_c)_i = - K_{cpk} W_{ikc}$. Since the gradient of a continuous piecewise polynomial of degree $N+1$ is a piecewise polynomial of degree $N$, the primary operator is exact,
\begin{equation}
	\phi_c \, \nabla_c^q Z_q = \nabla \tilde{Z}_h, \qquad \phi_c \, \nabla_c^q \times \mathbf{a}_q = \nabla \times \tilde{\mathbf{a}}_h, \qquad \phi_c \, \nabla_c^q \mathbf{z}_q = \nabla \tilde{\mathbf{z}}_h,
	\label{eqn.ho.exact}
\end{equation}
while the dual operator is the derivative in the sense of distributions, tested with $\psi_p$, e.g. $\tilde{\nabla}_p^c \cdot \mathbf{w}_c = - \int_\Omega \nabla \psi_p \cdot \mathbf{w}_h \, d\mathbf{x}$, and it deliberately does not contain the inverse of the global mass matrix $\mathbb{M} = (M_{pq})$. The composition of the two operators is the stiffness matrix $\mathbb{K} = (K_{pq})$ of the continuous finite elements of degree $N+1$,
\begin{equation}
	- \tilde{\nabla}_p^c \cdot \nabla_c^q Z_q = K_{pq} \, Z_q, \qquad K_{pq} = \mathbf{K}_{cp} \cdot D^{-1}_{ca} \, \mathbf{K}_{aq} = \int\limits_\Omega \nabla \psi_p \cdot \nabla \psi_q \, d\mathbf{x},
	\label{eqn.ho.stiffness}
\end{equation}
since $\mathbf{K}_{cp} \cdot D^{-1}_{ca} \mathbf{K}_{aq} Z_q = \int_\Omega \nabla \psi_p \cdot \nabla \tilde{Z}_h \, d\mathbf{x}$ by~\eqref{eqn.ho.exact}, see \cite{abgrall2025simple}.

\begin{lemma}[Compatibility and duality]
\label{lemma.ho.compat}
For all $\tilde{Z}_h$, $\tilde{\mathbf{a}}_h = (0, 0, \tilde{a}_h)$ and $\tilde{\mathbf{z}}_h$ in $\mathcal{W}_h^{N+1}$ and all $\mathbf{w}_h$ and $\mathbf{W}_h$ in $\mathcal{U}_h^N$ the discrete vector calculus identities
\begin{equation}
	\tilde{\nabla}_p^c \cdot \left( \nabla_c^q \times \mathbf{a}_q \right) = 0, \qquad
	\tilde{\nabla}_p^c \times \left( \nabla_c^q Z_q \right) = 0, \qquad
	\tilde{\nabla}_p^c \times \left( \nabla_c^q \mathbf{z}_q \right) = 0,
	\label{eqn.ho.compat}
\end{equation}
where the last one is understood row by row, hold for every node $p$ whose basis function $\psi_p$ vanishes on $\partial \Omega$, in particular for all $p$ on a periodic mesh, and the duality relations
\begin{equation}
\label{eqn.ho.duality}
	\int\limits_\Omega \mathbf{w}_h \cdot \nabla \tilde{Z}_h \, d\mathbf{x} = - Z_p \, \tilde{\nabla}_p^c \cdot \mathbf{w}_c,  \qquad
	\int\limits_\Omega \mathbf{w}_h \cdot \nabla \times \tilde{\mathbf{a}}_h \, d\mathbf{x} = \mathbf{a}_p \cdot \tilde{\nabla}_p^c \times \mathbf{w}_c,  \qquad
	\int\limits_\Omega \mathbf{W}_h : \nabla \tilde{\mathbf{z}}_h \, d\mathbf{x} = - \mathbf{z}_p \cdot \tilde{\nabla}_p^c \cdot \mathbf{W}_c,
\end{equation}
hold.
\end{lemma}
\begin{proof}
The identities~\eqref{eqn.ho.compat} follow from the discrete Schwarz theorem, i.e. from the symmetry of $K_{cpj} D^{-1}_{ca} K_{aqk} = \int_\Omega \partial_j \psi_p \, \partial_k \psi_q \, d\mathbf{x}$ in the tensor indices $j$ and $k$, see Lemma~1 and Theorem~1 of~\cite{abgrall2025simple}. The duality relations follow by inserting the ansatz~\eqref{eqn.ho.ansatz} and the definitions~\eqref{eqn.ho.matrices} and~\eqref{eqn.ho.operators}; for instance, $\int_\Omega \mathbf{w}_h \cdot ( \nabla \psi_p \times \mathbf{a}_p ) \, d\mathbf{x} = \mathbf{a}_p \cdot \int_\Omega \mathbf{w}_h \times \nabla \psi_p \, d\mathbf{x} = - \mathbf{a}_p \cdot ( \mathbf{K}_{cp} \times \mathbf{w}_c )$ gives the second relation of~\eqref{eqn.ho.duality}.
\end{proof}

The transfer between the two spaces is carried out with the $L^2$ projections $\Pi_D$ onto $\mathcal{U}_h^N$ and $\Pi_M$ onto $\mathcal{W}_h^{N+1}$, which are defined for every $f \in L^2(\Omega)$ by
\begin{equation}
	D_{ac} \left( \Pi_D f \right)_c = \int\limits_\Omega \phi_a \, f \, d\mathbf{x}, \qquad
	M_{pq} \left( \Pi_M f \right)_q = \int\limits_\Omega \psi_p \, f \, d\mathbf{x}.
	\label{eqn.ho.proj}
\end{equation}
The projection $\Pi_D$ is local to every triangle, while $\Pi_M$ requires the solution of a linear system with the symmetric positive definite matrix $\mathbb{M}$, which is solved with the conjugate gradient method.

\begin{lemma}[Properties of the projections]
\label{lemma.ho.proj}
For all $f \in L^2(\Omega)$, $\mathbf{f} \in L^2(\Omega)^3$, $\mathbf{w}_h \in \mathcal{U}_h^N$ and $\tilde{\mathbf{w}}_h \in \mathcal{W}_h^{N+1}$,
\begin{subequations}
\label{eqn.ho.proj.prop}
\begin{eqnarray}
	\int\limits_\Omega \Pi_D \mathbf{f} \cdot \mathbf{w}_h \, d\mathbf{x} = \int\limits_\Omega \mathbf{f} \cdot \mathbf{w}_h \, d\mathbf{x}, & \qquad & \int\limits_\Omega \Pi_M \mathbf{f} \cdot \tilde{\mathbf{w}}_h \, d\mathbf{x} = \int\limits_\Omega \mathbf{f} \cdot \tilde{\mathbf{w}}_h \, d\mathbf{x}, \label{eqn.ho.proj.adj} \\
	\int\limits_\Omega \Pi_D f \, d\mathbf{x} = \int\limits_\Omega f \, d\mathbf{x}, & \qquad & \int\limits_\Omega \Pi_M f \, d\mathbf{x} = \int\limits_\Omega f \, d\mathbf{x}, \label{eqn.ho.proj.cons} \\
	\int\limits_\Omega \left| \Pi_D \mathbf{f} \right|^2 d\mathbf{x} \leq \int\limits_\Omega |\mathbf{f}|^2 \, d\mathbf{x}, & \qquad & \int\limits_\Omega \left| \Pi_M \mathbf{f} \right|^2 d\mathbf{x} \leq \int\limits_\Omega |\mathbf{f}|^2 \, d\mathbf{x}. \label{eqn.ho.proj.bound}
\end{eqnarray}
\end{subequations}
\end{lemma}
\begin{proof}
The adjointness~\eqref{eqn.ho.proj.adj} is the definition~\eqref{eqn.ho.proj}, \eqref{eqn.ho.proj.cons} follows since the constants belong to both spaces, and~\eqref{eqn.ho.proj.bound} follows from~\eqref{eqn.ho.proj.adj} with $\mathbf{w}_h = \Pi_D \mathbf{f}$, respectively $\tilde{\mathbf{w}}_h = \Pi_M \mathbf{f}$, and the Cauchy-Schwarz inequality.
\end{proof}

The velocity of V3 and V4 is defined on an edge-based dual mesh, as in the staggered semi-implicit DG schemes of~\cite{TavelliDumbser2014,Tavelli2015} and in the hybrid finite volume / finite element schemes of~\cite{Bermudez2014,Bermudez2020}. For every edge $\Gamma_j$ of the triangles, the dual cell $R_j = T_{\ell(j),j} \cup T_{r(j),j}$ is the quadrilateral whose corners are the two vertices of $\Gamma_j$ and the barycentres of the two triangles $T_{\ell(j)}$ and $T_{r(j)}$ that share $\Gamma_j$, and $T_{i,j} = R_j \cap T_i$ are its two sub-triangles, which have the edge $\Gamma_j$ in common; for an edge on the boundary, $R_j$ is the single sub-triangle of the adjacent triangle. The space of the dual velocity is
\begin{equation}
	\mathcal{V}_h^N = \left\{ w_h \in L^2(\Omega) \, : \, w_h|_{R_j} \in C^0(R_j) \textnormal{ and } w_h|_{T_{i,j}} \in \mathbb{P}_N(T_{i,j}) \textnormal{ for } i \in \{ \ell(j), r(j) \} \textnormal{ and every edge } \Gamma_j \right\},
	\label{eqn.v3.space}
\end{equation}
which is applied componentwise to the velocity. It is a DG space on the dual mesh, whose ansatz in every dual cell is a continuous finite element space of degree $N$ on the submesh formed by the two sub-triangles, with $(N+1)^2$ degrees of freedom per dual cell and per velocity component. The velocity is therefore continuous across the edge $\Gamma_j$ inside $R_j$ and discontinuous across the boundaries of the dual cells, which lie inside the triangles of the primary mesh. The degrees of freedom of $\mathcal{V}_h^N$ are referred to by the Greek indices $\gamma$ and $\omega$.

\begin{table}[!tb]
	\centering
	\caption{Spaces of the variables of the four variants, the projection of the Lorentz force and of the elastic force onto the velocity space, the discretization of the convective terms (Rusanov flux on the edges of the triangles in V1 and on the boundaries of the dual cells in V3 and V4, central skew-symmetric form of Temam in V2) and the matrix of the pressure system, and the subsections in which every variant is defined for every PDE system.}
	\renewcommand{\arraystretch}{1.3}
	\setlength{\tabcolsep}{4pt}
	\begin{tabular}{lcccc}
		 & V1 & V2 & V3 & V4 \\
		\hline
		velocity $\mathbf{v}_h$ & $\mathcal{U}_h^N$ & $\tilde{\mathbf{v}}_h \in \mathcal{W}_h^{N+1}$, $\mathbf{v}_h \in \mathcal{U}_h^N$ & $\mathcal{V}_h^N$ & $\mathcal{V}_h^N$ \\
		$p_h$, $\rho_h$ & $\mathcal{W}_h^{N+1}$ & $\mathcal{W}_h^{N+1}$ & $\mathcal{W}_h^{N+1}$ & $\mathcal{U}_h^N$ \\
		$\mathbf{B}_h$, $\mathbf{A}_h$ & $\mathcal{U}_h^N$ & $\mathcal{U}_h^N$ & $\mathcal{U}_h^N$ & $\mathcal{U}_h^N$ \\
		$\tilde{\mathbf{j}}_h$, $\tilde{\mathbf{E}}_h$, $\tilde{\mathbf{z}}_h$, $\tilde{\mathbf{d}}_h$ & $\mathcal{W}_h^{N+1}$ & $\mathcal{W}_h^{N+1}$ & $\mathcal{W}_h^{N+1}$ & $\mathcal{W}_h^{N+1}$ \\
		forces & $\Pi_D$ & $\Pi_M$ & $\Pi_V$ & $\Pi_V$ \\
		convection & Rusanov & Temam & Rusanov & Rusanov \\
		pressure matrix & $\mathbb{K}$ & $\mathbb{K}$ & $\hat{\mathbb{K}}$ & $\check{\mathbb{K}}$ \\
		\hline
		Euler, Navier-Stokes & \ref{sec.ho.euler.v1} & \ref{sec.ho.euler.v2} & \ref{sec.ho.euler.v3} & \ref{sec.ho.euler.v4} \\
		weakly compressible Euler & \ref{sec.ho.wce.v1} & \ref{sec.ho.wce.v2} & \ref{sec.ho.wce.v3} & \ref{sec.ho.wce.v4} \\
		MHD & \ref{sec.ho.mhd.v1} & \ref{sec.ho.mhd.v2} & \ref{sec.ho.mhd.v3} & \ref{sec.ho.mhd.v4} \\
		GPR & \ref{sec.ho.gpr.v1} & \ref{sec.ho.gpr.v2} & \ref{sec.ho.gpr.v3} & \ref{sec.ho.gpr.v4} \\
		\hline
	\end{tabular}
	\label{tab.ho.spaces}
\end{table}

\subsection{Incompressible Euler and Navier-Stokes equations}
\label{sec.ho.euler}

The velocity that carries the mass fluxes, i.e. the DG velocity in V1, the flux velocity in V2 and the dual velocity in V3, satisfies the discrete divergence-free condition tested with the basis functions $\psi_p$ of the pressure space,
\begin{equation}
	\tilde{\nabla}_p^c \cdot \mathbf{v}_c^n = - \int\limits_\Omega \nabla \psi_p \cdot \mathbf{v}_h^n \, d\mathbf{x} = 0 \qquad \textnormal{for all } p,
	\label{eqn.ho.divfree}
\end{equation}
with $\hat{\nabla}_p^\gamma \cdot \mathbf{v}_\gamma^n$ of Section~\ref{sec.ho.euler.v3} in place of $\tilde{\nabla}_p^c \cdot \mathbf{v}_c^n$ in V3, and in V4 the corresponding condition~\eqref{eqn.v4.div} tested with the DG basis functions of the triangles. In every variant the pressure system is obtained by inserting the pressure correction into this condition.

\subsubsection{\texorpdfstring{Variant V1: $\mathbf{v}_h \in \mathcal{U}_h^N, \ \tilde{p}_h \in \mathcal{W}_h^{N+1}$}{Variant V1: DG velocity, continuous pressure}}
\label{sec.ho.euler.v1}
As in~\cite{abgrall2025simple}, V1 has a single velocity, i.e. state velocity and flux velocity coincide. Since the discrete divergence-free condition~\eqref{eqn.ho.divfree} is tested only with the functions of $\mathcal{W}_h^{N+1}$, while the velocity is a DG function, a skew-symmetric form of the convective terms with the mass flux of the DG velocity conserves either the kinetic energy or the momentum exactly, but not both, in contrast to V2, see Lemma~\ref{lemma.ho.bpq} and the discussion after it. V1 therefore uses the standard DG discretization of the convective terms in conservation form with a Rusanov flux, which conserves the momentum exactly. Since the DG velocity satisfies the divergence-free condition only in the weak sense~\eqref{eqn.ho.divfree}, the energy production of these convective terms contains a volume term and an edge term without sign, see Lemma~\ref{lemma.v1.conv}. Both terms are removed by the energy, momentum and angular momentum conserving (EMAC) form of~\cite{Charnyi2017}, in which the kinetic energy $k = \frac{1}{2} |\mathbf{v}|^2$ is added to the convective flux, $\rho \, \mathbf{v} \otimes \mathbf{v} + \rho \, k \, \mathbf{I}$, and subtracted from the pressure, which becomes the modified pressure $p - \rho k$; in this form the convective operator dissipates the kinetic energy for every DG velocity, without any divergence condition, see Lemma~\ref{lemma.v1.conv}. The same holds for V3 and V4, with the dual cells in place of the triangles. The velocity $\mathbf{v}_h = \phi_c \, \mathbf{v}_c \in \mathcal{U}_h^N$ carries the momentum and the kinetic energy $\mathcal{E} = \int_\Omega \frac{1}{2} \rho \, |\mathbf{v}_h|^2 \, d\mathbf{x}$. For every DG basis function $\phi_a$ with support in the triangle $T$ the explicit stage reads
\begin{equation}
	\rho \, D_{ac} \left( \mathbf{v}_c^* - \mathbf{v}_c^n \right) = \Delta t \int\limits_T \rho \left( \mathbf{v}_h^n \cdot \nabla \phi_a \right) \mathbf{v}_h^n \, d\mathbf{x} - \Delta t \int\limits_{\partial T} \phi_a \, \hat{\mathbf{f}}\left( \mathbf{v}_h^{n,-}, \mathbf{v}_h^{n,+}, \mathbf{n} \right) dS,
	\label{eqn.v1.conv}
\end{equation}
with the outward unit normal vector $\mathbf{n}$ of $T$, the boundary-extrapolated values $\mathbf{v}^-$ from the interior of $T$ and $\mathbf{v}^+$ from the neighbour triangle, and the Rusanov flux
\begin{equation}
	\hat{\mathbf{f}}\left( \mathbf{v}^-, \mathbf{v}^+, \mathbf{n} \right) = \frac{1}{2} \rho \left( \left( \mathbf{v}^- \cdot \mathbf{n} \right) \mathbf{v}^- + \left( \mathbf{v}^+ \cdot \mathbf{n} \right) \mathbf{v}^+ \right) - \frac{1}{2} \rho \, s \left( \mathbf{v}^+ - \mathbf{v}^- \right), \qquad s = 2 \max\left( |\mathbf{v}^-|, |\mathbf{v}^+| \right),
	\label{eqn.v1.rusanov}
\end{equation}
whose dissipation speed contains the full velocity vector and not only its normal component, as in the first order scheme of~\cite{BernardelliGaburroDumbser2026}. In the EMAC form, the right-hand side of~\eqref{eqn.v1.conv} contains in addition the volume term $\Delta t \int_T \rho \, k_h^n \nabla \phi_a \, d\mathbf{x}$ with $k_h^n = \frac{1}{2} |\mathbf{v}_h^n|^2$, and the flux~\eqref{eqn.v1.rusanov} the term $\frac{1}{2} \rho \, ( k^- + k^+ ) \, \mathbf{n}$ with $k^\pm = \frac{1}{2} |\mathbf{v}^\pm|^2$; the pressure stage then yields the modified pressure, from which the pressure is recovered by adding $\rho \, \Pi_M k_h$, and the largest eigenvalue of the convective flux is $3 |\mathbf{v}|$ instead of $2 |\mathbf{v}|$. For the incompressible Navier-Stokes equations the linear system for the viscous terms is posed in the continuous space $\mathcal{W}_h^{N+1}$: with $\tilde{\mathbf{w}}_h = \psi_p \mathbf{w}_p = \Pi_M \mathbf{v}_h^*$ the auxiliary velocity $\tilde{\mathbf{u}}_h = \psi_p \mathbf{u}_p \in \mathcal{W}_h^{N+1}$ and the new DG velocity are given by
\begin{equation}
	\rho \, M_{pq} \left( \mathbf{u}_q - \mathbf{w}_q \right) + \Delta t \, \mu \, K_{pq} \, \mathbf{u}_q = 0, \qquad
	\mathbf{v}_h^{**} = \mathbf{v}_h^* + \Pi_D \left( \tilde{\mathbf{u}}_h - \tilde{\mathbf{w}}_h \right),
	\label{eqn.v1.visc}
\end{equation}
i.e. the viscous stress $\mu \nabla \tilde{\mathbf{u}}_h$ is represented exactly in $\mathcal{U}_h^N$, and only the viscous correction is projected onto the DG space; this stage conserves the total momentum and does not increase the kinetic energy, see Lemma~\ref{lemma.v1.visc}. The pressure stage corrects the velocity itself,
\begin{equation}
	\mathbf{v}_c^{n+1} = \mathbf{v}_c^{**} - \frac{\Delta t}{\rho} \nabla_c^q p_q^{n+1}, \qquad
	\frac{\Delta t}{\rho} \, K_{pq} \, p_q^{n+1} = - \tilde{\nabla}_p^c \cdot \mathbf{v}_c^{**},
	\label{eqn.v1.pressure}
\end{equation}
where $\mathbf{v}_h^{**} = \mathbf{v}_h^*$ for the Euler equations and the second equation in \eqref{eqn.v1.pressure} is the classical pressure Poisson equation discretized with continuous finite elements, see the appendix of~\cite{AbgrallDumbserMaireZampa2026}. Since the gradient of the pressure belongs exactly to $\mathcal{U}_h^N$, the matrix of the fully discrete pressure system is the stiffness matrix~\eqref{eqn.ho.stiffness} of the finite elements of degree $N+1$, and the pressure stage is the $L^2$-orthogonal projection of $\mathbf{v}_h^{**}$ onto the discretely divergence-free functions of $\mathcal{U}_h^N$, see Lemma~\ref{lemma.v1.pressure}. At $t = 0$ the velocity is the discrete curl $\mathbf{v}_c^0 = \nabla_c^q \times \boldsymbol{\Psi}_q$ of the continuous interpolant of the stream function $\boldsymbol{\Psi} = (0, 0, \Psi)$, $\mathbf{v} = \nabla \times \boldsymbol{\Psi}$, which satisfies the discrete divergence-free condition by Lemma~\ref{lemma.ho.compat}.

\subsubsection{\texorpdfstring{Variant V2: $\tilde{\mathbf{v}}_h \in \mathcal{W}_h^{N+1}, \ \mathbf{v}_h \in \mathcal{U}_h^N, \ \tilde{p}_h \in \mathcal{W}_h^{N+1}$}{Variant V2: continuous state velocity, DG flux velocity, continuous pressure}}
\label{sec.ho.euler.v2}
At the time $t^n$ the scheme stores the state velocity $\tilde{\mathbf{v}}_h^n = \psi_p \mathbf{v}_p^n \in \mathcal{W}_h^{N+1}$, which carries the momentum and the kinetic energy
\begin{equation}
	\mathcal{E}^n = \int\limits_\Omega \frac{1}{2} \rho \, |\tilde{\mathbf{v}}_h^n|^2 \, d\mathbf{x} = \frac{1}{2} \rho \, \mathbf{v}_p^n \cdot M_{pq} \, \mathbf{v}_q^n,
	\label{eqn.ho.energy}
\end{equation}
and the flux velocity $\mathbf{v}_h^n = \phi_c \mathbf{v}_c^n \in \mathcal{U}_h^N$, which satisfies the discrete divergence-free condition~\eqref{eqn.ho.divfree}. With the mass flux $\mathbf{m}_h^n = \rho \, \mathbf{v}_h^n$ we define the matrix
\begin{equation}
	b_{pq}^n = \frac{1}{2} \int\limits_\Omega \left( \psi_q \, \mathbf{m}_h^n \cdot \nabla \psi_p - \psi_p \, \mathbf{m}_h^n \cdot \nabla \psi_q \right) d\mathbf{x},
	\label{eqn.ho.bpq}
\end{equation}
and the transport-diffusion stage, with explicit convective terms and the implicit viscous term of the incompressible Navier-Stokes equations, reads
\begin{equation}
	\rho \, M_{pq} \left( \mathbf{v}_q^* - \mathbf{v}_q^n \right) + \Delta t \, \mu \, K_{pq} \, \mathbf{v}_q^* = \Delta t \, b_{pq}^n \, \mathbf{v}_q^n .
	\label{eqn.ho.conv}
\end{equation}
Tested with $\psi_p$, the right-hand side is the skew-symmetric form of Temam~\cite{Temam1968},
\begin{equation}
	b_{pq}^n \, \mathbf{v}_q^n = \frac{1}{2} \int\limits_\Omega \left( \left( \mathbf{m}_h^n \cdot \nabla \psi_p \right) \tilde{\mathbf{v}}_h^n - \psi_p \left( \mathbf{m}_h^n \cdot \nabla \right) \tilde{\mathbf{v}}_h^n \right) d\mathbf{x},
	\label{eqn.ho.temam}
\end{equation}
i.e. the mean of the conservative and of the convective weak form of $- \nabla \cdot ( \rho \mathbf{v} \otimes \mathbf{v} )$, and the viscous term is the dual divergence of the primary gradient, $- \mu K_{pq} \mathbf{v}_q = \tilde{\nabla}_p^c \cdot ( \mu \nabla_c^q \mathbf{v}_q )$, i.e. the viscous stress $\mu \nabla \tilde{\mathbf{v}}_h$ is represented exactly in the DG space. The matrix $\rho \mathbb{M} + \Delta t \mu \mathbb{K}$ of~\eqref{eqn.ho.conv} is symmetric and positive definite and is inverted with the conjugate gradient method, separately for every velocity component.
The matrix~\eqref{eqn.ho.bpq} is antisymmetric, and if the flux velocity satisfies~\eqref{eqn.ho.divfree}, its row and column sums vanish, so that the convective operator conserves momentum and kinetic energy, see Lemma~\ref{lemma.ho.bpq}, and the transport-diffusion stage changes the kinetic energy only by the viscous dissipation and by the energy gain $\mathcal{G}^n = O(\Delta t^2)$ of the explicit Euler method, see Lemma~\ref{lemma.ho.conv}.

In the pressure stage, the flux velocity that is corrected by the pressure is the $L^2$ projection of the state velocity onto the DG space, and the pressure correction of the flux velocity and the discrete divergence-free condition read
\begin{equation}
	\mathbf{v}_h^* = \Pi_D \tilde{\mathbf{v}}_h^*, \qquad
	\mathbf{v}_c^{n+1} = \mathbf{v}_c^* - \frac{\Delta t}{\rho} \nabla_c^q p_q^{n+1}, \qquad
	\tilde{\nabla}_p^c \cdot \mathbf{v}_c^{n+1} = 0,
	\label{eqn.ho.proj.step}
\end{equation}
with the pressure $\tilde{p}_h^{n+1} = \psi_q p_q^{n+1} \in \mathcal{W}_h^{N+1}$. Inserting the second relation into the third one gives, with~\eqref{eqn.ho.stiffness}, the pressure system
\begin{equation}
	\frac{\Delta t}{\rho} \, K_{pq} \, p_q^{n+1} = - \tilde{\nabla}_p^c \cdot \mathbf{v}_c^*,
	\label{eqn.ho.pressure}
\end{equation}
whose matrix is the stiffness matrix of the continuous finite elements of degree $N+1$, which is symmetric and positive definite on the pressures with zero mean. Finally, the state velocity receives the projection of the same pressure correction,
\begin{equation}
	\tilde{\mathbf{v}}_h^{n+1} = \tilde{\mathbf{v}}_h^* - \frac{\Delta t}{\rho} \, \Pi_M \mathbf{g}_h, \qquad \mathbf{g}_h = \nabla \tilde{p}_h^{n+1} = \phi_c \, \nabla_c^q p_q^{n+1} .
	\label{eqn.ho.nodal}
\end{equation}
Only the correction is projected back onto the finite element space and not the flux velocity itself, since $\Pi_M \Pi_D \tilde{\mathbf{v}}_h$ differs from $\tilde{\mathbf{v}}_h$ by an error of the order $h^{N+1}$, which would be committed in every time step. At $t = 0$ the state velocity $\tilde{\mathbf{v}}_h^0$ is the interpolant of the initial velocity at the nodes of $\mathcal{W}_h^{N+1}$, and the flux velocity $\mathbf{v}_h^0$ is obtained from $\mathbf{v}_h^* = \Pi_D \tilde{\mathbf{v}}_h^0$ by~\eqref{eqn.ho.proj.step} and~\eqref{eqn.ho.pressure}; the state velocity is not corrected.

On a periodic mesh the time step conserves the total momentum $\int_\Omega \rho \, \tilde{\mathbf{v}}_h \, d\mathbf{x}$, the new flux velocity satisfies the discrete divergence-free condition exactly, and the pressure stage removes at least the kinetic energy $\frac{\Delta t^2}{2 \rho} \int_\Omega |\nabla \tilde{p}_h^{n+1}|^2 \, d\mathbf{x}$, so that only the explicit Euler gain $\mathcal{G}^n$ can increase the kinetic energy in the complete time step, see Proposition~\ref{prop.ho.cons}, Lemma~\ref{lemma.ho.pressure} and Theorem~\ref{theorem.ho.euler}.

\subsubsection{\texorpdfstring{Variant V3: $\mathbf{v}_h \in \mathcal{V}_h^N, \ \tilde{p}_h \in \mathcal{W}_h^{N+1}$}{Variant V3: dual DG velocity, continuous pressure}}
\label{sec.ho.euler.v3}
The velocity of V3 is a single function $\mathbf{v}_h = \hat{\phi}_\gamma \, \mathbf{v}_\gamma$ in the space $\mathcal{V}_h^N$ of the edge-based dual mesh~\eqref{eqn.v3.space}, which carries the momentum and the kinetic energy $\mathcal{E} = \int_\Omega \frac{1}{2} \rho \, |\mathbf{v}_h|^2 \, d\mathbf{x}$. With the basis functions $\hat{\phi}_\gamma$ of $\mathcal{V}_h^N$, the $L^2$ projection $\Pi_V$ onto $\mathcal{V}_h^N$ and the matrices
\begin{equation}
	\hat{D}_{\omega\gamma} = \int\limits_\Omega \hat{\phi}_\omega \, \hat{\phi}_\gamma \, d\mathbf{x}, \qquad
	\hat{\mathbf{K}}_{\gamma p} = \int\limits_\Omega \hat{\phi}_\gamma \, \nabla \psi_p \, d\mathbf{x}, \qquad
	\hat{K}_{pq} = \hat{\mathbf{K}}_{\gamma p} \cdot \hat{D}^{-1}_{\gamma\omega} \, \hat{\mathbf{K}}_{\omega q} = \int\limits_\Omega \Pi_V \nabla \psi_p \cdot \Pi_V \nabla \psi_q \, d\mathbf{x},
	\label{eqn.v3.matrices}
\end{equation}
with $\hat{\mathbb{D}} = (\hat{D}_{\omega\gamma})$ and $\hat{\mathbb{K}} = (\hat{K}_{pq})$, the discrete gradient from $\mathcal{W}_h^{N+1}$ into $\mathcal{V}_h^N$ and the discrete divergence from $\mathcal{V}_h^N$ into $\mathcal{W}_h^{N+1}$ are $\hat{\nabla}_\gamma^q p_q = \hat{D}^{-1}_{\gamma\omega} \hat{\mathbf{K}}_{\omega q} p_q$ and $\hat{\nabla}_p^\gamma \cdot \mathbf{w}_\gamma = - \hat{\mathbf{K}}_{\gamma p} \cdot \mathbf{w}_\gamma = - \int_\Omega \nabla \psi_p \cdot \mathbf{w}_h \, d\mathbf{x}$, whose composition is $- \hat{\nabla}_p^\gamma \cdot \hat{\nabla}_\gamma^q Z_q = \hat{K}_{pq} \, Z_q$. Since the normal component of $\nabla \psi_p$ jumps across the edges $\Gamma_j$, the gradient of the pressure does not belong to $\mathcal{V}_h^N$, and $\hat{\phi}_\gamma \hat{\nabla}_\gamma^q p_q = \Pi_V \nabla \tilde{p}_h$ is its $L^2$ projection, while the duality relation $\int_\Omega \mathbf{w}_h \cdot \Pi_V \nabla \tilde{p}_h \, d\mathbf{x} = - p_p \, \hat{\nabla}_p^\gamma \cdot \mathbf{w}_\gamma$ still holds for all $\mathbf{w}_h \in \mathcal{V}_h^N$. Inserting the pressure correction into the discrete divergence-free condition gives the fully discrete pressure system
\begin{equation}
	\mathbf{v}_\gamma^{n+1} = \mathbf{v}_\gamma^{**} - \frac{\Delta t}{\rho} \hat{\nabla}_\gamma^q p_q^{n+1}, \qquad
	\frac{\Delta t}{\rho} \, \hat{K}_{pq} \, p_q^{n+1} = - \hat{\nabla}_p^\gamma \cdot \mathbf{v}_\gamma^{**},
	\label{eqn.v3.pressure}
\end{equation}
whose matrix $\hat{\mathbb{K}}$ is symmetric and positive semidefinite and, in contrast to V1 and V2, differs from the stiffness matrix $\mathbb{K}$. With the largest constant $\beta$ such that $\| \Pi_V \nabla \tilde{Z}_h \| \geq \beta \, \| \nabla \tilde{Z}_h \|$ for all $\tilde{Z}_h \in \mathcal{W}_h^{N+1}$, the bound~\eqref{eqn.ho.proj.bound}, which holds for $\Pi_V$ with the same proof, gives the spectral equivalence
\begin{equation}
	\beta^2 \, Z_p \, K_{pq} \, Z_q \leq Z_p \, \hat{K}_{pq} \, Z_q \leq Z_p \, K_{pq} \, Z_q \qquad \textnormal{for all } Z_p,
	\label{eqn.v3.infsup}
\end{equation}
so that the condition number of $\hat{\mathbb{K}}$ on the pressures with zero mean is at most $\beta^{-2}$ times that of the stiffness matrix; the values of $\beta$ on a sequence of refined meshes are given in Section~\ref{sec.results.ho.infsup}. In a projection method in which the pressure Poisson equation is derived after the time discretization and then discretized with the classical FE stiffness matrix $\mathbb{K}$, as in~\cite{Bermudez2014,Bermudez2020}, the corrected velocity of this pair of spaces would satisfy the discrete divergence-free condition only up to the discretization error, since $\hat{\mathbb{K}} \neq \mathbb{K}$. The pressure stage~\eqref{eqn.v3.pressure} is instead the $L^2$-orthogonal projection onto the discretely divergence-free functions of $\mathcal{V}_h^N$, see Lemma~\ref{lemma.v3.pressure}. The explicit stage is the standard DG discretization~\eqref{eqn.v1.conv}, \eqref{eqn.v1.rusanov} on the dual cells $R_j$ in place of the triangles $T$, with the Rusanov flux on the boundaries of the dual cells and no flux on the edge $\Gamma_j$ inside $R_j$ and with $\hat{D}_{\omega\gamma}$ in place of $D_{ac}$, and the viscous stage is~\eqref{eqn.v1.visc} with $\hat{\mathbb{K}}$ in place of $\mathbb{K}$ and $\Pi_V$ in place of $\Pi_D$. At $t = 0$ the velocity is the $L^2$ projection of the initial data onto $\mathcal{V}_h^N$, followed by the pressure stage. For $N = 0$ the velocity is constant in every dual cell and the pressure is continuous and piecewise linear, which is the pair of spaces of the hybrid finite volume / finite element scheme of~\cite{Bermudez2014}, but here with the fully discrete pressure system in order to obtain a discretely divergence-free velocity field for the incompressible equations. For $N \geq 1$, V3 is thus a hybrid DG/FE scheme.

\subsubsection{\texorpdfstring{Variant V4: $\mathbf{v}_h \in \mathcal{V}_h^N, \ p_h \in \mathcal{U}_h^N$}{Variant V4: dual DG velocity, DG pressure}}
\label{sec.ho.euler.v4}
V4 is the staggered semi-implicit DG scheme of~\cite{TavelliDumbser2014,Tavelli2015} with the velocity space $\mathcal{V}_h^N$ of V3: the velocity, the convective and the viscous terms are those of V3, while the pressure $p_h = \phi_c \, p_c$ belongs to the DG space $\mathcal{U}_h^N$ of the triangles. The discrete divergence-free condition is tested with the DG basis functions: for every basis function $\phi_c$ with support in the triangle $T$,
\begin{equation}
	\check{\nabla}_c^\gamma \cdot \mathbf{v}_\gamma = \sum_{j \in S_T} \left( \int\limits_{\Gamma_j} \phi_c \, \mathbf{v}_h \cdot \mathbf{n}_T \, dS - \int\limits_{T_j} \nabla \phi_c \cdot \mathbf{v}_h \, d\mathbf{x} \right) = \check{\mathbf{K}}_{c\gamma} \cdot \mathbf{v}_\gamma ,
	\label{eqn.v4.div}
\end{equation}
where $S_T$ are the three edges of $T$, $T_j = R_j \cap T$ is the sub-triangle of $R_j$ in $T$ and $\mathbf{n}_T$ is the outward unit normal vector of $T$; the edge integrals are well defined, because $\mathbf{v}_h$ is continuous across $\Gamma_j$. The gradient of the pressure in $\mathcal{V}_h^N$ is the adjoint, $\check{\nabla}_\gamma^c p_c = - \hat{D}^{-1}_{\gamma\omega} \, \check{\mathbf{K}}_{c\omega} \, p_c$, i.e. the $L^2$ projection onto $\mathcal{V}_h^N$ of the gradient of the DG pressure in the sense of distributions,
\begin{equation}
	\int\limits_{R_j} \hat{\phi}_\omega \, \hat{\phi}_\gamma \, \check{\nabla}_\gamma^c p_c \, d\mathbf{x} = \sum_{i \in \{ \ell(j), r(j) \}} \int\limits_{T_{i,j}} \hat{\phi}_\omega \, \nabla p_i \, d\mathbf{x} + \int\limits_{\Gamma_j} \hat{\phi}_\omega \left( p_{r(j)} - p_{\ell(j)} \right) \mathbf{n}_j \, dS ,
	\label{eqn.v4.grad}
\end{equation}
with $p_i = p_h|_{T_i}$ and the unit normal vector $\mathbf{n}_j$ of $\Gamma_j$ directed from $T_{\ell(j)}$ to $T_{r(j)}$, so that $\int_\Omega \mathbf{w}_h \cdot \check{\nabla}_\gamma^c p_c \, \hat{\phi}_\gamma \, d\mathbf{x} = - p_c \, \check{\nabla}_c^\gamma \cdot \mathbf{w}_\gamma$ for all $\mathbf{w}_h \in \mathcal{V}_h^N$. Inserting the pressure correction into the discrete divergence-free condition gives the pressure system of~\cite{TavelliDumbser2014},
\begin{equation}
	\mathbf{v}_\gamma^{n+1} = \mathbf{v}_\gamma^{**} - \frac{\Delta t}{\rho} \check{\nabla}_\gamma^c p_c^{n+1}, \qquad
	\frac{\Delta t}{\rho} \, \check{K}_{cd} \, p_d^{n+1} = - \check{\nabla}_c^\gamma \cdot \mathbf{v}_\gamma^{**}, \qquad
	\check{K}_{cd} = \check{\mathbf{K}}_{c\gamma} \cdot \hat{D}^{-1}_{\gamma\omega} \, \check{\mathbf{K}}_{d\omega},
	\label{eqn.v4.pressure}
\end{equation}
whose matrix $\check{\mathbb{K}}$, $\check{K}_{cd} \, p_d = - \check{\nabla}_c^\gamma \cdot \check{\nabla}_\gamma^d p_d$, is symmetric and positive semidefinite, with the constants in its kernel, and couples every triangle only with its three neighbours across the edges, i.e. it has four nonzero blocks of size $\frac{1}{2}(N+1)(N+2)$ in every block row. The new velocity satisfies~\eqref{eqn.v4.div} exactly, and the pressure stage is the $L^2$-orthogonal projection onto the functions of $\mathcal{V}_h^N$ that satisfy it, see Lemma~\ref{lemma.v4.pressure}. On a wall the edge integral of~\eqref{eqn.v4.div} is omitted, which imposes $\mathbf{v} \cdot \mathbf{n} = 0$ weakly as the test functions of the boundary nodes do in V1--V3, while on a far-field boundary it is kept and the exterior pressure $p_{\textnormal{ext}}$ enters~\eqref{eqn.v4.grad} weakly through the jump $p_{\textnormal{ext}} - p_T$. On the isoparametric triangles of Section~\ref{sec.results.ho.curved} the DG basis is $\phi_c = \phi_c^{\textnormal{ref}} \circ F_T^{-1}$ with the basis functions $\phi_c^{\textnormal{ref}}$ of the reference triangle and the integrals are computed on the images of the sub-triangles as for V3. When V3 and V4 use the same convective form, they differ only in the pressure space, and their comparison therefore isolates the effect of this choice. For $N = 0$ the pressure is constant in every triangle and the velocity constant in every dual cell, i.e. the staggering of classical semi-implicit schemes on unstructured triangular meshes, which however carry only the normal velocity on the edges, while here we use the full velocity vector on the barycentric dual mesh, in combination with the fully discrete pressure system~\eqref{eqn.v4.pressure}.

\subsection{Weakly compressible Euler equations}
\label{sec.ho.wce}

For the weakly compressible Euler equations~\eqref{eqn.pde.wce} the momentum takes the place of the velocity in the explicit stage and in the pressure stage of every variant, and the density lies in the pressure space of the variant. The density is updated by the discrete continuity equation with the corrected momentum, tested with the same basis functions as the discrete divergence-free condition, and the pressure system follows by inserting the momentum correction into the continuity equation, so that the scheme for the incompressible Euler equations is recovered in the limit $c_0 \to \infty$ in every variant. In V1, V3 and V4 the density in the convective terms is evaluated at the quadrature points of the velocity space, and the velocity is $\mathbf{v} = \mathbf{m}_h / \rho_h$ there; in V2 the state velocity is the interpolant of the nodal ratios $\mathbf{m}_p / \rho_p$, see Section~\ref{sec.ho.wce.v2}, which in general differs from the ratio of the interpolants.

For the isothermal equation of state the stability of the pressure stage is measured with the acoustic energy, linearized around the reference density $\rho_0$,
\begin{equation}
	\mathcal{E}_{ac}(\rho_h, \mathbf{m}_h) = \int\limits_\Omega \left( \frac{|\mathbf{m}_h|^2}{2 \rho_0} + \frac{c_0^2 \left( \rho_h - \rho_0 \right)^2}{2 \rho_0} \right) d\mathbf{x},
	\label{eqn.ho.wce.acenergy}
\end{equation}
where $\rho_h$ and $\mathbf{m}_h$ are the density and the momentum of the variant, i.e. the state momentum $\tilde{\mathbf{m}}_h$ in V2. On a periodic mesh all four variants conserve the total mass and the total momentum, they are asymptotic preserving, i.e. for well-prepared data and $c_0 \to \infty$ their discrete pressure equation and their time step tend to those of the respective scheme for the incompressible equations with the density $\rho_0$. Their pressure stage does not increase the acoustic energy for any time step. The corresponding proofs are given in Sections~\ref{app.v1.wce}, \ref{app.v2.wce}, \ref{app.v3.wce} and~\ref{app.v4.wce} of the appendices.

\subsubsection{\texorpdfstring{Variant V1: $\mathbf{m}_h \in \mathcal{U}_h^N, \ \tilde{\rho}_h, \tilde{p}_h \in \mathcal{W}_h^{N+1}$}{Variant V1: DG momentum, continuous density and pressure}}
\label{sec.ho.wce.v1}
In V1 the density $\tilde{\rho}_h \in \mathcal{W}_h^{N+1}$ and the momentum $\mathbf{m}_h \in \mathcal{U}_h^N$ are the states, the convective flux in~\eqref{eqn.v1.conv} and~\eqref{eqn.v1.rusanov} is $\mathbf{m} \otimes \mathbf{v}$ with the velocity $\mathbf{v} = \mathbf{m}_h / \tilde{\rho}_h$ at the quadrature points, i.e. $\hat{\mathbf{f}} = \frac{1}{2} ( ( \mathbf{v}^- \cdot \mathbf{n} ) \mathbf{m}^- + ( \mathbf{v}^+ \cdot \mathbf{n} ) \mathbf{m}^+ ) - \frac{1}{2} s ( \mathbf{m}^+ - \mathbf{m}^- )$ with $s$ of~\eqref{eqn.v1.rusanov}, and the continuity equation and the pressure system are those of V2, see~\eqref{eqn.ho.wce.proj} and~\eqref{eqn.ho.wce.pressure} in Section~\ref{sec.ho.wce.v2}, with the explicit stage applied to the DG momentum directly, i.e. without the projection $\Pi_D$.

\subsubsection{\texorpdfstring{Variant V2: $\tilde{\mathbf{m}}_h \in \mathcal{W}_h^{N+1}, \ \mathbf{m}_h \in \mathcal{U}_h^N, \ \tilde{\rho}_h, \tilde{p}_h \in \mathcal{W}_h^{N+1}$}{Variant V2: continuous state momentum, DG mass flux, continuous density and pressure}}
\label{sec.ho.wce.v2}
For the weakly compressible Euler equations~\eqref{eqn.pde.wce} the density $\tilde{\rho}_h = \psi_p \rho_p$ and the momentum $\tilde{\mathbf{m}}_h = \psi_p \mathbf{m}_p$ are the states in $\mathcal{W}_h^{N+1}$, the velocity $\tilde{\mathbf{v}}_h = \psi_p \mathbf{v}_p$ is defined by its degrees of freedom $\mathbf{v}_p = \mathbf{m}_p / \rho_p$, and the flux variable is the DG momentum $\mathbf{m}_h = \phi_c \mathbf{m}_c \in \mathcal{U}_h^N$. Since in the compressible case the mass flux is in general not divergence-free, the row sums of the matrix $b_{pq}^n$ of~\eqref{eqn.ho.bpq} do not vanish, hence the convective operator is complemented by the term that in the continuous identity $\nabla \cdot ( \mathbf{m} \otimes \mathbf{v} ) = \frac{1}{2} \nabla \cdot ( \mathbf{m} \otimes \mathbf{v} ) + \frac{1}{2} ( \mathbf{m} \cdot \nabla ) \mathbf{v} + \frac{1}{2} \mathbf{v} \, \nabla \cdot \mathbf{m}$ contains the divergence of the mass flux. With the discrete divergence $\nabla_h \cdot \mathbf{m}_h^n = \psi_q ( \nabla_h \cdot \mathbf{m}_h^n )_q \in \mathcal{W}_h^{N+1}$ of the mass flux, defined by $M_{pq} ( \nabla_h \cdot \mathbf{m}_h^n )_q = \tilde{\nabla}_p^c \cdot \mathbf{m}_c^n$, the transport-diffusion stage reads
\begin{equation}
	M_{pq} \left( \mathbf{m}_q^* - \mathbf{m}_q^n \right) = \Delta t \, b_{pq}^n \, \mathbf{v}_q^n - \frac{\Delta t}{2} \int\limits_\Omega \psi_p \, \tilde{\mathbf{v}}_h^n \, ( \nabla_h \cdot \mathbf{m}_h^n ) \, d\mathbf{x},
	\label{eqn.ho.wce.conv}
\end{equation}
where $b_{pq}^n$ is computed with $\mathbf{m}_h^n$. The pressure stage consists of the projection of the momentum onto the DG space, of the pressure correction of the DG momentum, of the discrete continuity equation and of the equation of state,
\begin{equation}
	\mathbf{m}_h^* = \Pi_D \tilde{\mathbf{m}}_h^*, \qquad
	\mathbf{m}_c^{n+1} = \mathbf{m}_c^* - \Delta t \, \nabla_c^q p_q^{n+1}, \qquad
	M_{pq} \left( \rho_q^{n+1} - \rho_q^n \right) = - \Delta t \, \tilde{\nabla}_p^c \cdot \mathbf{m}_c^{n+1}, \qquad
	\rho_q^{n+1} = \rho\left( p_q^{n+1} \right),
	\label{eqn.ho.wce.proj}
\end{equation}
where the continuity equation is the weak form of~\eqref{eqn.pde.wce.mass} tested with $\psi_p$, in which the divergence of the DG momentum is the natural one in the sense of distributions. The mass fluxes that update the density in the pressure stage are therefore exactly the ones that transport the momentum in the following transport-diffusion stage. Inserting the pressure correction into the continuity equation gives the pressure system
\begin{equation}
	M_{pq} \, \rho\left( p_q^{n+1} \right) + \Delta t^2 \, K_{pq} \, p_q^{n+1} = M_{pq} \, \rho_q^n - \Delta t \, \tilde{\nabla}_p^c \cdot \mathbf{m}_c^* .
	\label{eqn.ho.wce.pressure}
\end{equation}
For the isothermal equation of state $\rho(p) = p / c_0^2$, $\tilde{\rho}_h = \tilde{p}_h / c_0^2$ holds exactly in $\mathcal{W}_h^{N+1}$ and the system~\eqref{eqn.ho.wce.pressure} is linear with the symmetric positive definite matrix $\mathbb{M} / c_0^2 + \Delta t^2 \mathbb{K}$; it is solved for the pressure deviation $p'_q = p_q - p_0$, which avoids the cancellation errors of the large background pressure $p_0 = c_0^2 \rho_0$. Finally, the state momentum receives the projection of the pressure correction,
\begin{equation}
	\tilde{\mathbf{m}}_h^{n+1} = \tilde{\mathbf{m}}_h^* - \Delta t \, \Pi_M \mathbf{g}_h, \qquad \mathbf{g}_h = \nabla \tilde{p}_h^{n+1} .
	\label{eqn.ho.wce.nodal}
\end{equation}

\subsubsection{\texorpdfstring{Variant V3: $\mathbf{m}_h \in \mathcal{V}_h^N, \ \tilde{\rho}_h, \tilde{p}_h \in \mathcal{W}_h^{N+1}$}{Variant V3: dual DG momentum, continuous density and pressure}}
\label{sec.ho.wce.v3}
In V3 the momentum $\mathbf{m}_h \in \mathcal{V}_h^N$ is convected as in V1, but now on the staggered dual cells, and corrected by $\mathbf{m}_\gamma^{n+1} = \mathbf{m}_\gamma^* - \Delta t \, \hat{\nabla}_\gamma^q p_q^{n+1}$, the density lies in $\mathcal{W}_h^{N+1}$ on the primary mesh and is evaluated at the quadrature points of the sub-triangles and of the boundaries of the dual cells, and the continuity equation and the pressure system are~\eqref{eqn.ho.wce.proj} and~\eqref{eqn.ho.wce.pressure} with $\hat{\nabla}_p^\gamma \cdot \mathbf{m}_\gamma$ in place of $\tilde{\nabla}_p^c \cdot \mathbf{m}_c$ and $\hat{\mathbb{K}}$ instead of $\mathbb{K}$, so that the density of the equation of state is the density of the discrete continuity equation, see Section~\ref{sec.results.ho.ap}.

\subsubsection{\texorpdfstring{Variant V4: $\mathbf{m}_h \in \mathcal{V}_h^N, \ \rho_h, p_h \in \mathcal{U}_h^N$}{Variant V4: dual DG momentum, DG density and pressure}}
\label{sec.ho.wce.v4}
In V4 the density deviation $\rho_h' = \phi_c \, \rho_c'$ belongs to $\mathcal{U}_h^N$ together with $p' = c_0^2 \rho'$, the continuity equation is $D_{cd} ( \rho_d'^{\,n+1} - \rho_d'^{\,n} ) = - \Delta t \, \check{\nabla}_c^\gamma \cdot \mathbf{m}_\gamma^{n+1}$ with the DG mass matrix $D_{cd}$, and the pressure system becomes
\begin{equation}
	\left( \frac{1}{c_0^2} D_{cd} + \Delta t^2 \, \check{K}_{cd} \right) p_d'^{\,n+1} = D_{cd} \, \rho_d'^{\,n} - \Delta t \, \check{\nabla}_c^\gamma \cdot \mathbf{m}_\gamma^* ,
	\label{eqn.v4.wce}
\end{equation}
in place of~\eqref{eqn.ho.wce.pressure}, with the momentum correction $\mathbf{m}_\gamma^{n+1} = \mathbf{m}_\gamma^* - \Delta t \, \check{\nabla}_\gamma^c p_c'^{\,n+1}$; the density in the convective terms is evaluated in the triangle that contains the sub-triangle or the dual face, where it is single-valued, since the dual faces lie inside the triangles.

\subsection{Incompressible MHD equations}
\label{sec.ho.mhd}

For the incompressible MHD equations~\eqref{eqn.pde.mhd} the magnetic field $\mathbf{B}_h = \phi_c \mathbf{B}_c$ belongs to the DG space $\mathcal{U}_h^N$ in all four variants, while the current density $\tilde{\mathbf{j}}_h = \psi_p \mathbf{j}_p$ and the electric field $\tilde{\mathbf{E}}_h = \psi_p \mathbf{E}_p$ belong to $\mathcal{W}_h^{N+1}$. Let $\mathbf{v}_h^n$ be the velocity of the variant in its velocity space $\mathcal{X}_h$, i.e. the DG velocity in $\mathcal{X}_h = \mathcal{U}_h^N$ for V1, the state velocity $\tilde{\mathbf{v}}_h^n$ in $\mathcal{X}_h = \mathcal{W}_h^{N+1}$ for V2 and the dual velocity in $\mathcal{X}_h = \mathcal{V}_h^N$ for V3 and V4, and $\Pi_X$ the $L^2$ projection onto $\mathcal{X}_h$, i.e. $\Pi_D$, $\Pi_M$, $\Pi_V$ and $\Pi_V$. With the dual curl of the magnetic field and a constant resistivity $\eta \geq 0$,
\begin{equation}
	M_{pq} \, \mathbf{j}_q^n = \tilde{\nabla}_p^c \times \mathbf{B}_c^n, \qquad
	\tilde{\mathbf{E}}_h^n = \Pi_M \left( - \mathbf{v}_h^n \times \mathbf{B}_h^n + \eta \, \tilde{\mathbf{j}}_h^n \right), \qquad
	\mathbf{F}_h^n = \Pi_X \left( \tilde{\mathbf{j}}_h^n \times \mathbf{B}_h^n \right),
	\label{eqn.ho.mhd.EF}
\end{equation}
the Lorentz force $\mathbf{F}_h^n \in \mathcal{X}_h$ is added to the explicit stage of the velocity of the variant, and the induction equation is discretized with the primary curl of the electric field,
\begin{equation}
	\mathbf{B}_c^{n+1} = \mathbf{B}_c^n - \Delta t \, \nabla_c^q \times \mathbf{E}_q^n .
	\label{eqn.ho.mhd.induction}
\end{equation}
By~\eqref{eqn.ho.exact} the induction equation reads $\mathbf{B}_h^{n+1} = \mathbf{B}_h^n - \Delta t \, \nabla \times \tilde{\mathbf{E}}_h^n$, and at $t = 0$ the magnetic field is computed as $\mathbf{B}_h^0 = \overline{\mathbf{B}} + \nabla \times \tilde{\mathbf{a}}_h^0$ with a constant field $\overline{\mathbf{B}}$, needed on periodic meshes as $\overline{\mathbf{A}}$ in Section~\ref{sec.ho.gpr}, and a vector potential $\tilde{\mathbf{a}}_h^0 \in \mathcal{W}_h^{N+1}$.

In every variant the magnetic field remains exactly divergence-free, $\mathbf{B}_h^n = \overline{\mathbf{B}} + \nabla \times \tilde{\mathbf{a}}_h^n$ with $\tilde{\mathbf{a}}_h^{n+1} = \tilde{\mathbf{a}}_h^n - \Delta t \, \tilde{\mathbf{E}}_h^n$, and the work of the discrete Lorentz force cancels exactly with the energy exchange of the discrete induction equation, up to the resistive term, see Lemmas~\ref{lemma.ho.mhd.div} and~\ref{lemma.ho.mhd.exchange}, whose proofs in Appendix~\ref{app.v1} do not depend on the variant.
\subsubsection{\texorpdfstring{Variant V1: $\mathbf{v}_h, \mathbf{F}_h \in \mathcal{U}_h^N, \ \tilde{p}_h \in \mathcal{W}_h^{N+1}$}{Variant V1: Lorentz force in the DG velocity space}}
\label{sec.ho.mhd.v1}
In V1 the Lorentz force $\mathbf{F}_h^n = \Pi_D ( \tilde{\mathbf{j}}_h^n \times \mathbf{B}_h^n )$ is added to the explicit stage~\eqref{eqn.v1.conv} as the source $\Delta t \, D_{ac} \mathbf{F}_c^n$, the electric field is computed with the DG velocity, and the pressure stage is~\eqref{eqn.v1.pressure}. Its energy balance, Theorem~\ref{theorem.v1.mhd}, contains, in addition to the terms of the energy balance of V2, the energy production of the DG convective operator, which has no sign in the standard form and is not positive in the EMAC form, see Lemma~\ref{lemma.v1.conv}.

\subsubsection{\texorpdfstring{Variant V2: $\tilde{\mathbf{v}}_h, \tilde{\mathbf{F}}_h \in \mathcal{W}_h^{N+1}, \ \mathbf{v}_h \in \mathcal{U}_h^N, \ \tilde{p}_h \in \mathcal{W}_h^{N+1}$}{Variant V2: Lorentz force in the space of the state velocity}}
\label{sec.ho.mhd.v2}
In V2 the Lorentz force $\tilde{\mathbf{F}}_h^n = \mathbf{F}_h^n$ lies in the space of the state velocity, the electric field is computed with the state velocity, $\tilde{\mathbf{E}}_h^n = \Pi_M ( - \tilde{\mathbf{v}}_h^n \times \mathbf{B}_h^n + \eta \, \tilde{\mathbf{j}}_h^n )$, the transport-diffusion stage~\eqref{eqn.ho.conv} is complemented by it, and with the induction equation~\eqref{eqn.ho.mhd.induction} the scheme reads
\begin{equation}
	\rho \, M_{pq} \left( \mathbf{v}_q^* - \mathbf{v}_q^n \right) + \Delta t \, \mu \, K_{pq} \, \mathbf{v}_q^* = \Delta t \, b_{pq}^n \, \mathbf{v}_q^n + \Delta t \, M_{pq} \, \mathbf{F}_q^n, \qquad
	\mathbf{B}_c^{n+1} = \mathbf{B}_c^n - \Delta t \, \nabla_c^q \times \mathbf{E}_q^n,
	\label{eqn.ho.mhd.scheme}
\end{equation}
followed by the unchanged pressure stage~\eqref{eqn.ho.proj.step}--\eqref{eqn.ho.nodal}.

On a periodic mesh this scheme satisfies a discrete energy inequality in which only the gain of the explicit Euler method can increase the total energy, see Theorem~\ref{theorem.ho.mhd}.

\subsubsection{\texorpdfstring{Variant V3: $\mathbf{v}_h, \mathbf{F}_h \in \mathcal{V}_h^N, \ \tilde{p}_h \in \mathcal{W}_h^{N+1}$}{Variant V3: Lorentz force in the dual velocity space}}
\label{sec.ho.mhd.v3}
In V3 the Lorentz force $\mathbf{F}_h^n = \Pi_V ( \tilde{\mathbf{j}}_h^n \times \mathbf{B}_h^n )$ is added to the explicit stage on the dual cells, and the electric field is computed with the dual velocity; the products $\mathbf{v}_h \times \mathbf{B}_h$ and $\tilde{\mathbf{j}}_h \times \mathbf{B}_h$ are polynomials on the sub-triangles $T_{i,j}$ and are integrated there. The pressure stage is~\eqref{eqn.v3.pressure}, and the energy balance, Theorem~\ref{theorem.v3.mhd}, has the structure of that of V1.

\subsubsection{\texorpdfstring{Variant V4: $\mathbf{v}_h, \mathbf{F}_h \in \mathcal{V}_h^N, \ p_h \in \mathcal{U}_h^N$}{Variant V4: Lorentz force in the dual velocity space, DG pressure}}
\label{sec.ho.mhd.v4}
V4 is V3 with the pressure stage~\eqref{eqn.v4.pressure}; its energy balance is given in Theorem~\ref{theorem.v4.mhd}.

\subsection{Incompressible GPR model}
\label{sec.ho.gpr}

For the incompressible GPR model~\eqref{eqn.pde.gpr} the distortion field $\mathbf{A}_h = \phi_c \mathbf{A}_c$ belongs to the DG space $\mathcal{U}_h^N$ in all four variants, while the potential $\tilde{\mathbf{z}}_h = \psi_p \mathbf{z}_p$ of the distortion equation and the weak divergence $\tilde{\mathbf{d}}_h = \psi_p \mathbf{d}_p$ of $\boldsymbol{\alpha}_h$ belong to $\mathcal{W}_h^{N+1}$. With the local $L^2$ projection $\boldsymbol{\alpha}_h^n = \Pi_D \boldsymbol{\alpha}(\mathbf{A}_h^n)$ of the nonlinear function~\eqref{eqn.pde.gpr.alpha}, a constant numerical dissipation coefficient $\zeta \geq 0$, which has no counterpart in~\eqref{eqn.pde.gpr}, and the velocity $\mathbf{v}_h^n \in \mathcal{X}_h$ and the projection $\Pi_X$ of the variant of Section~\ref{sec.ho.mhd} we define
\begin{equation}
	M_{pq} \, \mathbf{d}_q^n = \tilde{\nabla}_p^c \cdot \boldsymbol{\alpha}_c^n, \qquad
	\tilde{\mathbf{z}}_h^n = \Pi_M \left( \mathbf{A}_h^n \, \mathbf{v}_h^n - \zeta \, \tilde{\mathbf{d}}_h^n \right), \qquad
	\mathbf{F}_h^n = - \Pi_X \left( \left( \mathbf{A}_h^n \right)^T \tilde{\mathbf{d}}_h^n \right),
	\label{eqn.ho.gpr.zF}
\end{equation}
the elastic force $\mathbf{F}_h^n \in \mathcal{X}_h$ is added to the explicit stage of the velocity of the variant, the pressure is the modified pressure, and the distortion equation is discretized with the primary gradient of the potential,
\begin{equation}
	\mathbf{A}_c^{n+1} = \mathbf{A}_c^n - \Delta t \, \nabla_c^q \mathbf{z}_q^n .
	\label{eqn.ho.gpr.distortion}
\end{equation}
By~\eqref{eqn.ho.exact} the distortion equation reads $\mathbf{A}_h^{n+1} = \mathbf{A}_h^n - \Delta t \, \nabla \tilde{\mathbf{z}}_h^n$, and at $t = 0$ the distortion field is computed as $\mathbf{A}_h^0 = \overline{\mathbf{A}} + \nabla \tilde{\boldsymbol{\xi}}_h^0$ with a constant matrix $\overline{\mathbf{A}}$ and a vector field $\tilde{\boldsymbol{\xi}}_h^0 \in \mathcal{W}_h^{N+1}$, e.g. $\overline{\mathbf{A}} = \mathbf{I}$ and $\tilde{\boldsymbol{\xi}}_h^0 = 0$ for a solid that is initially undeformed. The constant part is needed on periodic meshes, on which a constant matrix $\overline{\mathbf{A}} \neq 0$ is not the gradient of a periodic function. All integrals of nonlinear functions, in $\Pi_D \boldsymbol{\alpha}(\mathbf{A}_h)$ as well as in the elastic energy, are evaluated with the same quadrature rule, which integrates polynomials of degree $3N+3$ exactly. Since $\boldsymbol{\alpha}$ is cubic and $\mathcal{E}_s$ is quartic in $\mathbf{A}$, the integrands $\boldsymbol{\alpha}(\mathbf{A}_h) \, \phi_c$ and $\mathcal{E}_s(\mathbf{A}_h)$ are polynomials of degree $4N$, which this rule integrates exactly for $N \leq 3$; for larger $N$ the energy statements of the appendices hold for the elastic energy and the projection $\Pi_D \boldsymbol{\alpha}(\mathbf{A}_h)$ evaluated with this rule.

Without the relaxation source, i.e. in the solid limit $\tau_1 \to \infty$, every row of the distortion field remains exactly curl-free in every variant, $\mathbf{A}_h^n = \overline{\mathbf{A}} + \nabla \tilde{\boldsymbol{\xi}}_h^n$ with $\tilde{\boldsymbol{\xi}}_h^{n+1} = \tilde{\boldsymbol{\xi}}_h^n - \Delta t \, \tilde{\mathbf{z}}_h^n$, also in the presence of the dissipative term, and the work of the discrete elastic force cancels exactly with the energy exchange of the discrete distortion equation, up to the dissipative term, see Lemmas~\ref{lemma.ho.gpr.curl} and~\ref{lemma.ho.gpr.exchange}, whose proofs in Appendix~\ref{app.v1} do not depend on the variant.
\paragraph{Strain relaxation} For a finite relaxation time $\tau_1$ the scheme is completed by the last term on the left of~\eqref{eqn.pde.gpr.A}, by the force $- \mathbf{w}$ and by the source. In the planar case of this paper, with the rows $\mathbf{a}_i = (A_{i1}, A_{i2}, A_{i3})$ of the distortion field, the third component $c_i = \partial_x A_{i2} - \partial_y A_{i1}$ of their curl $\nabla \times \mathbf{a}_i$, the rows $\boldsymbol{\alpha}_i$ of $\boldsymbol{\alpha}$ and the notation $\mathbf{u}^\perp = (-u_y, u_x, 0)$, these terms read $v_m ( \partial_m A_{ik} - \partial_k A_{im} ) = c_i \, v_k^\perp$ and $\mathbf{w} = \sum_i c_i \, \boldsymbol{\alpha}_i^\perp$. The curl of every row is discretized with the discrete curl of Lemma~\ref{lemma.ho.gpr.curl}, $M_{pq} \, c_{q,i}^n = \tilde{\nabla}_p^c \times \mathbf{a}_{c,i}^n$, i.e. $\tilde{c}_{h,i}^n = \psi_p \, c_{p,i}^n \in \mathcal{W}_h^{N+1}$, and
\begin{equation}
	\mathbf{r}_{h,i}^n = - \Pi_D \left( \tilde{c}_{h,i}^n \, ( \mathbf{v}_h^n )^\perp \right), \qquad
	\mathbf{F}_{w,h}^n = - \Pi_X \Big( \sum_i \tilde{c}_{h,i}^n \, ( \boldsymbol{\alpha}_{h,i}^n )^\perp \Big)
	\label{eqn.ho.gpr.rot}
\end{equation}
are added to the rate of the $i$-th row of the distortion field in~\eqref{eqn.ho.gpr.distortion} and to the elastic force~\eqref{eqn.ho.gpr.zF}, respectively, with the velocity $\mathbf{v}_h^n$ of the variant, in V2 the state velocity as in the potential. Since $\mathbf{v} \cdot \boldsymbol{\alpha}_i^\perp = - \boldsymbol{\alpha}_i \cdot \mathbf{v}^\perp$ pointwise, the adjointness~\eqref{eqn.ho.proj.adj} of $\Pi_D$ and of $\Pi_X$ gives
\begin{equation}
	\int\limits_\Omega \mathbf{v}_h^n \cdot \mathbf{F}_{w,h}^n \, d\mathbf{x} + \sum_i \int\limits_\Omega \boldsymbol{\alpha}_{h,i}^n \cdot \mathbf{r}_{h,i}^n \, d\mathbf{x} = 0,
	\label{eqn.ho.gpr.rot.exchange}
\end{equation}
i.e. the exchange identity of Lemma~\ref{lemma.ho.gpr.exchange} holds unchanged with these two terms; their integrands are polynomials of degree $3N+1$ and are integrated exactly. The source is discretized as $- \boldsymbol{\alpha}_h / \theta_1$ with $\boldsymbol{\alpha}_h = \Pi_D \boldsymbol{\alpha}(\mathbf{A}_h)$ and contributes $- \int_\Omega \boldsymbol{\alpha}_h : \boldsymbol{\alpha}_h / \theta_1 \, d\mathbf{x} \leq 0$ to the semi-discrete energy balance, in agreement with~\eqref{eqn.pde.gpr.energy}. Since $\theta_1$ can be much smaller than the time step, the source is the only term of the distortion equation that is treated implicitly in the IMEX stages of Section~\ref{sec.ho.imex}: in stage $i$
\begin{equation}
	\mathbf{A}_h^{(i)} = \mathbf{A}_h^n + \Delta t \sum_{j<i} \left( \tilde{a}_{ij} \, \mathbf{G}^{(j)} + a_{ij} \, \mathbf{S}^{(j)} \right) + \Delta t \, a_{ii} \, \mathbf{S}\big( \mathbf{A}_h^{(i)} \big), \qquad
	\mathbf{S}(\mathbf{A}_h) = - \frac{1}{\theta_1} \Pi_D \boldsymbol{\alpha}(\mathbf{A}_h),
	\label{eqn.ho.gpr.source}
\end{equation}
with the explicit rate $\mathbf{G}^{(j)} = - \nabla \tilde{\mathbf{z}}_h^{(j)} + \mathbf{r}_h^{(j)}$ and $\mathbf{S}^{(j)} = \mathbf{S}( \mathbf{A}_h^{(j)} )$. This nonlinear equation is local to every triangle and is solved with Newton's method and the exact Jacobian $\partial \boldsymbol{\alpha} / \partial \mathbf{A}$. It is the minimizing movement step of the $L^2$ gradient flow of the elastic energy: every solution that does not increase the functional of the step, in particular its minimizer, dissipates the elastic energy for every ratio $\Delta t / \theta_1$ without convexity of $\mathcal{E}_s$, see Lemma~\ref{lemma.ho.gpr.source}; with it the energy balances of the four variants hold with the additional dissipation of the source, see Proposition~\ref{prop.ho.gpr.relax}, and for $\theta_1 \to 0$ at fixed mesh and time step the elastic forces vanish, so that the scheme tends to the scheme of the variant for the incompressible Euler equations, see Lemma~\ref{lemma.ho.gpr.limit}. Since the elastic force is explicit, the time step contains $c_s$, and the Navier-Stokes limit, $\tau_1 \to 0$ with fixed $\mu = \frac{1}{6} \rho \tau_1 c_s^2$, is reached only with a time step that resolves the shear waves; an asymptotic-preserving discretization of this limit with a time step that does not depend on $\tau_1$ and $c_s$ requires the implicit discretization of the mechanical subsystem of the four-split schemes of~\cite{FourSplit} and, on unstructured meshes,~\cite{FourSplitUS}. As at the continuous level, the source and the curl term do not preserve the curl-free property of the distortion field. In the solid limit $\tau_1 \to \infty$ the source vanishes, the distortion field remains exactly curl-free by Lemma~\ref{lemma.ho.gpr.curl}, hence $\tilde{c}_{h,i}^n = 0$, and the scheme reduces to the one described above.

\subsubsection{\texorpdfstring{Variant V1: $\mathbf{v}_h, \mathbf{F}_h \in \mathcal{U}_h^N, \ \tilde{p}_h \in \mathcal{W}_h^{N+1}$}{Variant V1: elastic force in the DG velocity space}}
\label{sec.ho.gpr.v1}
In V1 the elastic force $\mathbf{F}_h^n = - \Pi_D ( ( \mathbf{A}_h^n )^T \tilde{\mathbf{d}}_h^n )$ is added to the explicit stage~\eqref{eqn.v1.conv}, the potential is computed with the DG velocity, and the pressure stage is~\eqref{eqn.v1.pressure}; its energy balance, Theorem~\ref{theorem.v1.gpr}, contains, in addition to the terms of the energy balance of V2, the energy production of the DG convective operator, which is not positive in the EMAC form.

\subsubsection{\texorpdfstring{Variant V2: $\tilde{\mathbf{v}}_h, \tilde{\mathbf{F}}_h \in \mathcal{W}_h^{N+1}, \ \mathbf{v}_h \in \mathcal{U}_h^N, \ \tilde{p}_h \in \mathcal{W}_h^{N+1}$}{Variant V2: elastic force in the space of the state velocity}}
\label{sec.ho.gpr.v2}
In V2 the elastic force $\tilde{\mathbf{F}}_h^n = \mathbf{F}_h^n$ lies in the space of the state velocity, the potential is computed with the state velocity, and the transport-diffusion stage and the discretization of the distortion equation read
\begin{equation}
	\rho \, M_{pq} \left( \mathbf{v}_q^* - \mathbf{v}_q^n \right) + \Delta t \, \mu \, K_{pq} \, \mathbf{v}_q^* = \Delta t \, b_{pq}^n \, \mathbf{v}_q^n + \Delta t \, M_{pq} \, \mathbf{F}_q^n, \qquad
	\mathbf{A}_c^{n+1} = \mathbf{A}_c^n - \Delta t \, \nabla_c^q \mathbf{z}_q^n,
	\label{eqn.ho.gpr.scheme}
\end{equation}
followed by the unchanged pressure stage~\eqref{eqn.ho.proj.step}--\eqref{eqn.ho.nodal} for the modified pressure.

On a periodic mesh this scheme satisfies a discrete energy inequality in which only the second order terms of the explicit Euler method can increase the total energy, see Theorem~\ref{theorem.ho.gpr}.

\subsubsection{\texorpdfstring{Variant V3: $\mathbf{v}_h, \mathbf{F}_h \in \mathcal{V}_h^N, \ \tilde{p}_h \in \mathcal{W}_h^{N+1}$}{Variant V3: elastic force in the dual velocity space}}
\label{sec.ho.gpr.v3}
In V3 the elastic force $\mathbf{F}_h^n = - \Pi_V ( ( \mathbf{A}_h^n )^T \tilde{\mathbf{d}}_h^n )$ is added to the explicit stage on the dual cells, the potential is computed with the dual velocity, the product $\mathbf{A}_h \mathbf{v}_h$ is integrated on the sub-triangles, and the pressure stage is~\eqref{eqn.v3.pressure}; its energy balance is given in Theorem~\ref{theorem.v3.gpr}.

\subsubsection{\texorpdfstring{Variant V4: $\mathbf{v}_h, \mathbf{F}_h \in \mathcal{V}_h^N, \ p_h \in \mathcal{U}_h^N$}{Variant V4: elastic force in the dual velocity space, DG pressure}}
\label{sec.ho.gpr.v4}
V4 is V3 with the pressure stage~\eqref{eqn.v4.pressure}; its energy balance is given in Theorem~\ref{theorem.v4.gpr}.

\subsection{Implicit-explicit Runge-Kutta time discretization}
\label{sec.ho.imex}

The explicit Euler discretization of the convective terms limits the accuracy in time to first order and, for the central convective operator of V2, produces the energy gain $\mathcal{G}^n$ of Lemma~\ref{lemma.ho.conv}. All four variants are therefore also integrated in time with implicit-explicit (IMEX) Runge-Kutta schemes~\cite{AscherRuuthSpiteri1997,PareschiRusso2005,BoscarinoPareschiRusso2013}, in which the convective terms are explicit, while the pressure and, for the Navier-Stokes equations, the viscous terms are implicit in every stage. Let $\mathbf{C}(\mathbf{v})$ be the semi-discrete convective operator of the respective variant, i.e. $\rho \mathbb{M} \, \mathbf{C}(\mathbf{v}) = \mathbb{B} \, \mathbf{v}$ with the matrix $\mathbb{B} = (b_{pq})$ of~\eqref{eqn.ho.bpq} for V2, while for V1, V3 and V4 the product of $\rho \mathbb{D}$, respectively $\rho \hat{\mathbb{D}}$, with $\mathbf{C}(\mathbf{v})$ is the right-hand side of~\eqref{eqn.v1.conv} divided by $\Delta t$; for the MHD and GPR systems $\mathbf{C}$ also contains the Lorentz force, respectively the elastic force. Let $\mathbf{V}(\mathbf{v}) = - \frac{\mu}{\rho} \mathbb{M}^{-1} \mathbb{K} \, \mathbf{v}$ be the viscous operator of V2, $\mathbf{V}(\mathbf{v}_h) = - \frac{\mu}{\rho} \Pi_D \mathbb{M}^{-1} \mathbb{K} \, \Pi_M \mathbf{v}_h$ that of V1 and the same with $\hat{\mathbb{K}}$ and $\Pi_V$ that of V3 and V4, and let $\mathcal{P}$ be the pressure stage of the variant with the time step $\Delta t$, i.e.~\eqref{eqn.ho.proj.step}--\eqref{eqn.ho.nodal} for V2, \eqref{eqn.v1.pressure} for V1, \eqref{eqn.v3.pressure} for V3 and~\eqref{eqn.v4.pressure} for V4, which maps a velocity to a discretely divergence-free one, in V2 the flux velocity; without pressure Dirichlet data its result does not depend on this time step, since the pressure scales with $1/\Delta t$. With the explicit and the implicit coefficients $\tilde{a}_{ij}$ and $a_{ij}$ of an IMEX pair with $s$ stages, whose implicit part is diagonally implicit, stage $i$ consists of an explicit predictor, a viscous stage with the time step $a_{ii} \Delta t$ and a pressure stage,
\begin{equation}
	\mathbf{r}^{(i)} = \mathbf{v}^n + \Delta t \sum_{j=1}^{i-1} \left( \tilde{a}_{ij} \, \mathbf{C}\left( \mathbf{v}^{(j)} \right) + a_{ij} \, \mathbf{V}^{(j)} \right), \qquad
	\mathbf{w}^{(i)} = \mathbf{r}^{(i)} + a_{ii} \Delta t \, \mathbf{V}^{(i)}, \qquad
	\mathbf{v}^{(i)} = \mathcal{P} \, \mathbf{w}^{(i)},
	\label{eqn.imex.stage}
\end{equation}
where $\mathbf{w}^{(i)}$ is the solution of the viscous stage with the time step $a_{ii} \Delta t$ and the right-hand side $\mathbf{r}^{(i)}$, i.e. $\rho \mathbb{M} ( \mathbf{w}^{(i)} - \mathbf{r}^{(i)} ) + a_{ii} \Delta t \, \mu \mathbb{K} \, \mathbf{w}^{(i)} = 0$ in V2 and~\eqref{eqn.v1.visc} in V1, V3 and V4, which defines the viscous rate $\mathbf{V}^{(i)}$ of the stage; if $a_{11} = 0$, the first stage is $\mathbf{v}^{(1)} = \mathbf{v}^n$ with $\mathbf{V}^{(1)} = \mathbf{V}(\mathbf{v}^n)$. The pressure is the Lagrange multiplier of the discrete divergence-free condition of every stage, and the pressure gradients of the previous stages are not carried along in $\mathbf{r}^{(i)}$; for V1, V3 and V4 without viscosity this is equivalent to the standard form of the IMEX stage, since $\mathcal{P}$ removes every discrete gradient. The two kinds of staggering lead to different properties of the stages. In V2 the viscous system is solved for the state velocity itself, so that the viscous stage is an exact stage of the diagonally implicit Runge-Kutta method, but the pressure stage acts on the state velocity as a linear map that is not a projection, since $\Pi_D \Pi_M \nabla \tilde{p}_h \neq \nabla \tilde{p}_h$. Since this map does not depend on $\Delta t$, V2 does not reach the order of the IMEX scheme if only the time step is refined on a fixed mesh. In V1, V3 and V4 the pressure stage is the orthogonal projection onto the discretely divergence-free fields, but the viscous system is solved in $\mathcal{W}_h^{N+1}$ and only its correction is projected onto the velocity space, $\mathbf{w}^{(i)} = \mathbf{r}^{(i)} + \Pi_D ( ( \mathbf{I} + a_{ii} \Delta t \, \mathbb{L} )^{-1} - \mathbf{I} ) \Pi_M \mathbf{r}^{(i)}$ with $\mathbb{L} = \frac{\mu}{\rho} \mathbb{M}^{-1} \mathbb{K}$ in V1 and the same with $\hat{\mathbb{K}}$ and $\Pi_V$ in V3 and V4. This differs from the exact stage $( \mathbf{I} - a_{ii} \Delta t \, \mathbf{V} )^{-1} \mathbf{r}^{(i)}$ by $a_{ii}^2 \Delta t^2 \, \Pi_D \mathbb{L} ( \mathbf{I} - \Pi_M \Pi_D ) \mathbb{L} \Pi_M \mathbf{r}^{(i)} + O(\Delta t^3)$, so that with viscosity these variants are in general only of first order in time, while the energy estimate~\eqref{eqn.v1.visc.energy} of the viscous stage holds unchanged. In V2 the transport velocity of $\mathbf{C}(\mathbf{v}^{(j)})$ is the discretely divergence-free flux velocity of stage $j$, so that the momentum is conserved exactly in every stage. With time-independent pressure Dirichlet data $p_{\textnormal{ext}}$, the pressure of stage $i$ takes the value $\tilde{c}_i \, p_{\textnormal{ext}}$, $\tilde{c}_i = \sum_j \tilde{a}_{ij}$, at the Dirichlet nodes. For the MHD and GPR systems the magnetic field and the distortion field are explicit,
\begin{equation}
	\mathbf{B}_c^{(i)} = \mathbf{B}_c^n - \Delta t \sum_{j=1}^{i-1} \tilde{a}_{ij} \, \nabla_c^q \times \mathbf{E}_q^{(j)}, \qquad
	\mathbf{A}_c^{(i)} = \mathbf{A}_c^n - \Delta t \sum_{j=1}^{i-1} \tilde{a}_{ij} \, \nabla_c^q \mathbf{z}_q^{(j)},
	\label{eqn.imex.fields}
\end{equation}
where the electric field, the potential and the forces of stage $j$ are~\eqref{eqn.ho.mhd.EF} and~\eqref{eqn.ho.gpr.zF} evaluated with the velocity and the field of stage $j$, with the projection of the forces onto the velocity space of the variant, see Sections~\ref{sec.ho.mhd} and~\ref{sec.ho.gpr}. For globally stiffly accurate pairs the new state is the last stage; otherwise $\mathbf{v}^{n+1} = \mathcal{P} ( \mathbf{v}^n + \Delta t \sum_j ( \tilde{b}_j \mathbf{C}(\mathbf{v}^{(j)}) + b_j \mathbf{V}^{(j)} ) )$, with one more pressure system, and the fields are combined with the weights $\tilde{b}_j$ and the relaxation source of the GPR model with the weights $b_j$. All computations of Section~\ref{sec.results.ho} are carried out with IMEX pairs; the explicit Euler schemes of Sections~\ref{sec.ho.euler} to~\ref{sec.ho.gpr} are the basis of the energy analysis of the appendices.

The stage pressures combine to the pressure at $t^{n+1}$ only for particular pairs and are not used as output. The pressure at $t^{n+1}$ is the Lagrange multiplier of the instantaneous acceleration $\mathbf{a} = \mathbf{C}(\mathbf{v}^{n+1}) + \mathbf{V}(\mathbf{v}^{n+1})$ of the new velocity, which for the MHD and GPR systems contains the force,
\begin{equation}
	\frac{1}{\rho} \, K_{pq} \, p_q^{n+1} = - \tilde{\nabla}_p^c \cdot \mathbf{a}_c,
	\label{eqn.imex.pressure}
\end{equation}
with the projection $\Pi_D \tilde{\mathbf{a}}_h$ of the acceleration of the state velocity in V2, with $\hat{\mathbb{K}}$ and $\hat{\nabla}_p^\gamma \cdot \mathbf{a}_\gamma$ in place of $\mathbb{K}$ and $\tilde{\nabla}_p^c \cdot \mathbf{a}_c$ in V3 and with the system~\eqref{eqn.v4.pressure} of the DG pressure in V4.

For the weakly compressible Euler equations the pressure gradient and the mass flux are implicit in every stage. With the convective rate $\mathbf{C}^{(j)}$ of stage $j$, evaluated with its momentum and density, and the discrete divergence $\nabla_h \cdot \mathbf{m}_h^{(j)}$ of its momentum, the momentum and the density deviation $\rho' = \rho - \rho_0$ of stage $i$ are predicted by
\begin{equation}
	\hat{\mathbf{m}}_c^{(i)} = \mathbf{m}_c^n + \Delta t \sum_{j=1}^{i-1} \left( \tilde{a}_{ij} \, \mathbf{C}_c^{(j)} - a_{ij} \, \nabla_c^q p_q'^{\,(j)} \right), \qquad
	\hat{\rho}_p'^{\,(i)} = \rho_p'^{\,n} - \Delta t \sum_{j=1}^{i-1} a_{ij} \left( \nabla_h \cdot \mathbf{m}_h^{(j)} \right)_p,
	\label{eqn.imex.wce.pred}
\end{equation}
and with $p' = c_0^2 \rho'$ the stage pressure solves
\begin{equation}
	\left( \frac{1}{c_0^2} M_{pq} + \left( a_{ii} \Delta t \right)^2 K_{pq} \right) p_q'^{\,(i)} = M_{pq} \, \hat{\rho}_q'^{\,(i)} - a_{ii} \Delta t \, \tilde{\nabla}_p^c \cdot \hat{\mathbf{m}}_c^{(i)}.
	\label{eqn.imex.wce}
\end{equation}
The stage values $\mathbf{m}_c^{(i)} = \hat{\mathbf{m}}_c^{(i)} - a_{ii} \Delta t \, \nabla_c^q p_q'^{\,(i)}$ and $\rho'^{(i)} = p'^{(i)} / c_0^2$ then satisfy both the equation of state and, by~\eqref{eqn.imex.wce}, the discrete continuity equation $M_{pq} ( \rho_q'^{\,(i)} - \hat{\rho}_q'^{\,(i)} ) = - a_{ii} \Delta t \, \tilde{\nabla}_p^c \cdot \mathbf{m}_c^{(i)}$. In V3 the gradient is $\hat{\nabla}_\gamma^q$, the divergence $\hat{\nabla}_p^\gamma \cdot$, and $\mathbb{K}$ is replaced by $\hat{\mathbb{K}}$; in V4 the pressure and the density deviation lie in $\mathcal{U}_h^N$, the gradient is $\check{\nabla}_\gamma^c$, the divergence $\check{\nabla}_c^\gamma \cdot$, and $\mathbb{M}$ and $\mathbb{K}$ are replaced by the DG mass matrix $\mathbb{D}$ and by $\check{\mathbb{K}}$, see~\eqref{eqn.v4.wce}. In V2 the gradients act on the flux momentum, $\mathbf{m}_h^{(i)} = \Pi_D \hat{\tilde{\mathbf{m}}}_h^{(i)} - \Delta t \sum_{j \leq i} a_{ij} \nabla \tilde{p}_h'^{\,(j)}$, and the state momentum is $\tilde{\mathbf{m}}_h^{(i)} = \hat{\tilde{\mathbf{m}}}_h^{(i)} - \Delta t \, \Pi_M \sum_{j \leq i} a_{ij} \nabla \tilde{p}_h'^{\,(j)}$, where the prediction $\hat{\tilde{\mathbf{m}}}_h^{(i)}$ contains only the explicit terms. Only globally stiffly accurate pairs with $a_{11} = 0$ are used: the first stage is the state at $t^n$ with its pressure, and the new state is the last stage. The forward-backward Euler pair, $s = 2$, $\tilde{a}_{21} = 1$, $a_{22} = 1$, gives the pressure system~\eqref{eqn.ho.wce.pressure}.

We use the pairs IMEX-SSP3(4,3,3) of~\cite{PareschiRusso2005} and BPR(3,5,3) of~\cite{BoscarinoPareschiRusso2013} of Table~\ref{tab.imex.pairs}, which are of third order; the second one is globally stiffly accurate. Since the convective operator of V2 is central and has a purely imaginary spectrum, the explicit part of the pair must be stable on a segment of the imaginary axis, which excludes the explicit Euler method, $|1 + i y|^2 = 1 + y^2$, and the explicit parts of the second order pairs of Heun type, while the explicit parts of IMEX-SSP3(4,3,3) and BPR(3,5,3) are stable for $|y| \leq \sqrt{3}$. The forward-backward Euler pair, i.e. the schemes of Section~\ref{sec.ho.wce}, is used only for the short computations of the weakly compressible Taylor-Green vortex in Section~\ref{sec.results.ho.ap}, which test the asymptotic-preserving property of the pressure stage. For the nonlinear schemes no discrete energy inequality is available with the IMEX discretization.

\begin{table}[!tb]
	\centering
	\caption{Explicit (left) and implicit (right) Butcher tableaux of the IMEX pairs, with $\tilde{c}_i = \sum_j \tilde{a}_{ij}$ and $c_i = \sum_j a_{ij}$ in the first column and the weights $\tilde{b}_j$ and $b_j$ in the last row. IMEX-SSP3(4,3,3): $\alpha_1 = 0.24169426078821$, $\alpha_2 = 0.06042356519705$, $\alpha_3 = 0.12915286960590$, $\alpha_4 = \frac{1}{2} - \alpha_1 - \alpha_2 - \alpha_3$.}
	\label{tab.imex.pairs}
	\renewcommand{\arraystretch}{1.25}
	\begin{tabular}{c}
	IMEX-SSP3(4,3,3)~\cite{PareschiRusso2005} \\[1mm]
	$\begin{array}{c|cccc}
	0 & 0 & & & \\
	0 & 0 & 0 & & \\
	1 & 0 & 1 & 0 & \\
	\frac{1}{2} & 0 & \frac{1}{4} & \frac{1}{4} & 0 \\ \hline
	 & 0 & \frac{1}{6} & \frac{1}{6} & \frac{2}{3}
	\end{array}
	\qquad
	\begin{array}{c|cccc}
	\alpha_1 & \alpha_1 & & & \\
	0 & -\alpha_1 & \alpha_1 & & \\
	1 & 0 & 1 - \alpha_1 & \alpha_1 & \\
	\frac{1}{2} & \alpha_2 & \alpha_3 & \alpha_4 & \alpha_1 \\ \hline
	 & 0 & \frac{1}{6} & \frac{1}{6} & \frac{2}{3}
	\end{array}$ \\[12mm]
	BPR(3,5,3)~\cite{BoscarinoPareschiRusso2013} \\[1mm]
	$\begin{array}{c|ccccc}
	0 & 0 & & & & \\
	1 & 1 & 0 & & & \\
	\frac{2}{3} & \frac{4}{9} & \frac{2}{9} & 0 & & \\
	1 & \frac{1}{4} & 0 & \frac{3}{4} & 0 & \\
	1 & \frac{1}{4} & 0 & \frac{3}{4} & 0 & 0 \\ \hline
	 & \frac{1}{4} & 0 & \frac{3}{4} & 0 & 0
	\end{array}
	\qquad
	\begin{array}{c|ccccc}
	0 & 0 & & & & \\
	1 & \frac{1}{2} & \frac{1}{2} & & & \\
	\frac{2}{3} & \frac{5}{18} & -\frac{1}{9} & \frac{1}{2} & & \\
	1 & \frac{1}{2} & 0 & 0 & \frac{1}{2} & \\
	1 & \frac{1}{4} & 0 & \frac{3}{4} & -\frac{1}{2} & \frac{1}{2} \\ \hline
	 & \frac{1}{4} & 0 & \frac{3}{4} & -\frac{1}{2} & \frac{1}{2}
	\end{array}$
	\end{tabular}
\end{table}

\subsection{Summary of the algorithm}
\label{sec.ho.summary}
\label{eqn.ho.summary.pressure}\label{eqn.ho.summary.wce}\label{eqn.ho.summary.visc}\label{tab.ho.summary}

We collect here the stages of one time step of the four variants, written with the discrete operators of Sections~\ref{sec.ho.spaces}, \ref{sec.ho.euler.v3} and~\ref{sec.ho.euler.v4}; every formula restates the numbered equation that is cited with it, with the time step $\tau$ of the stage in place of $\Delta t$. In an IMEX pair with $s$ stages, see Section~\ref{sec.ho.imex}, stage $i = 1, \ldots, s$ starts from the explicit predictor $\mathbf{r}^{(i)}$ of~\eqref{eqn.imex.stage}, which takes the place of $\mathbf{v}^*$ below, the viscous stage with $\tau = a_{ii} \Delta t$ yields $\mathbf{v}^{**}$, and the pressure stage with $\tau = \Delta t$ yields the velocity $\mathbf{v}^{(i)}$ of the stage, which takes the place of $\mathbf{v}^{n+1}$; for $a_{11} = 0$ the first stage is the state at $t^n$. For the MHD and GPR systems every stage begins with the update of the magnetic field and of the distortion field, which is the same in all variants, see~\eqref{eqn.imex.fields},
\begin{equation*}
	\mathbf{B}_c^{(i)} = \mathbf{B}_c^n - \Delta t \sum_{j=1}^{i-1} \tilde{a}_{ij} \, \nabla_c^q \times \mathbf{E}_q^{(j)}, \qquad
	\mathbf{A}_c^{(i)} = \mathbf{A}_c^n - \Delta t \sum_{j=1}^{i-1} \tilde{a}_{ij} \, \nabla_c^q \mathbf{z}_q^{(j)},
\end{equation*}
where the electric field, the potential and the forces of stage $j$ are given by~\eqref{eqn.ho.mhd.EF} and~\eqref{eqn.ho.gpr.zF} with the velocity of the variant in $\mathcal{X}_h$ and the projection $\Pi_X$.
With a finite relaxation time the distortion field of stage $i$ is given by~\eqref{eqn.ho.gpr.source}, whose explicit rate contains the term $\mathbf{r}_h$ of~\eqref{eqn.ho.gpr.rot}, and the force $\mathbf{F}_{w,h}$ of~\eqref{eqn.ho.gpr.rot} is added to the elastic force.

\paragraph{Explicit predictor} The convective rate $\mathbf{C}$ in~\eqref{eqn.imex.stage} is the standard DG discretization~\eqref{eqn.v1.conv} with the Rusanov flux~\eqref{eqn.v1.rusanov} on the triangles in V1 and on the dual cells in V3 and V4, in the EMAC form where this is stated in Section~\ref{sec.results.ho}, and the skew-symmetric form~\eqref{eqn.ho.temam} of Temam in V2; for the MHD and GPR systems it contains in addition the Lorentz force, respectively the elastic force, of the stage.

\paragraph{Viscous stage} For the Navier-Stokes equations the viscous term is implicit and is always discretized in $\mathcal{W}_h^{N+1}$ as the discrete divergence of the primary gradient. In V2 the state velocity itself is updated, see~\eqref{eqn.ho.conv},
\begin{equation*}
	\rho \, M_{pq} \left( \mathbf{v}_q^{**} - \mathbf{v}_q^* \right) - \tau \, \tilde{\nabla}_p^c \cdot \left( \mu \, \nabla_c^q \mathbf{v}_q^{**} \right) = 0,
\end{equation*}
while V1, V3 and V4 solve the same system for the projection $\tilde{\mathbf{w}}_h = \Pi_M \mathbf{v}_h^*$ and add only the projected correction to their velocity, see~\eqref{eqn.v1.visc}, i.e. in V1
\begin{equation*}
	\rho \, M_{pq} \left( \mathbf{u}_q - \mathbf{w}_q \right) - \tau \, \tilde{\nabla}_p^c \cdot \left( \mu \, \nabla_c^q \mathbf{u}_q \right) = 0, \qquad
	\mathbf{v}_h^{**} = \mathbf{v}_h^* + \Pi_D \left( \tilde{\mathbf{u}}_h - \tilde{\mathbf{w}}_h \right),
\end{equation*}
and in V3 and V4, with the operators of $\mathcal{V}_h^N$,
\begin{equation*}
	\rho \, M_{pq} \left( \mathbf{u}_q - \mathbf{w}_q \right) - \tau \, \hat{\nabla}_p^\gamma \cdot \left( \mu \, \hat{\nabla}_\gamma^q \mathbf{u}_q \right) = 0, \qquad
	\mathbf{v}_h^{**} = \mathbf{v}_h^* + \Pi_V \left( \tilde{\mathbf{u}}_h - \tilde{\mathbf{w}}_h \right).
\end{equation*}
For the Euler equations the viscous stage is omitted and $\mathbf{v}^{**} = \mathbf{v}^*$.

\paragraph{Pressure stage} In every variant the pressure system is the discrete divergence-free condition of the corrected velocity, in which the discrete divergence of the variant acts on its discrete pressure gradient. In V1 it reads, see~\eqref{eqn.v1.pressure},
\begin{equation*}
	\frac{\tau}{\rho} \, \tilde{\nabla}_p^c \cdot \nabla_c^q p_q^{n+1} = \tilde{\nabla}_p^c \cdot \mathbf{v}_c^{**}, \qquad
	\mathbf{v}_c^{n+1} = \mathbf{v}_c^{**} - \frac{\tau}{\rho} \nabla_c^q p_q^{n+1},
\end{equation*}
in V2 the same holds for the flux velocity $\mathbf{v}_h^{**} = \Pi_D \tilde{\mathbf{v}}_h^{**}$, and the state velocity receives the projected correction $\tilde{\mathbf{v}}_h^{n+1} = \tilde{\mathbf{v}}_h^{**} - \frac{\tau}{\rho} \Pi_M ( \phi_c \nabla_c^q p_q^{n+1} )$, see~\eqref{eqn.ho.proj.step}--\eqref{eqn.ho.nodal}, while in V3, see~\eqref{eqn.v3.pressure},
\begin{equation*}
	\frac{\tau}{\rho} \, \hat{\nabla}_p^\gamma \cdot \hat{\nabla}_\gamma^q p_q^{n+1} = \hat{\nabla}_p^\gamma \cdot \mathbf{v}_\gamma^{**}, \qquad
	\mathbf{v}_\gamma^{n+1} = \mathbf{v}_\gamma^{**} - \frac{\tau}{\rho} \hat{\nabla}_\gamma^q p_q^{n+1},
\end{equation*}
and in V4, with the DG pressure, see~\eqref{eqn.v4.pressure},
\begin{equation*}
	\frac{\tau}{\rho} \, \check{\nabla}_c^\gamma \cdot \check{\nabla}_\gamma^d p_d^{n+1} = \check{\nabla}_c^\gamma \cdot \mathbf{v}_\gamma^{**}, \qquad
	\mathbf{v}_\gamma^{n+1} = \mathbf{v}_\gamma^{**} - \frac{\tau}{\rho} \check{\nabla}_\gamma^c p_c^{n+1}.
\end{equation*}
The compositions on the left are the negative stiffness matrix $- K_{pq}$ of~\eqref{eqn.ho.stiffness} in V1 and V2 and the matrices $- \hat{K}_{pq}$ and $- \check{K}_{cd}$ of~\eqref{eqn.v3.matrices} and~\eqref{eqn.v4.pressure} in V3 and V4.

\paragraph{Weakly compressible Euler equations} The momentum takes the place of the velocity, the predictions $\hat{\mathbf{m}}^{(i)}$ and $\hat{\rho}'^{\,(i)}$ of~\eqref{eqn.imex.wce.pred} take the place of $\mathbf{v}^{**}$ and of the density deviation at the beginning of the stage, and with $\tau = a_{ii} \Delta t$ and $p' = c_0^2 \rho'$ the pressure stage reads in V1, see~\eqref{eqn.imex.wce},
\begin{equation*}
	\frac{1}{c_0^2} M_{pq} \, p_q' - \tau^2 \, \tilde{\nabla}_p^c \cdot \nabla_c^q p_q' = M_{pq} \, \hat{\rho}_q' - \tau \, \tilde{\nabla}_p^c \cdot \hat{\mathbf{m}}_c, \qquad
	\mathbf{m}_c = \hat{\mathbf{m}}_c - \tau \, \nabla_c^q p_q',
\end{equation*}
in V2 the same for the flux momentum, with the correction of the state momentum of Section~\ref{sec.ho.imex}, in V3
\begin{equation*}
	\frac{1}{c_0^2} M_{pq} \, p_q' - \tau^2 \, \hat{\nabla}_p^\gamma \cdot \hat{\nabla}_\gamma^q p_q' = M_{pq} \, \hat{\rho}_q' - \tau \, \hat{\nabla}_p^\gamma \cdot \hat{\mathbf{m}}_\gamma, \qquad
	\mathbf{m}_\gamma = \hat{\mathbf{m}}_\gamma - \tau \, \hat{\nabla}_\gamma^q p_q',
\end{equation*}
and in V4, where the density deviation and the pressure lie in $\mathcal{U}_h^N$, see~\eqref{eqn.v4.wce},
\begin{equation*}
	\frac{1}{c_0^2} D_{cd} \, p_d' - \tau^2 \, \check{\nabla}_c^\gamma \cdot \check{\nabla}_\gamma^d p_d' = D_{cd} \, \hat{\rho}_d' - \tau \, \check{\nabla}_c^\gamma \cdot \hat{\mathbf{m}}_\gamma, \qquad
	\mathbf{m}_\gamma = \hat{\mathbf{m}}_\gamma - \tau \, \check{\nabla}_\gamma^c p_c',
\end{equation*}
after which $\rho' = p' / c_0^2$ in all variants, so that the equation of state and the discrete continuity equation hold together.

\paragraph{End of the time step and linear systems} For globally stiffly accurate IMEX pairs the new state is the last stage; otherwise the rates of all stages are combined with the weights $\tilde{b}_j$ and $b_j$ and one more pressure stage follows, and the pressure at $t^{n+1}$, when it is needed, is computed from~\eqref{eqn.imex.pressure}. The mass matrices of the DG spaces are block diagonal and are inverted triangle by triangle, respectively dual cell by dual cell, while the mass matrix $\mathbb{M}$ of $\mathcal{W}_h^{N+1}$, the viscous systems and the pressure systems are symmetric and are solved with the conjugate gradient method with Jacobi preconditioner. The systems of the weakly compressible Euler equations are positive definite, while the pressure systems of the incompressible equations have the constants in their kernel and become positive definite when the pressure is fixed in one degree of freedom or prescribed at Dirichlet nodes, see Section~\ref{sec.results.ho}.

\section{Numerical results of the high order schemes}
\label{sec.results.ho}

In this section we compare the four variants on a large set of test problems for all PDE systems of Section~\ref{sec.pde}, on the same meshes, with the same polynomial degrees and with the same rule for the time step. Unless stated otherwise, the meshes are unstructured triangulations of the square with $N_x = 10$, $20$, $40$ and $80$ equidistant edges along each side, i.e. with $228$, $902$, $3608$ and $14374$ triangles, which are mapped affinely onto the domain of each test; for the Alfv\'en wave of Section~\ref{sec.results.ho.alfven} we also use $N_x = 60$, i.e. $8076$ triangles. As in~\cite{Tavelli2015}, the time step is $\Delta t = \textnormal{CFL} \, d_{\min} / ( (2N+1) \, 2 v_{\max} )$ with $\textnormal{CFL} = 0.4$, where $2 v_{\max}$ is the largest eigenvalue of the convective flux for the maximum $v_{\max}$ of the discrete velocity and $d_{\min}$ is the smallest value of $4 |K| / |\partial K|$, the incircle diameter for triangles, over the cells $K$ that carry the velocity, i.e. the triangles in V1 and V2 and the dual cells in V3 and V4, which therefore need more time steps than V1 and V2. All linear systems are solved with the Jacobi-preconditioned conjugate gradient method up to a relative residual of $10^{-14}$, and in the absence of Dirichlet data for the pressure its constant is fixed in one node. The $L^2$ errors refer to the velocity that is evolved by each variant, i.e. to the DG velocity of V1, to the state velocity of V2 and to the dual velocity of V3 and V4, and for V3 also to its projection $\Pi_M \mathbf{v}_h$ onto $\mathcal{W}_h^{N+1}$. Per triangle and velocity component, V1 has $\frac{1}{2}(N+1)(N+2)$ velocity degrees of freedom, V2 asymptotically $\frac{1}{2}(N+1)^2$ and V3 and V4 asymptotically $\frac{3}{2}(N+1)^2$, while the pressure has asymptotically $\frac{1}{2}(N+1)^2$ degrees of freedom per triangle in V1, V2 and V3 and $\frac{1}{2}(N+1)(N+2)$ in V4. The initial velocity of V1 is the discrete curl of the stream function $\boldsymbol{\Psi} = (0, 0, \Psi)$, with $\Psi = \sin x \sin y$ for the Taylor-Green vortex, $\Psi = - \frac{5}{2} r^2$, $\frac{1}{5} - 2 r + \frac{5}{2} r^2$ and $- \frac{1}{5}$ for $r < 0.2$, $0.2 \leq r < 0.4$ and $r \geq 0.4$ for the Gresho vortex, and $\Psi = e^{\frac{1}{2}(1 - r^2)}$ for the MHD vortex; for the other tests it is given in the respective sections.

If not stated otherwise, the convective terms of V1, V3 and V4 are used in the standard form, i.e. without the additional terms of the EMAC form of Section~\ref{sec.ho.euler.v1}. However, we found that in four tests with V3 the EMAC form was needed, see Appendix~\ref{app.v3}, since the energy did not always decrease with the standard form: the Taylor-Green vortex for the incompressible Euler equations (Section~\ref{sec.results.ho.tg}), the potential vortex in the annulus (Section~\ref{sec.results.ho.curved}), the large-amplitude Alfv\'en wave (Section~\ref{sec.results.ho.alfven}) and the smooth solid rotor (Section~\ref{sec.results.ho.gpr}). In these four tests all computations of V3 use the EMAC form, with the same Rusanov speed~\eqref{eqn.v1.rusanov} and with $3 v_{\max}$ instead of $2 v_{\max}$ in the time step, according to the largest eigenvalue $3 |\mathbf{v}|$ of the EMAC flux, and the energy of V3 then decreases in every time step up to round-off errors, in agreement with the energy estimates of Appendix~\ref{app.v3}.

In all incompressible computations the discrete divergence of the new velocity vanishes up to round-off errors, while in the weakly compressible computations it is of the order $M^2$, see Section~\ref{sec.results.ho.ap}.

\subsection{Taylor-Green vortex}
\label{sec.results.ho.tg}

\begin{figure}[!tb]
	\centering
	\begin{minipage}[t]{0.245\textwidth}
		\centering
		\includegraphics[width=0.9826\textwidth,trim=10 12 40 168,clip]{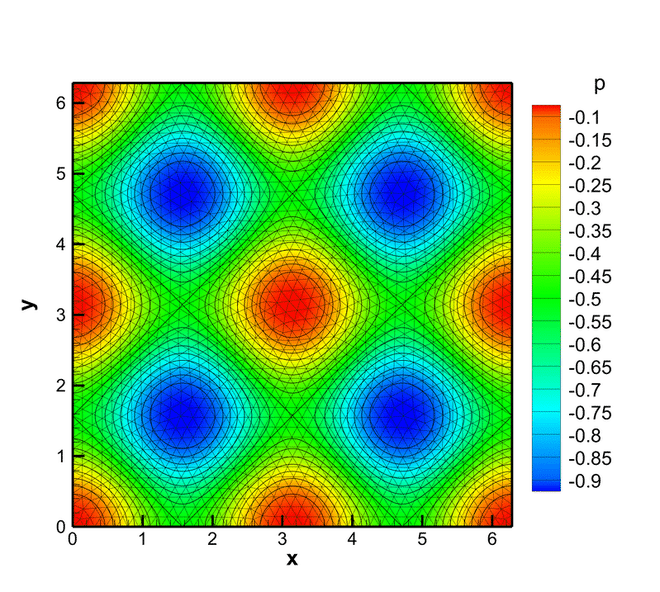}
	\end{minipage}
	\hfill
	\begin{minipage}[t]{0.245\textwidth}
		\centering
		\includegraphics[width=\textwidth,trim=10 12 40 165,clip]{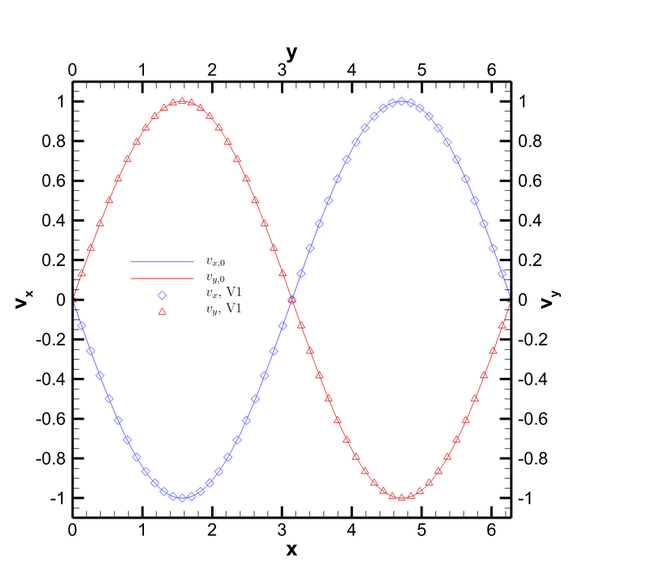}
	\end{minipage}
	\hfill
	\begin{minipage}[t]{0.245\textwidth}
		\centering
		\includegraphics[width=\textwidth,trim=10 12 40 165,clip]{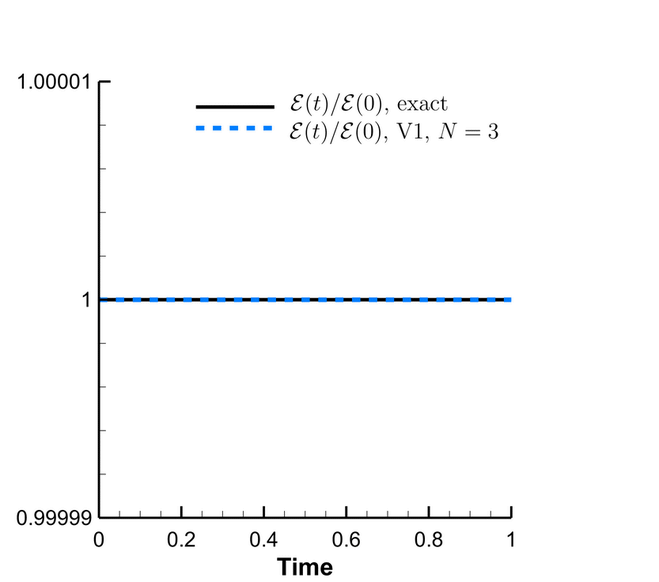}
	\end{minipage}
	\hfill
	\begin{minipage}[t]{0.245\textwidth}
		\centering
		\includegraphics[width=\textwidth,trim=10 12 40 165,clip]{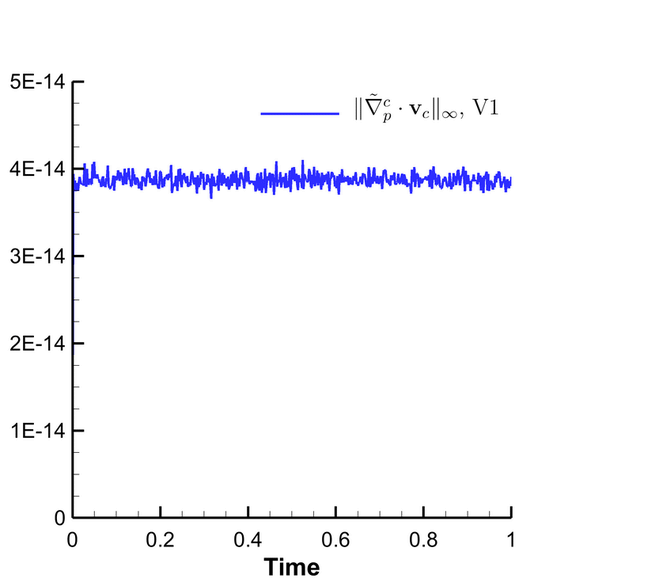}
	\end{minipage}
	\\[1mm]
	\begin{minipage}[t]{0.245\textwidth}
		\centering
		\includegraphics[width=0.9826\textwidth,trim=10 12 40 168,clip]{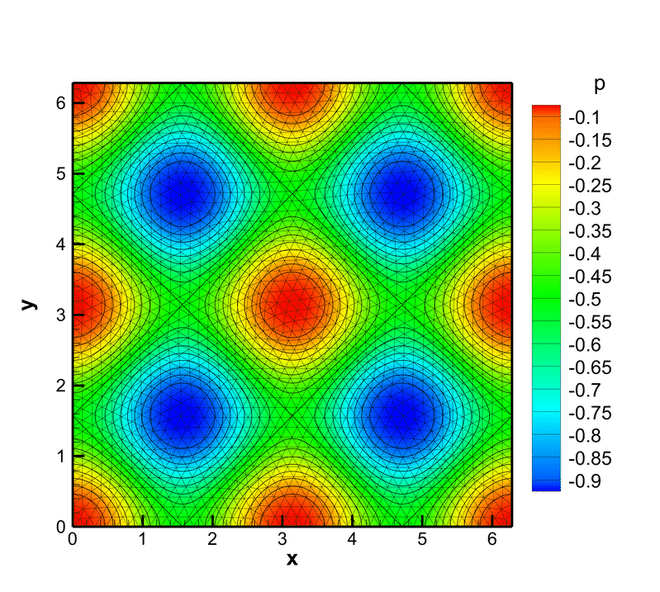}
	\end{minipage}
	\hfill
	\begin{minipage}[t]{0.245\textwidth}
		\centering
		\includegraphics[width=\textwidth,trim=10 12 40 165,clip]{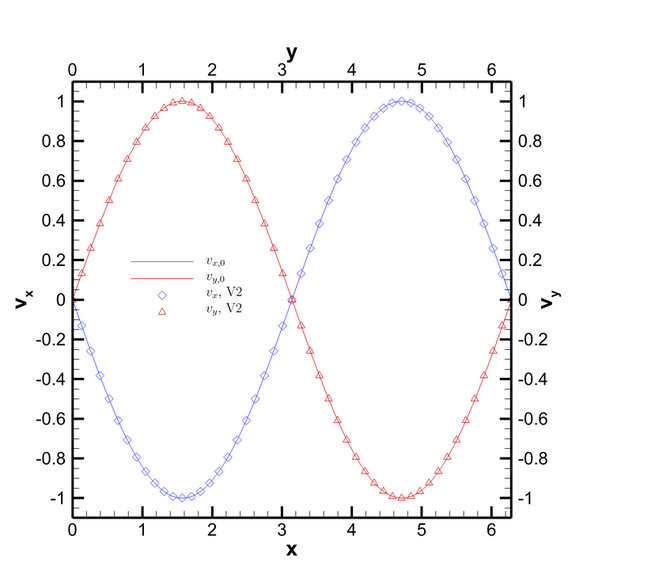}
	\end{minipage}
	\hfill
	\begin{minipage}[t]{0.245\textwidth}
		\centering
		\includegraphics[width=\textwidth,trim=10 12 40 165,clip]{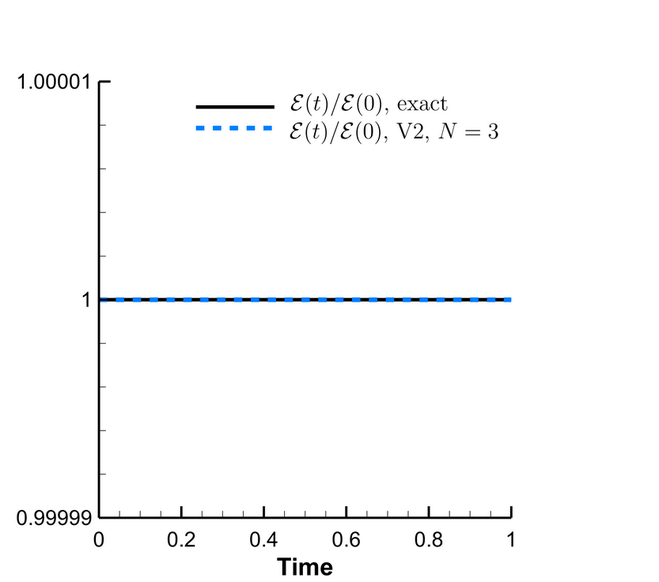}
	\end{minipage}
	\hfill
	\begin{minipage}[t]{0.245\textwidth}
		\centering
		\includegraphics[width=\textwidth,trim=10 12 40 165,clip]{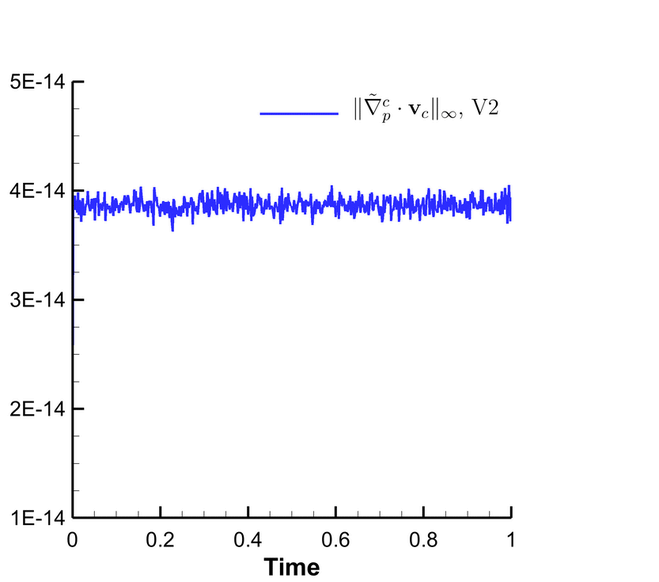}
	\end{minipage}
	\\[1mm]
	\begin{minipage}[t]{0.245\textwidth}
		\centering
		\includegraphics[width=0.9826\textwidth,trim=10 12 40 168,clip]{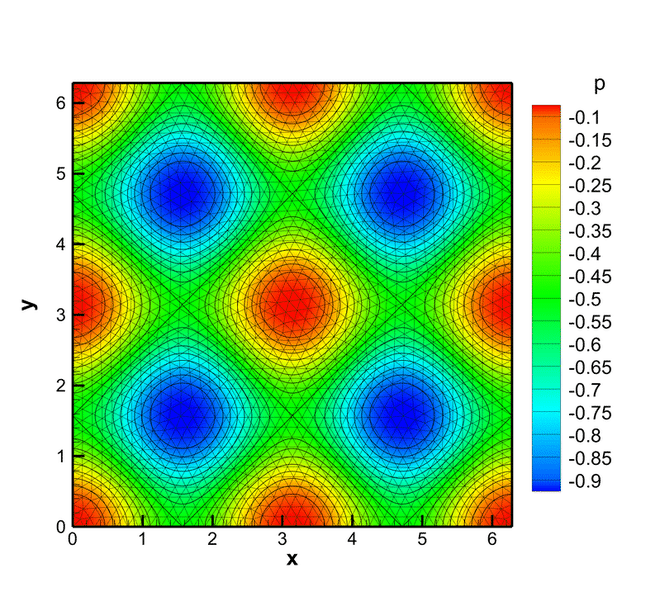}
	\end{minipage}
	\hfill
	\begin{minipage}[t]{0.245\textwidth}
		\centering
		\includegraphics[width=\textwidth,trim=10 12 40 165,clip]{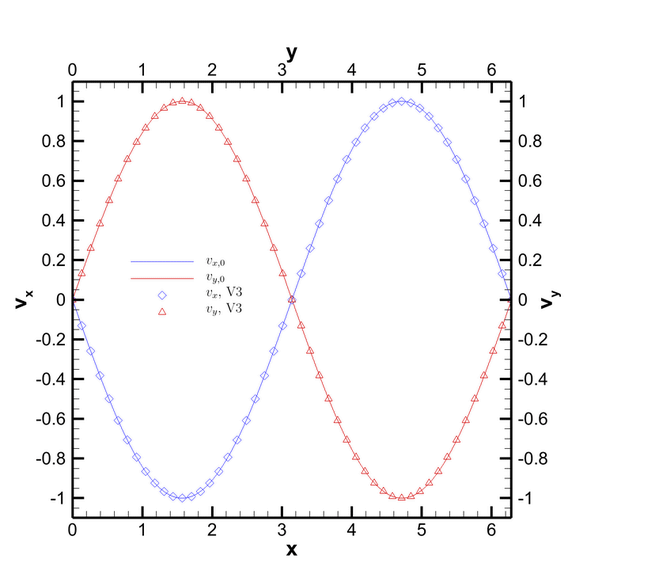}
	\end{minipage}
	\hfill
	\begin{minipage}[t]{0.245\textwidth}
		\centering
		\includegraphics[width=\textwidth,trim=10 12 40 165,clip]{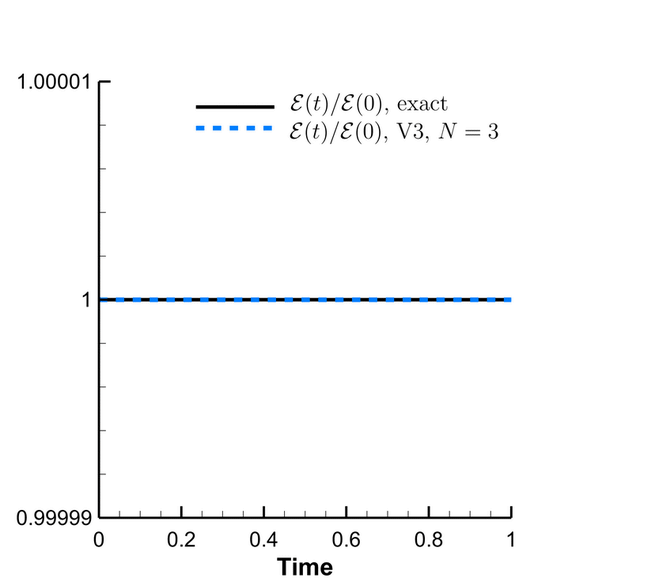}
	\end{minipage}
	\hfill
	\begin{minipage}[t]{0.245\textwidth}
		\centering
		\includegraphics[width=\textwidth,trim=10 12 40 165,clip]{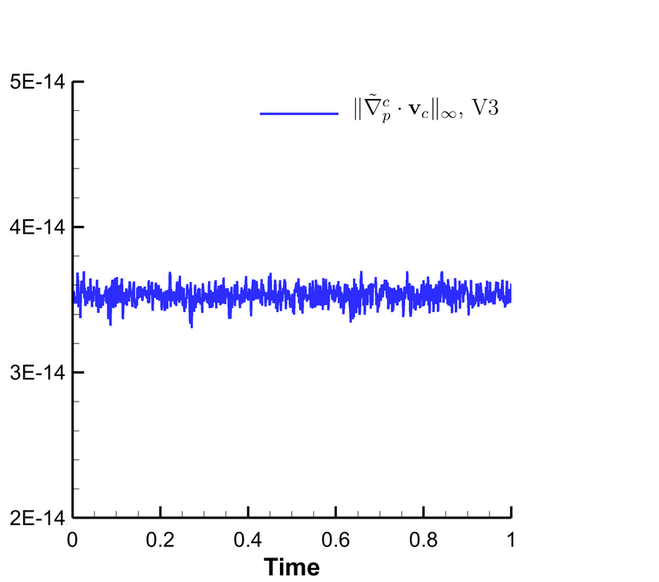}
	\end{minipage}
	\\[1mm]
	\begin{minipage}[t]{0.245\textwidth}
		\centering
		\includegraphics[width=0.9826\textwidth,trim=10 12 40 168,clip]{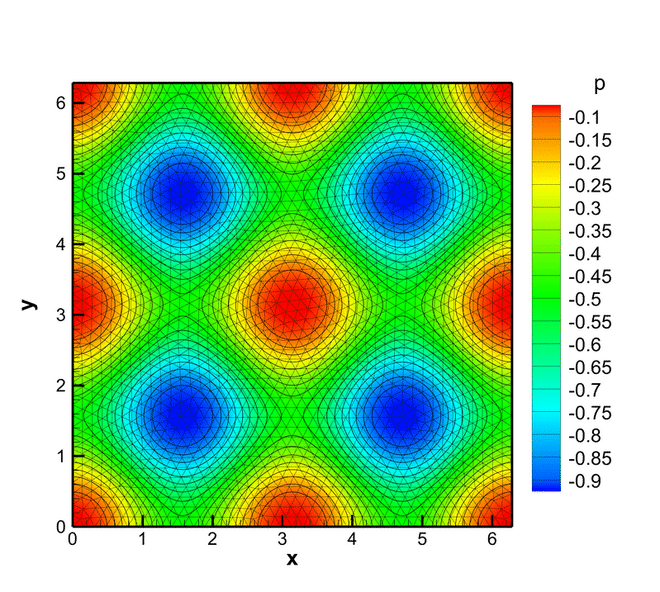}
	\end{minipage}
	\hfill
	\begin{minipage}[t]{0.245\textwidth}
		\centering
		\includegraphics[width=\textwidth,trim=10 12 40 165,clip]{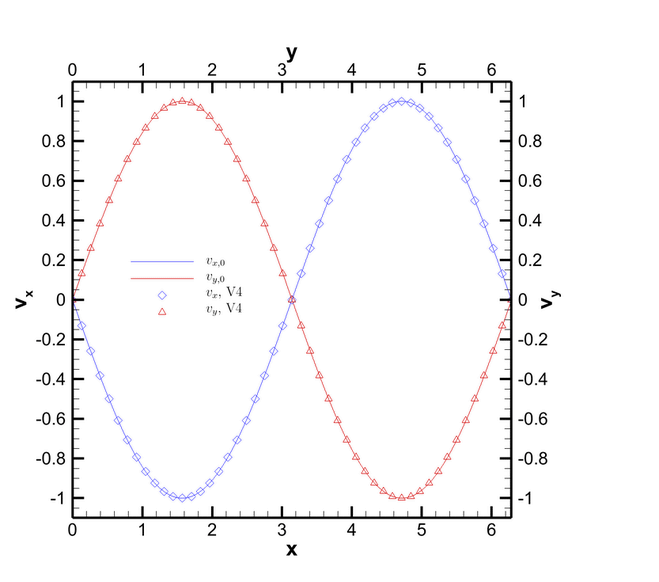}
	\end{minipage}
	\hfill
	\begin{minipage}[t]{0.245\textwidth}
		\centering
		\includegraphics[width=\textwidth,trim=10 12 40 165,clip]{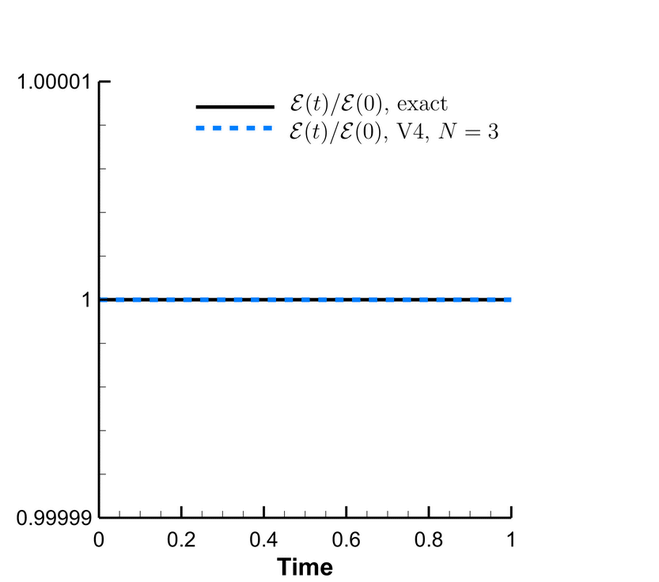}
	\end{minipage}
	\hfill
	\begin{minipage}[t]{0.245\textwidth}
		\centering
		\includegraphics[width=\textwidth,trim=10 12 40 165,clip]{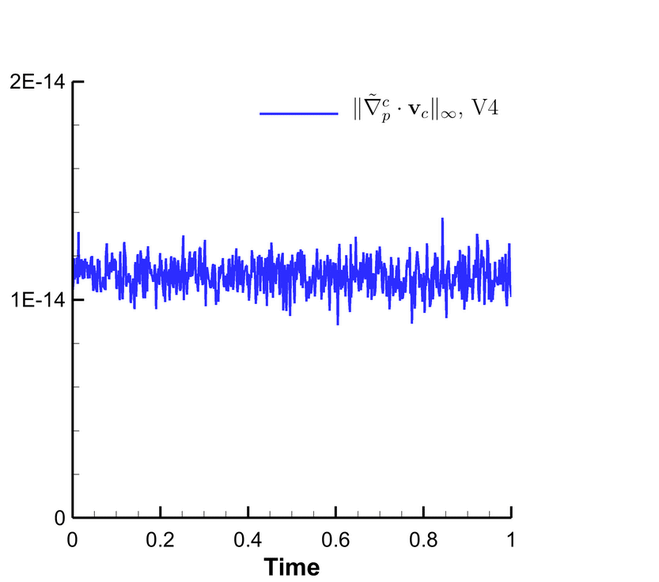}
	\end{minipage}
	\caption{Taylor-Green vortex for the incompressible Euler equations with the pair IMEX-SSP3(4,3,3), $N = 3$ on the mesh with $N_x = 40$, V1 to V4 from top to bottom, V3 with the EMAC form, computed up to $t = 1$. From left to right: pressure at $t = 1$; velocity components $v_x$ along the line $y = \pi$ and $v_y$ along the line $x = \pi$ at $t = 1$ (symbols), compared with the exact solution~\eqref{eqn.results.tg} (lines); time evolution of the kinetic energy normalized by its initial value; time evolution of the maximum of the discrete divergence of the velocity.}
	\label{fig.results.ho.tg.euler}
\end{figure}

As a first test problem we solve the Taylor-Green vortex \cite{TaylorGreen1937}, which is computed on the periodic domain $\Omega = [0, 2\pi]^2$ with $\rho = 1$. Its exact solution reads
\begin{equation}
	v_x = \sin(x) \cos(y) \, e^{-2 \nu t}, \qquad v_y = - \cos(x) \sin(y) \, e^{-2 \nu t}, \qquad p = P_0 + \frac{1}{4} \left( \cos(2x) + \cos(2y) \right) e^{-4 \nu t},
	\label{eqn.results.tg}
\end{equation}
with the kinematic viscosity $\nu = \mu / \rho$ and $P_0 = - \frac{1}{2}$. The final simulation time is $t_f = 0.25$ and we use the pair IMEX-SSP3(4,3,3). The errors are reported in Table~\ref{tab.results.ho.tg.euler} for the incompressible Euler equations and in Table~\ref{tab.results.ho.tg.ns} for the incompressible Navier-Stokes equations with $\nu = 0.1$. The velocities of V1 and V3 converge with the design order $N+1$, apart from V3 with $N = 2$ for the Navier-Stokes equations, which stays slightly below it on the finest meshes, and the projection $\Pi_M \mathbf{v}_h$ of the dual velocity of V3 is slightly more accurate than the dual velocity itself for the Euler equations and up to more than one order of magnitude more accurate for the Navier-Stokes equations. The state velocity of V2 converges with the order $N+2$ for the Navier-Stokes equations and, for the Euler equations, with second order already for $N = 0$ and with the order $N+1$ for $N \geq 1$; for every $N$ it is by far the most accurate velocity of all variants. The velocity of V4 converges up to about half an order below the order $N+1$ for the Euler equations and with about the order $N+1$ for $N \geq 2$ for the Navier-Stokes equations, and on the same mesh it is in general less accurate than that of V3. For the Euler equations the kinetic energy is conserved by V2 up to a very small dissipation and decreases slightly in V1, V3 and V4. This test needs the EMAC form for V3, since with the standard form of the convective terms the kinetic energy of V3 does not always decrease for $N = 3$. The solutions of the four variants for the Euler equations with $N = 3$ on the mesh with $N_x = 40$, computed with the same parameters up to $t = 1$, are depicted in Figure~\ref{fig.results.ho.tg.euler}: all four agree with the exact solution, and the discrete divergence of the velocity vanishes up to round-off errors, as it does in the Navier-Stokes computations.

\begin{table}[!tb]
	\centering
	\caption{Taylor-Green vortex for the incompressible Euler equations at $t_f = 0.25$, IMEX-SSP3(4,3,3), V3 with the EMAC form of the convective terms: $L^2$ errors of the velocity component $v_x$ of the velocity of each variant and of the projection $\Pi_M \mathbf{v}_h$ of the dual velocity of V3 onto $\mathcal{W}_h^{N+1}$, with the observed orders of convergence $\mathcal{O}$.}
	\setlength{\tabcolsep}{3pt}
	\begin{tabular}{cccccccccccc}
		& & \multicolumn{2}{c}{V1} & \multicolumn{2}{c}{V2} & \multicolumn{4}{c}{V3} & \multicolumn{2}{c}{V4} \\
		\hline
		$N$ & $N_x$ & $\mathbf{v}_h$ & $\mathcal{O}$ & $\tilde{\mathbf{v}}_h$ & $\mathcal{O}$ & $\mathbf{v}_h$ & $\mathcal{O}$ & $\Pi_M \mathbf{v}_h$ & $\mathcal{O}$ & $\mathbf{v}_h$ & $\mathcal{O}$ \\
		\hline
		0 & 10 & $6.99 \cdot 10^{-1}$ & - & $1.76 \cdot 10^{-1}$ & - & $5.93 \cdot 10^{-1}$ & - & $3.88 \cdot 10^{-1}$ & - & $6.08 \cdot 10^{-1}$ & - \\
		  & 20 & $3.51 \cdot 10^{-1}$ & 0.99 & $4.30 \cdot 10^{-2}$ & 2.03 & $3.06 \cdot 10^{-1}$ & 0.95 & $1.92 \cdot 10^{-1}$ & 1.02 & $3.20 \cdot 10^{-1}$ & 0.92 \\
		  & 40 & $1.75 \cdot 10^{-1}$ & 1.00 & $1.06 \cdot 10^{-2}$ & 2.02 & $1.57 \cdot 10^{-1}$ & 0.97 & $9.72 \cdot 10^{-2}$ & 0.98 & $1.65 \cdot 10^{-1}$ & 0.96 \\
		  & 80 & $8.76 \cdot 10^{-2}$ & 1.00 & $2.66 \cdot 10^{-3}$ & 2.00 & $7.94 \cdot 10^{-2}$ & 0.98 & $4.91 \cdot 10^{-2}$ & 0.98 & $8.30 \cdot 10^{-2}$ & 0.99 \\
		\hline
		1 & 10 & $7.83 \cdot 10^{-2}$ & - & $1.31 \cdot 10^{-2}$ & - & $7.49 \cdot 10^{-2}$ & - & $6.12 \cdot 10^{-2}$ & - & $9.33 \cdot 10^{-2}$ & - \\
		  & 20 & $1.87 \cdot 10^{-2}$ & 2.06 & $3.31 \cdot 10^{-3}$ & 1.99 & $1.99 \cdot 10^{-2}$ & 1.91 & $1.65 \cdot 10^{-2}$ & 1.89 & $3.16 \cdot 10^{-2}$ & 1.56 \\
		  & 40 & $4.61 \cdot 10^{-3}$ & 2.02 & $8.73 \cdot 10^{-4}$ & 1.92 & $4.91 \cdot 10^{-3}$ & 2.02 & $4.08 \cdot 10^{-3}$ & 2.02 & $9.55 \cdot 10^{-3}$ & 1.73 \\
		  & 80 & $1.16 \cdot 10^{-3}$ & 1.99 & $2.44 \cdot 10^{-4}$ & 1.84 & $1.23 \cdot 10^{-3}$ & 1.99 & $1.02 \cdot 10^{-3}$ & 2.00 & $2.69 \cdot 10^{-3}$ & 1.83 \\
		\hline
		2 & 10 & $6.64 \cdot 10^{-3}$ & - & $7.99 \cdot 10^{-4}$ & - & $4.89 \cdot 10^{-3}$ & - & $3.90 \cdot 10^{-3}$ & - & $1.13 \cdot 10^{-2}$ & - \\
		  & 20 & $1.01 \cdot 10^{-3}$ & 2.72 & $9.72 \cdot 10^{-5}$ & 3.04 & $6.71 \cdot 10^{-4}$ & 2.87 & $5.53 \cdot 10^{-4}$ & 2.82 & $2.08 \cdot 10^{-3}$ & 2.44 \\
		  & 40 & $1.31 \cdot 10^{-4}$ & 2.94 & $1.18 \cdot 10^{-5}$ & 3.04 & $8.94 \cdot 10^{-5}$ & 2.91 & $7.48 \cdot 10^{-5}$ & 2.89 & $3.66 \cdot 10^{-4}$ & 2.51 \\
		  & 80 & $1.76 \cdot 10^{-5}$ & 2.90 & $1.54 \cdot 10^{-6}$ & 2.94 & $1.20 \cdot 10^{-5}$ & 2.90 & $1.02 \cdot 10^{-5}$ & 2.88 & $5.55 \cdot 10^{-5}$ & 2.72 \\
		\hline
		3 & 10 & $3.23 \cdot 10^{-4}$ & - & $5.22 \cdot 10^{-5}$ & - & $3.19 \cdot 10^{-4}$ & - & $2.66 \cdot 10^{-4}$ & - & $1.22 \cdot 10^{-3}$ & - \\
		  & 20 & $1.87 \cdot 10^{-5}$ & 4.11 & $3.25 \cdot 10^{-6}$ & 4.01 & $1.99 \cdot 10^{-5}$ & 4.00 & $1.77 \cdot 10^{-5}$ & 3.91 & $1.22 \cdot 10^{-4}$ & 3.32 \\
		  & 40 & $1.10 \cdot 10^{-6}$ & 4.08 & $2.23 \cdot 10^{-7}$ & 3.86 & $1.17 \cdot 10^{-6}$ & 4.08 & $1.06 \cdot 10^{-6}$ & 4.07 & $1.12 \cdot 10^{-5}$ & 3.45 \\
		\hline
	\end{tabular}
	\label{tab.results.ho.tg.euler}
\end{table}

\begin{table}[!tb]
	\centering
	\caption{Taylor-Green vortex for the incompressible Navier-Stokes equations with $\nu = 0.1$ at $t_f = 0.25$, IMEX-SSP3(4,3,3): $L^2$ errors of the velocity component $v_x$ of the velocity of each variant and of the projection $\Pi_M \mathbf{v}_h$ of the dual velocity of V3 onto $\mathcal{W}_h^{N+1}$, with the observed orders of convergence $\mathcal{O}$.}
	\setlength{\tabcolsep}{3pt}
	\begin{tabular}{cccccccccccc}
		& & \multicolumn{2}{c}{V1} & \multicolumn{2}{c}{V2} & \multicolumn{4}{c}{V3} & \multicolumn{2}{c}{V4} \\
		\hline
		$N$ & $N_x$ & $\mathbf{v}_h$ & $\mathcal{O}$ & $\tilde{\mathbf{v}}_h$ & $\mathcal{O}$ & $\mathbf{v}_h$ & $\mathcal{O}$ & $\Pi_M \mathbf{v}_h$ & $\mathcal{O}$ & $\mathbf{v}_h$ & $\mathcal{O}$ \\
		\hline
		0 & 10 & $6.60 \cdot 10^{-1}$ & - & $1.74 \cdot 10^{-1}$ & - & $5.44 \cdot 10^{-1}$ & - & $3.48 \cdot 10^{-1}$ & - & $5.72 \cdot 10^{-1}$ & - \\
		 & 20 & $3.29 \cdot 10^{-1}$ & 1.01 & $4.26 \cdot 10^{-2}$ & 2.03 & $2.77 \cdot 10^{-1}$ & 0.97 & $1.65 \cdot 10^{-1}$ & 1.07 & $3.00 \cdot 10^{-1}$ & 0.93 \\
		 & 40 & $1.64 \cdot 10^{-1}$ & 1.01 & $1.05 \cdot 10^{-2}$ & 2.02 & $1.40 \cdot 10^{-1}$ & 0.99 & $8.09 \cdot 10^{-2}$ & 1.03 & $1.54 \cdot 10^{-1}$ & 0.96 \\
		 & 80 & $8.15 \cdot 10^{-2}$ & 1.01 & $2.64 \cdot 10^{-3}$ & 2.00 & $7.03 \cdot 10^{-2}$ & 0.99 & $4.01 \cdot 10^{-2}$ & 1.01 & $7.75 \cdot 10^{-2}$ & 0.99 \\
		\hline
		1 & 10 & $6.18 \cdot 10^{-2}$ & - & $8.46 \cdot 10^{-3}$ & - & $5.28 \cdot 10^{-2}$ & - & $2.86 \cdot 10^{-2}$ & - & $7.70 \cdot 10^{-2}$ & - \\
		 & 20 & $1.53 \cdot 10^{-2}$ & 2.02 & $1.04 \cdot 10^{-3}$ & 3.02 & $1.30 \cdot 10^{-2}$ & 2.02 & $4.83 \cdot 10^{-3}$ & 2.57 & $2.49 \cdot 10^{-2}$ & 1.63 \\
		 & 40 & $3.87 \cdot 10^{-3}$ & 1.98 & $1.24 \cdot 10^{-4}$ & 3.07 & $3.26 \cdot 10^{-3}$ & 1.99 & $7.51 \cdot 10^{-4}$ & 2.68 & $7.59 \cdot 10^{-3}$ & 1.71 \\
		 & 80 & $9.73 \cdot 10^{-4}$ & 1.99 & $1.53 \cdot 10^{-5}$ & 3.02 & $8.30 \cdot 10^{-4}$ & 1.97 & $1.15 \cdot 10^{-4}$ & 2.71 & $2.20 \cdot 10^{-3}$ & 1.78 \\
		\hline
		2 & 10 & $4.19 \cdot 10^{-3}$ & - & $4.28 \cdot 10^{-4}$ & - & $3.68 \cdot 10^{-3}$ & - & $1.22 \cdot 10^{-3}$ & - & $6.29 \cdot 10^{-3}$ & - \\
		 & 20 & $4.95 \cdot 10^{-4}$ & 3.08 & $2.39 \cdot 10^{-5}$ & 4.16 & $4.77 \cdot 10^{-4}$ & 2.95 & $9.06 \cdot 10^{-5}$ & 3.76 & $7.55 \cdot 10^{-4}$ & 3.06 \\
		 & 40 & $6.36 \cdot 10^{-5}$ & 2.96 & $1.43 \cdot 10^{-6}$ & 4.07 & $6.94 \cdot 10^{-5}$ & 2.78 & $7.86 \cdot 10^{-6}$ & 3.53 & $8.64 \cdot 10^{-5}$ & 3.13 \\
		 & 80 & $8.24 \cdot 10^{-6}$ & 2.95 & $8.88 \cdot 10^{-8}$ & 4.01 & $1.10 \cdot 10^{-5}$ & 2.65 & $7.79 \cdot 10^{-7}$ & 3.33 & $1.01 \cdot 10^{-5}$ & 3.09 \\
		\hline
		3 & 10 & $2.53 \cdot 10^{-4}$ & - & $1.72 \cdot 10^{-5}$ & - & $2.69 \cdot 10^{-4}$ & - & $7.51 \cdot 10^{-5}$ & - & $5.94 \cdot 10^{-4}$ & - \\
		 & 20 & $1.42 \cdot 10^{-5}$ & 4.15 & $4.84 \cdot 10^{-7}$ & 5.15 & $1.63 \cdot 10^{-5}$ & 4.04 & $3.07 \cdot 10^{-6}$ & 4.61 & $3.79 \cdot 10^{-5}$ & 3.97 \\
		 & 40 & $8.48 \cdot 10^{-7}$ & 4.07 & $1.40 \cdot 10^{-8}$ & 5.11 & $9.71 \cdot 10^{-7}$ & 4.07 & $1.32 \cdot 10^{-7}$ & 4.54 & $2.18 \cdot 10^{-6}$ & 4.12 \\
		\hline
	\end{tabular}
	\label{tab.results.ho.tg.ns}
\end{table}

\subsection{Gresho vortex}
\label{sec.results.ho.gresho}

The Gresho vortex \cite{gresho1990theory} is a stationary solution of the incompressible Euler equations in which the centrifugal force is balanced by the pressure gradient, so that every change of the numerical solution is due to numerical dissipation and dispersion. With the distance $r$ from the centre of the periodic unit square and the azimuthal unit vector $\mathbf{e}_\phi$, the initial data read
\begin{equation}
	\mathbf{v} = \mathbf{e}_\phi \left\{
	\begin{array}{ll}
		5 r & \textnormal{if } r < 0.2, \\
		2 - 5 r & \textnormal{if } 0.2 \leq r < 0.4, \\
		0 & \textnormal{if } r \geq 0.4,
	\end{array}
	\right.
	\qquad
	p' = \left\{
	\begin{array}{ll}
		\frac{25}{2} r^2 & \textnormal{if } r < 0.2, \\
		\frac{25}{2} r^2 + 4 ( 1 - 5 r ) + 4 \log (5 r) & \textnormal{if } 0.2 \leq r < 0.4, \\
		4 \log 2 - 2 & \textnormal{if } r \geq 0.4,
	\end{array}
	\right.
	\label{eqn.results.gresho}
\end{equation}
The vortex is computed for the incompressible Euler equations with the pair IMEX-SSP3(4,3,3) up to $t = 1$, on the mesh with $N_x = 40$ for $N = 1$ and on the mesh with $N_x = 20$ for $N = 3$. The kinetic energy and the error of the velocity at $t = 1$ are reported in Table~\ref{tab.results.ho.gresho}.

\begin{table}[!tb]
	\centering
	\caption{Gresho vortex for the incompressible Euler equations at $t = 1$ with the pair IMEX-SSP3(4,3,3): ratio $\mathcal{E}(1) / \mathcal{E}(0)$ of the kinetic energies and $L^2$ error of the velocity component $v_x$ of the evolved velocity.}
	\begin{tabular}{cccc}
		variant & $N$, $N_x$ & $\mathcal{E}(1) / \mathcal{E}(0)$ & $L^2(v_x)$ \\
		\hline
		V1 & 1, 40 & 0.999054 & $4.67 \cdot 10^{-3}$ \\
		V2 & 1, 40 & 0.999988 & $1.92 \cdot 10^{-3}$ \\
		V3 & 1, 40 & 0.998610 & $4.94 \cdot 10^{-3}$ \\
		V4 & 1, 40 & 0.997690 & $4.71 \cdot 10^{-3}$ \\
		\hline
		V1 & 3, 20 & 0.999906 & $2.08 \cdot 10^{-3}$ \\
		V2 & 3, 20 & 0.999971 & $2.86 \cdot 10^{-3}$ \\
		V3 & 3, 20 & 0.999914 & $2.26 \cdot 10^{-3}$ \\
		V4 & 3, 20 & 0.999911 & $2.39 \cdot 10^{-3}$ \\
		\hline
	\end{tabular}
	\label{tab.results.ho.gresho}
\end{table}

\subsection{Double shear layer}
\label{sec.results.ho.dsl}
\begin{figure}[!tb]
	\centering
	\begin{minipage}{0.48\textwidth}
		\centering
		\includegraphics[width=\textwidth,trim=15 12 40 185,clip]{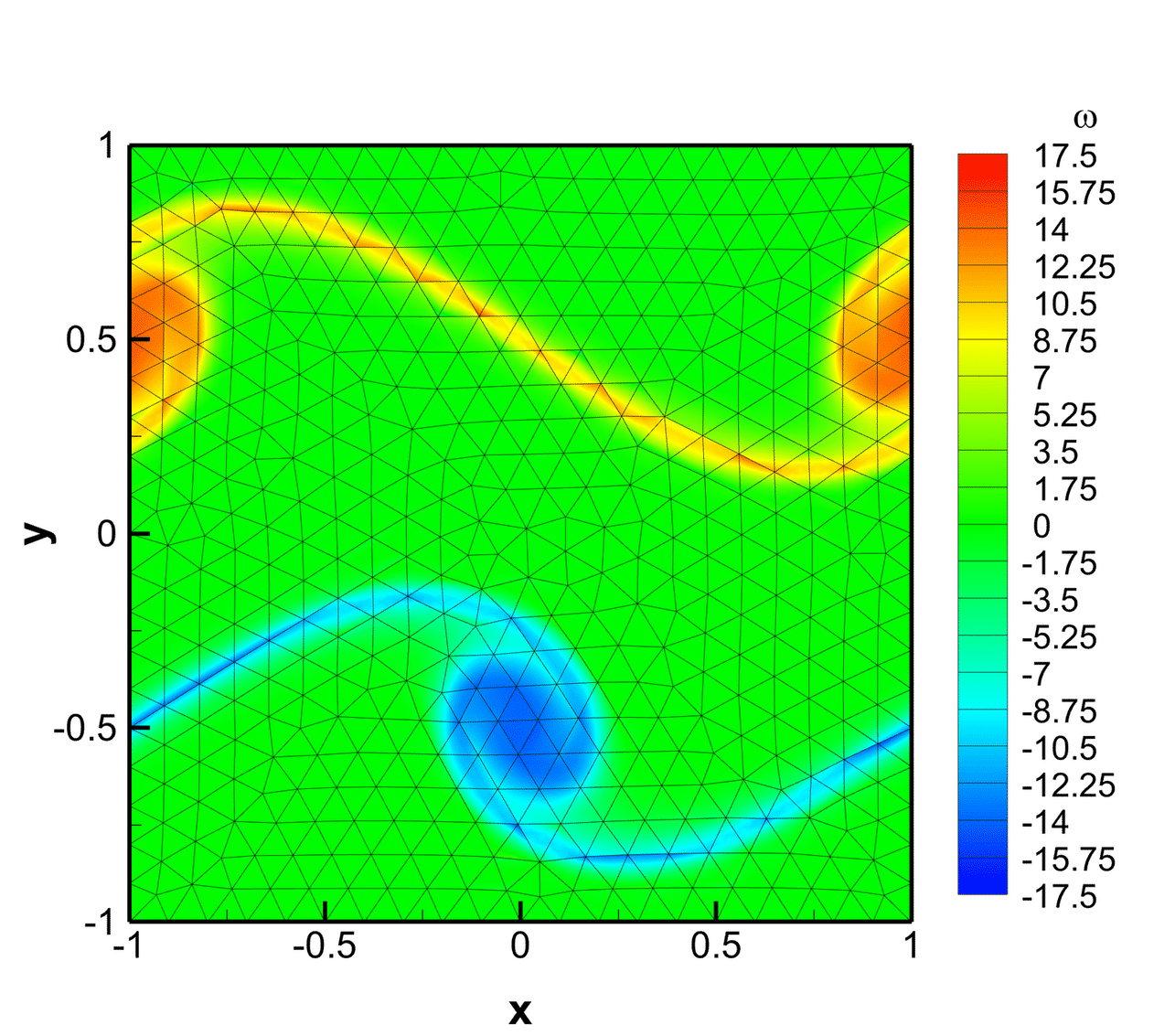}
	\end{minipage}
	\hfill
	\begin{minipage}{0.48\textwidth}
		\centering
		\includegraphics[width=\textwidth,trim=15 12 40 185,clip]{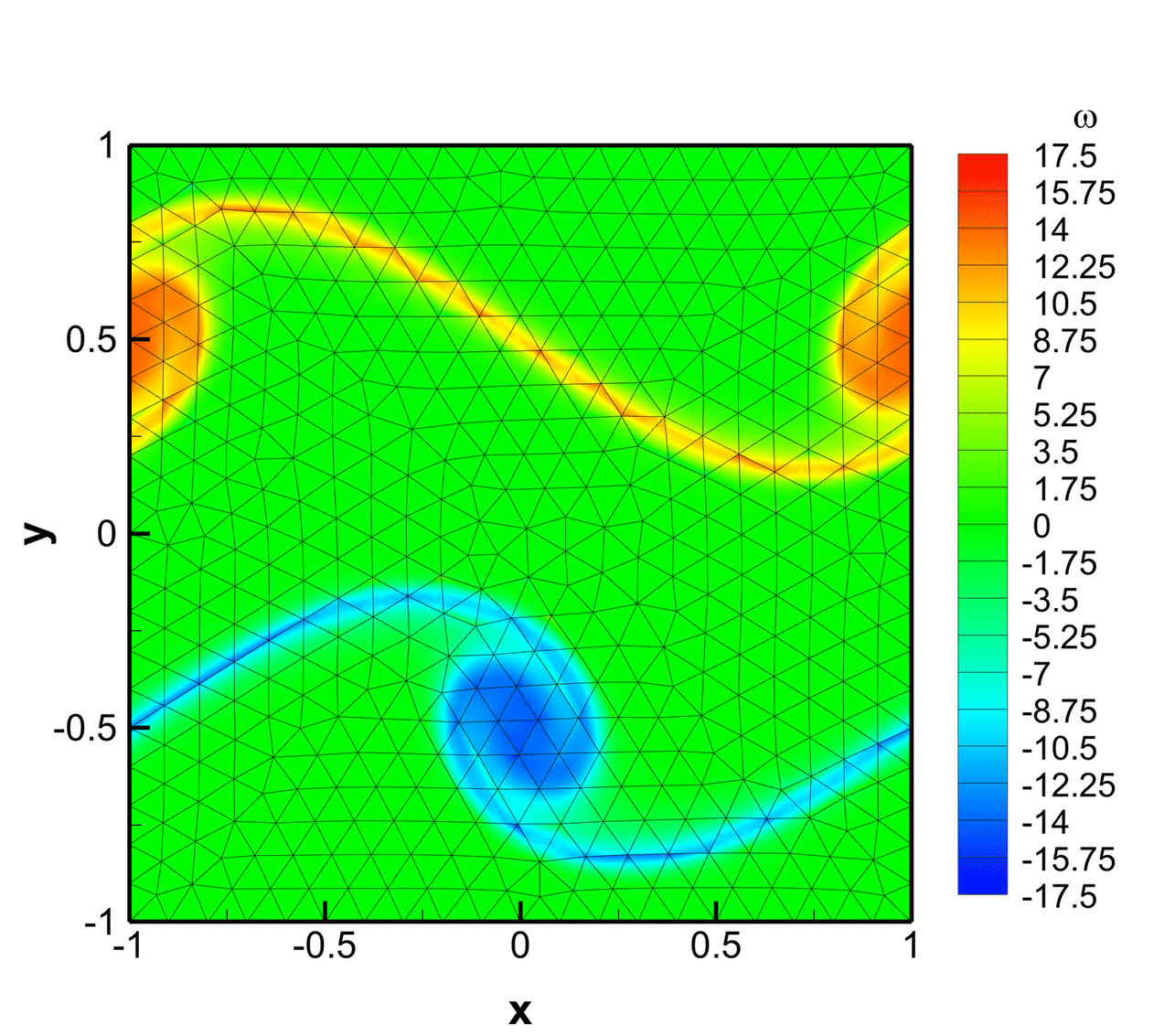}
	\end{minipage}\\[2mm]
	\begin{minipage}{0.48\textwidth}
		\centering
		\includegraphics[width=\textwidth,trim=15 12 40 185,clip]{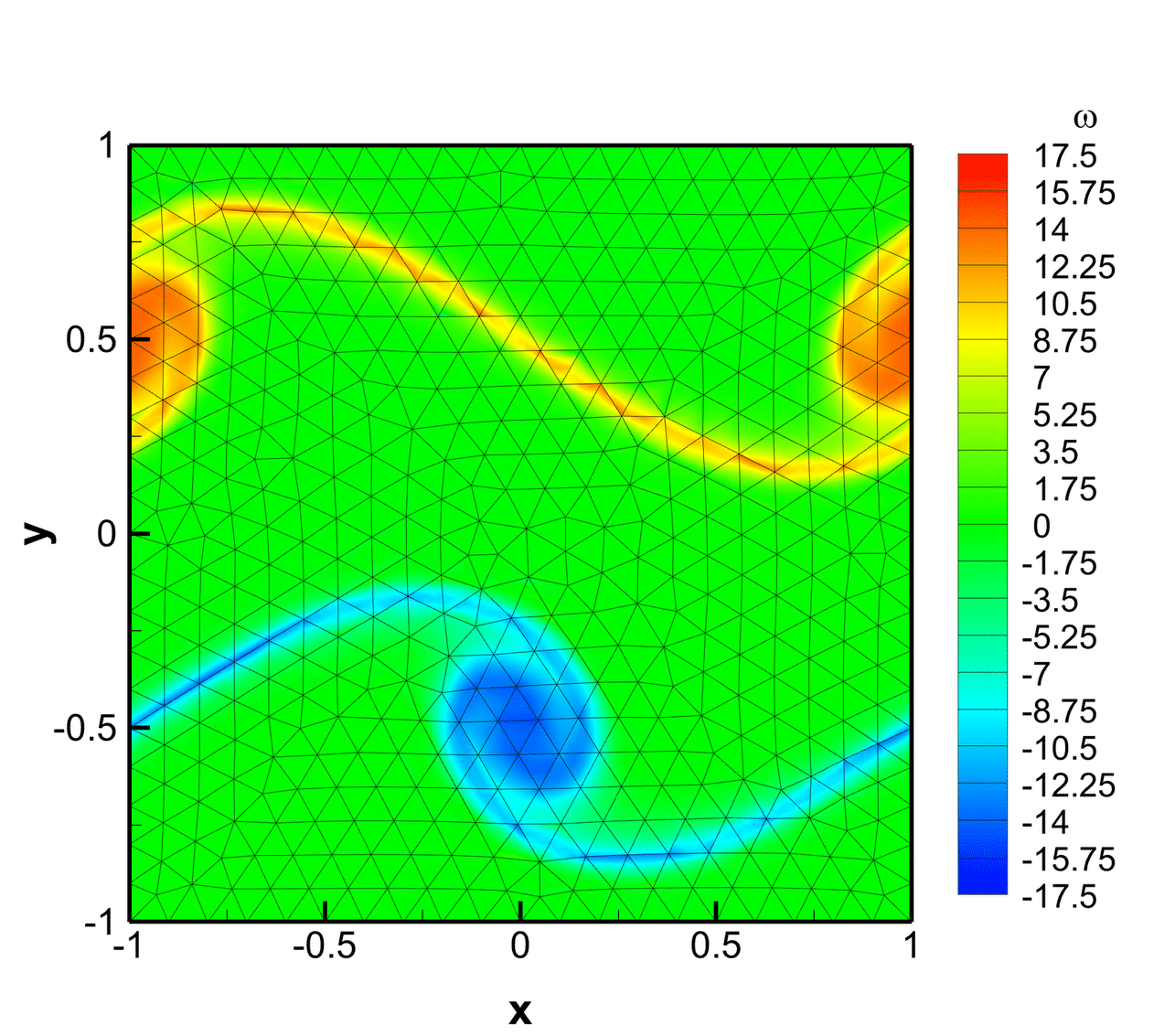}
	\end{minipage}
	\hfill
	\begin{minipage}{0.48\textwidth}
		\centering
		\includegraphics[width=\textwidth,trim=15 12 40 185,clip]{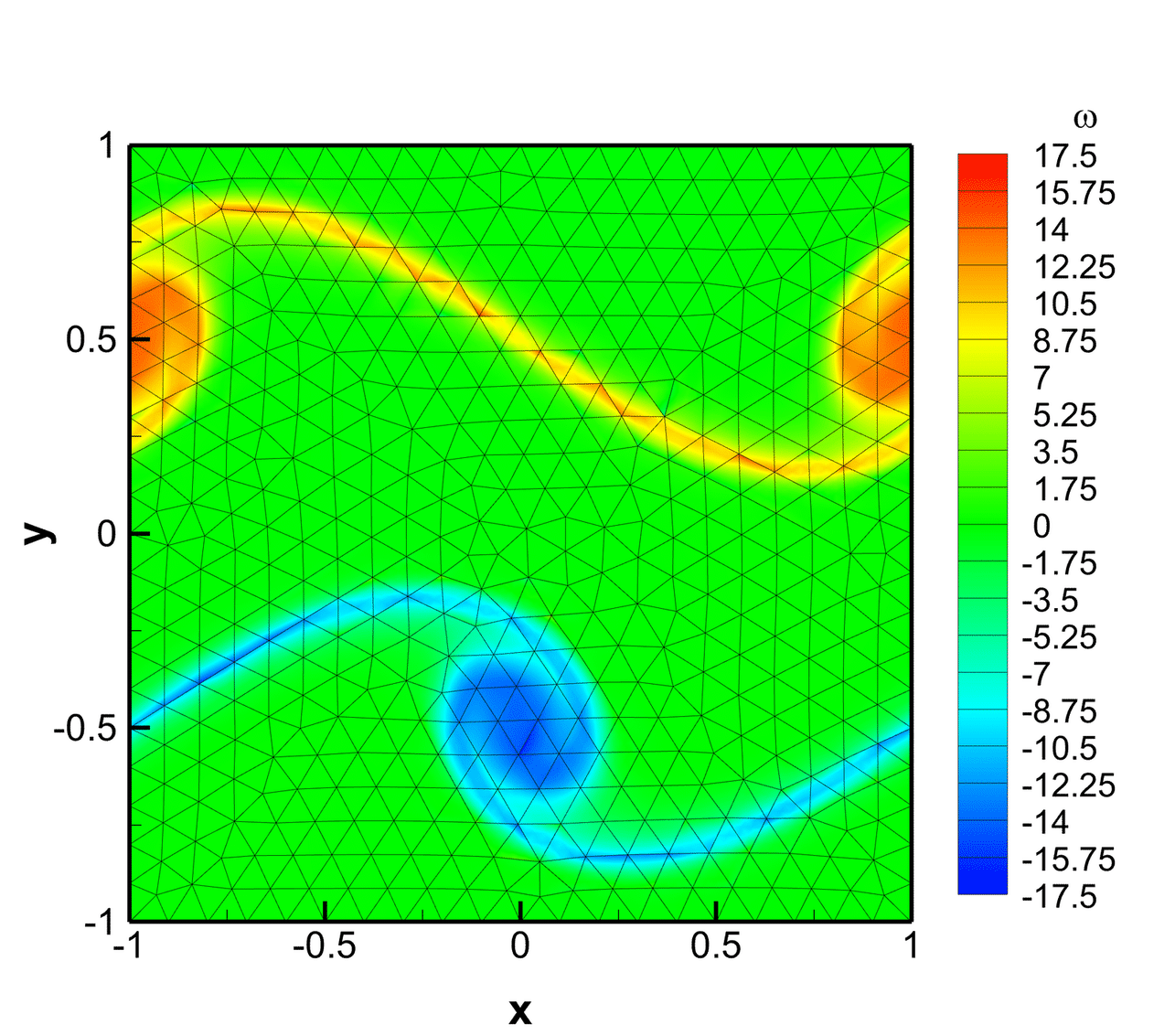}
	\end{minipage}
	\caption{Double shear layer with $\nu = 2 \cdot 10^{-4}$ for $N = 3$ on the mesh with $N_x = 20$: vorticity $\omega = \partial_x v_y - \partial_y v_x$ at $t_f = 1.8$ for V1 (top left), V2 (top right), V3 (bottom left) and V4 (bottom right), for comparison with the staggered DG scheme of~\cite{Tavelli2015}; the same 21 contour levels in all panels.}
	\label{fig.results.ho.dsl}
\end{figure}

The double shear layer, see e.g.~\cite{bell1989second,Tavelli2015}, tests the schemes on a flow with thin, under-resolved shear layers. We use the set-up of~\cite{Tavelli2015}: on $\Omega = [-1,1]^2$ with periodic boundaries and with the normalized coordinates $x_n = (x+1)/2$, $y_n = (y+1)/2$, the initial velocity is $v_x = \tanh(30 (y_n - \frac{1}{4}))$ for $y_n \leq \frac{1}{2}$, $v_x = \tanh(30 (\frac{3}{4} - y_n))$ otherwise, and $v_y = 0.05 \sin(2 \pi x_n)$, with the viscosity $\nu = 2 \cdot 10^{-4}$ and the final time $t_f = 1.8$. The computations are carried out with $N = 3$ on the mesh with $N_x = 20$ ($902$ triangles) and the pair IMEX-SSP3(4,3,3). The vorticity at $t_f$ is depicted in Figure~\ref{fig.results.ho.dsl}: in all four variants each of the two layers has rolled up into one vortex, the vortices are connected by thin bands, and the four solutions agree closely with each other and with results shown previously in the literature  \cite{bell1989second,Tavelli2015}.

\subsection{Lid-driven cavity}
\label{sec.results.ho.cavity}

\begin{figure}[!htbp]
	\centering
	\begin{minipage}[t]{0.36\textwidth}
		\centering
		\includegraphics[width=\textwidth,trim=10 0 40 185,clip]{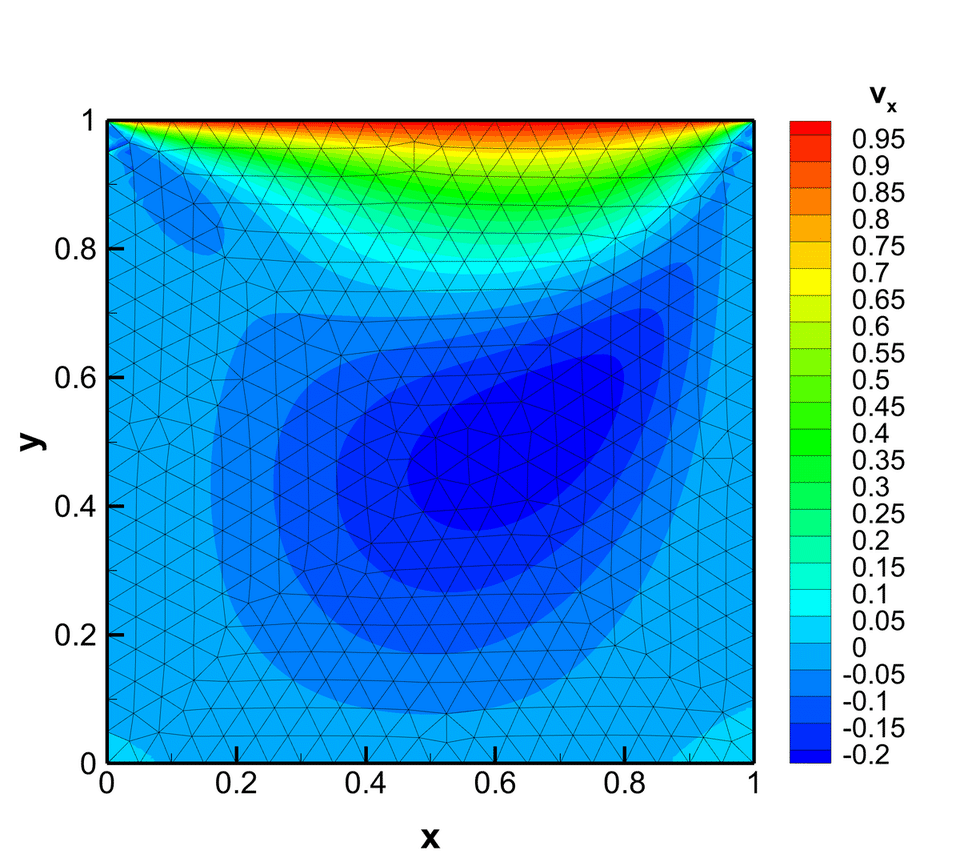}
	\end{minipage}
	\hspace{0.04\textwidth}
	\begin{minipage}[t]{0.36\textwidth}
		\centering
		\includegraphics[width=\textwidth,trim=10 0 40 185,clip]{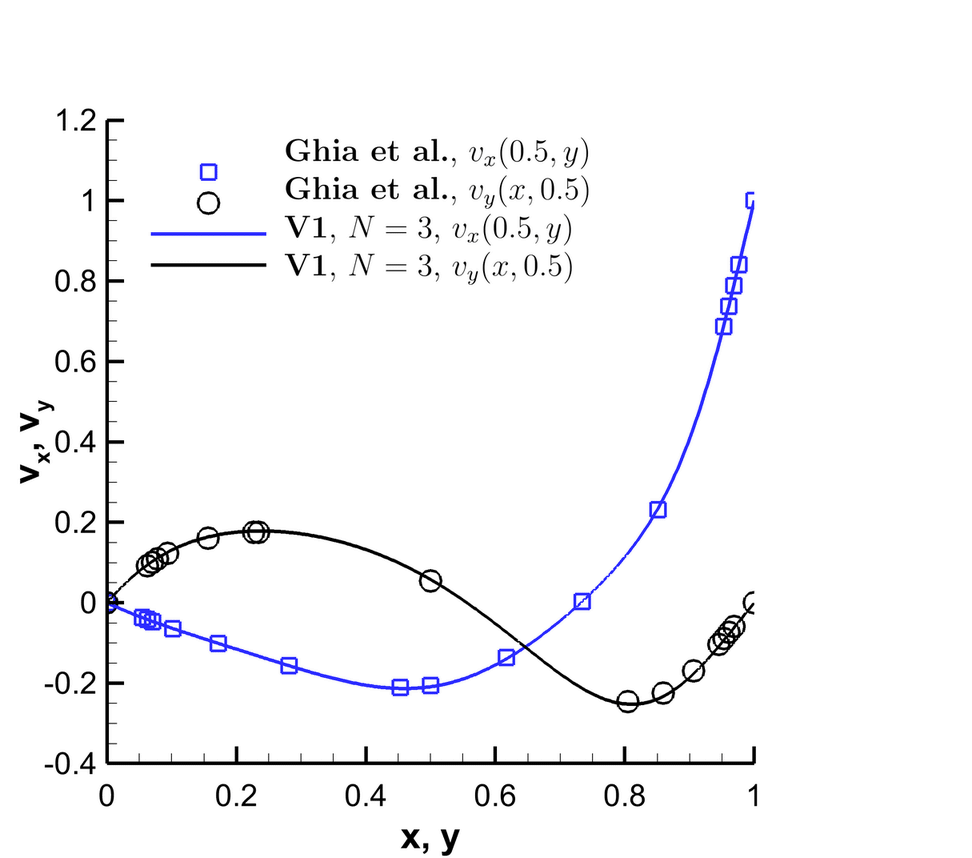}
	\end{minipage}
	\\[1mm]
	\begin{minipage}[t]{0.36\textwidth}
		\centering
		\includegraphics[width=\textwidth,trim=10 0 40 185,clip]{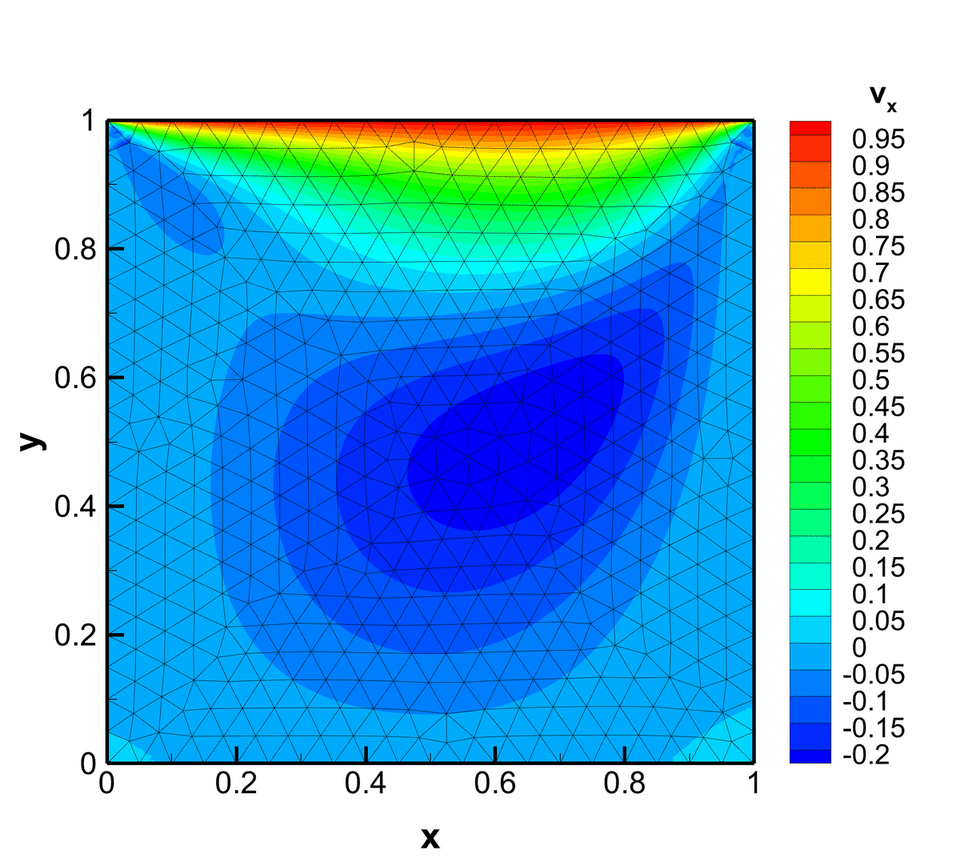}
	\end{minipage}
	\hspace{0.04\textwidth}
	\begin{minipage}[t]{0.36\textwidth}
		\centering
		\includegraphics[width=\textwidth,trim=10 0 40 185,clip]{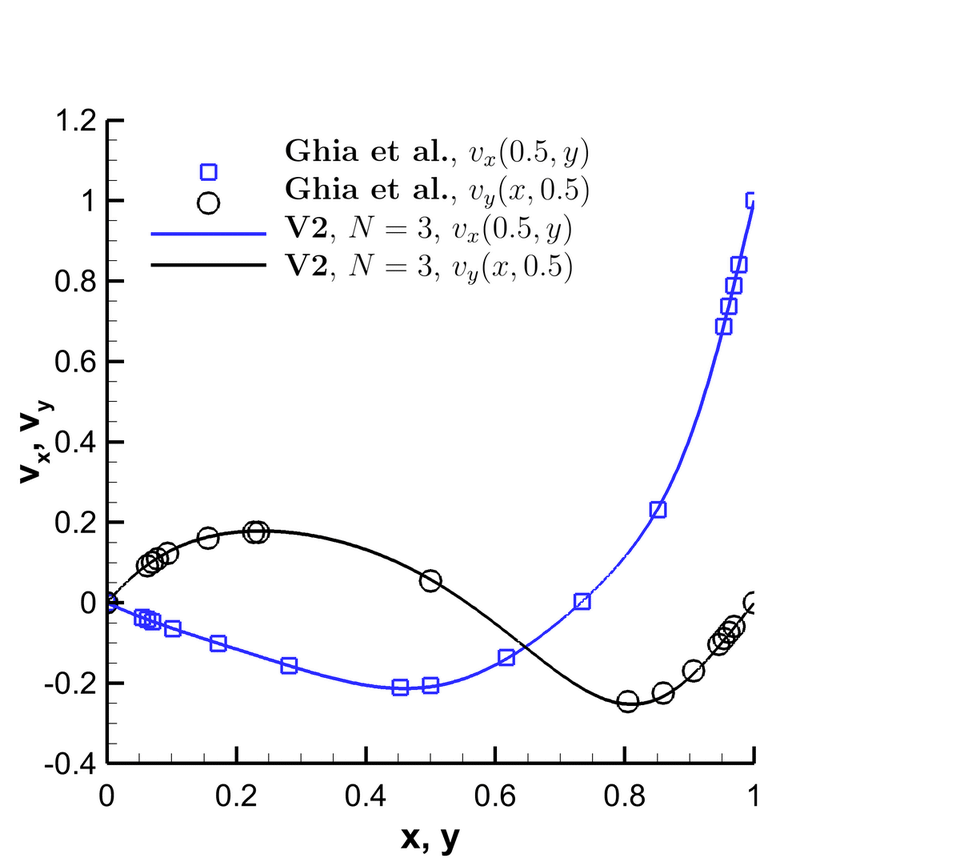}
	\end{minipage}
	\\[1mm]
	\begin{minipage}[t]{0.36\textwidth}
		\centering
		\includegraphics[width=\textwidth,trim=10 0 40 185,clip]{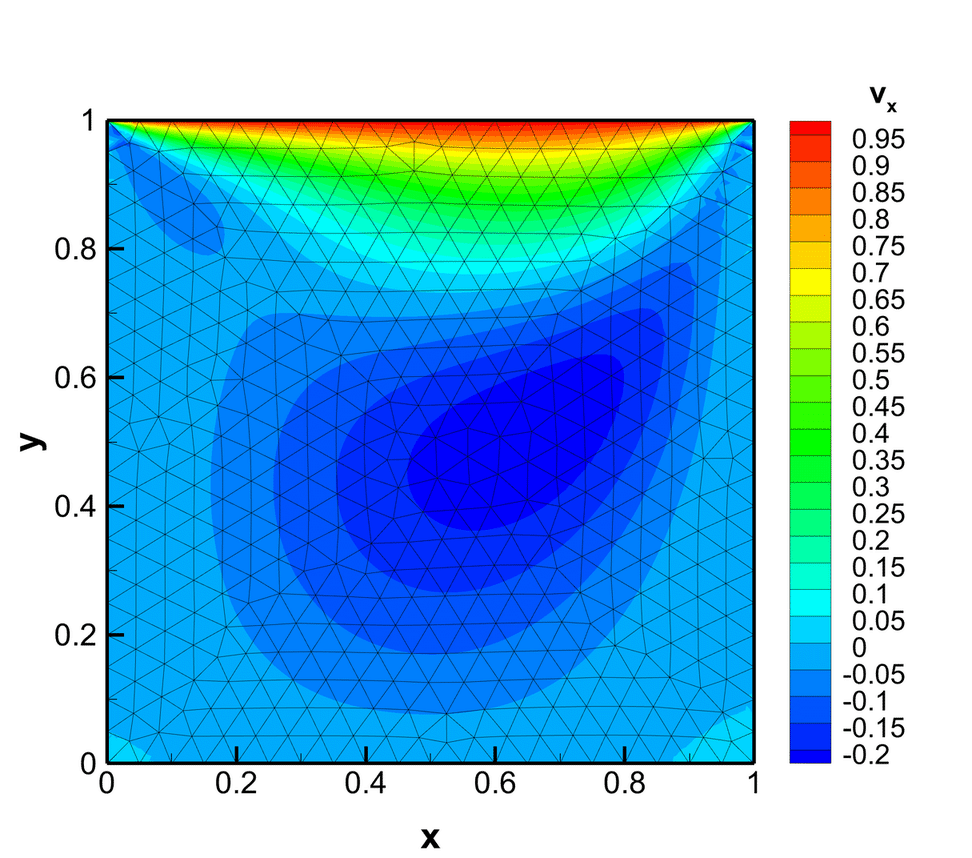}
	\end{minipage}
	\hspace{0.04\textwidth}
	\begin{minipage}[t]{0.36\textwidth}
		\centering
		\includegraphics[width=\textwidth,trim=10 0 40 185,clip]{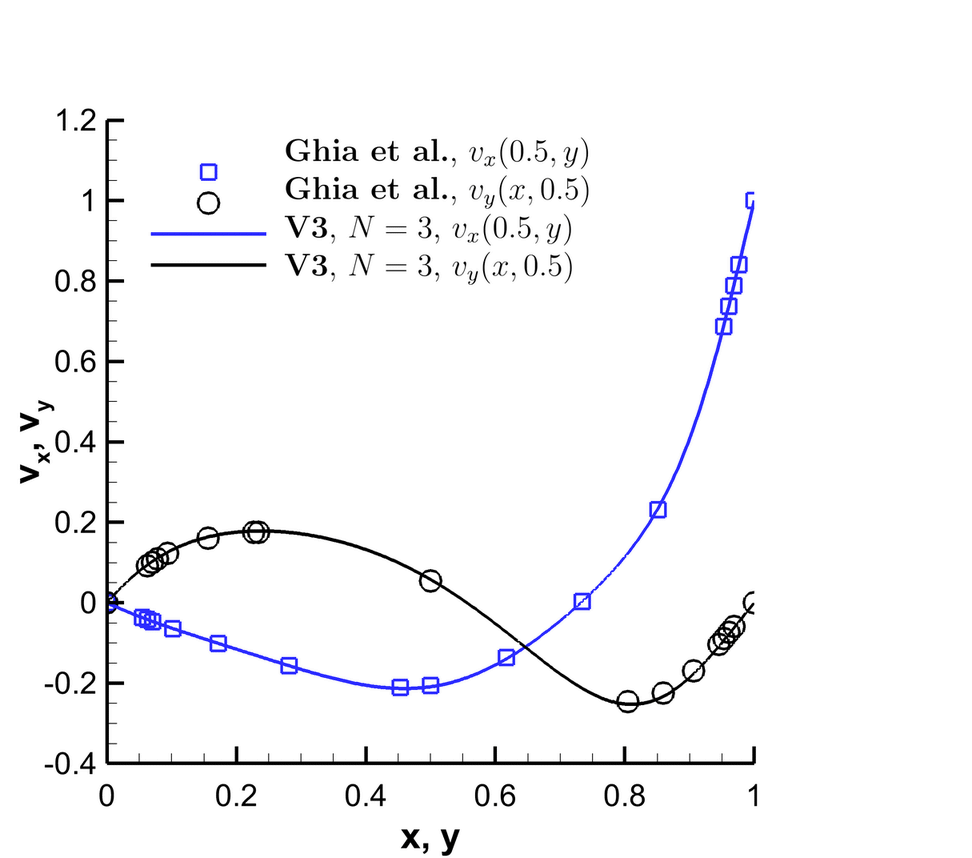}
	\end{minipage}
	\\[1mm]
	\begin{minipage}[t]{0.36\textwidth}
		\centering
		\includegraphics[width=\textwidth,trim=10 0 40 185,clip]{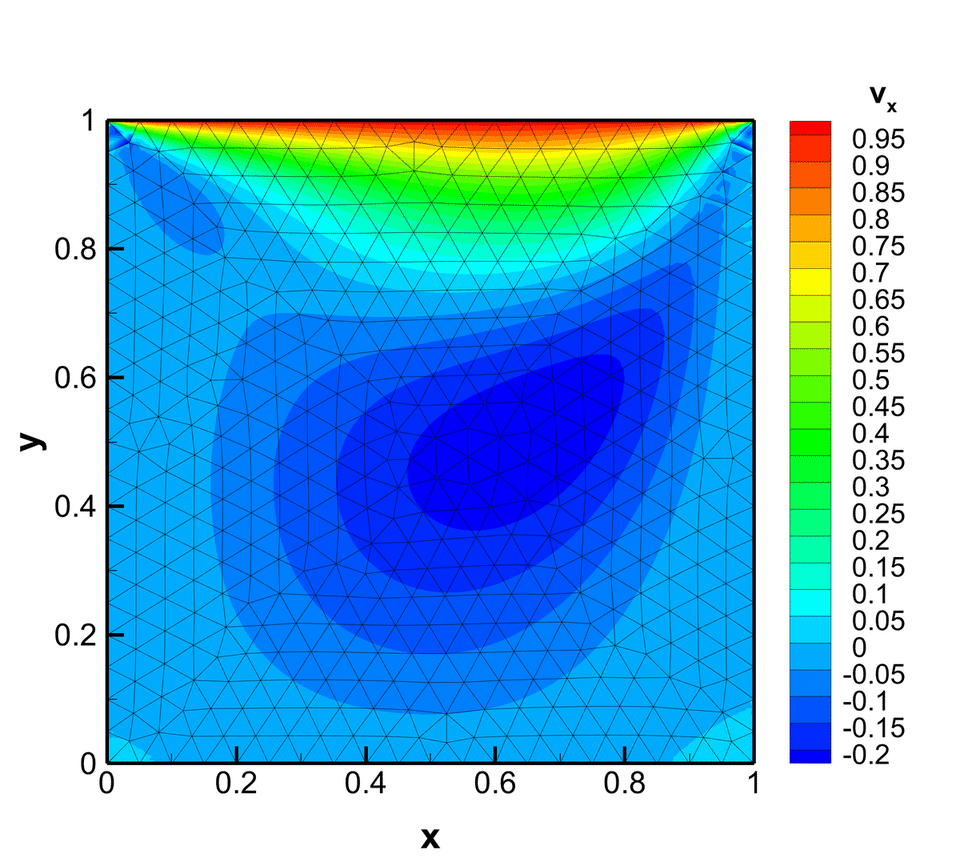}
	\end{minipage}
	\hspace{0.04\textwidth}
	\begin{minipage}[t]{0.36\textwidth}
		\centering
		\includegraphics[width=\textwidth,trim=10 0 40 185,clip]{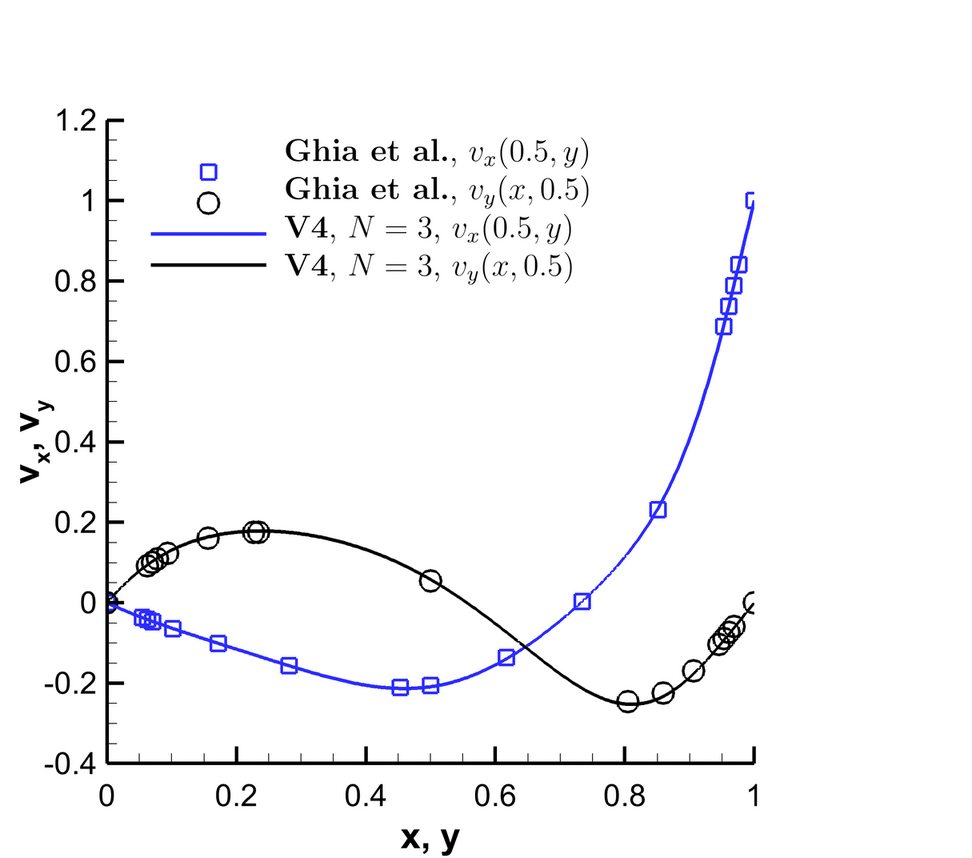}
	\end{minipage}
	\caption{Lid-driven cavity at $Re = 100$ for the incompressible Navier-Stokes equations with the pair IMEX-SSP3(4,3,3), $N = 3$ on the mesh with $N_x = 20$ (902 triangles), V1 to V4 from top to bottom, at $t = 10$. Left: velocity component $v_x$. Right: velocity components $v_x$ along the line $x = 0.5$ and $v_y$ along the line $y = 0.5$ (lines), compared with the reference solution of Ghia et al.~\cite{Ghia1982} (symbols).}
	\label{fig.results.ho.cavity.n3}
\end{figure}

As a test with walls, the lid-driven cavity~\cite{Ghia1982} is computed for the incompressible Navier-Stokes equations with the set-up of~\cite{FourSplit}: on $\Omega = [0, 1]^2$ with $\rho = 1$ and $\mathbf{v} = 0$ at $t = 0$, the velocity is $\mathbf{v} = (1, 0, 0)$ on the lid $y = 1$, including its two end points, and $\mathbf{v} = 0$ on the other three sides, while the viscosity $\mu = 10^{-2}$ gives the Reynolds number $Re = 100$ with respect to the lid velocity and the side length. The no-slip condition is imposed strongly on the boundary nodes of $\mathcal{W}_h^{N+1}$ in every linear system whose unknown is a velocity, by a lifting of the boundary values and the symmetric elimination of these nodes, i.e. for the auxiliary velocity $\tilde{\mathbf{u}}_h$ of the viscous stage~\eqref{eqn.v1.visc} in V1, V3 and V4 and for the state velocity in V2. The pressure needs no boundary condition, since the discrete divergence-free condition is tested with all $\psi_p$, including those of the boundary nodes, and in V4 with all basis functions of the DG pressure space, so that $\mathbf{v} \cdot \mathbf{n} = 0$ holds weakly; on the boundary faces the Rusanov flux of V1, V3 and V4 uses the mirrored state, which reverses only the normal velocity. The flow is computed up to $t = 10$ for $N = 3$ on the mesh with $N_x = 20$ with the pair IMEX-SSP3(4,3,3), with the lid velocity in $v_{\max}$. The velocity component $v_x$ at $t = 10$ and the velocity profiles along the two centre lines of the cavity are depicted in Figure~\ref{fig.results.ho.cavity.n3}: the four variants agree with each other and with the reference solution of Ghia et al.~\cite{Ghia1982}.

\subsection{Curved walls: potential vortex in an annulus and flow around a circular cylinder}
\label{sec.results.ho.curved}

On a curved wall, straight triangles replace the boundary by a polygon. The discrete divergence-free condition, which is tested with all basis functions $\psi_p$ including those of the boundary nodes, then imposes $\mathbf{v} \cdot \mathbf{n} = 0$ weakly with the normals of the polygon, so that the flow has to turn around its corners, which destroys the accuracy of high order schemes, as already observed by Bassi and Rebay~\cite{bassi1997high} for DG schemes. Every triangle with an edge on a curved wall is therefore replaced by the isoparametric triangle $T = F_T(\hat{T})$, where $F_T$ is the Lagrange interpolant of degree $N+1$, the degree of $\mathcal{W}_h^{N+1}$, of the blending map
\begin{equation}
	\mathbf{x}(\hat{\mathbf{x}}) = \mathbf{x}_{\textnormal{aff}}(\hat{\mathbf{x}}) + \left( \lambda_A + \lambda_B \right) \left( \mathbf{g}(s) - (1 - s) \, \mathbf{x}_A - s \, \mathbf{x}_B \right), \qquad s = \frac{\lambda_B}{\lambda_A + \lambda_B},
	\label{eqn.results.curved.map}
\end{equation}
with the affine map $\mathbf{x}_{\textnormal{aff}}$ of the straight triangle, the barycentric coordinates $\lambda_A$ and $\lambda_B$ of the end points $\mathbf{x}_A$ and $\mathbf{x}_B$ of the wall edge and the parametrization $\mathbf{g}(s)$ of the wall between them, here a circular arc with the polar angle linear in $s$. The nodes of the two other edges keep their positions, so that the mesh remains conforming. On the curved triangles the basis functions are $\phi_c = \phi_c^{\textnormal{ref}} \circ F_T^{-1}$ and $\psi_p = \psi_p^{\textnormal{ref}} \circ F_T^{-1}$, with the basis functions $\phi_c^{\textnormal{ref}}$ and $\psi_p^{\textnormal{ref}}$ of the reference triangle, and the integrals~\eqref{eqn.ho.matrices} and~\eqref{eqn.ho.proj}, as well as the integrals over the wall edges including the mirrored state of the Rusanov flux, are computed with the Jacobian, the normal and the length element of $F_T$ at the quadrature points. The definitions~\eqref{eqn.ho.operators} and the first duality relation of~\eqref{eqn.ho.duality} remain unchanged, but the gradient of $\psi_p$ is no longer a mapped polynomial, so that the exactness~\eqref{eqn.ho.exact} is replaced by $\phi_c \nabla_c^q Z_q = \Pi_D \nabla \tilde{Z}_h$, as for $\Pi_V$ in V3 on every mesh, and the composition~\eqref{eqn.ho.stiffness} differs from the stiffness matrix. On the curved triangles the pressure systems of V1 and V2 therefore contain $\mathbf{K}_{cp} \cdot D^{-1}_{ca} \mathbf{K}_{aq}$ instead of $K_{pq}$, just as V3 contains $\hat{\mathbb{K}}$ on all triangles, so that the new velocity satisfies the discrete divergence-free condition exactly and the pressure stage remains energy stable also on curved meshes. In V3 and V4, the sub-triangles, the dual faces and the wall edges in a curved triangle are the images under $F_T$ of their counterparts in the reference triangle. The compatibility identities~\eqref{eqn.ho.compat} rely on the exactness~\eqref{eqn.ho.exact} and do not hold on curved triangles, so that the MHD and GPR schemes, whose structure preservation rests on them, still require straight triangles.

\begin{figure}[!tbp]
	\centering
	\begin{minipage}{0.245\textwidth}
		\centering
		\includegraphics[width=\textwidth,trim=15 12 40 185,clip]{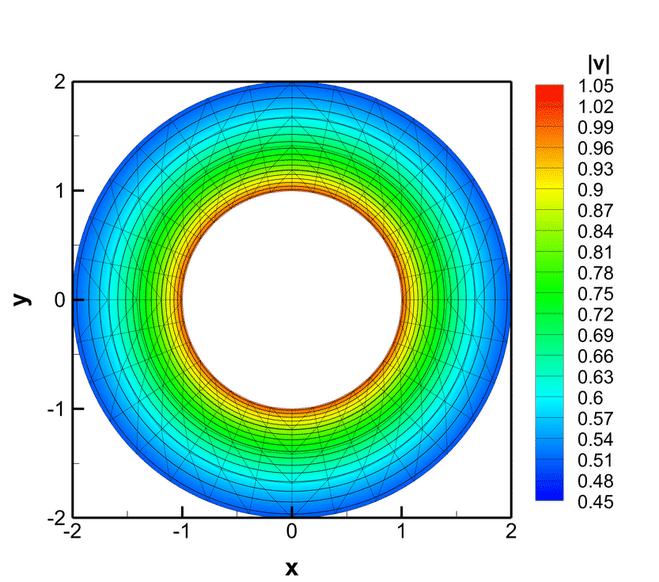}
	\end{minipage}
	\hfill
	\begin{minipage}{0.245\textwidth}
		\centering
		\includegraphics[width=\textwidth,trim=15 12 40 185,clip]{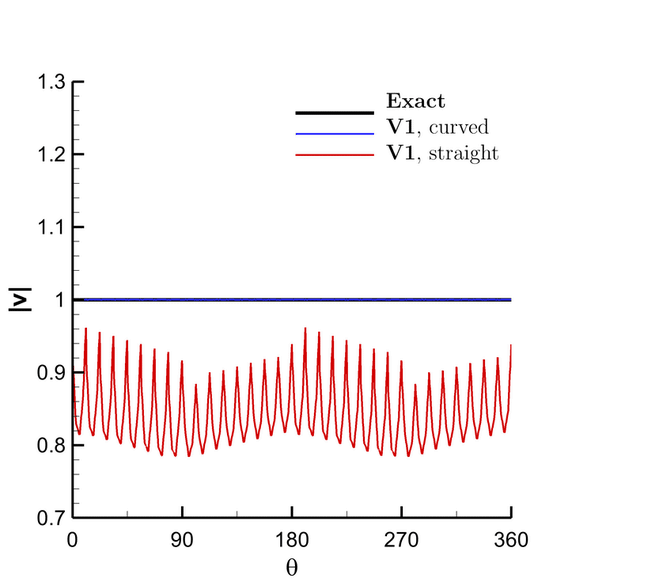}
	\end{minipage}
	\hfill
	\begin{minipage}{0.245\textwidth}
		\centering
		\includegraphics[width=\textwidth,trim=15 12 40 185,clip]{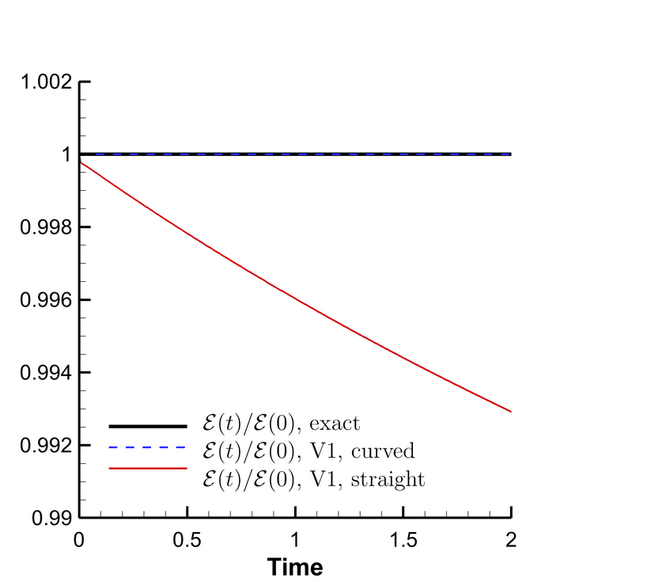}
	\end{minipage}
	\hfill
	\begin{minipage}{0.245\textwidth}
		\centering
		\includegraphics[width=\textwidth,trim=15 12 40 185,clip]{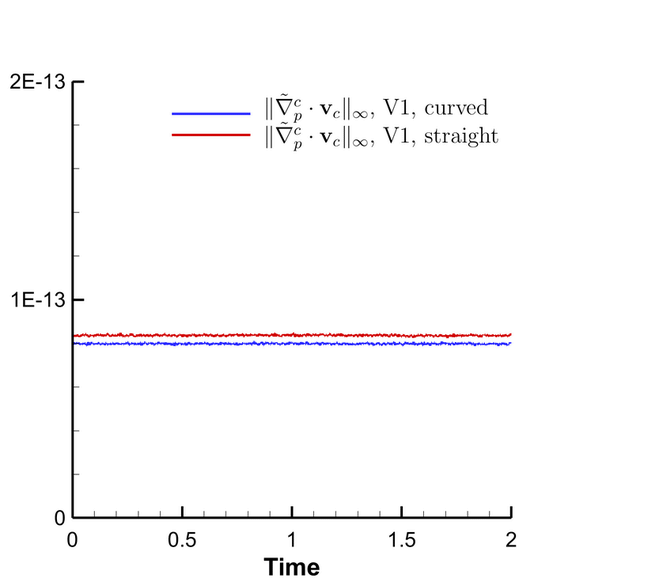}
	\end{minipage}
	\\[1mm]
	\begin{minipage}{0.245\textwidth}
		\centering
		\includegraphics[width=\textwidth,trim=15 12 40 185,clip]{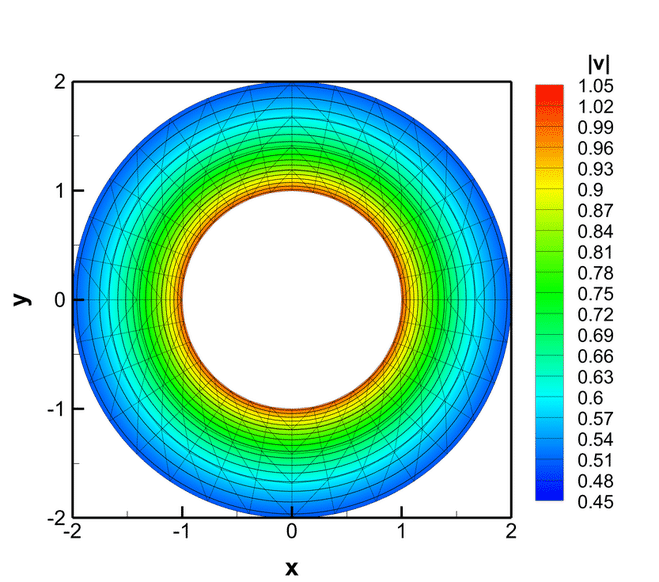}
	\end{minipage}
	\hfill
	\begin{minipage}{0.245\textwidth}
		\centering
		\includegraphics[width=\textwidth,trim=15 12 40 185,clip]{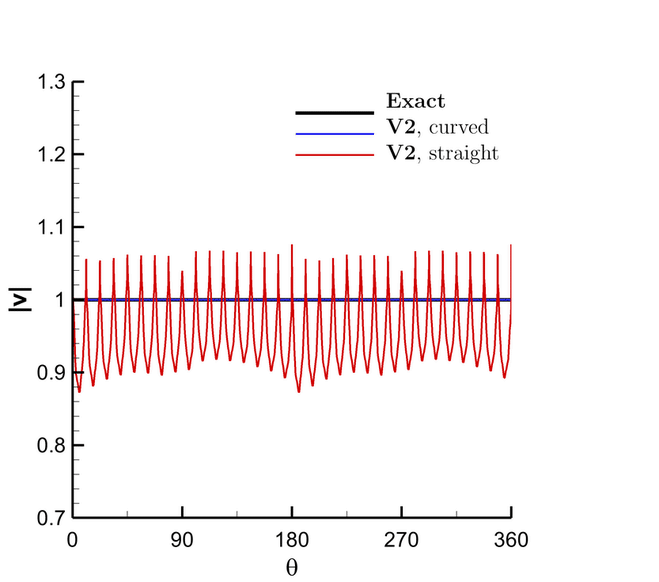}
	\end{minipage}
	\hfill
	\begin{minipage}{0.245\textwidth}
		\centering
		\includegraphics[width=\textwidth,trim=15 12 40 185,clip]{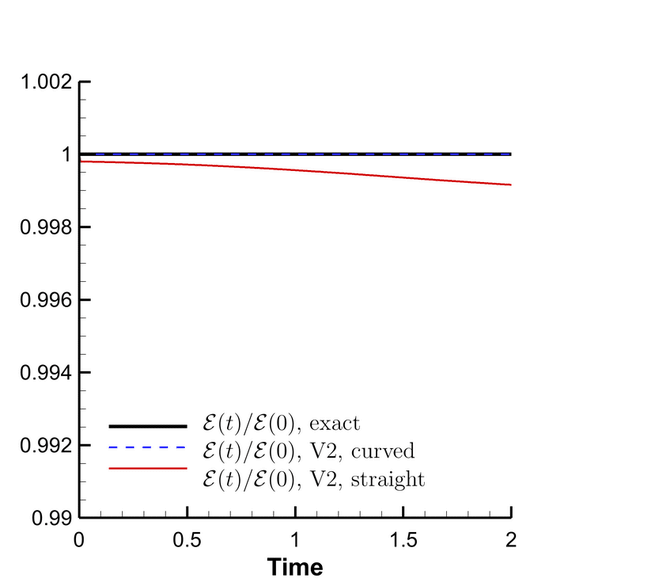}
	\end{minipage}
	\hfill
	\begin{minipage}{0.245\textwidth}
		\centering
		\includegraphics[width=\textwidth,trim=15 12 40 185,clip]{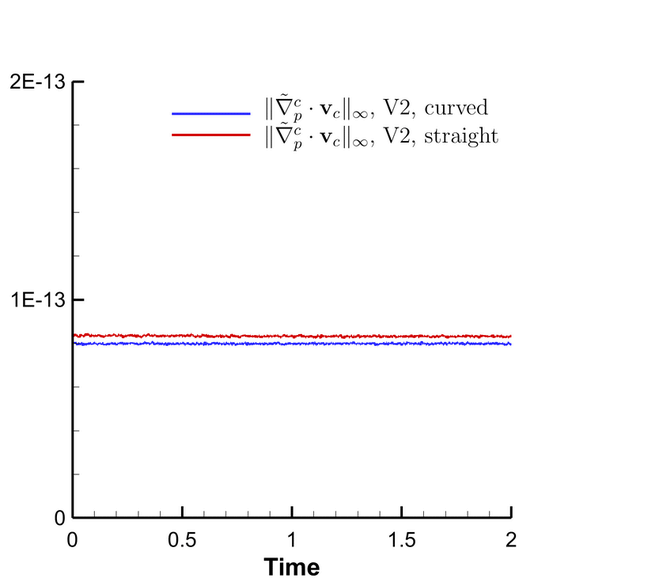}
	\end{minipage}
	\\[1mm]
	\begin{minipage}{0.245\textwidth}
		\centering
		\includegraphics[width=\textwidth,trim=15 12 40 185,clip]{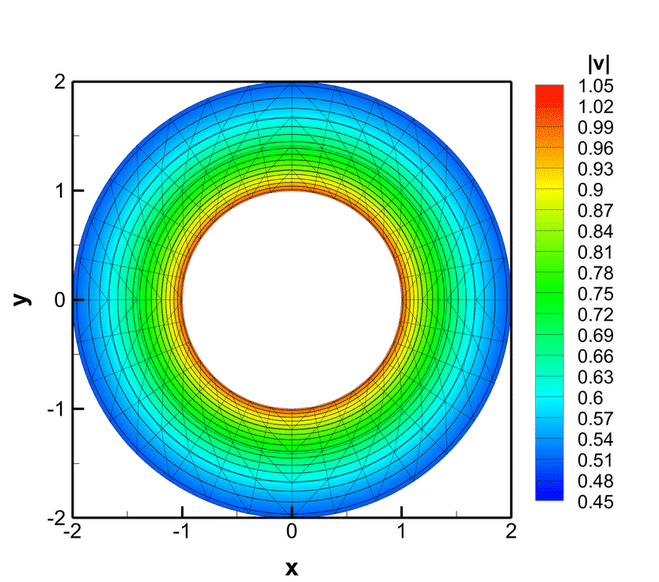}
	\end{minipage}
	\hfill
	\begin{minipage}{0.245\textwidth}
		\centering
		\includegraphics[width=\textwidth,trim=15 12 40 185,clip]{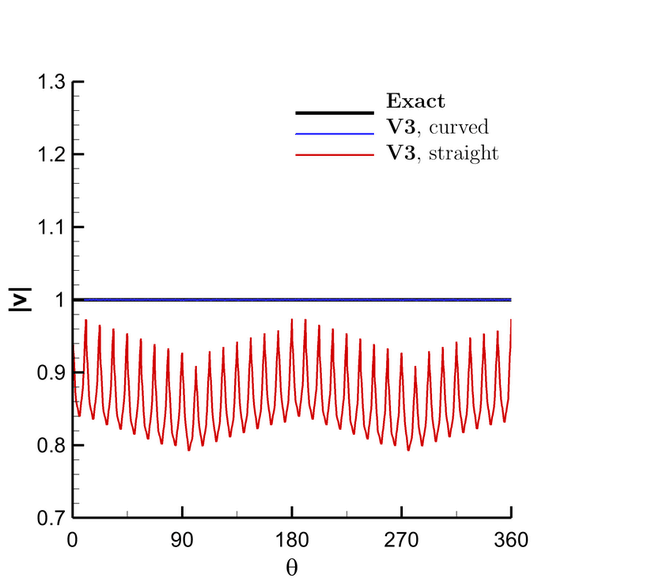}
	\end{minipage}
	\hfill
	\begin{minipage}{0.245\textwidth}
		\centering
		\includegraphics[width=\textwidth,trim=15 12 40 185,clip]{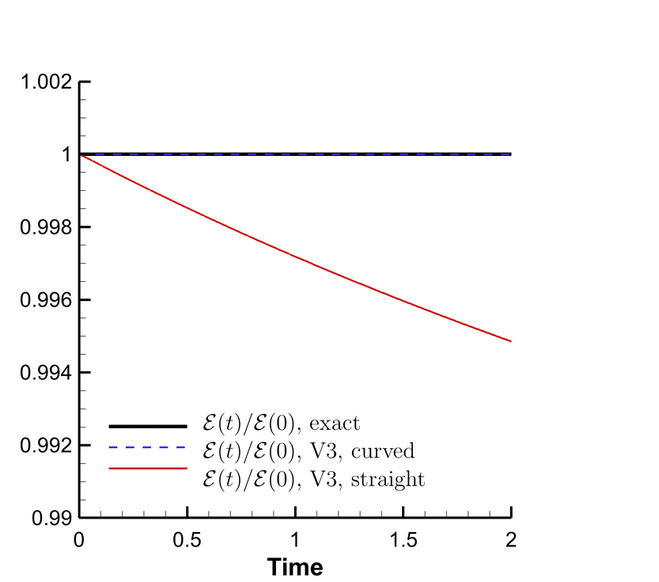}
	\end{minipage}
	\hfill
	\begin{minipage}{0.245\textwidth}
		\centering
		\includegraphics[width=\textwidth,trim=15 12 40 185,clip]{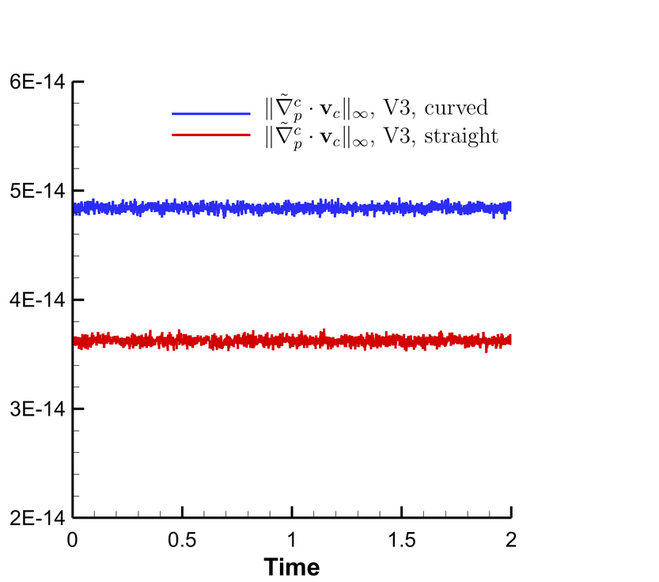}
	\end{minipage}
	\\[1mm]
	\begin{minipage}{0.245\textwidth}
		\centering
		\includegraphics[width=\textwidth,trim=15 12 40 185,clip]{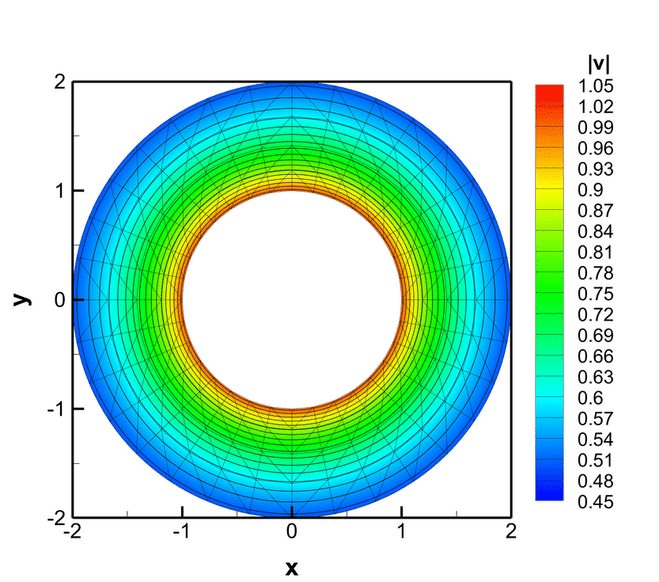}
	\end{minipage}
	\hfill
	\begin{minipage}{0.245\textwidth}
		\centering
		\includegraphics[width=\textwidth,trim=15 12 40 185,clip]{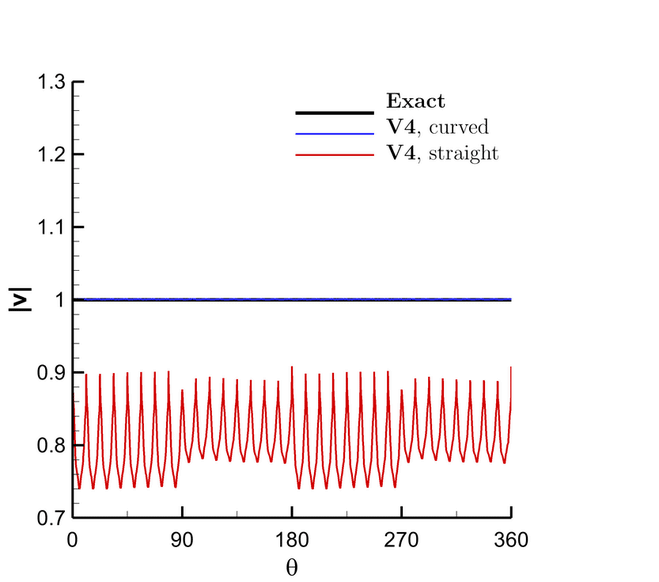}
	\end{minipage}
	\hfill
	\begin{minipage}{0.245\textwidth}
		\centering
		\includegraphics[width=\textwidth,trim=15 12 40 185,clip]{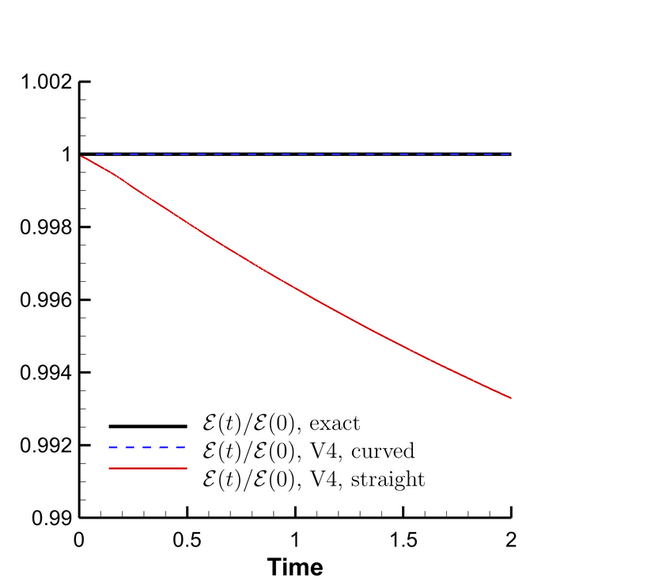}
	\end{minipage}
	\hfill
	\begin{minipage}{0.245\textwidth}
		\centering
		\includegraphics[width=\textwidth,trim=15 12 40 185,clip]{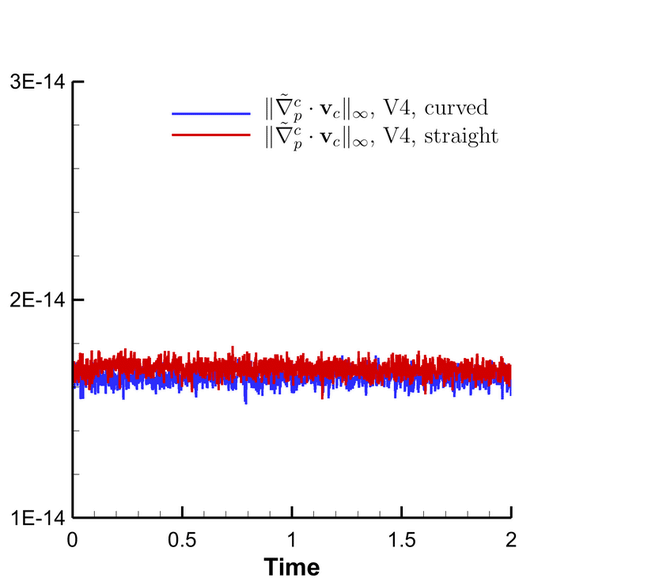}
	\end{minipage}
	\caption{Potential vortex in the annulus $1 \leq r \leq 2$ for the incompressible Euler equations, $N = 3$ on the mesh with $n_\theta = 32$ (256 triangles), pair IMEX-SSP3(4,3,3), V1 to V4 from top to bottom, V3 with the EMAC form. From left to right: velocity magnitude $|\mathbf{v}|$ at $t = 2$ with the mesh, isoparametric triangles at the walls; velocity magnitude on the inner wall $r = 1$ as a function of the polar angle $\theta$ (in degrees) at $t = 2$ with isoparametric (curved) and straight triangles, compared with the exact value $1$; time evolution of the kinetic energy normalized by its initial value; time evolution of the maximum of the discrete divergence of the velocity.}
	\label{fig.results.ho.annulus}
\end{figure}

The potential vortex $\mathbf{v} = \mathbf{e}_\phi / r$, $p = \frac{1}{2} ( 1 - r^{-2} )$ in the annulus $1 \leq r \leq 2$ is a stationary solution of the incompressible Euler equations with slip walls on both circles. It is computed up to $t = 2$ with the pair IMEX-SSP3(4,3,3) on O-grid meshes with $n_\theta = 16$, $32$, $64$ and $128$ nodes on each circle at the angles $2 \pi k / n_\theta$ and $n_\theta / 8$ layers of cells between the radii $r_k = 2^{8 k / n_\theta}$, each quadrilateral cell being cut into two triangles by a diagonal whose direction is mirrored at both coordinate axes, i.e. with $64$, $256$, $1024$ and $4096$ triangles. In V1 the initial velocity is computed from the stream function $\boldsymbol{\Psi} = (0, 0, -\ln r)$, and the pressure is fixed at the wall node $(1, 0)$. The $L^2$ errors of the velocity at $t = 2$ are reported in Table~\ref{tab.results.ho.annulus}. With straight triangles the error does not decrease significantly with the polynomial degree, while with isoparametric triangles it decreases with the polynomial degree and converges with the design order $N+1$ for $N = 1$ and $2$ and with lower orders for $N = 3$ on these meshes. The solution for $N = 3$ on the mesh with $n_\theta = 32$ is depicted in Figure~\ref{fig.results.ho.annulus}: on the inner wall the straight triangles produce large deviations of the velocity magnitude, with a spike at every vertex of the polygon, while the isoparametric triangles reproduce the exact value. In all computations the discrete divergence vanishes up to round-off errors, and the kinetic energy of V1, V2 and V3 decreases in every time step. This test needs the EMAC form for V3, since with the standard form of the convective terms the kinetic energy of V3 does not always decrease for $N = 3$ on the isoparametric meshes.

\begin{table}[!tb]
	\centering
	\caption{Potential vortex in the annulus at $t = 2$ with the pair IMEX-SSP3(4,3,3), V3 with the EMAC form of the convective terms: $L^2$ errors of the velocity of each variant on the meshes with $n_\theta$ nodes on each circle and isoparametric triangles at the walls, with the observed orders of convergence $\mathcal{O}$, and on the mesh with $n_\theta = 32$ with straight triangles (last block).}
	\setlength{\tabcolsep}{4pt}
	\begin{tabular}{cccccccccc}
		& & \multicolumn{2}{c}{V1} & \multicolumn{2}{c}{V2} & \multicolumn{2}{c}{V3} & \multicolumn{2}{c}{V4} \\
		\hline
		$N$ & $n_\theta$ & $\mathbf{v}_h$ & $\mathcal{O}$ & $\tilde{\mathbf{v}}_h$ & $\mathcal{O}$ & $\mathbf{v}_h$ & $\mathcal{O}$ & $\mathbf{v}_h$ & $\mathcal{O}$ \\
		\hline
		1 & 16 & $6.02 \cdot 10^{-2}$ & - & $4.62 \cdot 10^{-2}$ & - & $5.65 \cdot 10^{-2}$ & - & $9.27 \cdot 10^{-2}$ & - \\
		  & 32 & $1.44 \cdot 10^{-2}$ & 2.07 & $1.33 \cdot 10^{-2}$ & 1.80 & $1.36 \cdot 10^{-2}$ & 2.05 & $2.37 \cdot 10^{-2}$ & 1.97 \\
		  & 64 & $3.39 \cdot 10^{-3}$ & 2.08 & $3.56 \cdot 10^{-3}$ & 1.90 & $3.28 \cdot 10^{-3}$ & 2.05 & $5.71 \cdot 10^{-3}$ & 2.05 \\
		  & 128 & $8.18 \cdot 10^{-4}$ & 2.05 & $9.25 \cdot 10^{-4}$ & 1.95 & $8.01 \cdot 10^{-4}$ & 2.04 & $1.37 \cdot 10^{-3}$ & 2.06 \\
		\hline
		2 & 16 & $1.08 \cdot 10^{-2}$ & - & $3.64 \cdot 10^{-3}$ & - & $7.80 \cdot 10^{-3}$ & - & $1.82 \cdot 10^{-2}$ & - \\
		  & 32 & $1.42 \cdot 10^{-3}$ & 2.92 & $3.68 \cdot 10^{-4}$ & 3.31 & $1.02 \cdot 10^{-3}$ & 2.94 & $2.43 \cdot 10^{-3}$ & 2.90 \\
		  & 64 & $1.88 \cdot 10^{-4}$ & 2.91 & $3.78 \cdot 10^{-5}$ & 3.28 & $1.31 \cdot 10^{-4}$ & 2.95 & $3.30 \cdot 10^{-4}$ & 2.88 \\
		  & 128 & $2.54 \cdot 10^{-5}$ & 2.89 & $3.89 \cdot 10^{-6}$ & 3.28 & $1.70 \cdot 10^{-5}$ & 2.95 & $4.53 \cdot 10^{-5}$ & 2.86 \\
		\hline
		3 & 16 & $1.71 \cdot 10^{-3}$ & - & $8.19 \cdot 10^{-4}$ & - & $9.73 \cdot 10^{-4}$ & - & $5.28 \cdot 10^{-3}$ & - \\
		  & 32 & $1.99 \cdot 10^{-4}$ & 3.10 & $1.04 \cdot 10^{-4}$ & 2.98 & $7.84 \cdot 10^{-5}$ & 3.63 & $8.36 \cdot 10^{-4}$ & 2.66 \\
		  & 64 & $3.25 \cdot 10^{-5}$ & 2.62 & $1.36 \cdot 10^{-5}$ & 2.93 & $9.92 \cdot 10^{-6}$ & 2.98 & $1.49 \cdot 10^{-4}$ & 2.49 \\
		\hline
		\multicolumn{10}{l}{straight triangles} \\
		1 & 32 & $6.80 \cdot 10^{-2}$ &  & $1.45 \cdot 10^{-2}$ &  & $6.31 \cdot 10^{-2}$ &  & $7.90 \cdot 10^{-2}$ &  \\
		2 & 32 & $7.89 \cdot 10^{-2}$ &  & $1.07 \cdot 10^{-1}$ &  & $5.96 \cdot 10^{-2}$ &  & $8.53 \cdot 10^{-2}$ &  \\
		3 & 32 & $5.71 \cdot 10^{-2}$ &  & $4.94 \cdot 10^{-2}$ &  & $5.19 \cdot 10^{-2}$ &  & $7.41 \cdot 10^{-2}$ &  \\
		\hline
	\end{tabular}
	\label{tab.results.ho.annulus}
\end{table}

\begin{figure}[!tbp]
	\centering
	\begin{minipage}{0.245\textwidth}
		\centering
		\includegraphics[width=\textwidth,trim=15 12 40 185,clip]{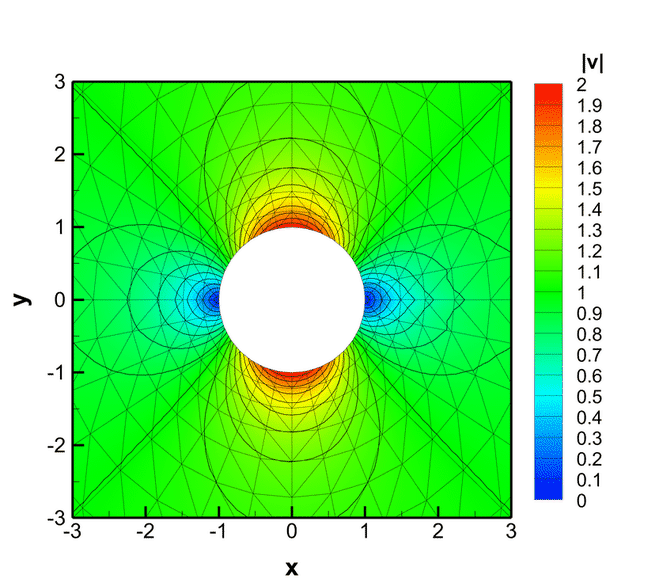}
	\end{minipage}
	\hfill
	\begin{minipage}{0.245\textwidth}
		\centering
		\includegraphics[width=\textwidth,trim=15 12 40 185,clip]{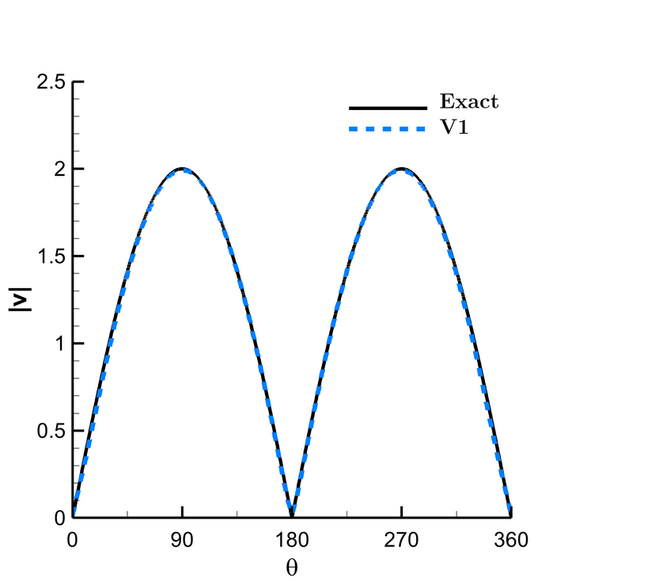}
	\end{minipage}
	\hfill
	\begin{minipage}{0.245\textwidth}
		\centering
		\includegraphics[width=\textwidth,trim=15 12 40 185,clip]{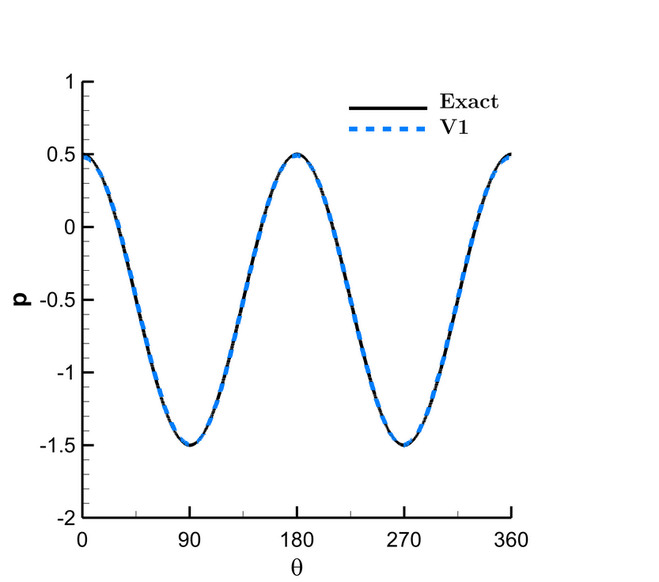}
	\end{minipage}
	\hfill
	\begin{minipage}{0.245\textwidth}
		\centering
		\includegraphics[width=\textwidth,trim=15 12 40 185,clip]{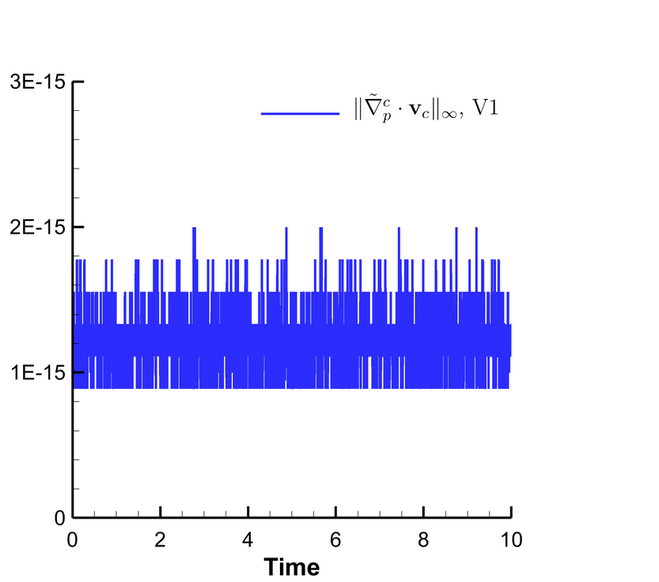}
	\end{minipage}
	\\[1mm]
	\begin{minipage}{0.245\textwidth}
		\centering
		\includegraphics[width=\textwidth,trim=15 12 40 185,clip]{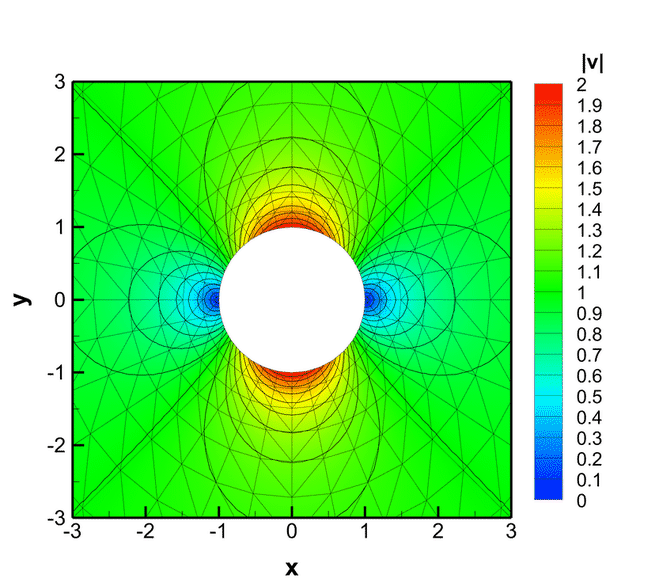}
	\end{minipage}
	\hfill
	\begin{minipage}{0.245\textwidth}
		\centering
		\includegraphics[width=\textwidth,trim=15 12 40 185,clip]{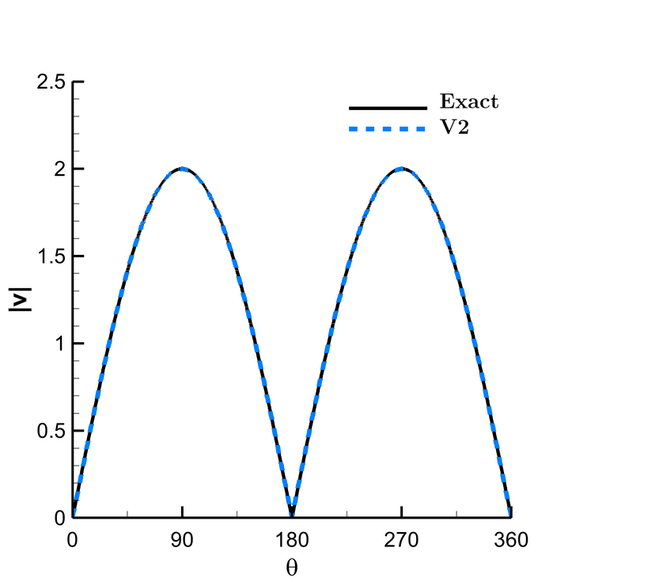}
	\end{minipage}
	\hfill
	\begin{minipage}{0.245\textwidth}
		\centering
		\includegraphics[width=\textwidth,trim=15 12 40 185,clip]{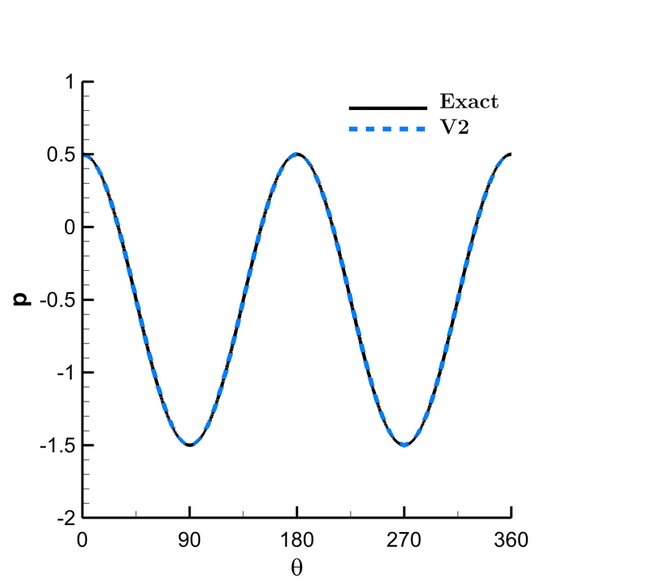}
	\end{minipage}
	\hfill
	\begin{minipage}{0.245\textwidth}
		\centering
		\includegraphics[width=\textwidth,trim=15 12 40 185,clip]{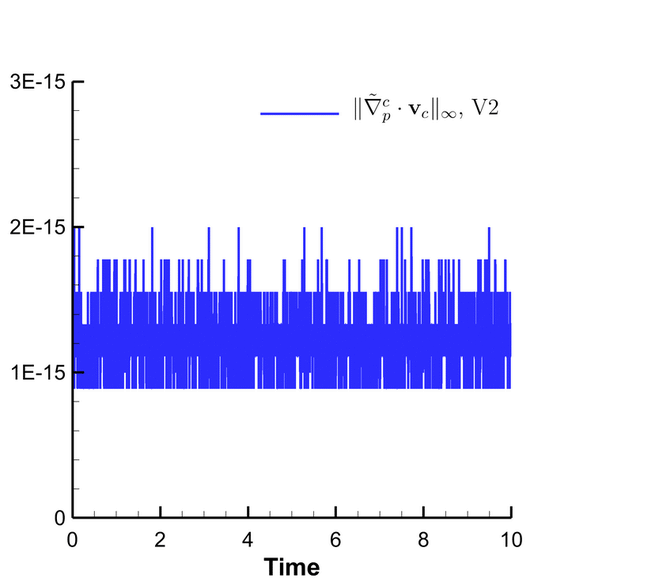}
	\end{minipage}
	\\[1mm]
	\begin{minipage}{0.245\textwidth}
		\centering
		\includegraphics[width=\textwidth,trim=15 12 40 185,clip]{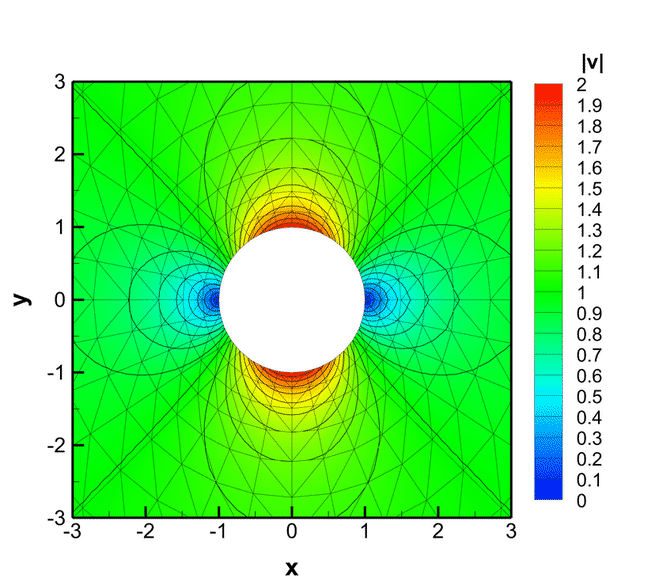}
	\end{minipage}
	\hfill
	\begin{minipage}{0.245\textwidth}
		\centering
		\includegraphics[width=\textwidth,trim=15 12 40 185,clip]{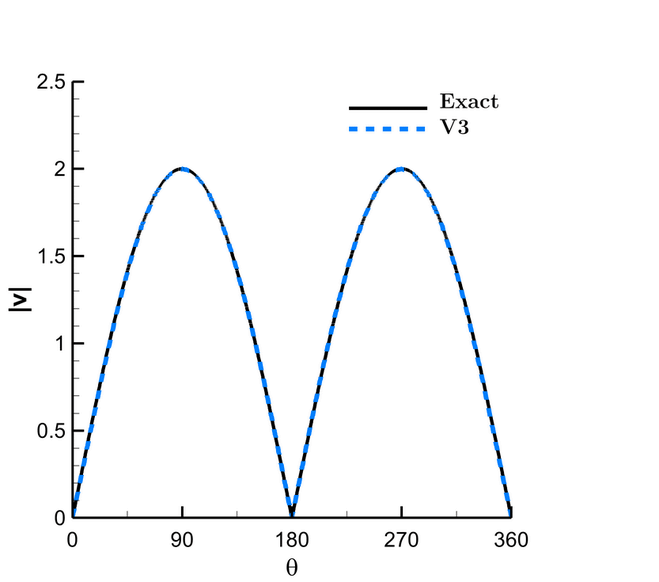}
	\end{minipage}
	\hfill
	\begin{minipage}{0.245\textwidth}
		\centering
		\includegraphics[width=\textwidth,trim=15 12 40 185,clip]{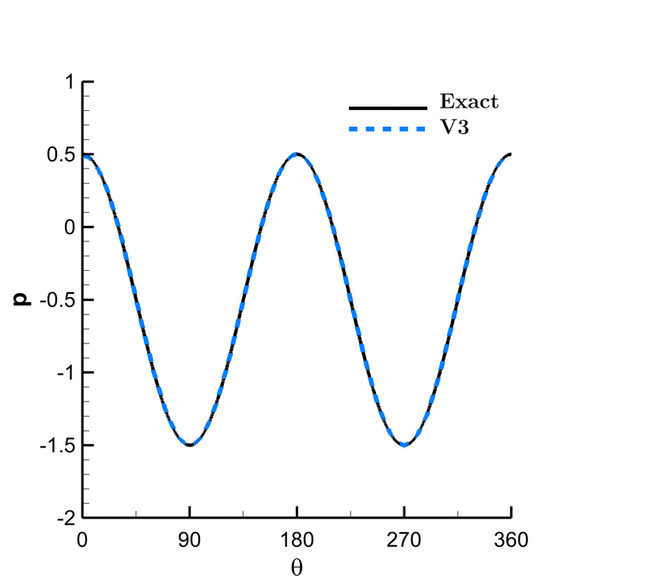}
	\end{minipage}
	\hfill
	\begin{minipage}{0.245\textwidth}
		\centering
		\includegraphics[width=\textwidth,trim=15 12 40 185,clip]{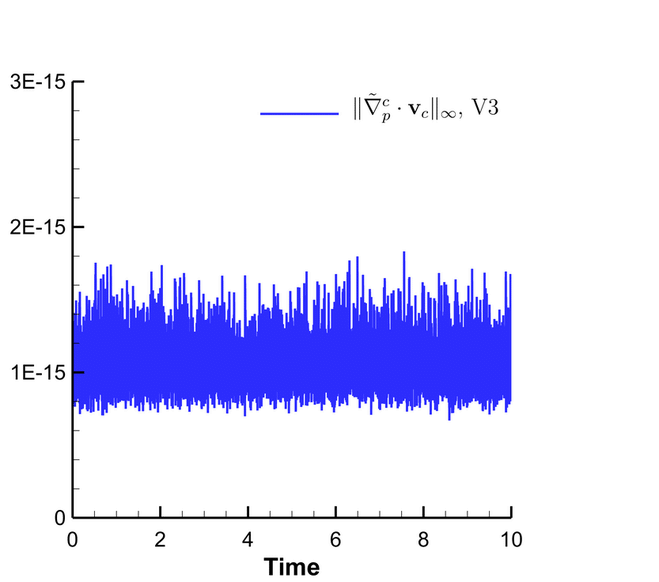}
	\end{minipage}
	\\[1mm]
	\begin{minipage}{0.245\textwidth}
		\centering
		\includegraphics[width=\textwidth,trim=15 12 40 185,clip]{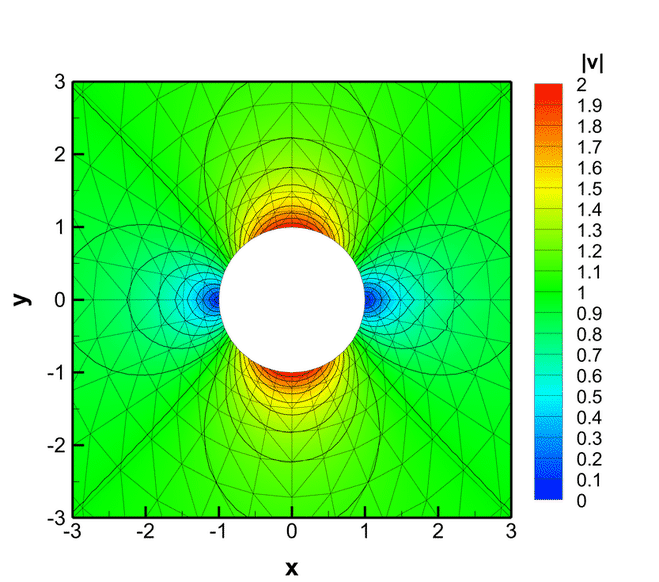}
	\end{minipage}
	\hfill
	\begin{minipage}{0.245\textwidth}
		\centering
		\includegraphics[width=\textwidth,trim=15 12 40 185,clip]{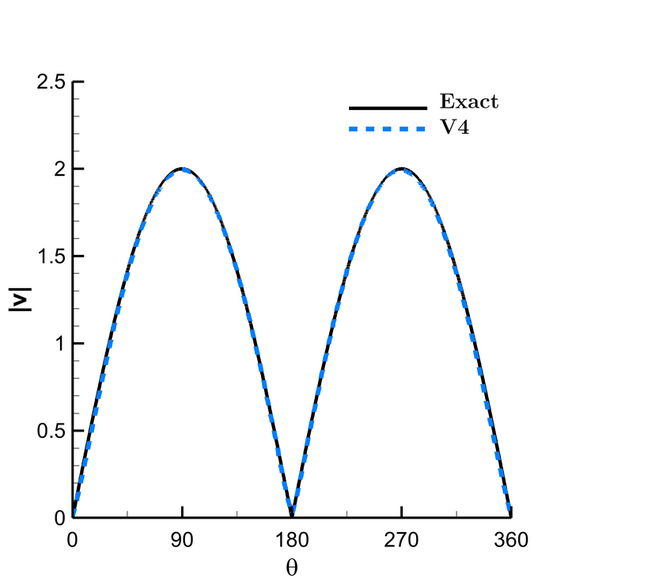}
	\end{minipage}
	\hfill
	\begin{minipage}{0.245\textwidth}
		\centering
		\includegraphics[width=\textwidth,trim=15 12 40 185,clip]{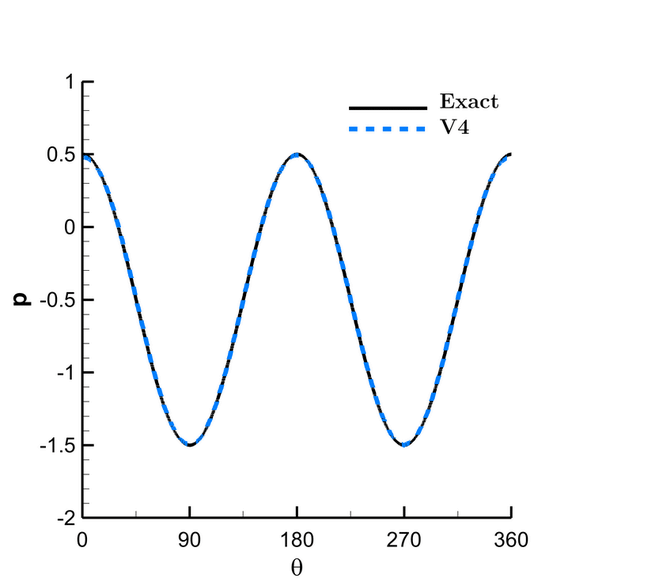}
	\end{minipage}
	\hfill
	\begin{minipage}{0.245\textwidth}
		\centering
		\includegraphics[width=\textwidth,trim=15 12 40 185,clip]{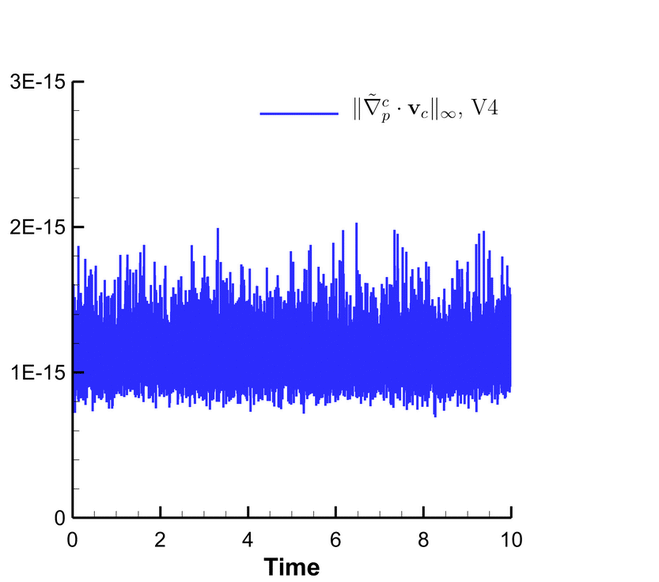}
	\end{minipage}
	\caption{Potential flow around the unit cylinder for the incompressible Euler equations, $N = 2$ on the O-grid mesh with $32$ nodes on the cylinder (960 triangles) and isoparametric triangles at the wall, pair IMEX-SSP3(4,3,3), V1 to V4 from top to bottom. From left to right: velocity magnitude $|\mathbf{v}|$ at $t = 10$ with the mesh; velocity magnitude and pressure on the circle $r = 1$ at $t = 10$ as functions of the polar angle $\theta$ (in degrees), compared with the potential flow; time evolution of the maximum of the discrete divergence of the velocity at the nodes without Dirichlet condition.}
	\label{fig.results.ho.cylinder}
\end{figure}

For the flow around the unit cylinder, the potential flow $v_x = 1 - (x^2 - y^2) / r^4$, $v_y = - 2 x y / r^4$, $p = \frac{1}{2} ( 1 - |\mathbf{v}|^2 )$ is a stationary solution of the incompressible Euler equations with a slip wall at $r = 1$ and the free stream $\mathbf{v} = (1, 0, 0)$ at infinity. It is used as initial condition, in V1 through its stream function $\boldsymbol{\Psi} = (0, 0, y ( 1 - r^{-2} ))$, and as Dirichlet data on the outer circle $r = 20$: it is the outer state of the Rusanov flux of V1, V3 and V4, it prescribes the state velocity of V2 at the outer nodes, and its pressure is imposed at the outer nodes of $\mathcal{W}_h^{N+1}$ in V1, V2 and V3 by a lifting of the boundary values, so that the pressure system needs no fixed node, while in V4 it enters the pressure gradient~\eqref{eqn.v4.grad} weakly through the integrals over the outer edges. The O-grid mesh, constructed as those of the annulus, has $32$ nodes on the cylinder and $15$ layers of cells between the radii $r_k = 20^{k/15}$, i.e. $960$ triangles, and the flow is computed up to $t = 10$ with the pair IMEX-SSP3(4,3,3). Table~\ref{tab.results.ho.cylinder} shows the behaviour of the previous test in a more pronounced form. With straight triangles and for $N \geq 2$ the error is larger than for $N = 1$ and an unphysical wake forms behind the cylinder in all four variants, which agrees with the findings of Bassi and Rebay~\cite{bassi1997high}. With curved isoparametric triangles the potential flow is recovered for all four schemes, see Figure~\ref{fig.results.ho.cylinder}, and the error decreases with the polynomial degree. The discrete divergence vanishes up to round-off errors at all nodes without Dirichlet condition.
\begin{table}[!tb]
	\centering
	\caption{Potential flow around the unit cylinder for the incompressible Euler equations at $t = 10$ with the pair IMEX-SSP3(4,3,3) on the O-grid mesh with $32$ nodes on the cylinder: $L^2$ error of the velocity evolved by each variant and velocity component $v_x$ on the wake axis at $x = 1.5$, where the potential flow has $v_x = 5/9 \approx 0.556$, with straight and with isoparametric triangles at the wall.}
	\begin{tabular}{cccccc}
		 & & \multicolumn{2}{c}{$L^2(\mathbf{v})$} & \multicolumn{2}{c}{$v_x(1.5, 0)$} \\
		 \hline
		variant & $N$ & straight & isoparametric & straight & isoparametric \\
		\hline
		V1 & 1 & $5.34 \cdot 10^{-1}$ & $1.07 \cdot 10^{-1}$ & $-0.044$ & $0.457$ \\
		 & 2 & $1.54$ & $2.22 \cdot 10^{-2}$ & $-1.196$ & $0.506$ \\
		 & 3 & $1.85$ & $7.59 \cdot 10^{-4}$ & $-1.482$ & $0.554$ \\
		\hline
		V2 & 1 & $4.02 \cdot 10^{-2}$ & $5.10 \cdot 10^{-2}$ & $0.558$ & $0.553$ \\
		 & 2 & $5.73 \cdot 10^{-1}$ & $2.41 \cdot 10^{-3}$ & $-0.326$ & $0.553$ \\
		 & 3 & $4.59 \cdot 10^{-1}$ & $9.04 \cdot 10^{-4}$ & $0.008$ & $0.556$ \\
		\hline
		V3 & 1 & $2.68 \cdot 10^{-1}$ & $6.06 \cdot 10^{-2}$ & $0.291$ & $0.563$ \\
		 & 2 & $3.32 \cdot 10^{-1}$ & $9.45 \cdot 10^{-3}$ & $0.069$ & $0.536$ \\
		\hline
		V4 & 1 & $4.69 \cdot 10^{-1}$ & $1.39 \cdot 10^{-1}$ & $0.119$ & $0.454$ \\
		 & 2 & $1.51$ & $2.07 \cdot 10^{-2}$ & $-1.535$ & $0.511$ \\
		 & 3 & $1.54$ & $1.01 \cdot 10^{-3}$ & $-0.754$ & $0.555$ \\
		\hline
	\end{tabular}
	\label{tab.results.ho.cylinder}
\end{table}

\subsection{Weakly compressible Euler equations in the low Mach number limit}
\label{sec.results.ho.ap}

\begin{figure}[!tb]
	\centering
	\begin{minipage}{0.245\textwidth}
		\centering
		\includegraphics[width=\textwidth,trim=15 12 40 185,clip]{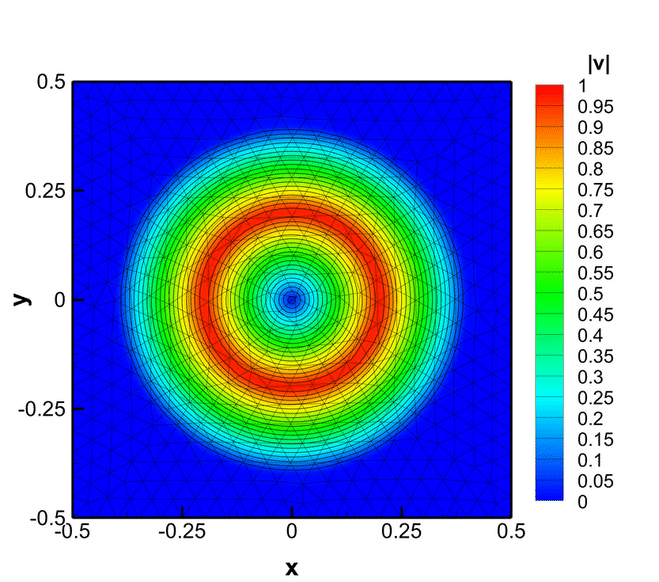}
	\end{minipage}
	\hfill
	\begin{minipage}{0.245\textwidth}
		\centering
		\includegraphics[width=\textwidth,trim=15 12 40 185,clip]{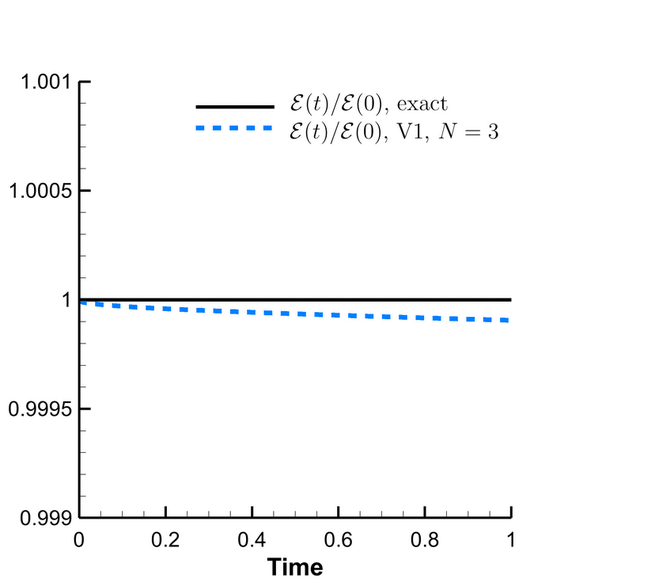}
	\end{minipage}
	\hfill
	\begin{minipage}{0.245\textwidth}
		\centering
		\includegraphics[width=\textwidth,trim=15 12 40 185,clip]{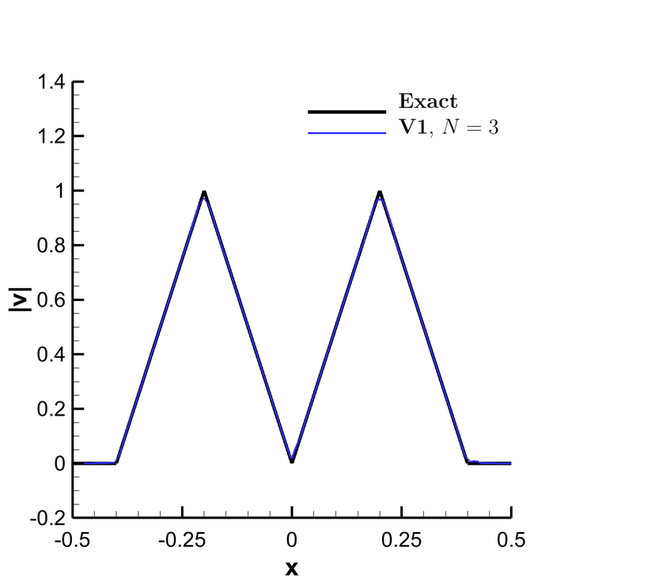}
	\end{minipage}
	\hfill
	\begin{minipage}{0.245\textwidth}
		\centering
		\includegraphics[width=\textwidth,trim=15 12 40 185,clip]{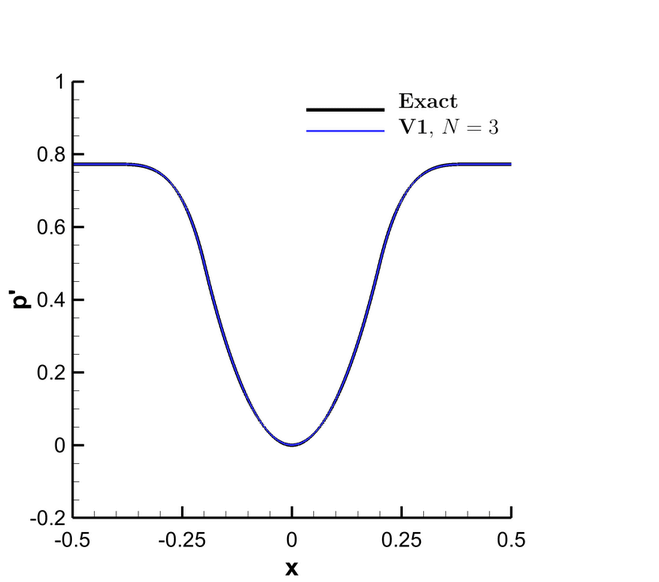}
	\end{minipage}
	\\[1mm]
	\begin{minipage}{0.245\textwidth}
		\centering
		\includegraphics[width=\textwidth,trim=15 12 40 185,clip]{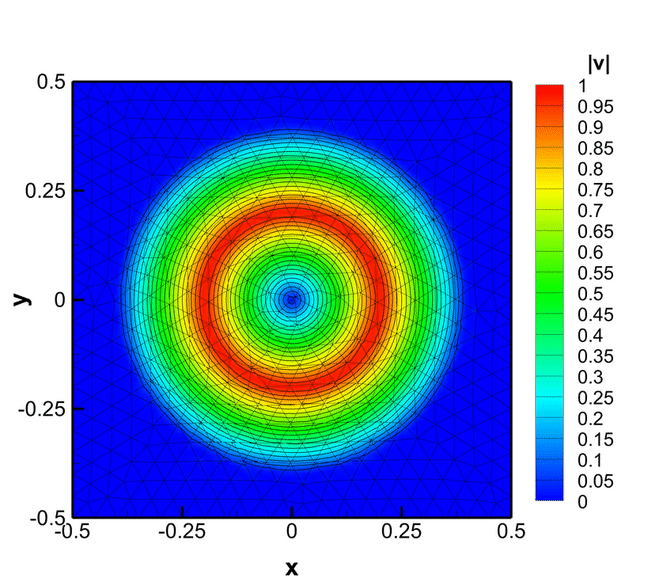}
	\end{minipage}
	\hfill
	\begin{minipage}{0.245\textwidth}
		\centering
		\includegraphics[width=\textwidth,trim=15 12 40 185,clip]{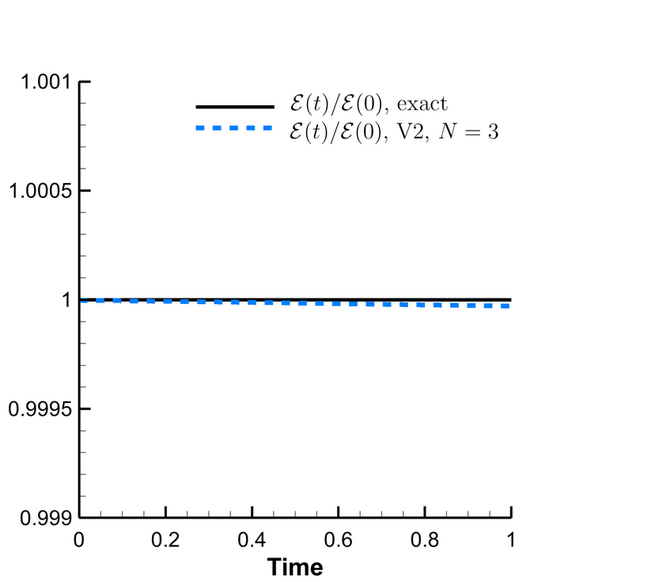}
	\end{minipage}
	\hfill
	\begin{minipage}{0.245\textwidth}
		\centering
		\includegraphics[width=\textwidth,trim=15 12 40 185,clip]{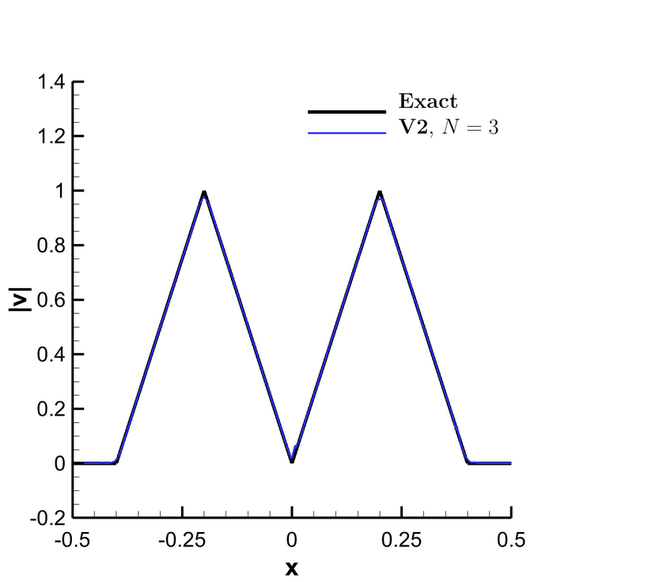}
	\end{minipage}
	\hfill
	\begin{minipage}{0.245\textwidth}
		\centering
		\includegraphics[width=\textwidth,trim=15 12 40 185,clip]{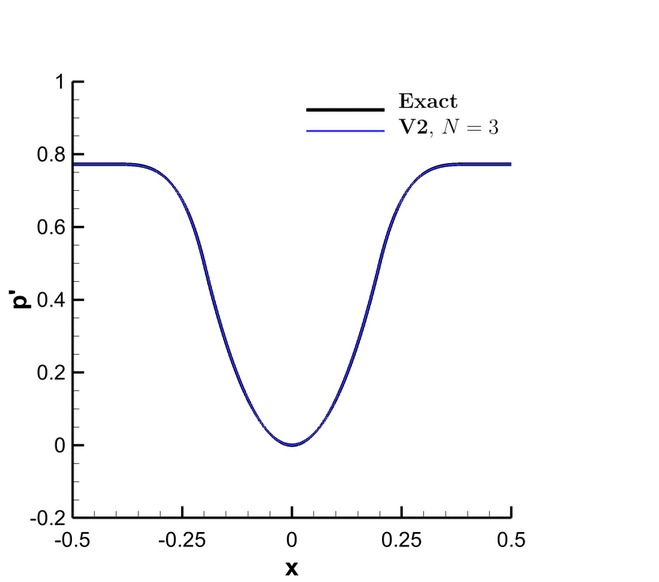}
	\end{minipage}
	\\[1mm]
	\begin{minipage}{0.245\textwidth}
		\centering
		\includegraphics[width=\textwidth,trim=15 12 40 185,clip]{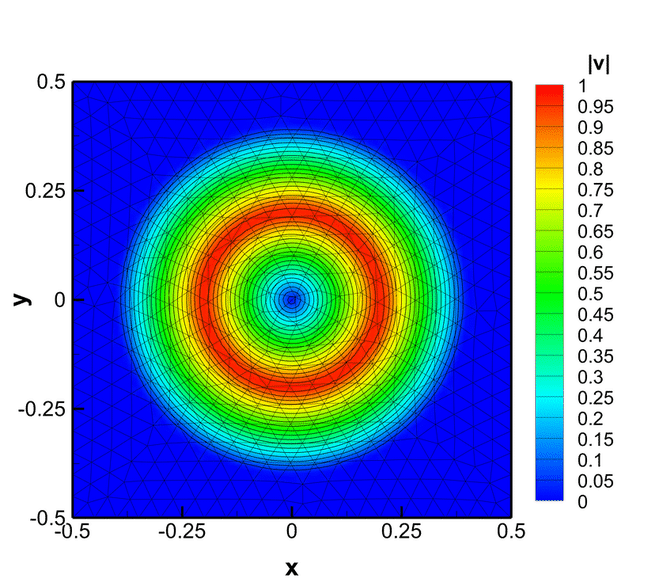}
	\end{minipage}
	\hfill
	\begin{minipage}{0.245\textwidth}
		\centering
		\includegraphics[width=\textwidth,trim=15 12 40 185,clip]{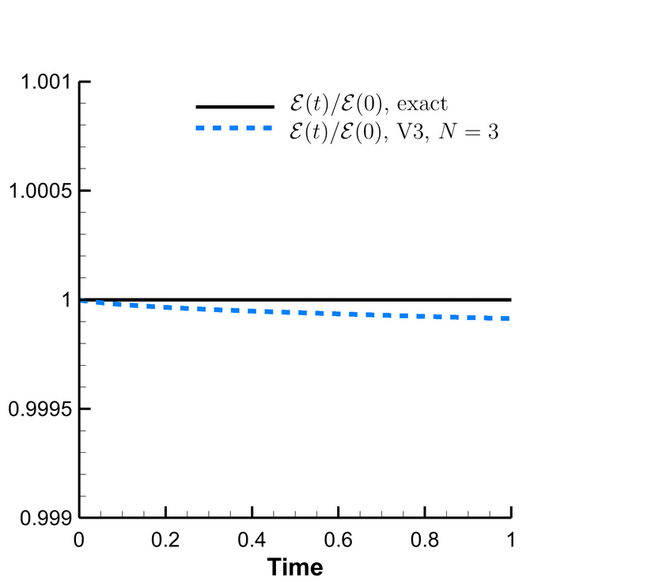}
	\end{minipage}
	\hfill
	\begin{minipage}{0.245\textwidth}
		\centering
		\includegraphics[width=\textwidth,trim=15 12 40 185,clip]{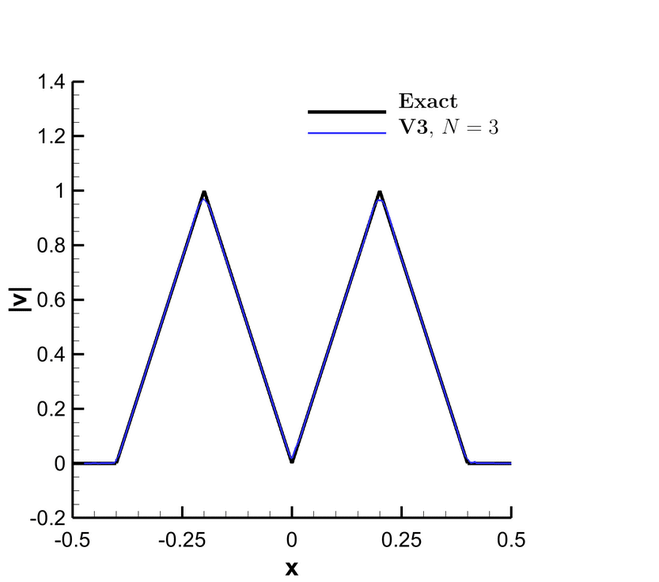}
	\end{minipage}
	\hfill
	\begin{minipage}{0.245\textwidth}
		\centering
		\includegraphics[width=\textwidth,trim=15 12 40 185,clip]{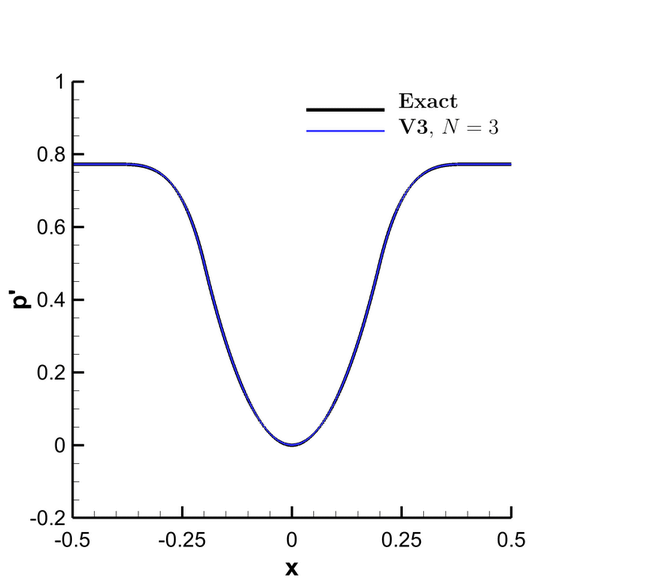}
	\end{minipage}
	\\[1mm]
	\begin{minipage}{0.245\textwidth}
		\centering
		\includegraphics[width=\textwidth,trim=15 12 40 185,clip]{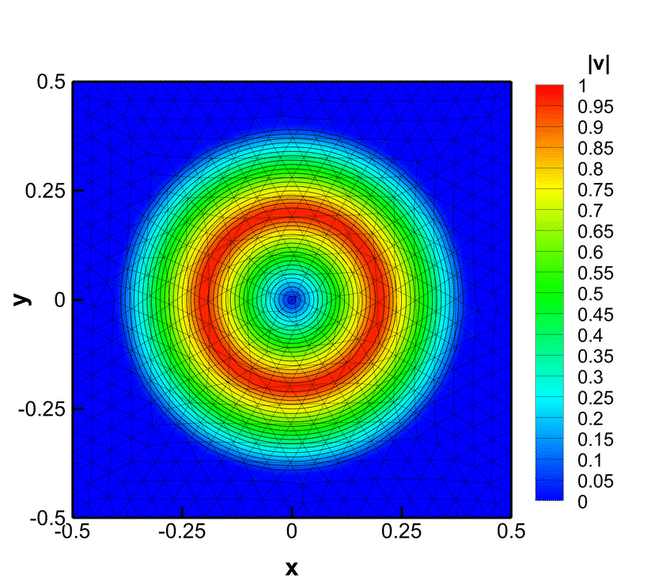}
	\end{minipage}
	\hfill
	\begin{minipage}{0.245\textwidth}
		\centering
		\includegraphics[width=\textwidth,trim=15 12 40 185,clip]{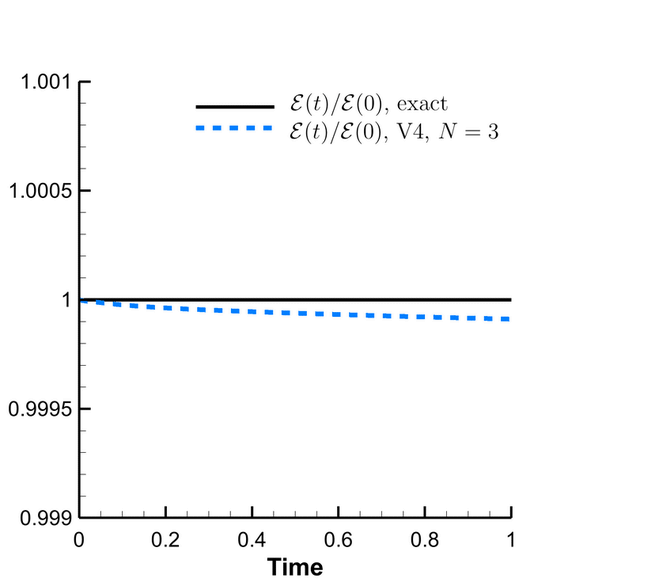}
	\end{minipage}
	\hfill
	\begin{minipage}{0.245\textwidth}
		\centering
		\includegraphics[width=\textwidth,trim=15 12 40 185,clip]{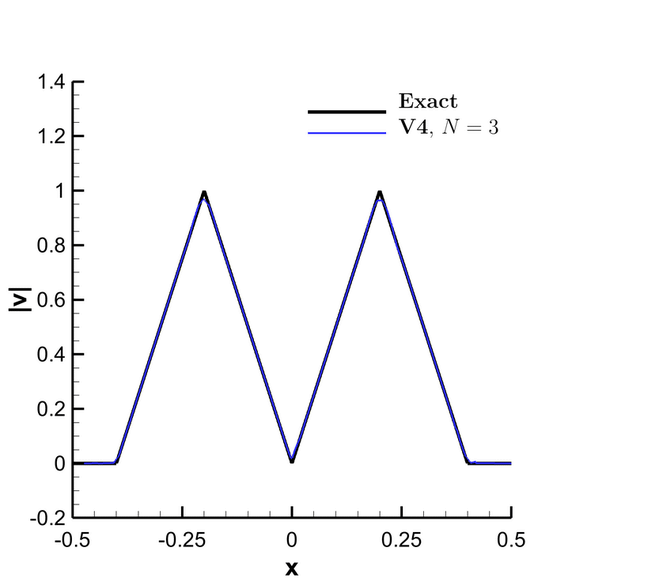}
	\end{minipage}
	\hfill
	\begin{minipage}{0.245\textwidth}
		\centering
		\includegraphics[width=\textwidth,trim=15 12 40 185,clip]{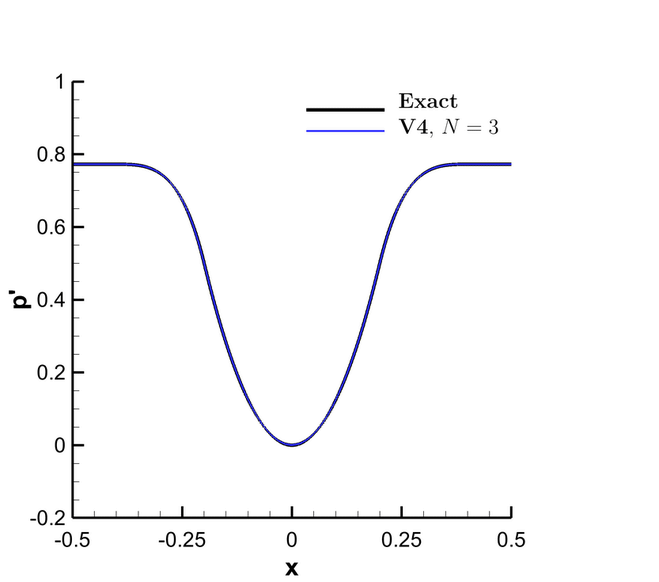}
	\end{minipage}
	\caption{Weakly compressible Gresho vortex at $M = 10^{-5}$ for $N = 3$ on the mesh with $N_x = 20$, pair BPR(3,5,3), V1 to V4 from top to bottom. From left to right: velocity magnitude at $t_f = 1$; acoustic energy~\eqref{eqn.ho.wce.acenergy} normalized by its initial value; velocity magnitude and pressure deviation $p'$ along the horizontal line through the centre of the vortex at $t_f$, compared with the exact solution~\eqref{eqn.results.gresho}.}
	\label{fig.results.ho.gresho}
\end{figure}

For the weakly compressible Euler equations with the isothermal equation of state, the Taylor-Green vortex and the Gresho vortex are computed with $\rho_0 = 1$, $c_0 = 1/M$ and well-prepared initial data for $M = 10^{-1}, \ldots, 10^{-5}$ on a fixed mesh and with a fixed time step, which is computed from the velocity only. The initial density deviation is $p'_0 / c_0^2$, with the exact incompressible pressure $p'_0$ of~\eqref{eqn.results.tg} with $P_0 = -\frac{1}{2}$, respectively of~\eqref{eqn.results.gresho} minus $(4 \log 2 - 2)$, and the initial velocity is the discretely divergence-free velocity of the incompressible scheme. The Taylor-Green vortex is computed with the forward-backward Euler pair on the mesh with $N_x = 20$ up to $t_f = 0.25$, and the Gresho vortex with the pair BPR(3,5,3) up to $t_f = 1$. In all series the maximum density deviation and the maximum of the discrete divergence of the velocity decrease as $M^2$, see Tables~\ref{tab.results.ho.ap} and~\ref{tab.results.ho.ap.gresho}.
Figure~\ref{fig.results.ho.gresho} shows the Gresho vortex at $M = 10^{-5}$ for $N = 3$: the acoustic energy~\eqref{eqn.ho.wce.acenergy} decreases monotonically, and the velocity and the pressure deviation agree with the exact solution.

\begin{table}[!tb]
	\centering
	\caption{Weakly compressible Taylor-Green vortex at $t_f = 0.25$ with the forward-backward Euler pair on a fixed mesh with $N_x = 20$ and using a fixed time step: maximum density deviation and maximum discrete divergence of the velocity as functions of $M$. Simply by checking the exponents of the tabulated values it is obvious that the observed convergence order in the Mach number $M$ is $2$ for both the density deviation and the velocity divergence, thus confirming numerically the asymptotic-preserving (AP) property of all four variants in the low Mach number limit. }
	\setlength{\tabcolsep}{2.5pt}
	\begin{tabular}{cccccccccc}
		& & \multicolumn{2}{c}{V1} & \multicolumn{2}{c}{V2} & \multicolumn{2}{c}{V3} & \multicolumn{2}{c}{V4} \\
		\hline
		$N$ & $M$ & $\tilde{\rho}_h - \rho_0$ & $\nabla_h \cdot \mathbf{v}_h$ & $\tilde{\rho}_h - \rho_0$ & $\nabla_h \cdot \mathbf{v}_h$ & $\tilde{\rho}_h - \rho_0$ & $\nabla_h \cdot \mathbf{v}_h$ & $\rho_h - \rho_0$ & $\nabla_h \cdot \mathbf{v}_h$ \\
		\hline
		1 & $10^{-1}$ & $9.97 \cdot 10^{-3\phantom{0}}$ & $4.08 \cdot 10^{-3\phantom{0}}$ & $9.96 \cdot 10^{-3\phantom{0}}$ & $3.80 \cdot 10^{-3\phantom{0}}$ & $9.97 \cdot 10^{-3\phantom{0}}$ & $4.18 \cdot 10^{-3\phantom{0}}$ & $1.01 \cdot 10^{-2\phantom{0}}$ & $5.05 \cdot 10^{-3\phantom{0}}$ \\
		   & $10^{-2}$ & $9.99 \cdot 10^{-5\phantom{0}}$ & $4.17 \cdot 10^{-5\phantom{0}}$ & $9.99 \cdot 10^{-5\phantom{0}}$ & $3.89 \cdot 10^{-5\phantom{0}}$ & $9.99 \cdot 10^{-5\phantom{0}}$ & $4.22 \cdot 10^{-5\phantom{0}}$ & $1.01 \cdot 10^{-4\phantom{0}}$ & $5.34 \cdot 10^{-5\phantom{0}}$ \\
		   & $10^{-3}$ & $9.99 \cdot 10^{-7\phantom{0}}$ & $4.17 \cdot 10^{-7\phantom{0}}$ & $9.99 \cdot 10^{-7\phantom{0}}$ & $3.89 \cdot 10^{-7\phantom{0}}$ & $9.99 \cdot 10^{-7\phantom{0}}$ & $4.22 \cdot 10^{-7\phantom{0}}$ & $1.01 \cdot 10^{-6\phantom{0}}$ & $5.34 \cdot 10^{-7\phantom{0}}$ \\
		   & $10^{-4}$ & $9.99 \cdot 10^{-9\phantom{0}}$ & $4.17 \cdot 10^{-9\phantom{0}}$ & $9.99 \cdot 10^{-9\phantom{0}}$ & $3.89 \cdot 10^{-9\phantom{0}}$ & $9.99 \cdot 10^{-9\phantom{0}}$ & $4.22 \cdot 10^{-9\phantom{0}}$ & $1.01 \cdot 10^{-8\phantom{0}}$ & $5.34 \cdot 10^{-9\phantom{0}}$ \\
		   & $10^{-5}$ & $9.99 \cdot 10^{-11}$ & $4.17 \cdot 10^{-11}$ & $9.99 \cdot 10^{-11}$ & $3.89 \cdot 10^{-11}$ & $9.99 \cdot 10^{-11}$ & $4.22 \cdot 10^{-11}$ & $1.01 \cdot 10^{-10}$ & $5.34 \cdot 10^{-11}$ \\
		\hline
		2 & $10^{-1}$ & $9.98 \cdot 10^{-3\phantom{0}}$ & $3.94 \cdot 10^{-3\phantom{0}}$ & $9.98 \cdot 10^{-3\phantom{0}}$ & $3.92 \cdot 10^{-3\phantom{0}}$ & $9.98 \cdot 10^{-3\phantom{0}}$ & $3.99 \cdot 10^{-3\phantom{0}}$ & $9.98 \cdot 10^{-3\phantom{0}}$ & $4.10 \cdot 10^{-3\phantom{0}}$ \\
		   & $10^{-2}$ & $1.00 \cdot 10^{-4\phantom{0}}$ & $3.86 \cdot 10^{-5\phantom{0}}$ & $1.00 \cdot 10^{-4\phantom{0}}$ & $3.85 \cdot 10^{-5\phantom{0}}$ & $1.00 \cdot 10^{-4\phantom{0}}$ & $3.86 \cdot 10^{-5\phantom{0}}$ & $1.00 \cdot 10^{-4\phantom{0}}$ & $3.97 \cdot 10^{-5\phantom{0}}$ \\
		   & $10^{-3}$ & $1.00 \cdot 10^{-6\phantom{0}}$ & $3.86 \cdot 10^{-7\phantom{0}}$ & $1.00 \cdot 10^{-6\phantom{0}}$ & $3.85 \cdot 10^{-7\phantom{0}}$ & $1.00 \cdot 10^{-6\phantom{0}}$ & $3.86 \cdot 10^{-7\phantom{0}}$ & $1.00 \cdot 10^{-6\phantom{0}}$ & $3.97 \cdot 10^{-7\phantom{0}}$ \\
		   & $10^{-4}$ & $1.00 \cdot 10^{-8\phantom{0}}$ & $3.86 \cdot 10^{-9\phantom{0}}$ & $1.00 \cdot 10^{-8\phantom{0}}$ & $3.85 \cdot 10^{-9\phantom{0}}$ & $1.00 \cdot 10^{-8\phantom{0}}$ & $3.86 \cdot 10^{-9\phantom{0}}$ & $1.00 \cdot 10^{-8\phantom{0}}$ & $3.97 \cdot 10^{-9\phantom{0}}$ \\
		   & $10^{-5}$ & $1.00 \cdot 10^{-10}$ & $3.86 \cdot 10^{-11}$ & $1.00 \cdot 10^{-10}$ & $3.85 \cdot 10^{-11}$ & $1.00 \cdot 10^{-10}$ & $3.86 \cdot 10^{-11}$ & $1.00 \cdot 10^{-10}$ & $3.97 \cdot 10^{-11}$ \\
		\hline
		3 & $10^{-1}$ & $9.98 \cdot 10^{-3\phantom{0}}$ & $4.03 \cdot 10^{-3\phantom{0}}$ & $9.98 \cdot 10^{-3\phantom{0}}$ & $4.03 \cdot 10^{-3\phantom{0}}$ & $9.99 \cdot 10^{-3\phantom{0}}$ & $4.07 \cdot 10^{-3\phantom{0}}$ & $9.99 \cdot 10^{-3\phantom{0}}$ & $4.07 \cdot 10^{-3\phantom{0}}$ \\
		   & $10^{-2}$ & $1.00 \cdot 10^{-4\phantom{0}}$ & $3.85 \cdot 10^{-5\phantom{0}}$ & $1.00 \cdot 10^{-4\phantom{0}}$ & $3.85 \cdot 10^{-5\phantom{0}}$ & $1.00 \cdot 10^{-4\phantom{0}}$ & $3.85 \cdot 10^{-5\phantom{0}}$ & $1.00 \cdot 10^{-4\phantom{0}}$ & $3.85 \cdot 10^{-5\phantom{0}}$ \\
		   & $10^{-3}$ & $1.00 \cdot 10^{-6\phantom{0}}$ & $3.85 \cdot 10^{-7\phantom{0}}$ & $1.00 \cdot 10^{-6\phantom{0}}$ & $3.85 \cdot 10^{-7\phantom{0}}$ & $1.00 \cdot 10^{-6\phantom{0}}$ & $3.85 \cdot 10^{-7\phantom{0}}$ & $1.00 \cdot 10^{-6\phantom{0}}$ & $3.85 \cdot 10^{-7\phantom{0}}$ \\
		   & $10^{-4}$ & $1.00 \cdot 10^{-8\phantom{0}}$ & $3.85 \cdot 10^{-9\phantom{0}}$ & $1.00 \cdot 10^{-8\phantom{0}}$ & $3.85 \cdot 10^{-9\phantom{0}}$ & $1.00 \cdot 10^{-8\phantom{0}}$ & $3.85 \cdot 10^{-9\phantom{0}}$ & $1.00 \cdot 10^{-8\phantom{0}}$ & $3.85 \cdot 10^{-9\phantom{0}}$ \\
		   & $10^{-5}$ & $1.00 \cdot 10^{-10}$ & $3.85 \cdot 10^{-11}$ & $1.00 \cdot 10^{-10}$ & $3.85 \cdot 10^{-11}$ & $1.00 \cdot 10^{-10}$ & $3.85 \cdot 10^{-11}$ & $1.00 \cdot 10^{-10}$ & $3.86 \cdot 10^{-11}$ \\
		\hline
	\end{tabular}
	\label{tab.results.ho.ap}
	\label{tab.results.ho.ap.v4}
\end{table}

\begin{table}[!tbp]
	\centering
	\caption{Weakly compressible Gresho vortex at $t_f = 1$ with the pair BPR(3,5,3), for $N = 1$ on the mesh with $N_x = 40$ and for $N = 3$ on the mesh with $N_x = 20$: maximum density deviation and maximum discrete divergence of the velocity, and their observed orders in $M$.}
	\begin{tabular}{ccccccc}
		variant & $N$ & $M$ & $L^\infty(\tilde{\rho}_h - \rho_0)$ & $L^\infty(\nabla_h \cdot \mathbf{v}_h)$ & $\mathcal{O}^\infty_M(\tilde{\rho}_h)$ & $\mathcal{O}^\infty_M(\nabla_h \cdot \mathbf{v}_h)$ \\
		\hline
		V1 & 1 & $10^{-1}$ & $7.70 \cdot 10^{-3\phantom{0}}$ & $5.87 \cdot 10^{-3\phantom{0}}$ & - & - \\
		  &    & $10^{-2}$ & $7.72 \cdot 10^{-5\phantom{0}}$ & $5.48 \cdot 10^{-5\phantom{0}}$ & $2.00$ & $2.03$ \\
		  &    & $10^{-3}$ & $7.72 \cdot 10^{-7\phantom{0}}$ & $5.45 \cdot 10^{-7\phantom{0}}$ & $2.00$ & $2.00$ \\
		  &    & $10^{-4}$ & $7.72 \cdot 10^{-9\phantom{0}}$ & $5.45 \cdot 10^{-9\phantom{0}}$ & $2.00$ & $2.00$ \\
		  &    & $10^{-5}$ & $7.72 \cdot 10^{-11}$ & $5.45 \cdot 10^{-11}$ & $2.00$ & $2.00$ \\
		\cline{2-7}
		  & 3 & $10^{-1}$ & $7.71 \cdot 10^{-3\phantom{0}}$ & $1.96 \cdot 10^{-3\phantom{0}}$ & - & - \\
		  &    & $10^{-2}$ & $7.72 \cdot 10^{-5\phantom{0}}$ & $1.46 \cdot 10^{-5\phantom{0}}$ & $2.00$ & $2.13$ \\
		  &    & $10^{-3}$ & $7.73 \cdot 10^{-7\phantom{0}}$ & $1.43 \cdot 10^{-7\phantom{0}}$ & $2.00$ & $2.01$ \\
		  &    & $10^{-4}$ & $7.73 \cdot 10^{-9\phantom{0}}$ & $1.42 \cdot 10^{-9\phantom{0}}$ & $2.00$ & $2.00$ \\
		  &    & $10^{-5}$ & $7.72 \cdot 10^{-11}$ & $1.42 \cdot 10^{-11}$ & $2.00$ & $2.00$ \\
		\hline
		V2 & 1 & $10^{-1}$ & $7.71 \cdot 10^{-3\phantom{0}}$ & $1.44 \cdot 10^{-2\phantom{0}}$ & - & - \\
		  &    & $10^{-2}$ & $7.73 \cdot 10^{-5\phantom{0}}$ & $5.64 \cdot 10^{-4\phantom{0}}$ & $2.00$ & $1.41$ \\
		  &    & $10^{-3}$ & $7.73 \cdot 10^{-7\phantom{0}}$ & $5.77 \cdot 10^{-6\phantom{0}}$ & $2.00$ & $1.99$ \\
		  &    & $10^{-4}$ & $7.73 \cdot 10^{-9\phantom{0}}$ & $5.78 \cdot 10^{-8\phantom{0}}$ & $2.00$ & $2.00$ \\
		  &    & $10^{-5}$ & $7.73 \cdot 10^{-11}$ & $5.78 \cdot 10^{-10}$ & $2.00$ & $2.00$ \\
		\cline{2-7}
		  & 3 & $10^{-1}$ & $7.72 \cdot 10^{-3\phantom{0}}$ & $4.38 \cdot 10^{-2\phantom{0}}$ & - & - \\
		  &    & $10^{-2}$ & $7.73 \cdot 10^{-5\phantom{0}}$ & $1.12 \cdot 10^{-3\phantom{0}}$ & $2.00$ & $1.59$ \\
		  &    & $10^{-3}$ & $7.73 \cdot 10^{-7\phantom{0}}$ & $1.14 \cdot 10^{-5\phantom{0}}$ & $2.00$ & $2.00$ \\
		  &    & $10^{-4}$ & $7.73 \cdot 10^{-9\phantom{0}}$ & $1.14 \cdot 10^{-7\phantom{0}}$ & $2.00$ & $2.00$ \\
		  &    & $10^{-5}$ & $7.73 \cdot 10^{-11}$ & $1.14 \cdot 10^{-9\phantom{0}}$ & $2.00$ & $2.00$ \\
		\hline
		V3 & 1 & $10^{-1}$ & $7.70 \cdot 10^{-3\phantom{0}}$ & $7.43 \cdot 10^{-3\phantom{0}}$ & - & - \\
		  &    & $10^{-2}$ & $7.72 \cdot 10^{-5\phantom{0}}$ & $7.09 \cdot 10^{-5\phantom{0}}$ & $2.00$ & $2.02$ \\
		  &    & $10^{-3}$ & $7.72 \cdot 10^{-7\phantom{0}}$ & $7.07 \cdot 10^{-7\phantom{0}}$ & $2.00$ & $2.00$ \\
		  &    & $10^{-4}$ & $7.72 \cdot 10^{-9\phantom{0}}$ & $7.07 \cdot 10^{-9\phantom{0}}$ & $2.00$ & $2.00$ \\
		  &    & $10^{-5}$ & $7.72 \cdot 10^{-11}$ & $7.07 \cdot 10^{-11}$ & $2.00$ & $2.00$ \\
		\cline{2-7}
		  & 3 & $10^{-1}$ & $7.71 \cdot 10^{-3\phantom{0}}$ & $2.63 \cdot 10^{-3\phantom{0}}$ & - & - \\
		  &    & $10^{-2}$ & $7.72 \cdot 10^{-5\phantom{0}}$ & $2.91 \cdot 10^{-5\phantom{0}}$ & $2.00$ & $1.96$ \\
		  &    & $10^{-3}$ & $7.72 \cdot 10^{-7\phantom{0}}$ & $2.88 \cdot 10^{-7\phantom{0}}$ & $2.00$ & $2.01$ \\
		  &    & $10^{-4}$ & $7.72 \cdot 10^{-9\phantom{0}}$ & $2.88 \cdot 10^{-9\phantom{0}}$ & $2.00$ & $2.00$ \\
		  &    & $10^{-5}$ & $7.72 \cdot 10^{-11}$ & $2.88 \cdot 10^{-11}$ & $2.00$ & $2.00$ \\
		\hline
		V4 & 1 & $10^{-1}$ & $7.70 \cdot 10^{-3\phantom{0}}$ & $7.84 \cdot 10^{-3\phantom{0}}$ & - & - \\
		  &    & $10^{-2}$ & $7.73 \cdot 10^{-5\phantom{0}}$ & $6.90 \cdot 10^{-5\phantom{0}}$ & $2.00$ & $2.06$ \\
		  &    & $10^{-3}$ & $7.73 \cdot 10^{-7\phantom{0}}$ & $6.96 \cdot 10^{-7\phantom{0}}$ & $2.00$ & $2.00$ \\
		  &    & $10^{-4}$ & $7.73 \cdot 10^{-9\phantom{0}}$ & $6.97 \cdot 10^{-9\phantom{0}}$ & $2.00$ & $2.00$ \\
		  &    & $10^{-5}$ & $7.73 \cdot 10^{-11}$ & $6.98 \cdot 10^{-11}$ & $2.00$ & $2.00$ \\
		\cline{2-7}
		  & 3 & $10^{-1}$ & $7.71 \cdot 10^{-3\phantom{0}}$ & $4.65 \cdot 10^{-3\phantom{0}}$ & - & - \\
		  &    & $10^{-2}$ & $7.72 \cdot 10^{-5\phantom{0}}$ & $4.16 \cdot 10^{-5\phantom{0}}$ & $2.00$ & $2.05$ \\
		  &    & $10^{-3}$ & $7.72 \cdot 10^{-7\phantom{0}}$ & $4.12 \cdot 10^{-7\phantom{0}}$ & $2.00$ & $2.00$ \\
		  &    & $10^{-4}$ & $7.72 \cdot 10^{-9\phantom{0}}$ & $4.12 \cdot 10^{-9\phantom{0}}$ & $2.00$ & $2.00$ \\
		  &    & $10^{-5}$ & $7.72 \cdot 10^{-11}$ & $4.13 \cdot 10^{-11}$ & $2.00$ & $2.00$ \\
		\hline
	\end{tabular}
	\label{tab.results.ho.ap.gresho}
\end{table}

The decay as $M^2$ rests on the fully discrete derivation of the pressure system. In the original weakly compressible hybrid FV/FE method of~\cite{Bermudez2020}, the pressure equation is derived before the spatial discretization and is discretized with the stiffness matrix of the continuous finite elements. To isolate the effect of this choice, we replace in V3 only the matrix $\hat{K}_{pq}$ in~\eqref{eqn.ho.wce.pressure} by the stiffness matrix $K_{pq}$, which is not the complete method of~\cite{Bermudez2020}. The density is still updated by the discrete continuity equation, so that mass is still conserved locally, but it no longer satisfies the equation of state:
\begin{equation}
	M_{pq} \left( \rho_q^{n+1} - \rho(p_q^{n+1}) \right) = \Delta t^2 \left( K_{pq} - \hat{K}_{pq} \right) p_q^{n+1}.
	\label{eqn.results.ho.semi}
\end{equation}
Since $p'$ remains of order one for $M \to 0$, the right-hand side does not vanish in the low Mach number limit. Table~\ref{tab.results.ho.ap.semi} shows this for the Taylor-Green vortex with V3 and $N = 2$: with $K_{pq}$ the density deviation and the divergence of the velocity stall at a level that does not depend on $M$, and the acoustic energy increases as $M^{-2}$.

\begin{table}[!tb]
	\centering
	\caption{Weakly compressible Taylor-Green vortex at $t_f = 0.25$ with V3 for $N = 2$, the forward-backward Euler pair and the mesh with $N_x = 20$, with the fully discrete pressure system ($\hat{\mathbb{K}}$) and with the semi-discrete one ($\mathbb{K}$): maximum density deviation and maximum discrete divergence of the velocity, and their observed orders in $M$.}
	\begin{tabular}{ccccccc}
		pressure system & $N$ & $M$ & $L^\infty(\tilde{\rho}_h - \rho_0)$ & $L^\infty(\nabla_h \cdot \mathbf{v}_h)$ & $\mathcal{O}^\infty_M(\tilde{\rho}_h)$ & $\mathcal{O}^\infty_M(\nabla_h \cdot \mathbf{v}_h)$ \\
		\hline
		fully discrete & 2 & $10^{-1}$ & $9.98 \cdot 10^{-3\phantom{0}}$ & $3.99 \cdot 10^{-3\phantom{0}}$ & - & - \\
		  &    & $10^{-2}$ & $1.00 \cdot 10^{-4\phantom{0}}$ & $3.86 \cdot 10^{-5\phantom{0}}$ & $\phantom{-}2.00$ & $\phantom{-}2.01$ \\
		  &    & $10^{-3}$ & $1.00 \cdot 10^{-6\phantom{0}}$ & $3.86 \cdot 10^{-7\phantom{0}}$ & $\phantom{-}2.00$ & $\phantom{-}2.00$ \\
		  &    & $10^{-4}$ & $1.00 \cdot 10^{-8\phantom{0}}$ & $3.86 \cdot 10^{-9\phantom{0}}$ & $\phantom{-}2.00$ & $\phantom{-}2.00$ \\
		  &    & $10^{-5}$ & $1.00 \cdot 10^{-10}$ & $3.86 \cdot 10^{-11}$ & $\phantom{-}2.00$ & $\phantom{-}2.00$ \\
		\hline
		semi-discrete & 2 & $10^{-1}$ & $9.98 \cdot 10^{-3\phantom{0}}$ & $4.02 \cdot 10^{-3\phantom{0}}$ & - & - \\
		  &    & $10^{-2}$ & $1.01 \cdot 10^{-4\phantom{0}}$ & $9.55 \cdot 10^{-5\phantom{0}}$ & $\phantom{-}2.00$ & $\phantom{-}1.62$ \\
		  &    & $10^{-3}$ & $1.00 \cdot 10^{-5\phantom{0}}$ & $7.63 \cdot 10^{-5\phantom{0}}$ & $\phantom{-}1.00$ & $\phantom{-}0.10$ \\
		  &    & $10^{-4}$ & $1.03 \cdot 10^{-5\phantom{0}}$ & $7.62 \cdot 10^{-5\phantom{0}}$ & $-0.01$ & $\phantom{-}0.00$ \\
		  &    & $10^{-5}$ & $1.03 \cdot 10^{-5\phantom{0}}$ & $7.62 \cdot 10^{-5\phantom{0}}$ & $-0.00$ & $\phantom{-}0.00$ \\
		\hline
	\end{tabular}
	\label{tab.results.ho.ap.semi}
\end{table}

The cylinder of Section~\ref{sec.results.ho.curved} is also computed for the weakly compressible Euler equations on the same mesh with isoparametric triangles at the wall, with the potential flow with $\rho' = p'_0 / c_0^2$ as initial and far-field data, the pair BPR(3,5,3) and the time step of the velocity, up to $t_f = 2$ for $M = 10^{-1}, \ldots, 10^{-5}$. Also here the density deviation and the divergence of the velocity decrease as $M^2$ on a fixed mesh with a fixed time step, see Table~\ref{tab.results.ho.ap.cylinder}. All four schemes presented in this paper are therefore asymptotic preserving (AP).

\begin{table}[!tb]
	\centering
	\caption{Weakly compressible flow around the unit cylinder at $t_f = 2$ with the pair BPR(3,5,3) and isoparametric triangles at the wall: maximum density deviation and maximum discrete divergence of the velocity at the nodes without Dirichlet condition, and their observed orders in $M$.}
	\begin{tabular}{ccccccc}
		variant & $N$ & $M$ & $L^\infty(\tilde{\rho}_h - \rho_0)$ & $L^\infty(\nabla_h \cdot \mathbf{v}_h)$ & $\mathcal{O}^\infty_M(\tilde{\rho}_h)$ & $\mathcal{O}^\infty_M(\nabla_h \cdot \mathbf{v}_h)$ \\
		\hline
		V1 & 2 & $10^{-1}$ & $1.51 \cdot 10^{-2\phantom{0}}$ & $3.15 \cdot 10^{-2\phantom{0}}$ & - & - \\
		  &    & $10^{-2}$ & $1.50 \cdot 10^{-4\phantom{0}}$ & $3.18 \cdot 10^{-4\phantom{0}}$ & $2.00$ & $2.00$ \\
		  &    & $10^{-3}$ & $1.50 \cdot 10^{-6\phantom{0}}$ & $3.25 \cdot 10^{-6\phantom{0}}$ & $2.00$ & $1.99$ \\
		  &    & $10^{-4}$ & $1.50 \cdot 10^{-8\phantom{0}}$ & $3.25 \cdot 10^{-8\phantom{0}}$ & $2.00$ & $2.00$ \\
		  &    & $10^{-5}$ & $1.50 \cdot 10^{-10}$ & $3.25 \cdot 10^{-10}$ & $2.00$ & $2.00$ \\
		\cline{2-7}
		  & 3 & $10^{-1}$ & $1.51 \cdot 10^{-2\phantom{0}}$ & $3.13 \cdot 10^{-2\phantom{0}}$ & - & - \\
		  &    & $10^{-2}$ & $1.50 \cdot 10^{-4\phantom{0}}$ & $3.02 \cdot 10^{-4\phantom{0}}$ & $2.00$ & $2.02$ \\
		  &    & $10^{-3}$ & $1.50 \cdot 10^{-6\phantom{0}}$ & $3.09 \cdot 10^{-6\phantom{0}}$ & $2.00$ & $1.99$ \\
		  &    & $10^{-4}$ & $1.50 \cdot 10^{-8\phantom{0}}$ & $3.09 \cdot 10^{-8\phantom{0}}$ & $2.00$ & $2.00$ \\
		  &    & $10^{-5}$ & $1.50 \cdot 10^{-10}$ & $3.09 \cdot 10^{-10}$ & $2.00$ & $2.00$ \\
		\hline
		V2 & 2 & $10^{-1}$ & $1.51 \cdot 10^{-2\phantom{0}}$ & $3.14 \cdot 10^{-2\phantom{0}}$ & - & - \\
		  &    & $10^{-2}$ & $1.50 \cdot 10^{-4\phantom{0}}$ & $3.21 \cdot 10^{-4\phantom{0}}$ & $2.00$ & $1.99$ \\
		  &    & $10^{-3}$ & $1.50 \cdot 10^{-6\phantom{0}}$ & $3.24 \cdot 10^{-6\phantom{0}}$ & $2.00$ & $1.99$ \\
		  &    & $10^{-4}$ & $1.50 \cdot 10^{-8\phantom{0}}$ & $3.24 \cdot 10^{-8\phantom{0}}$ & $2.00$ & $2.00$ \\
		  &    & $10^{-5}$ & $1.50 \cdot 10^{-10}$ & $3.25 \cdot 10^{-10}$ & $2.00$ & $2.00$ \\
		\cline{2-7}
		  & 3 & $10^{-1}$ & $1.51 \cdot 10^{-2\phantom{0}}$ & $3.18 \cdot 10^{-2\phantom{0}}$ & - & - \\
		  &    & $10^{-2}$ & $1.50 \cdot 10^{-4\phantom{0}}$ & $3.21 \cdot 10^{-4\phantom{0}}$ & $2.00$ & $2.00$ \\
		  &    & $10^{-3}$ & $1.50 \cdot 10^{-6\phantom{0}}$ & $3.22 \cdot 10^{-6\phantom{0}}$ & $2.00$ & $2.00$ \\
		  &    & $10^{-4}$ & $1.50 \cdot 10^{-8\phantom{0}}$ & $3.23 \cdot 10^{-8\phantom{0}}$ & $2.00$ & $2.00$ \\
		  &    & $10^{-5}$ & $1.50 \cdot 10^{-10}$ & $3.34 \cdot 10^{-10}$ & $2.00$ & $1.99$ \\
		\hline
		V3 & 2 & $10^{-1}$ & $1.51 \cdot 10^{-2\phantom{0}}$ & $3.16 \cdot 10^{-2\phantom{0}}$ & - & - \\
		  &    & $10^{-2}$ & $1.50 \cdot 10^{-4\phantom{0}}$ & $3.20 \cdot 10^{-4\phantom{0}}$ & $2.00$ & $1.99$ \\
		  &    & $10^{-3}$ & $1.50 \cdot 10^{-6\phantom{0}}$ & $3.23 \cdot 10^{-6\phantom{0}}$ & $2.00$ & $2.00$ \\
		  &    & $10^{-4}$ & $1.50 \cdot 10^{-8\phantom{0}}$ & $3.23 \cdot 10^{-8\phantom{0}}$ & $2.00$ & $2.00$ \\
		  &    & $10^{-5}$ & $1.50 \cdot 10^{-10}$ & $3.23 \cdot 10^{-10}$ & $2.00$ & $2.00$ \\
		\hline
		V4 & 2 & $10^{-1}$ & $1.51 \cdot 10^{-2\phantom{0}}$ & $3.47 \cdot 10^{-2\phantom{0}}$ & - & - \\
		  &    & $10^{-2}$ & $1.50 \cdot 10^{-4\phantom{0}}$ & $3.29 \cdot 10^{-4\phantom{0}}$ & $2.00$ & $2.02$ \\
		  &    & $10^{-3}$ & $1.50 \cdot 10^{-6\phantom{0}}$ & $3.35 \cdot 10^{-6\phantom{0}}$ & $2.00$ & $1.99$ \\
		  &    & $10^{-4}$ & $1.50 \cdot 10^{-8\phantom{0}}$ & $3.35 \cdot 10^{-8\phantom{0}}$ & $2.00$ & $2.00$ \\
		  &    & $10^{-5}$ & $1.50 \cdot 10^{-10}$ & $3.35 \cdot 10^{-10}$ & $2.00$ & $2.00$ \\
		\hline
	\end{tabular}
	\label{tab.results.ho.ap.cylinder}
\end{table}

\subsection{Circular explosion problem}
\label{sec.results.ho.explosion}

The circular explosion problem, see e.g.~\cite{torobook,liska2003comparison}, tests the weakly compressible schemes on a flow with a shock. We use the isothermal Riemann problem of~\cite{BernardelliGaburroDumbser2026} in a radially symmetric set-up: on $\Omega = [-1, 1]^2$ with periodic boundaries the fluid is initially at rest (the initial momentum is zero) with the density
\begin{equation}
	\rho(\mathbf{x}, 0) = \rho_R + \frac{1}{2} \left( \rho_L - \rho_R \right) \left( 1 - \textnormal{erf}\left( \frac{r - r_0}{\delta} \right) \right), \qquad r = |\mathbf{x}|,
	\label{eqn.results.explosion}
\end{equation}
with $\rho_L = 1$, $\rho_R = 0.125$, $r_0 = \frac{1}{2}$ and the width $\delta = 0.05$ of the smoothed jump, and with the isothermal equation of state with $c_0 = 1$ and $\rho_0 = 1$. This flow is not of the low Mach number type: a rarefaction wave travels towards the centre and a shock moves outwards. The reference solution is the numerical solution of the equivalent radially symmetric 1D equations $\partial_t \rho + \partial_r (\rho u) = - \rho u / r$, $\partial_t (\rho u) + \partial_r (\rho u^2 + c_0^2 \rho) = - \rho u^2 / r$ with the same initial data, solved on a fine mesh of $4000$ cells in $0 < r < 1$ with a classical second order MUSCL-Hancock finite volume scheme, see \cite{torobook}.

As in~\cite{TavelliDumbser2017}, the shock is captured by artificial viscosity, which, however, is switched on here by the \textit{a priori} oscillation-eliminating (OE) sensor of~\cite{AbgrallLiuDg} instead of the \textit{a posteriori} detection used in the first reference. This sensor was devised for the PAMPA scheme, an active flux type method~\cite{AbgrallBoscheriLiu2026,AbgrallLiuOeffner2026}, and is used here as in~\cite{AbgrallDumbserMaireZampa2026}, in the same form for all four variants. Every scalar component $q$ of the density deviation and of the momentum receives the diffusion term $\nabla \cdot ( \epsilon \nabla q )$, which is treated implicitly in every stage of the IMEX scheme: in the stages with $a_{ii} > 0$, the predictions~\eqref{eqn.imex.wce.pred} are replaced, before the pressure system~\eqref{eqn.imex.wce} is solved, by the solutions $q^{(i)}$ of
\begin{equation}
	\left( \mathbb{M}_q + a_{ii} \Delta t \, \mathbb{A}_\epsilon \right) q^{(i)} = \mathbb{M}_q \, \hat{q}^{(i)},
	\label{eqn.results.explosion.av}
\end{equation}
where $\mathbb{M}_q$ is the mass matrix of the space of $q$, and the rates $( q^{(i)} - \hat{q}^{(i)} ) / ( a_{ii} \Delta t )$ enter the predictions of the following stages $k > i$ with the coefficients $a_{ki}$, as the other implicit terms; the first stage, with $a_{11} = 0$, contributes the rate $- \mathbb{M}_q^{-1} \mathbb{A}_\epsilon \, q^n$. For the fields in $\mathcal{W}_h^{N+1}$, i.e. the density of V1, V2 and V3 and the state momentum of V2, $\mathbb{A}_\epsilon$ is the stiffness matrix $\int_\Omega \epsilon_h \nabla \psi_p \cdot \nabla \psi_q \, d\mathbf{x}$, while for the DG fields, i.e. the momentum of V1, the dual momentum of V3 and V4 and the density of V4, it is the compatible Laplacian of~\cite{AbgrallDumbserMaireZampa2026} in symmetric form, which is defined by
\begin{equation}
	w^\top \mathbb{A}_\epsilon \, q = \int\limits_\Omega \epsilon_h \, \mathbf{g}_h(w) \cdot \mathbf{g}_h(q) \, d\mathbf{x}, \qquad
	M_{pq} \, \mathbf{g}_q(q) = - \int\limits_\Omega q_h \nabla \psi_p \, d\mathbf{x},
	\label{eqn.results.explosion.lap}
\end{equation}
with the discrete gradient $\mathbf{g}_h(q) = \psi_p \, \mathbf{g}_p(q) \in \mathcal{W}_h^{N+1}$ of the DG function $q_h$, defined like the discrete divergence $\nabla_h \cdot \mathbf{m}_h$ of Section~\ref{sec.ho.wce.v2}; the integral is computed on the triangles in $\mathcal{U}_h^N$ and on the sub-triangles of the dual cells in $\mathcal{V}_h^N$. Since $\mathbb{A}_\epsilon$ is symmetric and positive semidefinite and contains the constants in its kernel, the artificial viscosity conserves the total mass and momentum, and no solve of~\eqref{eqn.results.explosion.av} increases the norm of $q$ induced by $\mathbb{M}_q$, hence neither the acoustic energy~\eqref{eqn.ho.wce.acenergy}. The viscosity $\epsilon_h = \max( 0, \psi_p \epsilon_p )$ is computed once per time step from the state at $t^n$, with
\begin{equation}
	\epsilon_p = \frac{2 \, \chi_p \, h_p \, a_p}{2N+1},
	\label{eqn.results.explosion.eps}
\end{equation}
where $\chi_p$ and $a_p$ are the maxima of the indicator $\chi_T$ and of the largest signal speed $a_T = \max ( |\mathbf{v}| + c_0 )$ at the quadrature points, and $h_p$ is the minimum of twice the distance between the barycentre and the edge midpoints, over the triangles $T$ that share the node $p$; the coefficient is four times that of~\cite{AbgrallDumbserMaireZampa2026}. The indicator is the OE sensor of~\cite{AbgrallLiuDg}, evaluated in all variants for the $L^2$ projections onto $\mathcal{U}_h^N$ of the density deviation and of the momentum,
\begin{equation}
	\chi_T = 1 - \exp\left( - \sum_{e \subset \partial T} \frac{\alpha_e \, (2N+1) \Delta t}{\ell_{e,T}} \, \sigma_{e,T} \right), \qquad
	\sigma_{e,T} = \max_k \frac{1}{A_k} \sum_{\kappa=0}^{N} \ell_{e,T}^{\kappa} \sum_{|\beta| = \kappa} \frac{1}{|e|} \int\limits_e \left| [\![ \partial^\beta u_k ]\!] \right| ds,
	\label{eqn.results.explosion.oe}
\end{equation}
with $\ell_{e,T} = 2 |T| / |e|$, the largest signal speed $\alpha_e$ of the two traces on the edge $e$, the jumps $[\![ \partial^\beta u_k ]\!]$ of all derivatives up to the order $N$ of the components $u_k$, i.e. of the density deviation and of the normal and tangential components $\mathbf{m} \cdot \mathbf{n}_e$, $\mathbf{m} \cdot \mathbf{t}_e$ of the momentum, and the amplitude $A_k$ of $u_k$, i.e. the maximum of $|u_k - \bar{u}_k|$ over all degrees of freedom with the mean value $\bar{u}_k$ over $\Omega$, which is common to the two momentum components. Unlike in~\cite{AbgrallLiuDg}, the sum over the edges in~\eqref{eqn.results.explosion.oe} is not divided by the number of edges of $T$.

\begin{figure}[!tbp]
	\centering
	\begin{minipage}{0.33\textwidth}
		\centering
		\includegraphics[width=\textwidth,trim=90 80 80 32,clip]{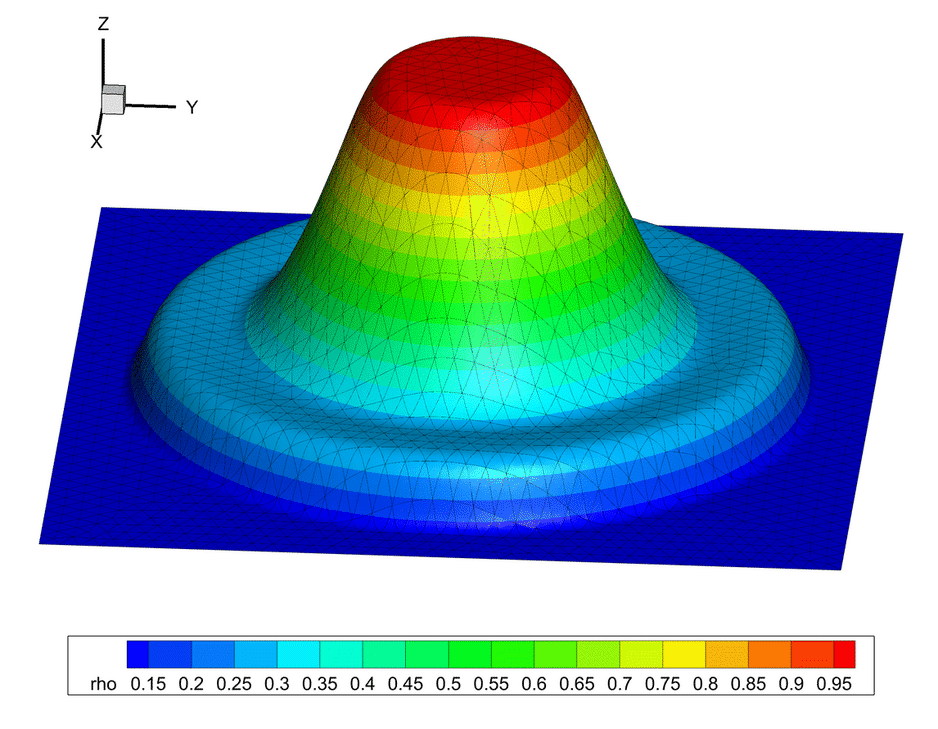}
	\end{minipage}
	\hfill
	\begin{minipage}{0.26\textwidth}
		\centering
		\includegraphics[width=\textwidth,trim=40 12 535 265,clip]{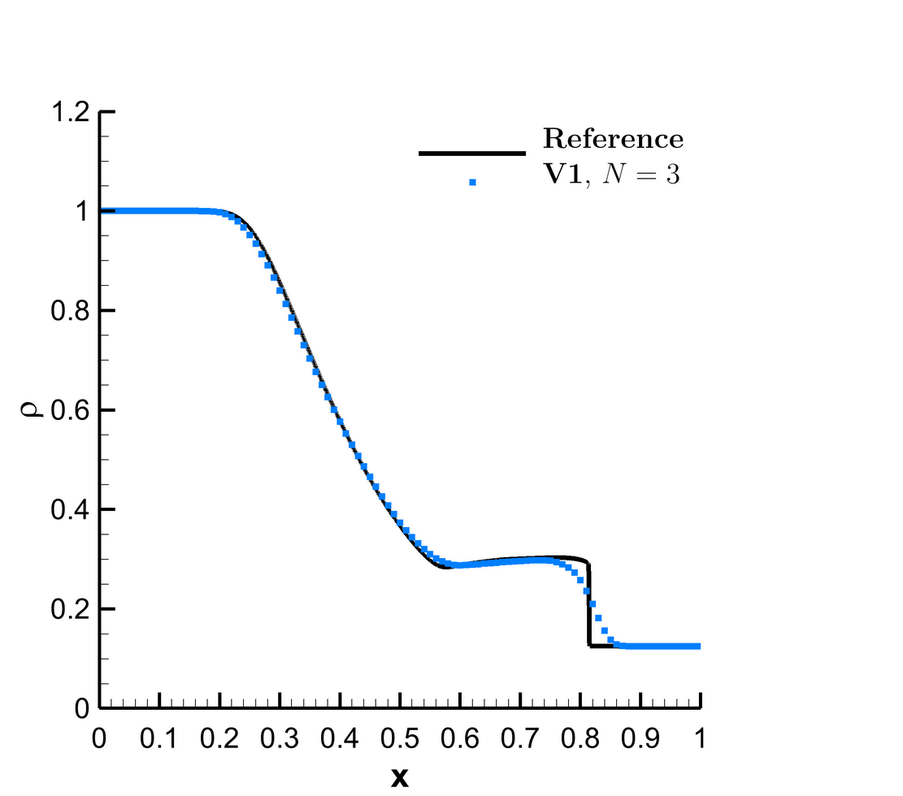}
	\end{minipage}
	\hfill
	\begin{minipage}{0.26\textwidth}
		\centering
		\includegraphics[width=\textwidth,trim=40 12 535 265,clip]{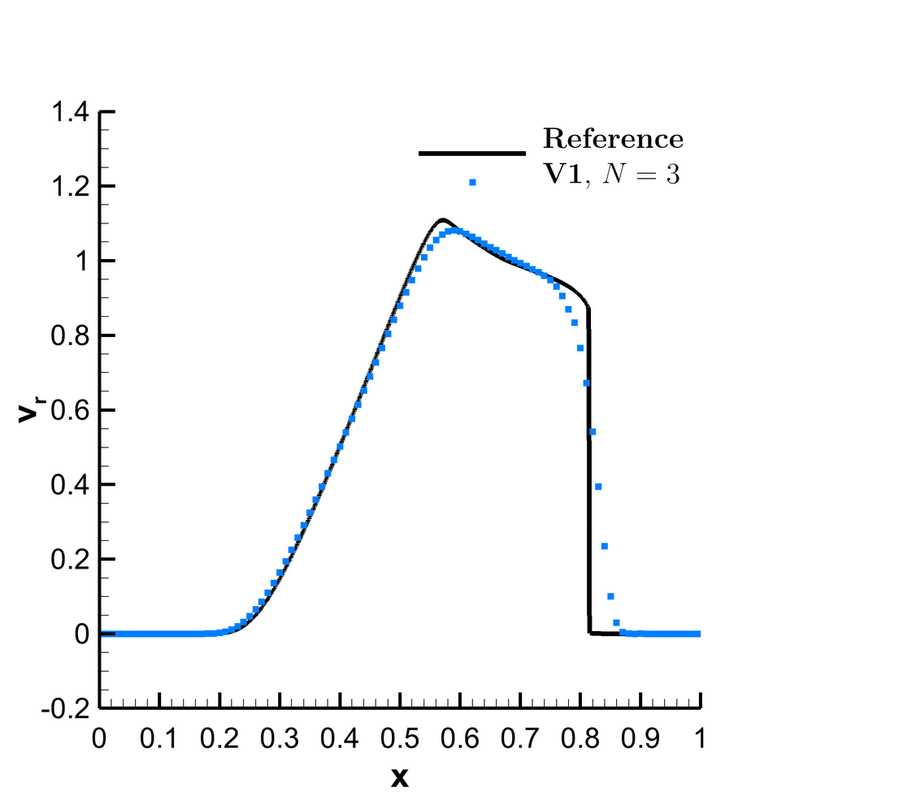}
	\end{minipage}
	\\[1mm]
	\begin{minipage}{0.33\textwidth}
		\centering
		\includegraphics[width=\textwidth,trim=90 80 80 32,clip]{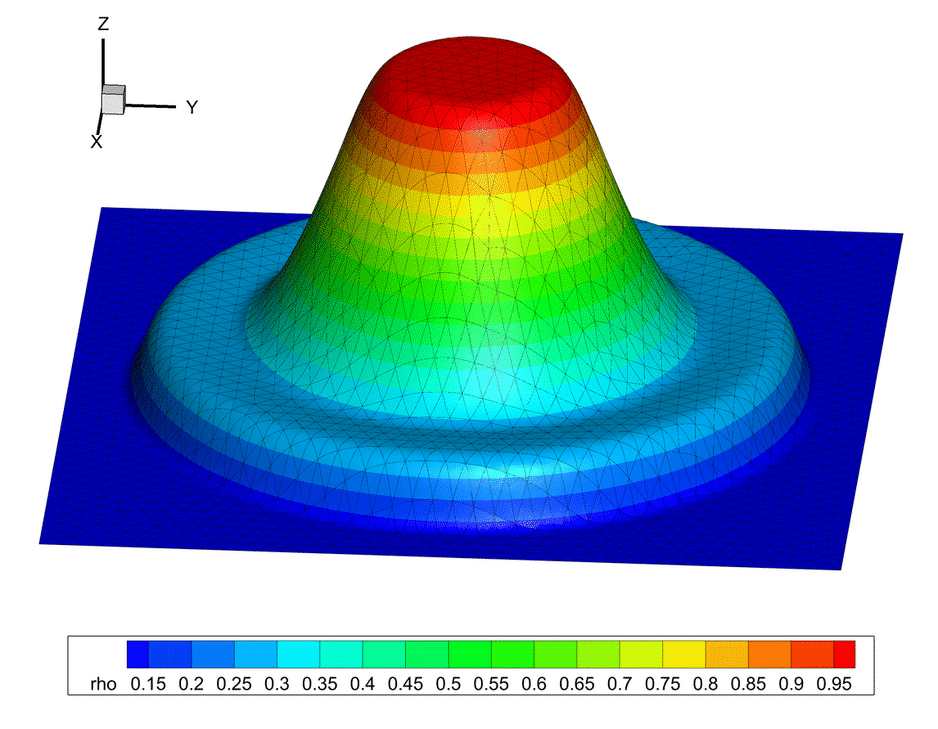}
	\end{minipage}
	\hfill
	\begin{minipage}{0.26\textwidth}
		\centering
		\includegraphics[width=\textwidth,trim=40 12 535 265,clip]{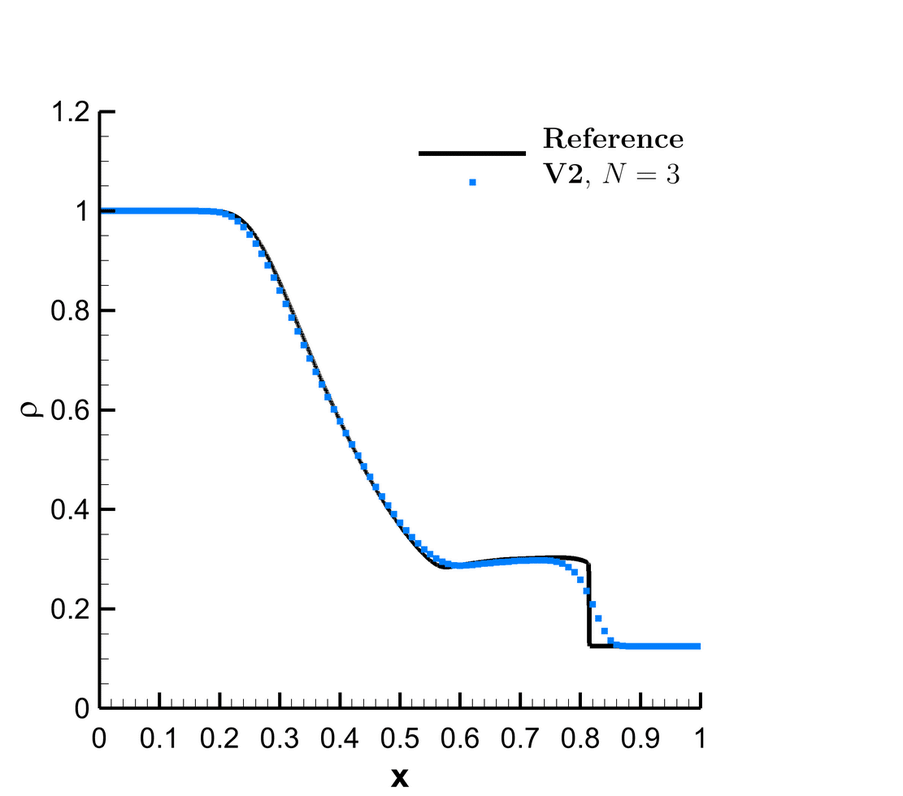}
	\end{minipage}
	\hfill
	\begin{minipage}{0.26\textwidth}
		\centering
		\includegraphics[width=\textwidth,trim=40 12 535 265,clip]{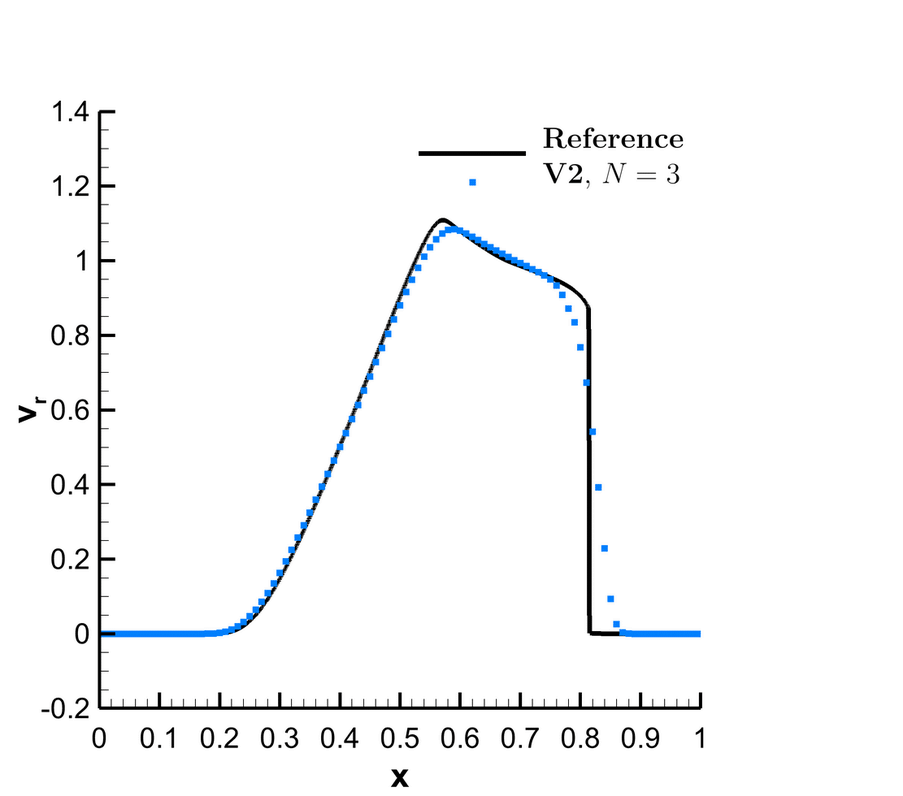}
	\end{minipage}
	\\[1mm]
	\begin{minipage}{0.33\textwidth}
		\centering
		\includegraphics[width=\textwidth,trim=90 80 80 32,clip]{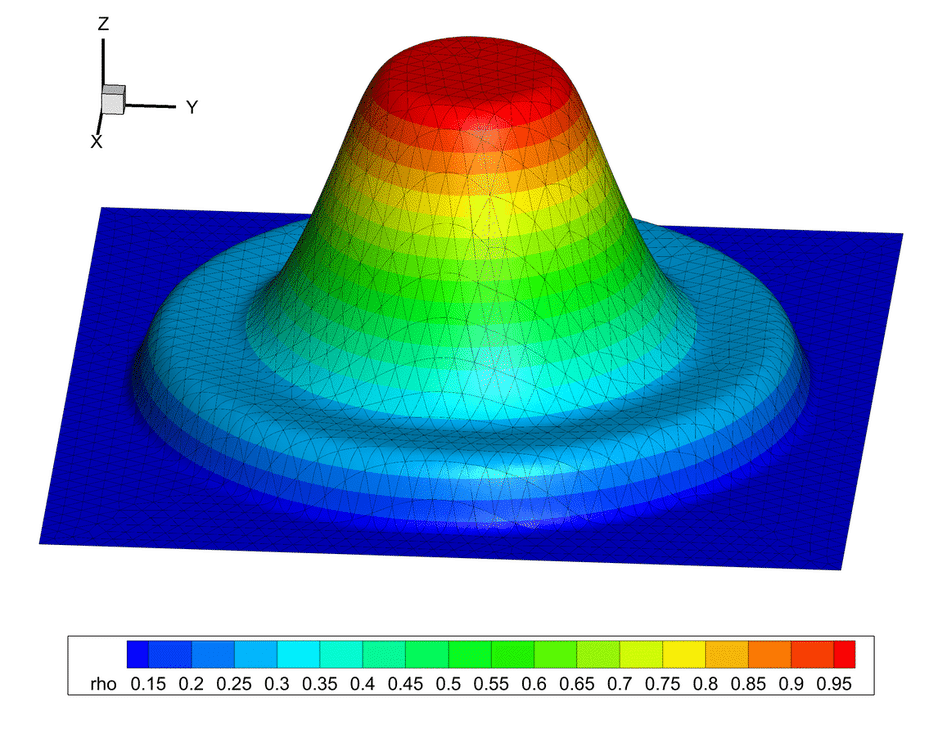}
	\end{minipage}
	\hfill
	\begin{minipage}{0.26\textwidth}
		\centering
		\includegraphics[width=\textwidth,trim=40 12 535 265,clip]{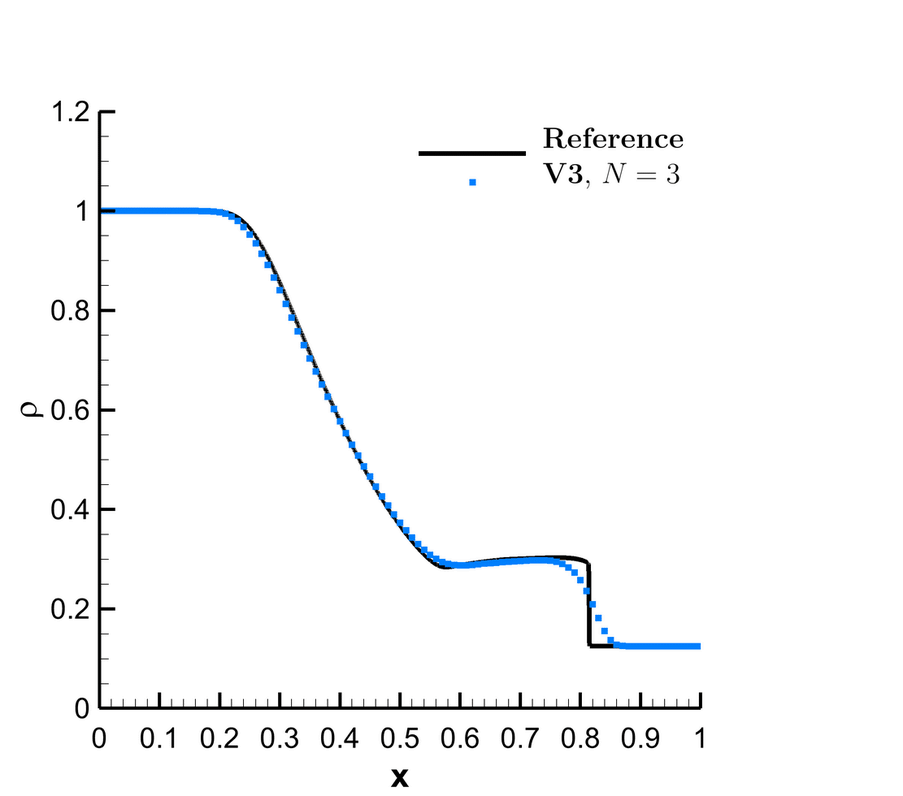}
	\end{minipage}
	\hfill
	\begin{minipage}{0.26\textwidth}
		\centering
		\includegraphics[width=\textwidth,trim=40 12 535 265,clip]{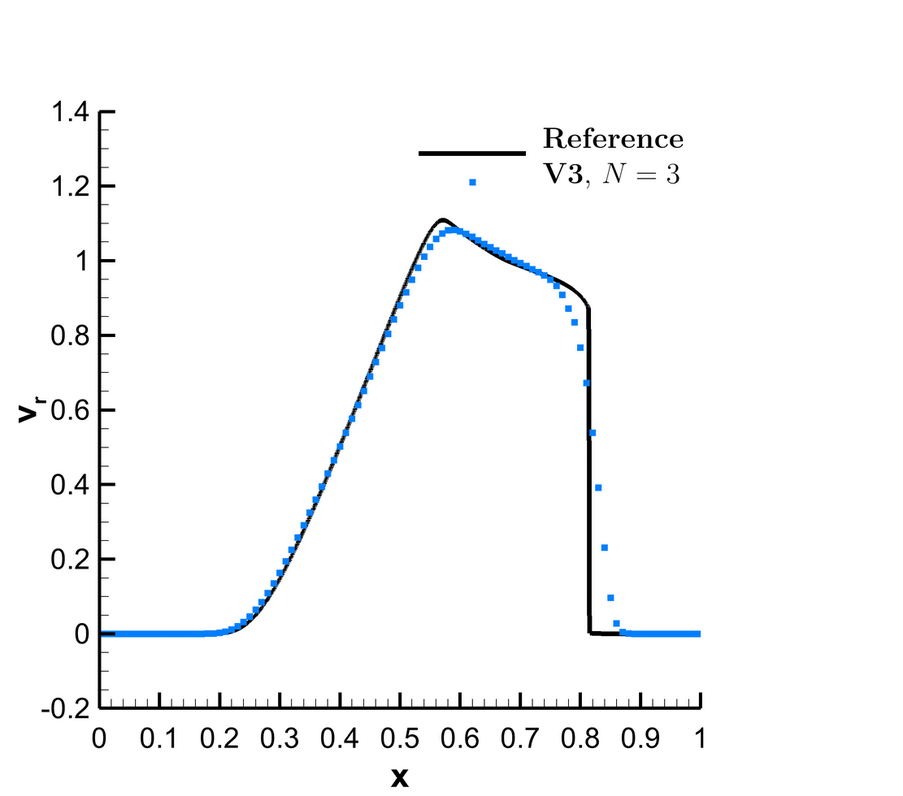}
	\end{minipage}
	\\[1mm]
	\begin{minipage}{0.33\textwidth}
		\centering
		\includegraphics[width=\textwidth,trim=90 80 80 32,clip]{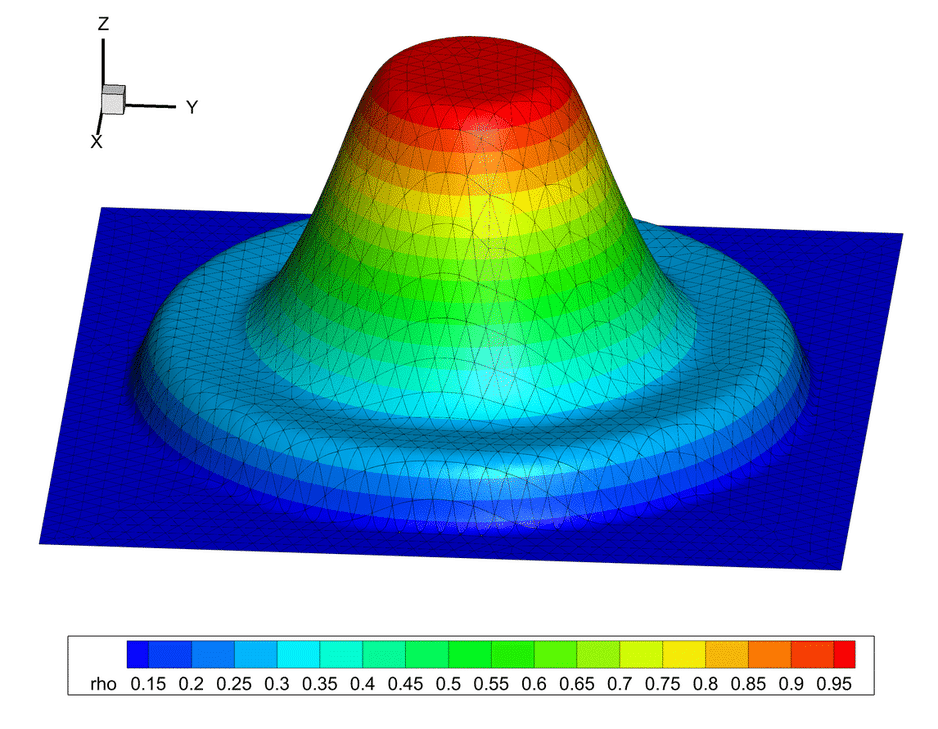}
	\end{minipage}
	\hfill
	\begin{minipage}{0.26\textwidth}
		\centering
		\includegraphics[width=\textwidth,trim=40 12 535 265,clip]{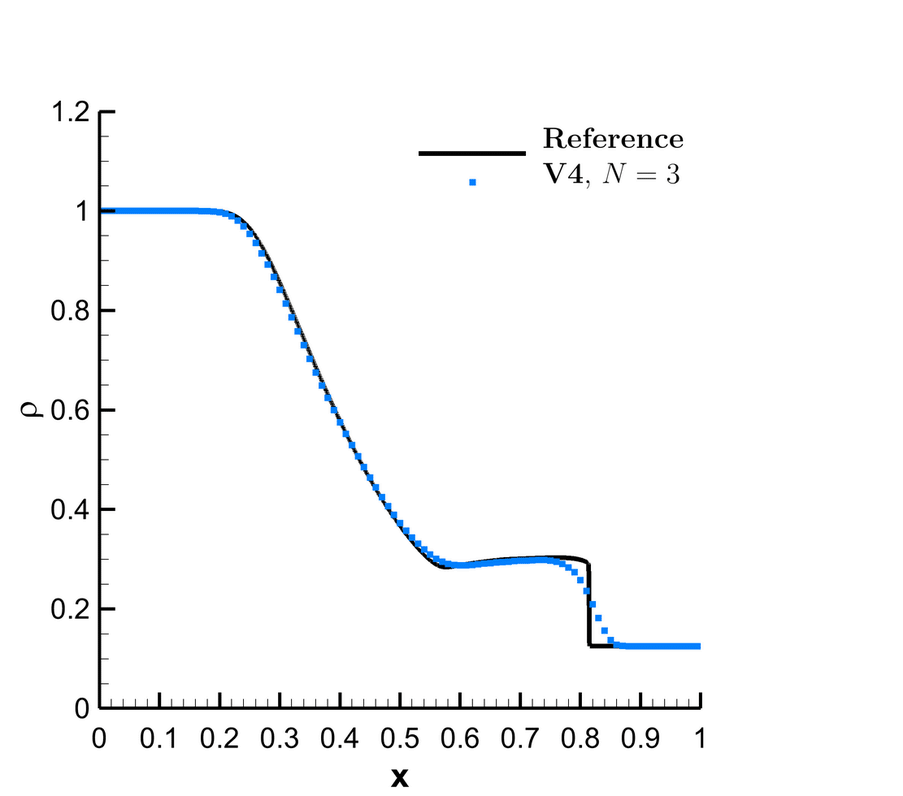}
	\end{minipage}
	\hfill
	\begin{minipage}{0.26\textwidth}
		\centering
		\includegraphics[width=\textwidth,trim=40 12 535 265,clip]{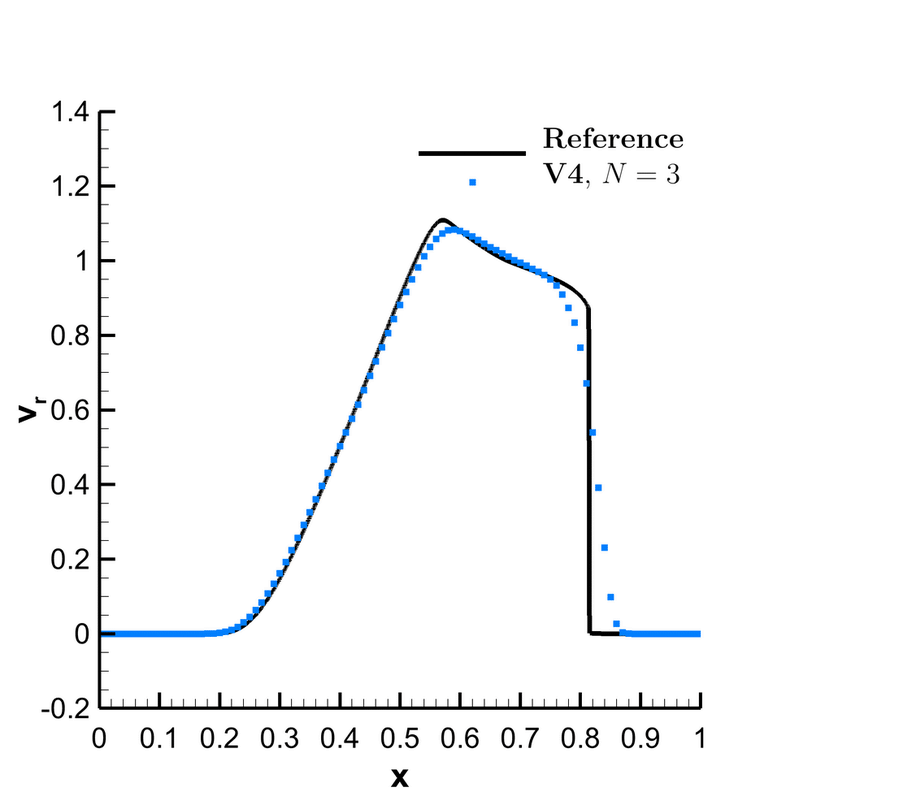}
	\end{minipage}
	\caption{Circular explosion problem for the weakly compressible Euler equations with $c_0 = 1$ at $t_f = 0.2$, $N = 3$ on the mesh with $N_x = 40$, pair BPR(3,5,3), artificial viscosity with the OE sensor, V1 to V4 from top to bottom. Left: density $\rho$ as a surface over the $x$-$y$ plane, coloured by $\rho$, with the element mesh. Centre and right: density $\rho$ and radial velocity $v_r$ along the positive $x$ axis, numerical solution (symbols, spacing $0.01$) and reference solution (line).}
	\label{fig.results.ho.explosion}
\end{figure}

We use $N = 3$ on the mesh with $N_x = 40$ ($3608$ triangles, edge length about $0.05$), the pair BPR(3,5,3) and the time step of Section~\ref{sec.results.ho} up to $t_f = 0.2$. The density at $t_f$ as a surface over the $x$-$y$ plane with the mesh, and the density and the radial velocity $v_r = \mathbf{m} \cdot \mathbf{x} / ( \rho \, r )$ along the positive $x$ axis, compared with the reference solution, are depicted in Figure~\ref{fig.results.ho.explosion}. All four variants capture the rarefaction and the shock properly and the four solutions agree closely with each other and with the reference solution.

\subsection{Incompressible MHD vortex}
\label{sec.results.ho.mhd}

\begin{figure}[!tb]
	\centering
	\begin{minipage}{0.245\textwidth}
		\centering
		\includegraphics[width=\textwidth,trim=10 12 40 185,clip]{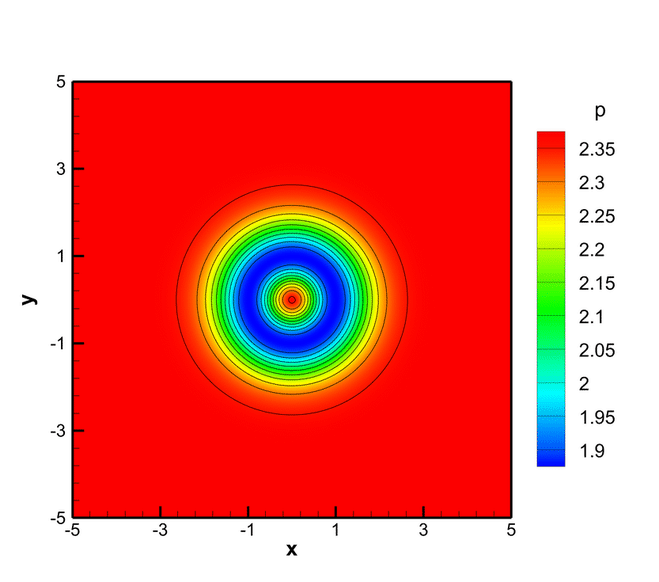}
	\end{minipage}
	\hfill
	\begin{minipage}{0.245\textwidth}
		\centering
		\includegraphics[width=\textwidth,trim=10 12 40 185,clip]{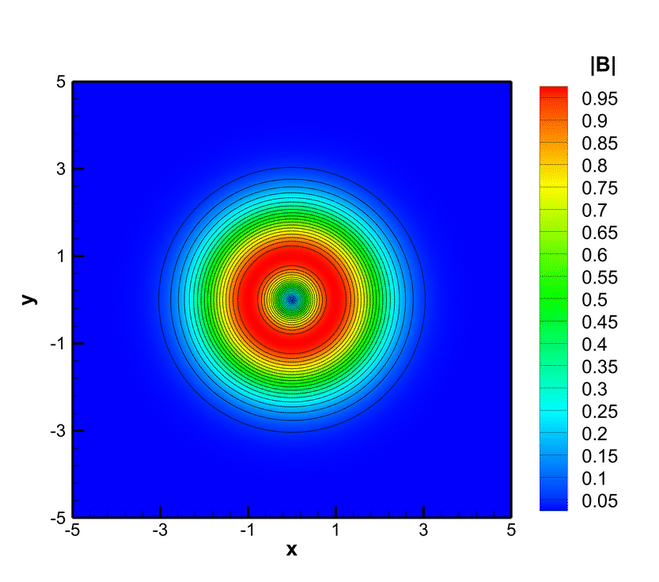}
	\end{minipage}
	\hfill
	\begin{minipage}{0.245\textwidth}
		\centering
		\includegraphics[width=\textwidth,trim=10 12 40 185,clip]{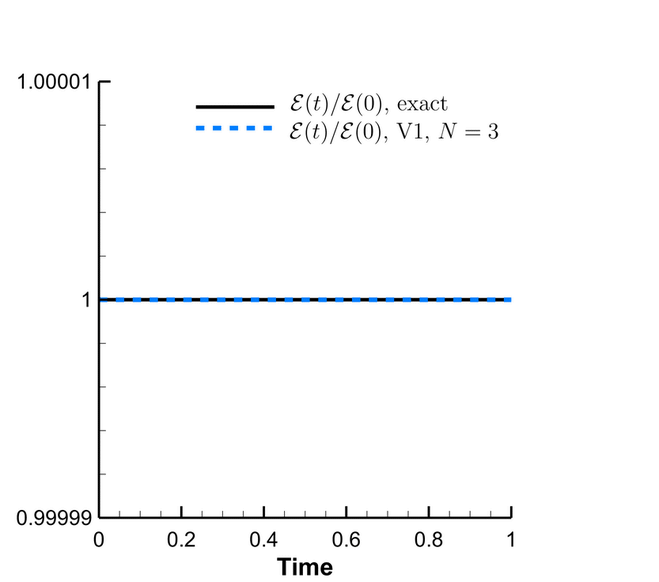}
	\end{minipage}
	\hfill
	\begin{minipage}{0.245\textwidth}
		\centering
		\includegraphics[width=\textwidth,trim=10 12 40 185,clip]{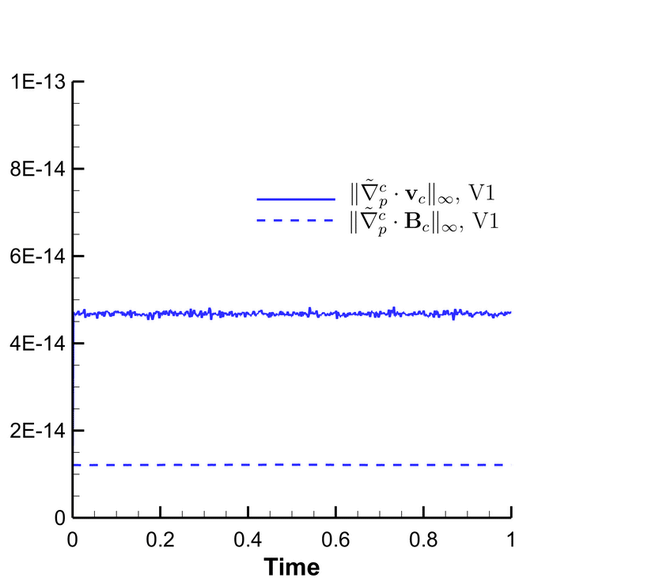}
	\end{minipage}
	\\[1mm]
	\begin{minipage}{0.245\textwidth}
		\centering
		\includegraphics[width=\textwidth,trim=10 12 40 185,clip]{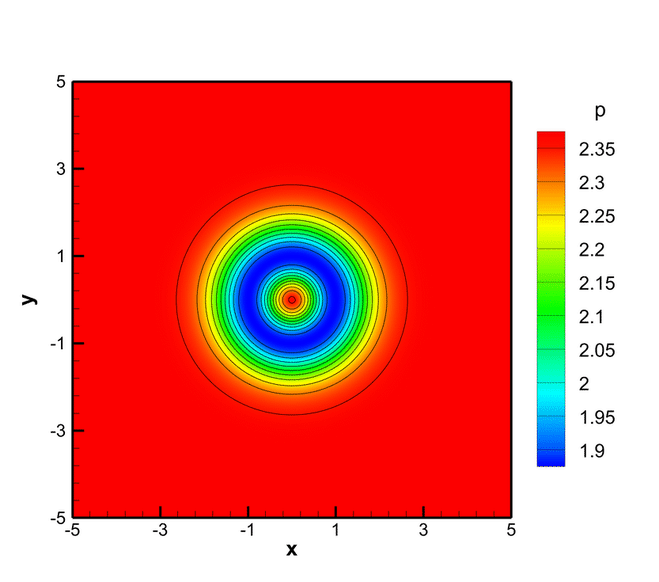}
	\end{minipage}
	\hfill
	\begin{minipage}{0.245\textwidth}
		\centering
		\includegraphics[width=\textwidth,trim=10 12 40 185,clip]{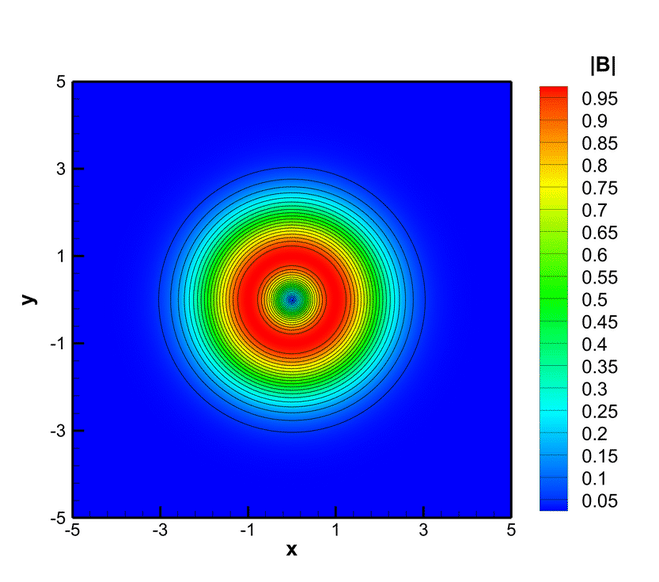}
	\end{minipage}
	\hfill
	\begin{minipage}{0.245\textwidth}
		\centering
		\includegraphics[width=\textwidth,trim=10 12 40 185,clip]{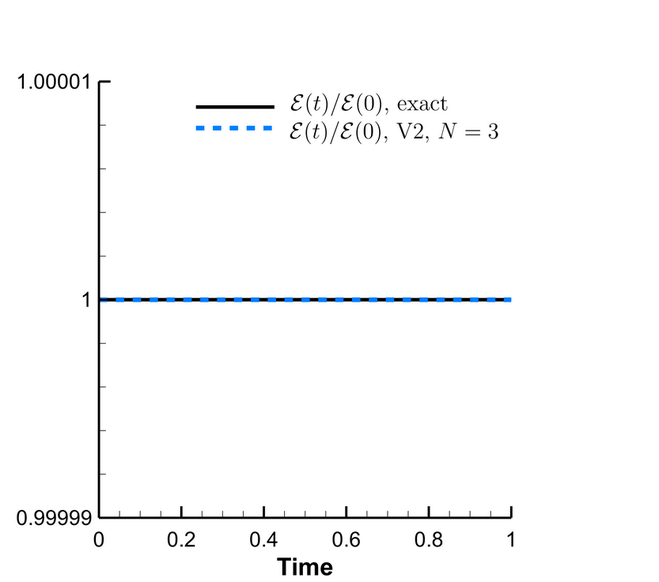}
	\end{minipage}
	\hfill
	\begin{minipage}{0.245\textwidth}
		\centering
		\includegraphics[width=\textwidth,trim=10 12 40 185,clip]{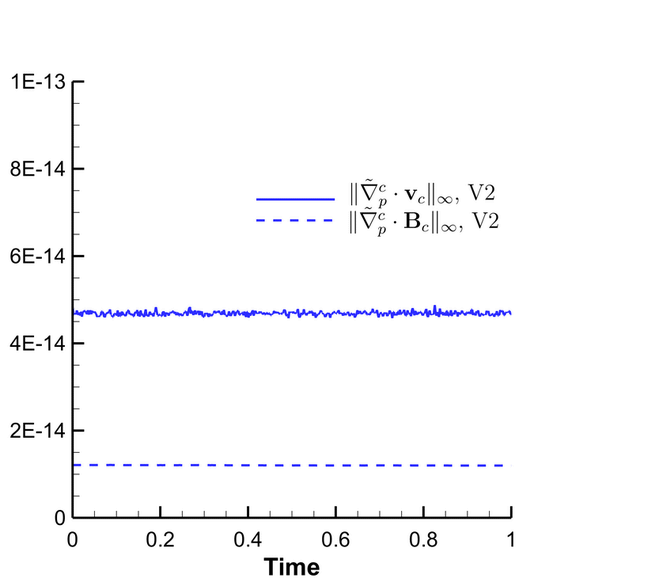}
	\end{minipage}
	\\[1mm]
	\begin{minipage}{0.245\textwidth}
		\centering
		\includegraphics[width=\textwidth,trim=10 12 40 185,clip]{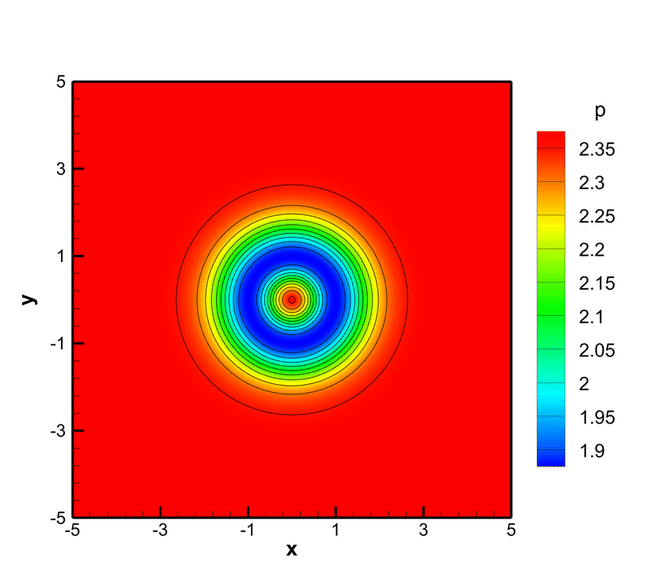}
	\end{minipage}
	\hfill
	\begin{minipage}{0.245\textwidth}
		\centering
		\includegraphics[width=\textwidth,trim=10 12 40 185,clip]{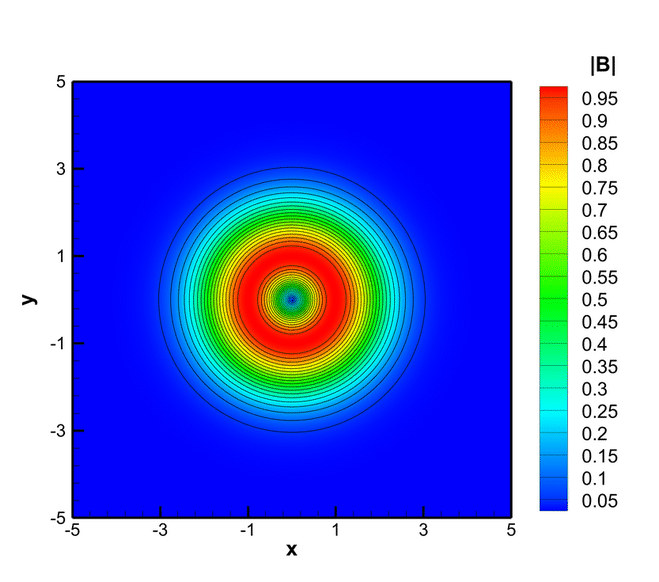}
	\end{minipage}
	\hfill
	\begin{minipage}{0.245\textwidth}
		\centering
		\includegraphics[width=\textwidth,trim=10 12 40 185,clip]{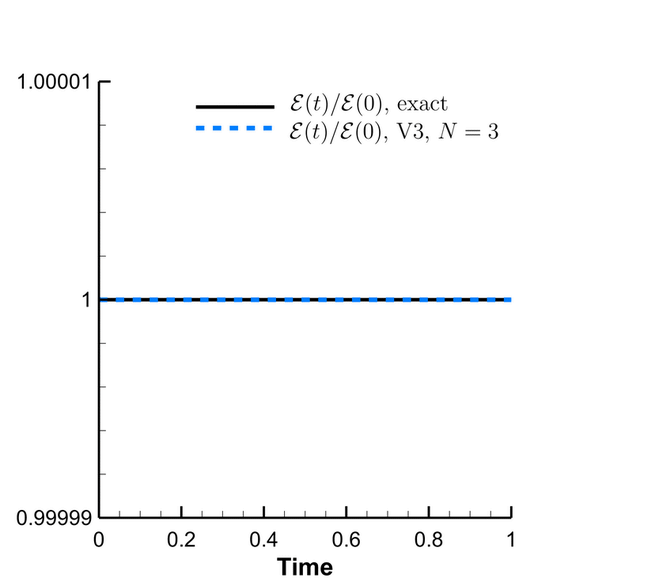}
	\end{minipage}
	\hfill
	\begin{minipage}{0.245\textwidth}
		\centering
		\includegraphics[width=\textwidth,trim=10 12 40 185,clip]{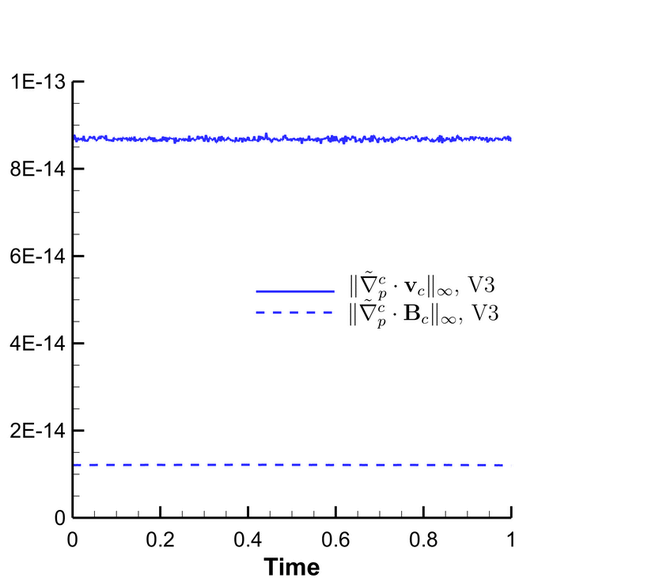}
	\end{minipage}
	\\[1mm]
	\begin{minipage}{0.245\textwidth}
		\centering
		\includegraphics[width=\textwidth,trim=10 12 40 185,clip]{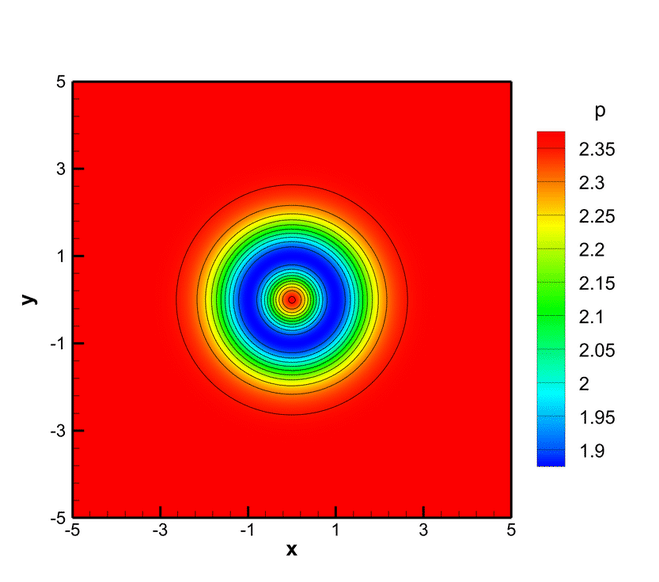}
	\end{minipage}
	\hfill
	\begin{minipage}{0.245\textwidth}
		\centering
		\includegraphics[width=\textwidth,trim=10 12 40 185,clip]{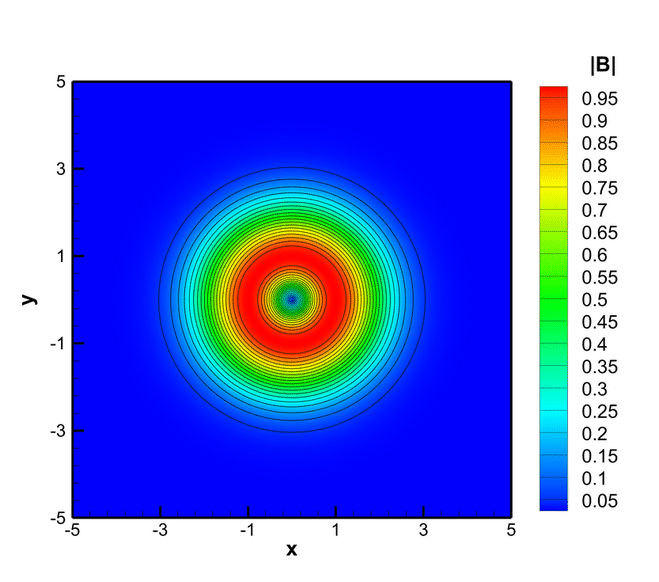}
	\end{minipage}
	\hfill
	\begin{minipage}{0.245\textwidth}
		\centering
		\includegraphics[width=\textwidth,trim=10 12 40 185,clip]{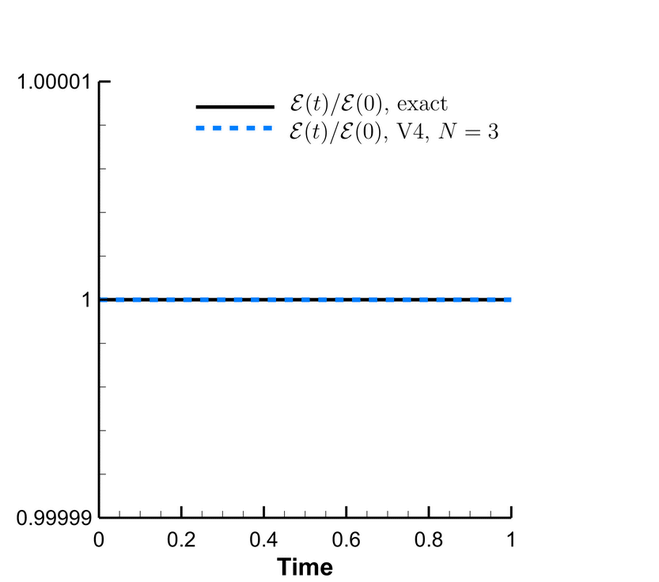}
	\end{minipage}
	\hfill
	\begin{minipage}{0.245\textwidth}
		\centering
		\includegraphics[width=\textwidth,trim=10 12 40 185,clip]{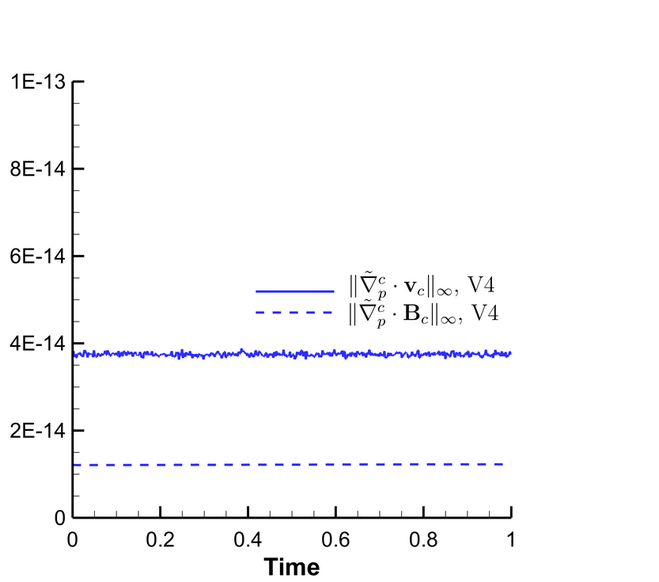}
	\end{minipage}
	\caption{MHD vortex for $N = 3$ on the mesh with $N_x = 40$, pair IMEX-SSP3(4,3,3), V1 to V4 from top to bottom. From left to right: pressure and magnitude of the magnetic field at $t = 1$; time evolution of the total energy, i.e. of the sum of the kinetic and of the magnetic energy, normalized by its initial value; time evolution of the maximum of the discrete divergence of the velocity (solid line) and of the magnetic field (dashed line). Pressure with the constant $1 + \frac{1}{2} e$ of the exact solution.}
	\label{fig.results.ho.mhd}
\end{figure}

The MHD vortex of~\cite{BernardelliGaburroDumbser2026}, see also~\cite{Balsara2004} for its compressible counterpart, is a stationary solution of the ideal incompressible MHD equations on the periodic domain $\Omega = [-5, 5]^2$ with $\rho = 1$, the velocity $\mathbf{v} = e^{\frac{1}{2}(1 - r^2)} ( -y, x, 0 )$, the vector potential $\mathbf{a} = e^{\frac{1}{2}(1 - r^2)} ( 0, 0, -1 )$, i.e. the magnetic field $\mathbf{B} = - \mathbf{v}$, and the pressure $p = 1 + \frac{1}{2} e - \frac{1}{2} r^2 e^{1 - r^2}$. We use $N = 3$ on the mesh with $N_x = 40$, the pair IMEX-SSP3(4,3,3), no resistivity and the time step $\Delta t = \textnormal{CFL} \, d_{\min} / ( (2N+1) ( 2 v_{\max} + B_{\max} / \sqrt{\rho} ) )$ with the Alfv\'en speed, up to $t_f = 1$. The initial magnetic field in $\mathcal{U}_h^N$ is computed in a compatible manner as the primary curl of the interpolation of the vector potential in $\mathcal{W}_h^{N+1}$. In all four variants the total energy does not increase in any time step, and the discrete divergences of the velocity and of the magnetic field vanish up to round-off errors, as expected, see Figure~\ref{fig.results.ho.mhd}.

\subsection{Large-amplitude Alfv\'en wave}
\label{sec.results.ho.alfven}
\begin{figure}[!tb]
	\centering
	\begin{minipage}{0.48\textwidth}
		\centering
		\includegraphics[width=\textwidth,trim=15 12 40 185,clip]{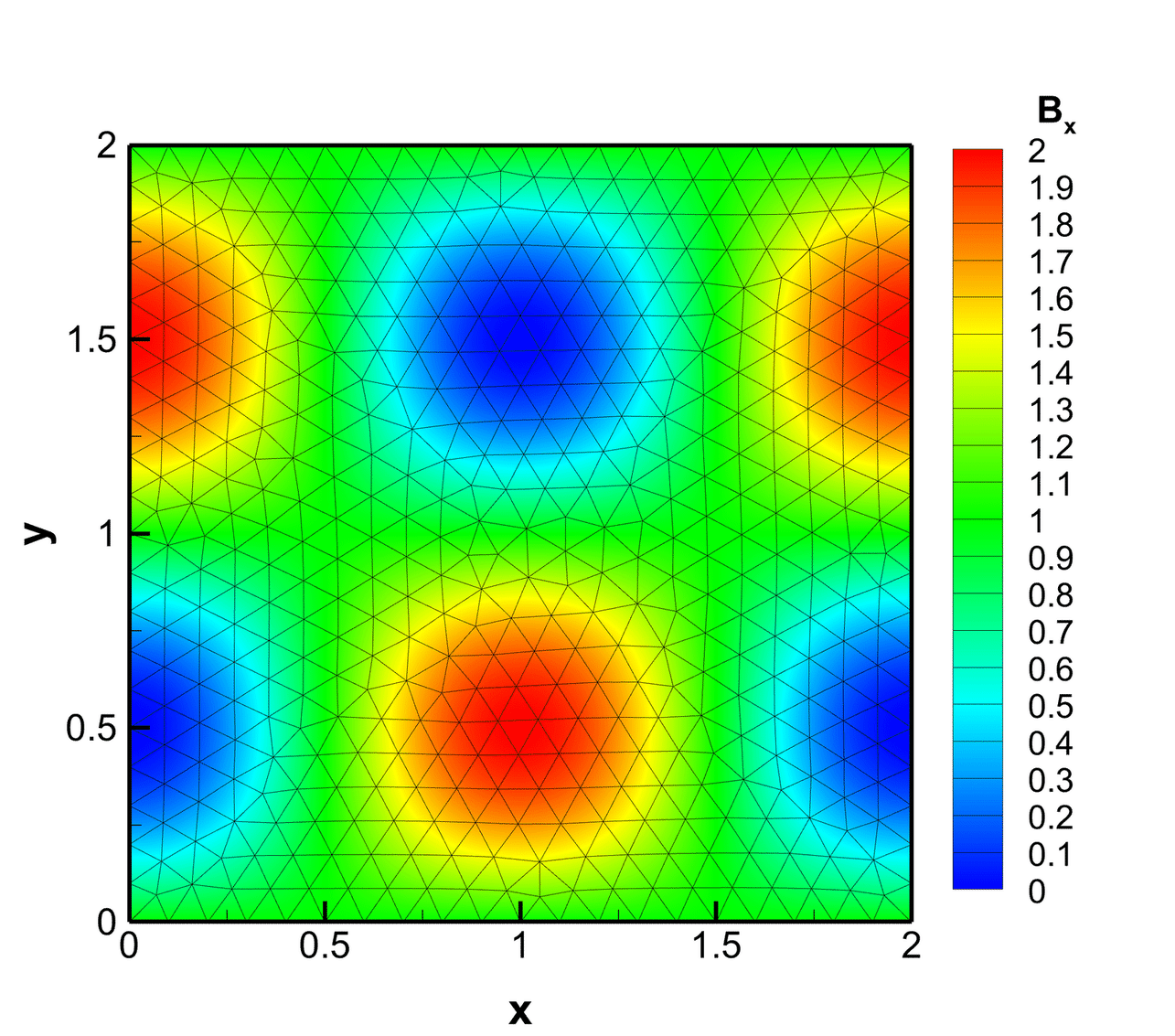}
	\end{minipage}
	\hfill
	\begin{minipage}{0.48\textwidth}
		\centering
		\includegraphics[width=\textwidth,trim=15 12 40 185,clip]{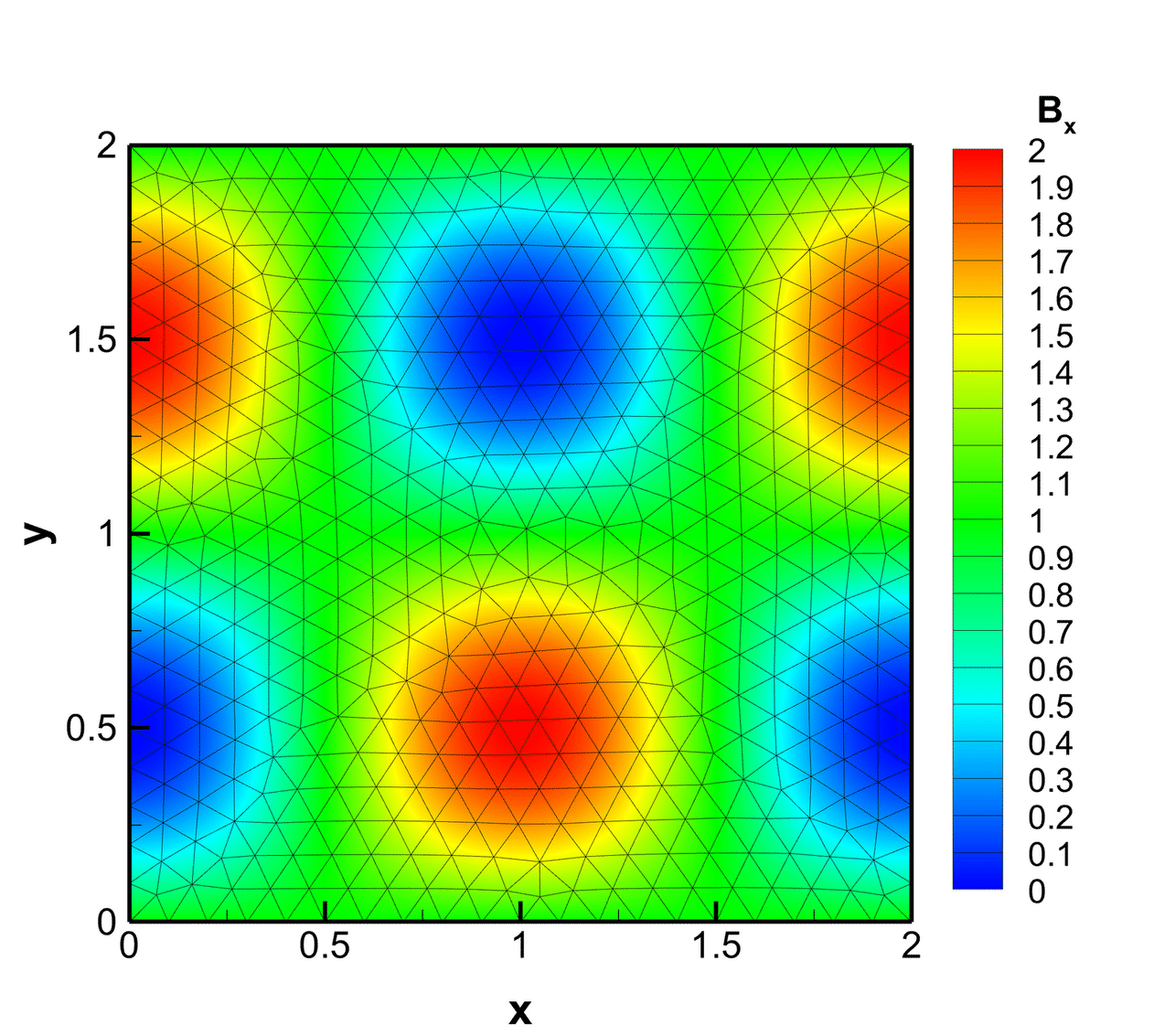}
	\end{minipage}\\[2mm]
	\begin{minipage}{0.48\textwidth}
		\centering
		\includegraphics[width=\textwidth,trim=15 12 40 185,clip]{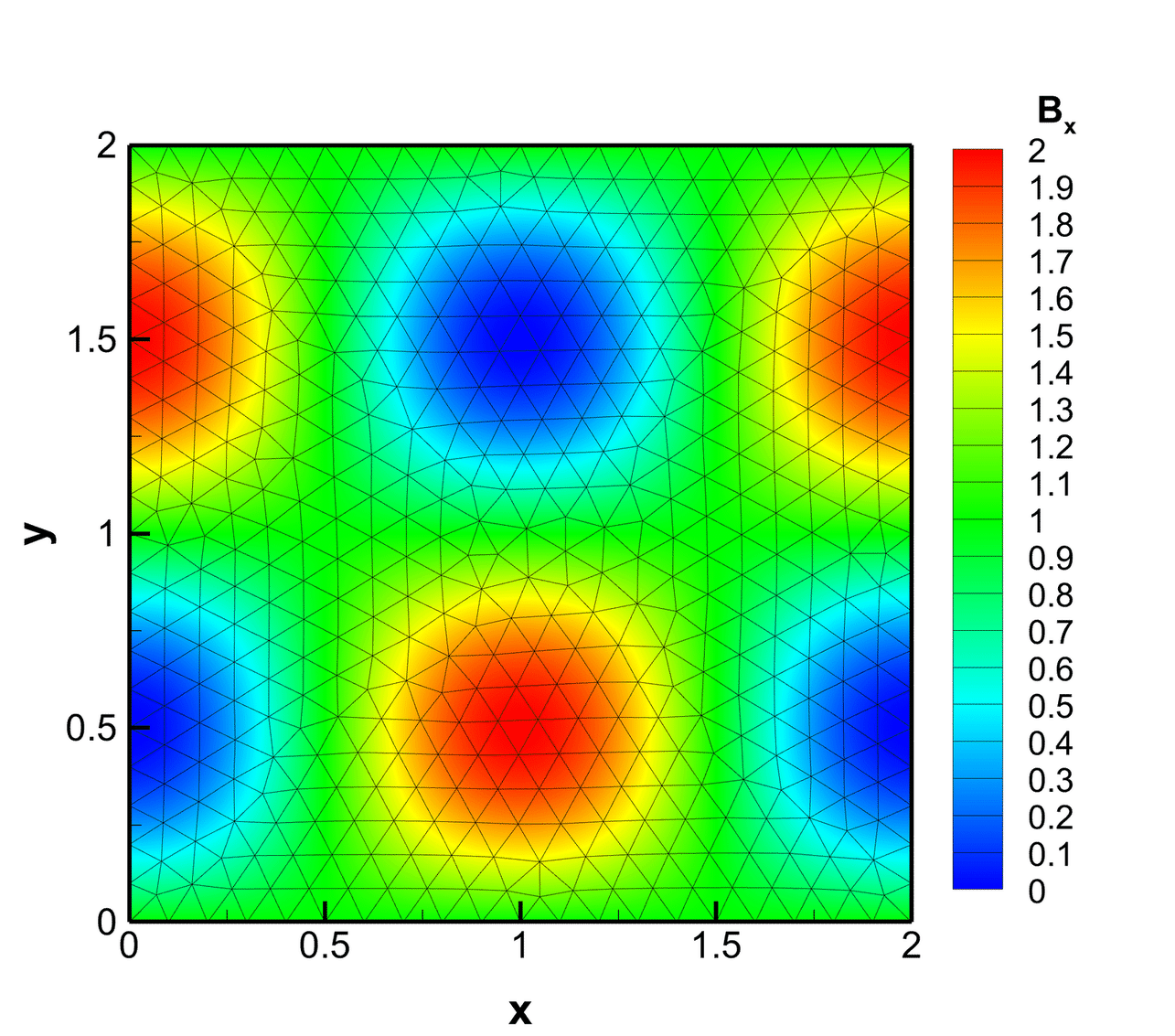}
	\end{minipage}
	\hfill
	\begin{minipage}{0.48\textwidth}
		\centering
		\includegraphics[width=\textwidth,trim=15 12 40 185,clip]{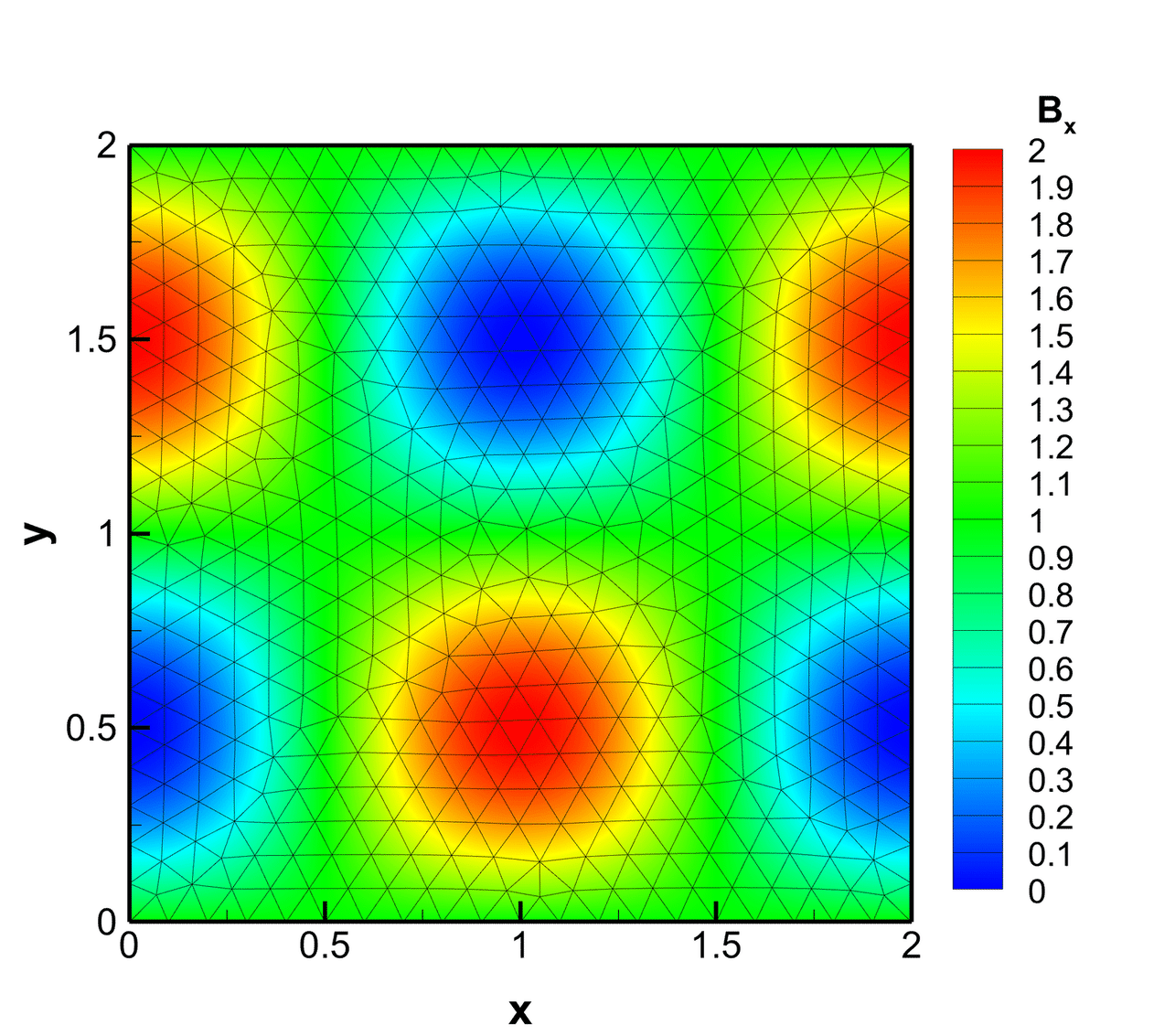}
	\end{minipage}
	\caption{Large-amplitude Alfv\'en wave for $N = 3$ on the mesh with $N_x = 20$: magnetic field component $B_x$ at $t_f = 0.5$ with the element mesh, V1 (top left), V2 (top right), V3 with the EMAC form (bottom left) and V4 (bottom right).}
	\label{fig.results.ho.alfven}
\end{figure}

Alfv\'en waves are a classical smooth test problem for MHD codes, see e.g.~\cite{Toth2000}, and for a smooth unsteady test with $\mathbf{v} \times \mathbf{B} \neq 0$ we use the following exact solution of the ideal incompressible MHD equations with $\rho = 1$: for a constant field $\mathbf{B}_0$ and a divergence-free field $\delta \mathbf{B}$, the magnetic field $\mathbf{B}(\mathbf{x}, t) = \mathbf{B}_0 + \delta \mathbf{B}(\mathbf{x} - \mathbf{B}_0 t)$ with the velocity $\mathbf{v}(\mathbf{x}, t) = - \delta \mathbf{B}(\mathbf{x} - \mathbf{B}_0 t)$ and the pressure $p = p_0 - \frac{1}{2} |\mathbf{B}|^2$ solves the equations, since $\mathbf{v} + \mathbf{B} = \mathbf{B}_0$ is constant and $\mathbf{v} - \mathbf{B}$ is transported with the velocity $\mathbf{B}_0$, while the nonlinear terms do not vanish. We take the periodic domain $\Omega = [0, 2]^2$, the background field $\mathbf{B}_0 = (1, 1, 0)$, i.e. propagation along the diagonal, and the perturbation $\delta \mathbf{B} = (\sin \pi x \cos \pi y, - \cos \pi x \sin \pi y, 0)$ of amplitude $1$, which is comparable to $|\mathbf{B}_0| = \sqrt{2}$; at the final time $t_f = 0.5$ the perturbation has been transported by $\mathbf{B}_0 t_f = (\frac{1}{2}, \frac{1}{2})$, half of the shift $(1,1)$ that maps $\delta \mathbf{B}$ onto itself. The constant background field is added to the DG magnetic field, the perturbation is the primary curl of the interpolated vector potential $\mathbf{a} = (0, 0, \frac{1}{\pi} \sin \pi x \sin \pi y)$, the initial velocity of V1 is the primary curl of the interpolated stream function $\boldsymbol{\Psi} = (0, 0, - \frac{1}{\pi} \sin \pi x \sin \pi y)$, and the computations are run without resistivity with IMEX-SSP3(4,3,3) and the time step of the MHD vortex, for V3 with $3 v_{\max}$ in place of $2 v_{\max}$. The $L^2$ errors of the magnetic field and of the velocity are reported in Tables~\ref{tab.results.ho.alfven.B} and~\ref{tab.results.ho.alfven.v}: V3 and, for $N = 1$ and $N = 3$, also V2 converge with about the design order $N+1$, and for $N = 3$ V2 is the most accurate variant, while V1 and, for $N = 1$ and $N = 3$, also V4 converge with lower orders, V1 with $N = 1$ only very slowly in the magnetic field. The discrete divergence of the magnetic field vanishes up to round-off errors. This test needs the EMAC form for V3, since with the standard form of the convective terms V3 does not converge on the finer meshes for $N = 2$ and $3$, and its total energy does not always decrease. The component $B_x$ of the magnetic field at $t_f$ is depicted in Figure~\ref{fig.results.ho.alfven}.

\begin{table}[!tb]
	\centering
	\caption{Large-amplitude Alfv\'en wave at $t_f = 0.5$, IMEX-SSP3(4,3,3), V3 with the EMAC form of the convective terms: $L^2$ errors of the magnetic field $\mathbf{B}_h$ and observed orders of convergence $\mathcal{O}$.}
	\setlength{\tabcolsep}{3pt}
	\begin{tabular}{cccccccccc}
		& & \multicolumn{2}{c}{V1} & \multicolumn{2}{c}{V2} & \multicolumn{2}{c}{V3} & \multicolumn{2}{c}{V4} \\
		\hline
		$N$ & $N_x$ & $\mathbf{B}_h$ & $\mathcal{O}$ & $\mathbf{B}_h$ & $\mathcal{O}$ & $\mathbf{B}_h$ & $\mathcal{O}$ & $\mathbf{B}_h$ & $\mathcal{O}$ \\
		\hline
		1 & 10 & $7.53 \cdot 10^{-2\phantom{0}}$ & - & $4.12 \cdot 10^{-2\phantom{0}}$ & - & $5.37 \cdot 10^{-2\phantom{0}}$ & - & $7.03 \cdot 10^{-2\phantom{0}}$ & - \\
		  & 20 & $3.88 \cdot 10^{-2\phantom{0}}$ & 0.95 & $8.70 \cdot 10^{-3\phantom{0}}$ & 2.24 & $1.30 \cdot 10^{-2\phantom{0}}$ & 2.05 & $2.05 \cdot 10^{-2\phantom{0}}$ & 1.78 \\
		  & 40 & $2.65 \cdot 10^{-2\phantom{0}}$ & 0.55 & $2.06 \cdot 10^{-3\phantom{0}}$ & 2.08 & $3.16 \cdot 10^{-3\phantom{0}}$ & 2.04 & $6.27 \cdot 10^{-3\phantom{0}}$ & 1.71 \\
		  & 60 & $2.11 \cdot 10^{-2\phantom{0}}$ & 0.57 & $9.14 \cdot 10^{-4\phantom{0}}$ & 2.01 & $1.40 \cdot 10^{-3\phantom{0}}$ & 2.01 & $3.25 \cdot 10^{-3\phantom{0}}$ & 1.62 \\
		\hline
		2 & 10 & $6.69 \cdot 10^{-3\phantom{0}}$ & - & $3.02 \cdot 10^{-3\phantom{0}}$ & - & $3.34 \cdot 10^{-3\phantom{0}}$ & - & $5.60 \cdot 10^{-3\phantom{0}}$ & - \\
		  & 20 & $1.29 \cdot 10^{-3\phantom{0}}$ & 2.37 & $3.97 \cdot 10^{-4\phantom{0}}$ & 2.93 & $4.59 \cdot 10^{-4\phantom{0}}$ & 2.87 & $7.23 \cdot 10^{-4\phantom{0}}$ & 2.95 \\
		  & 40 & $3.05 \cdot 10^{-4\phantom{0}}$ & 2.09 & $6.39 \cdot 10^{-5\phantom{0}}$ & 2.63 & $6.84 \cdot 10^{-5\phantom{0}}$ & 2.74 & $1.04 \cdot 10^{-4\phantom{0}}$ & 2.80 \\
		  & 60 & $1.60 \cdot 10^{-4\phantom{0}}$ & 1.59 & $2.23 \cdot 10^{-5\phantom{0}}$ & 2.60 & $2.16 \cdot 10^{-5\phantom{0}}$ & 2.84 & $3.15 \cdot 10^{-5\phantom{0}}$ & 2.94 \\
		\hline
		3 & 10 & $6.18 \cdot 10^{-4\phantom{0}}$ & - & $1.77 \cdot 10^{-4\phantom{0}}$ & - & $2.85 \cdot 10^{-4\phantom{0}}$ & - & $6.95 \cdot 10^{-4\phantom{0}}$ & - \\
		  & 20 & $9.58 \cdot 10^{-5\phantom{0}}$ & 2.69 & $9.06 \cdot 10^{-6\phantom{0}}$ & 4.29 & $1.70 \cdot 10^{-5\phantom{0}}$ & 4.07 & $5.12 \cdot 10^{-5\phantom{0}}$ & 3.76 \\
		  & 40 & $1.58 \cdot 10^{-5\phantom{0}}$ & 2.60 & $5.44 \cdot 10^{-7\phantom{0}}$ & 4.06 & $1.04 \cdot 10^{-6\phantom{0}}$ & 4.04 & $4.24 \cdot 10^{-6\phantom{0}}$ & 3.59 \\
		  & 60 & $5.43 \cdot 10^{-6\phantom{0}}$ & 2.64 & $1.08 \cdot 10^{-7\phantom{0}}$ & 3.99 & $2.00 \cdot 10^{-7\phantom{0}}$ & 4.05 & $1.55 \cdot 10^{-6\phantom{0}}$ & 2.48 \\
		\hline
	\end{tabular}
	\label{tab.results.ho.alfven.B}
\end{table}

\begin{table}[!tb]
	\centering
	\caption{Large-amplitude Alfv\'en wave at $t_f = 0.5$, IMEX-SSP3(4,3,3), V3 with the EMAC form of the convective terms: $L^2$ errors of the velocity of each variant and observed orders of convergence $\mathcal{O}$.}
	\setlength{\tabcolsep}{3pt}
	\begin{tabular}{cccccccccc}
		& & \multicolumn{2}{c}{V1} & \multicolumn{2}{c}{V2} & \multicolumn{2}{c}{V3} & \multicolumn{2}{c}{V4} \\
		\hline
		$N$ & $N_x$ & $\mathbf{v}_h$ & $\mathcal{O}$ & $\tilde{\mathbf{v}}_h$ & $\mathcal{O}$ & $\mathbf{v}_h$ & $\mathcal{O}$ & $\mathbf{v}_h$ & $\mathcal{O}$ \\
		\hline
		1 & 10 & $4.97 \cdot 10^{-2\phantom{0}}$ & - & $3.35 \cdot 10^{-2\phantom{0}}$ & - & $4.99 \cdot 10^{-2\phantom{0}}$ & - & $7.18 \cdot 10^{-2\phantom{0}}$ & - \\
		  & 20 & $1.51 \cdot 10^{-2\phantom{0}}$ & 1.72 & $5.75 \cdot 10^{-3\phantom{0}}$ & 2.54 & $1.19 \cdot 10^{-2\phantom{0}}$ & 2.07 & $2.23 \cdot 10^{-2\phantom{0}}$ & 1.69 \\
		  & 40 & $4.91 \cdot 10^{-3\phantom{0}}$ & 1.62 & $1.21 \cdot 10^{-3\phantom{0}}$ & 2.24 & $2.76 \cdot 10^{-3\phantom{0}}$ & 2.10 & $6.75 \cdot 10^{-3\phantom{0}}$ & 1.73 \\
		  & 60 & $2.56 \cdot 10^{-3\phantom{0}}$ & 1.60 & $5.11 \cdot 10^{-4\phantom{0}}$ & 2.14 & $1.22 \cdot 10^{-3\phantom{0}}$ & 2.01 & $3.31 \cdot 10^{-3\phantom{0}}$ & 1.76 \\
		\hline
		2 & 10 & $4.79 \cdot 10^{-3\phantom{0}}$ & - & $2.53 \cdot 10^{-3\phantom{0}}$ & - & $3.30 \cdot 10^{-3\phantom{0}}$ & - & $8.31 \cdot 10^{-3\phantom{0}}$ & - \\
		  & 20 & $7.21 \cdot 10^{-4\phantom{0}}$ & 2.73 & $3.08 \cdot 10^{-4\phantom{0}}$ & 3.04 & $4.31 \cdot 10^{-4\phantom{0}}$ & 2.94 & $1.13 \cdot 10^{-3\phantom{0}}$ & 2.88 \\
		  & 40 & $1.18 \cdot 10^{-4\phantom{0}}$ & 2.62 & $5.73 \cdot 10^{-5\phantom{0}}$ & 2.43 & $6.52 \cdot 10^{-5\phantom{0}}$ & 2.73 & $1.72 \cdot 10^{-4\phantom{0}}$ & 2.72 \\
		  & 60 & $4.13 \cdot 10^{-5\phantom{0}}$ & 2.58 & $2.06 \cdot 10^{-5\phantom{0}}$ & 2.52 & $2.08 \cdot 10^{-5\phantom{0}}$ & 2.82 & $5.37 \cdot 10^{-5\phantom{0}}$ & 2.87 \\
		\hline
		3 & 10 & $4.15 \cdot 10^{-4\phantom{0}}$ & - & $1.60 \cdot 10^{-4\phantom{0}}$ & - & $3.10 \cdot 10^{-4\phantom{0}}$ & - & $1.42 \cdot 10^{-3\phantom{0}}$ & - \\
		  & 20 & $6.47 \cdot 10^{-5\phantom{0}}$ & 2.68 & $7.52 \cdot 10^{-6\phantom{0}}$ & 4.42 & $1.83 \cdot 10^{-5\phantom{0}}$ & 4.08 & $1.26 \cdot 10^{-4\phantom{0}}$ & 3.49 \\
		  & 40 & $1.14 \cdot 10^{-5\phantom{0}}$ & 2.51 & $4.73 \cdot 10^{-7\phantom{0}}$ & 3.99 & $1.10 \cdot 10^{-6\phantom{0}}$ & 4.06 & $1.12 \cdot 10^{-5\phantom{0}}$ & 3.50 \\
		  & 60 & $3.99 \cdot 10^{-6\phantom{0}}$ & 2.59 & $9.59 \cdot 10^{-8\phantom{0}}$ & 3.94 & $2.12 \cdot 10^{-7\phantom{0}}$ & 4.06 & $3.84 \cdot 10^{-6\phantom{0}}$ & 2.63 \\
		\hline
	\end{tabular}
	\label{tab.results.ho.alfven.v}
\end{table}

\subsection{Smooth solid rotor for the incompressible GPR model}
\label{sec.results.ho.gpr}

\begin{figure}[!tb]
	\centering
	\begin{minipage}{0.245\textwidth}
		\centering
		\includegraphics[width=\textwidth,trim=15 12 40 185,clip]{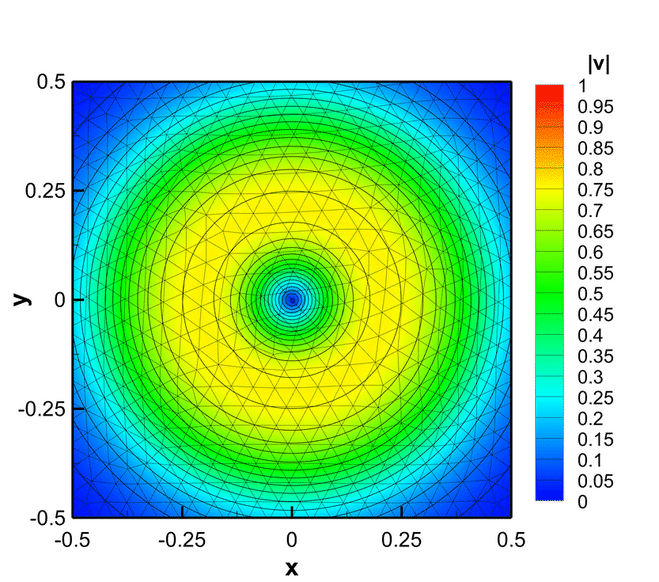}
	\end{minipage}
	\hfill
	\begin{minipage}{0.245\textwidth}
		\centering
		\includegraphics[width=\textwidth,trim=15 12 40 185,clip]{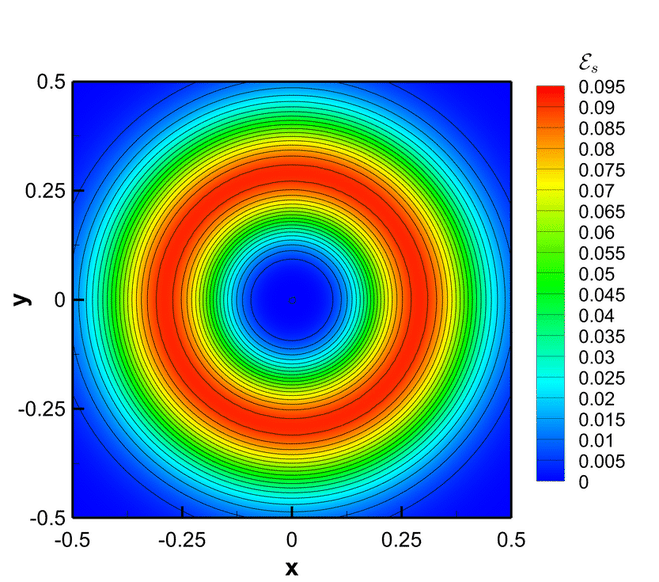}
	\end{minipage}
	\hfill
	\begin{minipage}{0.245\textwidth}
		\centering
		\includegraphics[width=\textwidth,trim=15 12 40 185,clip]{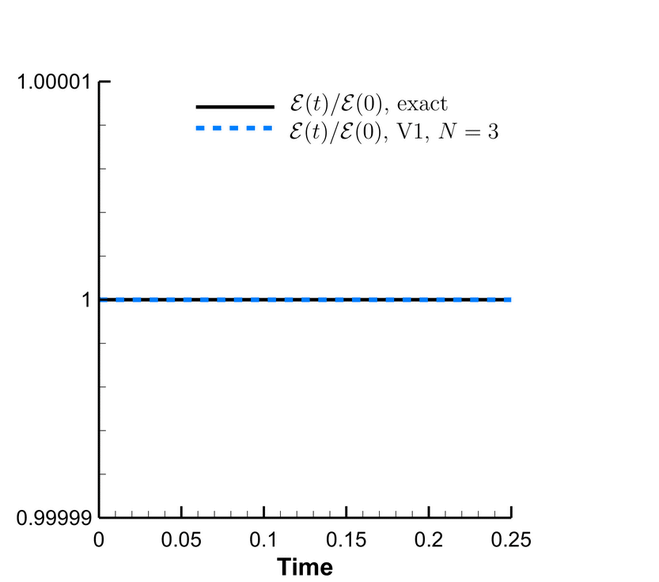}
	\end{minipage}
	\hfill
	\begin{minipage}{0.245\textwidth}
		\centering
		\includegraphics[width=\textwidth,trim=15 12 40 185,clip]{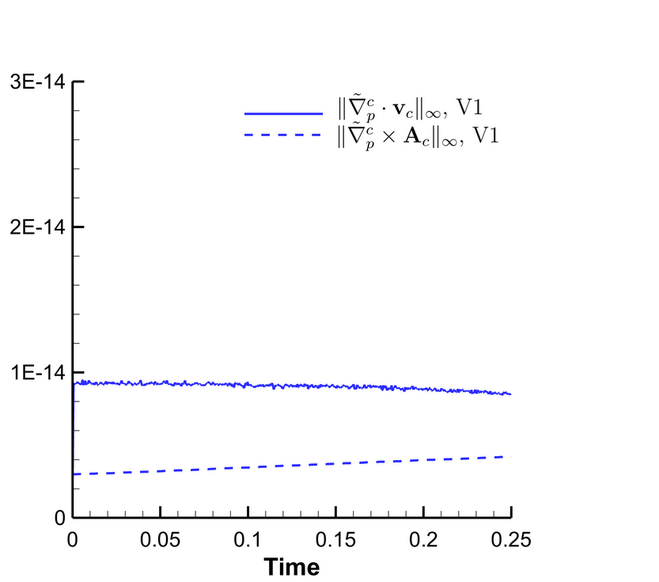}
	\end{minipage}
	\\[1mm]
	\begin{minipage}{0.245\textwidth}
		\centering
		\includegraphics[width=\textwidth,trim=15 12 40 185,clip]{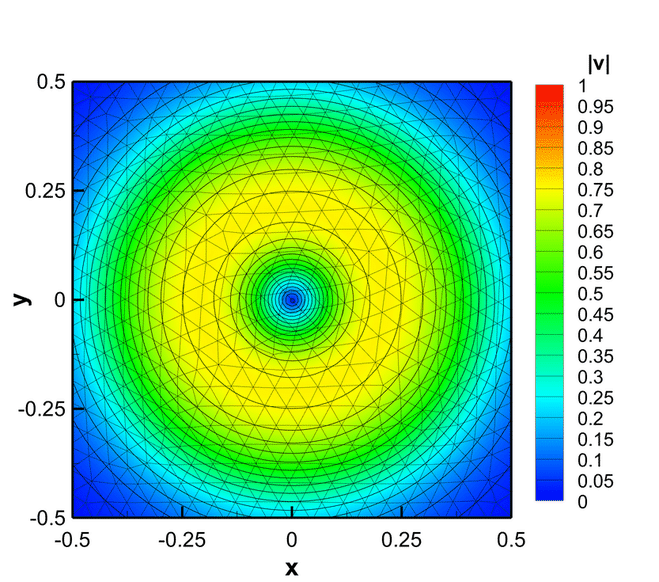}
	\end{minipage}
	\hfill
	\begin{minipage}{0.245\textwidth}
		\centering
		\includegraphics[width=\textwidth,trim=15 12 40 185,clip]{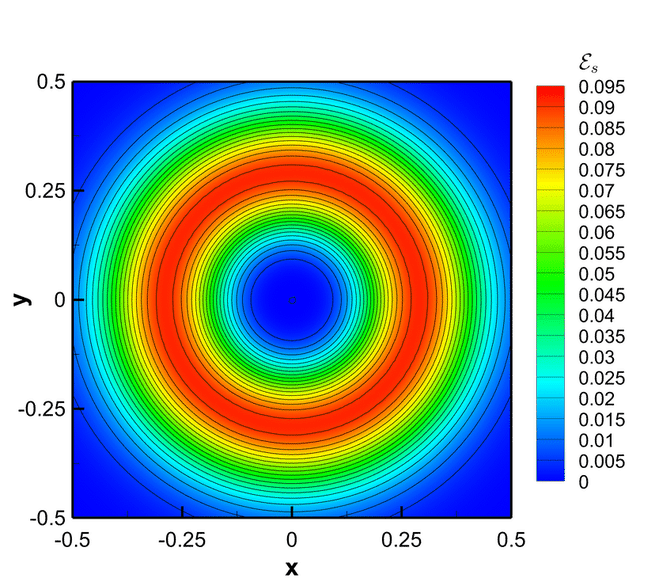}
	\end{minipage}
	\hfill
	\begin{minipage}{0.245\textwidth}
		\centering
		\includegraphics[width=\textwidth,trim=15 12 40 185,clip]{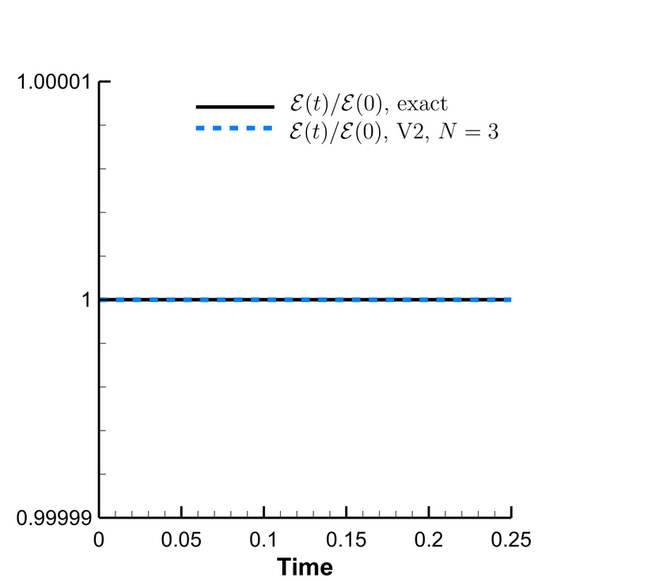}
	\end{minipage}
	\hfill
	\begin{minipage}{0.245\textwidth}
		\centering
		\includegraphics[width=\textwidth,trim=15 12 40 185,clip]{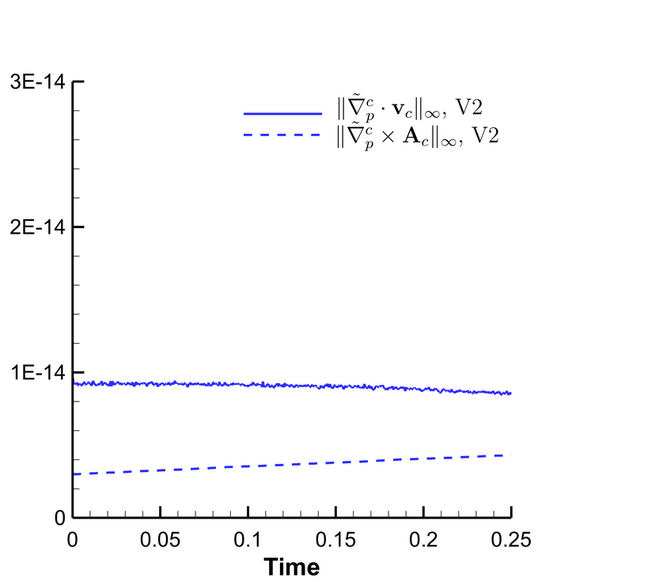}
	\end{minipage}
	\\[1mm]
	\begin{minipage}{0.245\textwidth}
		\centering
		\includegraphics[width=\textwidth,trim=15 12 40 185,clip]{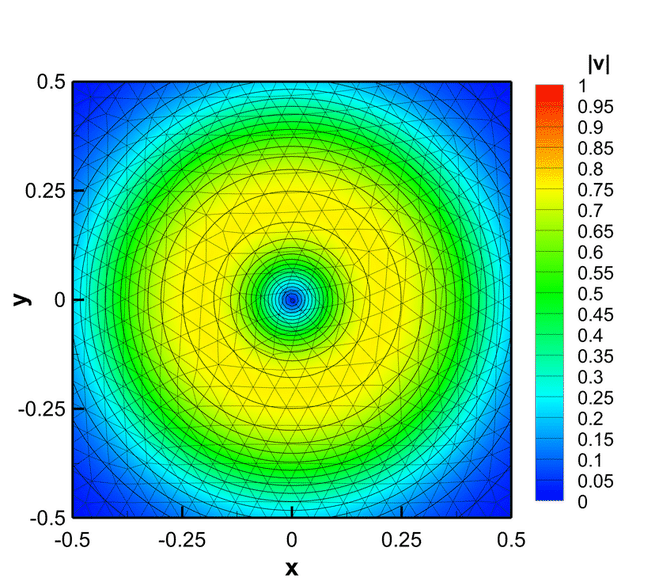}
	\end{minipage}
	\hfill
	\begin{minipage}{0.245\textwidth}
		\centering
		\includegraphics[width=\textwidth,trim=15 12 40 185,clip]{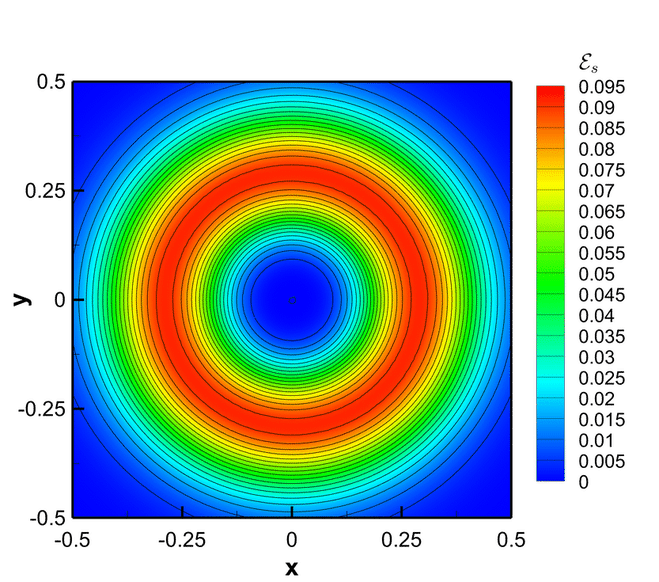}
	\end{minipage}
	\hfill
	\begin{minipage}{0.245\textwidth}
		\centering
		\includegraphics[width=\textwidth,trim=15 12 40 185,clip]{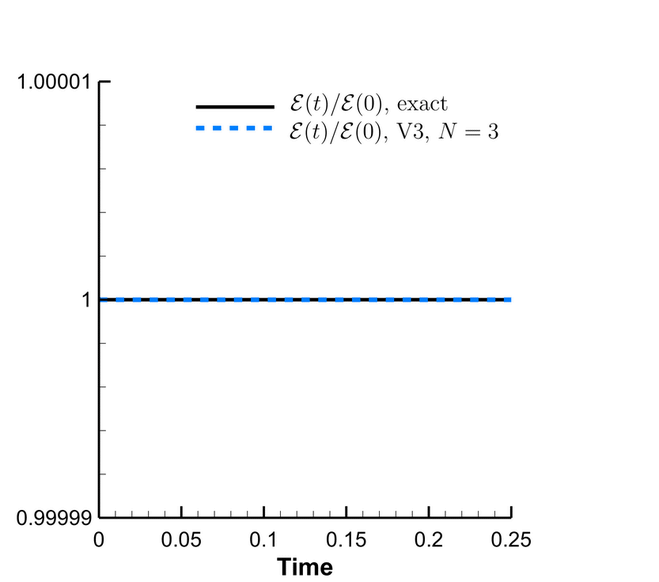}
	\end{minipage}
	\hfill
	\begin{minipage}{0.245\textwidth}
		\centering
		\includegraphics[width=\textwidth,trim=15 12 40 185,clip]{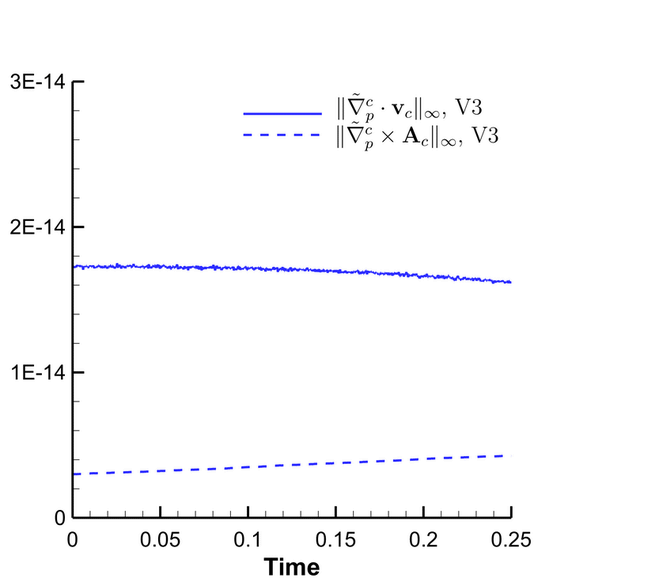}
	\end{minipage}
	\\[1mm]
	\begin{minipage}{0.245\textwidth}
		\centering
		\includegraphics[width=\textwidth,trim=15 12 40 185,clip]{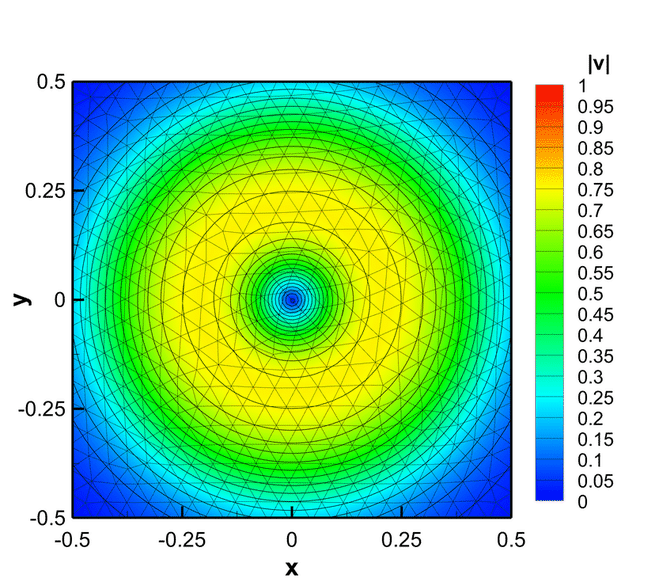}
	\end{minipage}
	\hfill
	\begin{minipage}{0.245\textwidth}
		\centering
		\includegraphics[width=\textwidth,trim=15 12 40 185,clip]{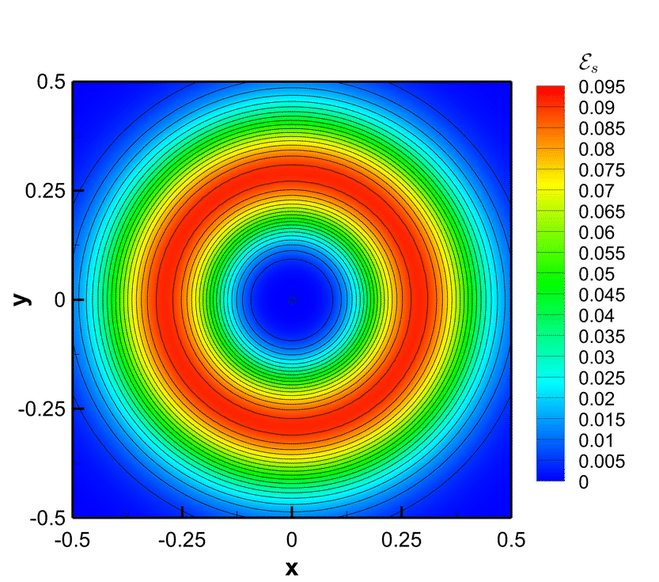}
	\end{minipage}
	\hfill
	\begin{minipage}{0.245\textwidth}
		\centering
		\includegraphics[width=\textwidth,trim=15 12 40 185,clip]{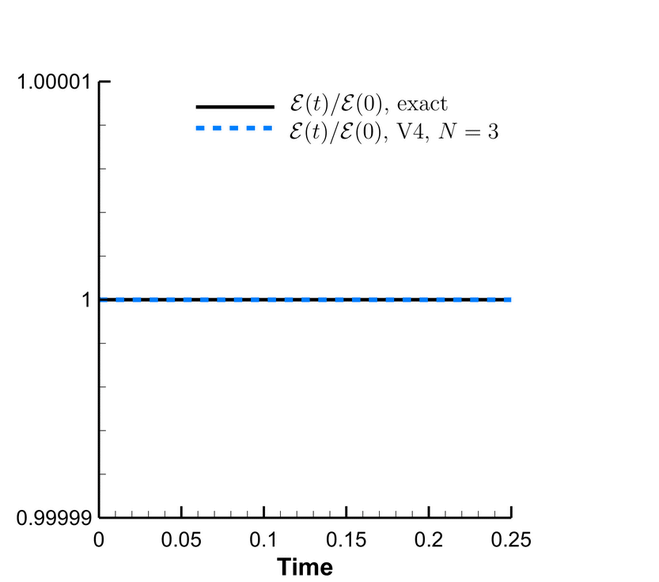}
	\end{minipage}
	\hfill
	\begin{minipage}{0.245\textwidth}
		\centering
		\includegraphics[width=\textwidth,trim=15 12 40 185,clip]{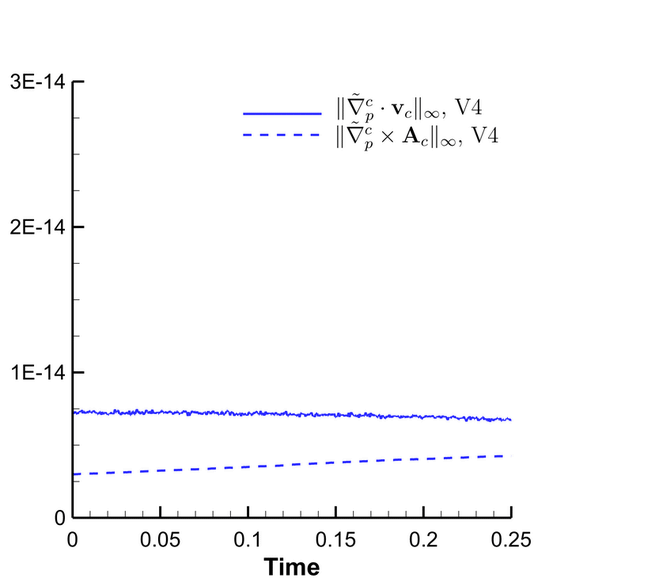}
	\end{minipage}
	\caption{Smooth solid rotor for the incompressible GPR model with $N = 3$ on the mesh with $N_x = 40$, pair IMEX-SSP3(4,3,3), at $t_f = 0.25$, V1 to V4 from top to bottom, V3 with the EMAC form. From left to right: velocity magnitude with the mesh and elastic energy density $\mathcal{E}_s$ in $[-0.5, 0.5]^2$; time evolution of the total energy normalized by its initial value; time evolution of the maximum of the discrete divergence of the velocity (solid line) and of the discrete curl of both rows of the distortion field (dashed line).}
	\label{fig.results.ho.gpr}
\end{figure}

The smooth solid rotor of~\cite{BernardelliGaburroDumbser2026} is computed for the incompressible GPR model~\eqref{eqn.pde.gpr} without dissipation ($\zeta = 0$) and without strain relaxation ($\tau_1 = \infty$) on the periodic domain $\Omega = [-1, 1]^2$ with $\rho = 1$, the shear sound speed $c_s = 0.25$, the undeformed solid $\mathbf{A} = \mathbf{I}$ and the initial velocity $\mathbf{v} = \frac{1}{R} \, e^{\frac{1}{2}(1 - r^2/R^2)} ( -y, x, 0 )$ with $R = 0.2$, which is computed from the stream function $\boldsymbol{\Psi} = (0, 0, R \, e^{\frac{1}{2}(1 - r^2/R^2)})$. We use $N = 3$ on the mesh with $N_x = 40$, the pair IMEX-SSP3(4,3,3), the EMAC form in V3 and the time step $\Delta t = \textnormal{CFL} \, d_{\min} / ( (2N+1) ( 2 v_{\max} + c_s ) )$, in V3 with $3 v_{\max}$ in place of $2 v_{\max}$, up to $t_f = 0.25$. The rotating core shears the solid and converts about one quarter of the initial energy into elastic energy, see Figure~\ref{fig.results.ho.gpr}. In all four variants the discrete divergence of the velocity and the discrete curl $\tilde{\nabla}_p^c \times \mathbf{A}_c$ of both rows of the distortion field, see Lemma~\ref{lemma.ho.gpr.curl}, vanish up to round-off errors. The total energy of V1, V2 and V3 does not increase in any time step.

\subsection{Taylor-Green vortex in the fluid limit of the GPR model}
\label{sec.results.ho.gpr.ns}

The smooth solid rotor tests the four variants in the solid limit of the GPR model. In order to show that the same four schemes also reproduce its fluid limit, the Taylor-Green vortex of Section~\ref{sec.results.ho.tg} is now computed with the GPR model with strain relaxation and the scheme of Section~\ref{sec.ho.gpr}, with $\rho = 1$, $c_s = 10$ and $\tau_1 = 6 \mu / (\rho c_s^2) = 6 \cdot 10^{-3}$, so that the viscosity of the fluid limit is $\mu = 0.1$ as in the Navier-Stokes computations of Table~\ref{tab.results.ho.tg.ns}, with $\zeta = 0$, the undeformed initial state $\mathbf{A}_h^0 = \mathbf{I}$, the initial velocity of Section~\ref{sec.results.ho.tg}, the pair IMEX-SSP3(4,3,3) and $N = 3$ on the mesh with $N_x = 20$, up to $t_f = 0.25$, i.e. $t_f / \tau_1 \approx 42$. The numerical results obtained with all four schemes applied to the GPR model and directly applied to the incompressible Navier-Stokes equations are compared with the exact solution~\eqref{eqn.results.tg} of the incompressible Navier-Stokes equations in Table~\ref{tab.results.ho.gpr.ns}. All four variants applied to the GPR model give similar results and are in good agreement with the Navier-Stokes reference solution.

In all four computations the total energy decreases in every time step and the discrete divergence of the velocity vanishes up to round-off errors, while the discrete curl of the distortion field is not preserved due to the presence of the strain relaxation source term.

\begin{table}[!tb]
	\centering
	\caption{Taylor-Green vortex in the fluid limit of the GPR model ($c_s = 10$, $\tau_1 = 6 \cdot 10^{-3}$, i.e. $\mu = 0.1$) at $t_f = 0.25$, pair IMEX-SSP3(4,3,3), $N = 3$ on the mesh with $N_x = 20$: number of time steps, kinetic energy $\mathcal{E}_{kin}$ and elastic energy $\mathcal{E}_s$ at $t_f$ normalized by the initial energy, with the exact decay $e^{-4 \nu t_f} = 0.904837$ of the Navier-Stokes equations, and $L^2$ error of the velocity component $v_x$ with respect to the exact solution~\eqref{eqn.results.tg} of the Navier-Stokes equations, for the GPR model and, for comparison, for the Navier-Stokes equations on the same mesh (Table~\ref{tab.results.ho.tg.ns}); velocity of the variants as in Table~\ref{tab.results.ho.tg.ns}.}
	\begin{tabular}{cccccc}
		variant & steps & $\mathcal{E}_{kin}(t_f) / \mathcal{E}(0)$ & $\mathcal{E}_s(t_f) / \mathcal{E}(0)$ & $L^2(v_x)$, GPR & $L^2(v_x)$, Navier-Stokes \\
		\hline
		V1 & 345 & 0.905180 & $1.80 \cdot 10^{-4}$ & $5.67 \cdot 10^{-4}$ & $1.42 \cdot 10^{-5}$ \\
		V2 & 345 & 0.905180 & $1.80 \cdot 10^{-4}$ & $5.66 \cdot 10^{-4}$ & $4.84 \cdot 10^{-7}$ \\
		V3 & 399 & 0.905181 & $1.80 \cdot 10^{-4}$ & $5.67 \cdot 10^{-4}$ & $1.63 \cdot 10^{-5}$ \\
		V4 & 399 & 0.905181 & $1.80 \cdot 10^{-4}$ & $5.68 \cdot 10^{-4}$ & $3.79 \cdot 10^{-5}$ \\
		\hline
	\end{tabular}
	\label{tab.results.ho.gpr.ns}
\end{table}

\subsection{Inf-sup constant and pressure system of V3}
\label{sec.results.ho.infsup}

The constant $\beta$ of~\eqref{eqn.v3.infsup}, i.e. the inf-sup constant in the sense of Babu\v{s}ka and Brezzi~\cite{Babuska1973,Brezzi1974,BoffiBrezziFortin2013}, is computed as the square root of the smallest eigenvalue of $\mathbb{K}^{-1} \hat{\mathbb{K}}$ on the pressures with zero mean. On the tested meshes listed in Table~\ref{tab.results.ho.infsup}, $\beta^2$ is larger than $0.4$ for $N = 0, \ldots, 3$ and shows no trend towards zero under mesh refinement, which indicates that the pair of the continuous pressure space of degree $N+1$ on the primary mesh and of the velocity space $\mathcal{V}_h^N$ on the edge-based dual mesh is stable.
\begin{table}[!tb]
	\centering
	\caption{V3: square $\beta^2$ of the inf-sup constant of the pair of the continuous pressure space $\mathcal{W}_h^{N+1}$ and the velocity space $\mathcal{V}_h^N$, i.e. the smallest eigenvalue of $\mathbb{K}^{-1} \hat{\mathbb{K}}$ on the pressures with zero mean.}
	\begin{tabular}{cccc}
		$N$ & $N_x = 10$ & $N_x = 20$ & $N_x = 40$ \\
		\hline
		0 & 0.4226 & 0.4771 & 0.4180 \\
		1 & 0.4854 & 0.4962 & 0.4809 \\
		2 & 0.5094 & 0.5032 & 0.5010 \\
		3 & 0.5308 & 0.5317 & 0.5317 \\
		\hline
	\end{tabular}
	\label{tab.results.ho.infsup}
\end{table}

\subsection{Comparison of the computational efficiency of the four variants}
\label{sec.results.ho.efficiency}

To make the comparison as fair as possible, all four variants are implemented in the same Fortran code in the same programming style, and all computations were carried out on the same workstation with an Intel Core i9-10980XE processor (18 cores with a nominal clock frequency of 3.0\,GHz) and 64\,GB of RAM, with the Intel Fortran compiler 2021.1, optimization level \texttt{-O2} and double precision. Every computation runs serially on its own physical core and all linear systems of all variants are solved with the same Jacobi-preconditioned conjugate gradient method.

Table~\ref{tab.results.ho.eff.groups} gives the accumulated CPU time of every variant for several groups of test problems shown in this paper. It is determined by the number of time steps and by the cost of a time step. Since the time step is computed from the cells that carry the velocity, V3 and V4 need more time steps than V1 and V2, and V3 with the EMAC form costs still more since its time step restriction contains $3 v_{\max}$ instead of $2 v_{\max}$. A time step of V2 and of V3 costs somewhat more than one of V1, while a time step of V4 is about two times more expensive than a time step of V1. Therefore, V1 is the cheapest variant in all groups, except for the circular explosion, and V4 is the most expensive one except in the smooth solid rotor, in which V3 with the EMAC form costs more. In the circular explosion V2 is about six times cheaper per time step than the other variants, since its artificial viscosity acts on continuous fields and requires one conjugate gradient solve per field, while the compatible Laplacian of the DG fields of V1, V3 and V4 contains the inverse of the mass matrix $\mathbb{M}$ and therefore inner conjugate gradient solves.

\begin{figure}[!tb]
\centering
\begin{tikzpicture}\begin{loglogaxis}[width=0.335\textwidth, height=0.33\textwidth, xminorticks=false, yminorticks=false, ylabel={$L^2(v_x)$}, label style={font=\footnotesize}, tick label style={font=\scriptsize}, xmin=1e-1, xmax=1e5, xtick={1e-1,1e0,1e1,1e2,1e3,1e4,1e5}, xticklabels={$10^{-1}$,,$10^{1}$,,$10^{3}$,,$10^{5}$}, ymin=1e-7, ymax=1e-1, ytick={1e-7,1e-6,1e-5,1e-4,1e-3,1e-2,1e-1}, yticklabels={$10^{-7}$,$10^{-6}$,$10^{-5}$,$10^{-4}$,$10^{-3}$,$10^{-2}$,$10^{-1}$}, legend style={at={(0.03,0.03)}, anchor=south west, draw=none, fill=none, font=\scriptsize}, legend cell align=left]
\addplot[color=blue, mark=o, mark size=1.6pt, line width=0.6pt] coordinates {(1.234,0.00663578) (14.828,0.00100662) (252.484,0.000131103) (7872.72,1.75517e-05)};
\addplot[color=red, mark=square, mark size=1.6pt, line width=0.6pt] coordinates {(1.688,0.000798701) (16.875,9.72059e-05) (276.547,1.17971e-05) (7934.09,1.53624e-06)};
\addplot[color=ForestGreen, mark=triangle, mark size=1.6pt, line width=0.6pt] coordinates {(2.563,0.00489409) (33.406,0.000670548) (710.641,8.94056e-05) (10490.8,1.19587e-05)};
\addplot[color=orange, mark=diamond, mark size=1.6pt, line width=0.6pt] coordinates {(2.734,0.0113327) (37.594,0.00208447) (743.125,0.000366095) (20822.6,5.5472e-05)};
\legend{V1, V2, V3, V4}
\end{loglogaxis}\end{tikzpicture}\hfill
\begin{tikzpicture}\begin{loglogaxis}[width=0.335\textwidth, height=0.33\textwidth, xminorticks=false, yminorticks=false, ylabel={$L^2(v_x)$}, label style={font=\footnotesize}, tick label style={font=\scriptsize}, xmin=1e-1, xmax=1e5, xtick={1e-1,1e0,1e1,1e2,1e3,1e4,1e5}, xticklabels={$10^{-1}$,,$10^{1}$,,$10^{3}$,,$10^{5}$}, ymin=1e-8, ymax=1e-1, ytick={1e-8,1e-7,1e-6,1e-5,1e-4,1e-3,1e-2,1e-1}, yticklabels={$10^{-8}$,$10^{-7}$,$10^{-6}$,$10^{-5}$,$10^{-4}$,$10^{-3}$,$10^{-2}$,$10^{-1}$}, legend style={at={(0.03,0.03)}, anchor=south west, draw=none, fill=none, font=\scriptsize}, legend cell align=left]
\addplot[color=blue, mark=o, mark size=1.6pt, line width=0.6pt] coordinates {(1.594,0.0041913) (15.797,0.00049506) (266.453,6.36104e-05) (7644.84,8.23751e-06)};
\addplot[color=red, mark=square, mark size=1.6pt, line width=0.6pt] coordinates {(1.875,0.000427699) (17.625,2.3943e-05) (288.344,1.42641e-06) (7829.19,8.88072e-08)};
\addplot[color=ForestGreen, mark=triangle, mark size=1.6pt, line width=0.6pt] coordinates {(2.344,0.00367882) (26.813,0.000477154) (484.703,6.94419e-05) (12718.3,1.10396e-05)};
\addplot[color=orange, mark=diamond, mark size=1.6pt, line width=0.6pt] coordinates {(3.297,0.00628692) (40.203,0.000754876) (688.734,8.64225e-05) (19047.7,1.01355e-05)};
\legend{V1, V2, V3, V4}
\end{loglogaxis}\end{tikzpicture}\hfill
\begin{tikzpicture}\begin{loglogaxis}[width=0.335\textwidth, height=0.33\textwidth, xminorticks=false, yminorticks=false, ylabel={$L^2(\mathbf{B})$}, label style={font=\footnotesize}, tick label style={font=\scriptsize}, xmin=1e0, xmax=1e6, xtick={1e0,1e1,1e2,1e3,1e4,1e5,1e6}, xticklabels={$10^{0}$,,$10^{2}$,,$10^{4}$,,$10^{6}$}, ymin=1e-6, ymax=1e-1, ytick={1e-6,1e-5,1e-4,1e-3,1e-2,1e-1}, yticklabels={$10^{-6}$,$10^{-5}$,$10^{-4}$,$10^{-3}$,$10^{-2}$,$10^{-1}$}, legend style={at={(0.03,0.03)}, anchor=south west, draw=none, fill=none, font=\scriptsize}, legend cell align=left]
\addplot[color=blue, mark=o, mark size=1.6pt, line width=0.6pt] coordinates {(16.484,0.00668917) (189.219,0.00129359) (3255.09,0.000304806) (30514.9,0.000159764)};
\addplot[color=red, mark=square, mark size=1.6pt, line width=0.6pt] coordinates {(26.188,0.00302494) (237.531,0.000397076) (3712.09,6.39286e-05) (32425.5,2.22837e-05)};
\addplot[color=ForestGreen, mark=triangle, mark size=1.6pt, line width=0.6pt] coordinates {(31.156,0.00334237) (393.453,0.000458515) (10449.6,6.84063e-05) (51113.1,2.16443e-05)};
\addplot[color=orange, mark=diamond, mark size=1.6pt, line width=0.6pt] coordinates {(36.063,0.00559501) (443.969,0.000723365) (8846.73,0.000103633) (69032.3,3.1497e-05)};
\legend{V1, V2, V3, V4}
\end{loglogaxis}\end{tikzpicture}\\[2mm]
\begin{tikzpicture}\begin{loglogaxis}[width=0.335\textwidth, height=0.33\textwidth, xminorticks=false, yminorticks=false, xlabel={CPU time [s]}, ylabel={$L^2(v_x)$}, label style={font=\footnotesize}, tick label style={font=\scriptsize}, xmin=1e-1, xmax=1e5, xtick={1e-1,1e0,1e1,1e2,1e3,1e4,1e5}, xticklabels={$10^{-1}$,,$10^{1}$,,$10^{3}$,,$10^{5}$}, ymin=1e-7, ymax=1e-2, ytick={1e-7,1e-6,1e-5,1e-4,1e-3,1e-2}, yticklabels={$10^{-7}$,$10^{-6}$,$10^{-5}$,$10^{-4}$,$10^{-3}$,$10^{-2}$}, legend style={at={(0.03,0.03)}, anchor=south west, draw=none, fill=none, font=\scriptsize}, legend cell align=left]
\addplot[color=blue, mark=o, mark size=1.6pt, line width=0.6pt] coordinates {(5.891,0.00032298) (77.844,1.87105e-05) (1565.75,1.1041e-06)};
\addplot[color=red, mark=square, mark size=1.6pt, line width=0.6pt] coordinates {(7.734,5.21832e-05) (89.656,3.24692e-06) (1982.81,2.23161e-07)};
\addplot[color=ForestGreen, mark=triangle, mark size=1.6pt, line width=0.6pt] coordinates {(9.359,0.000318609) (129.766,1.98895e-05) (3052.16,1.17265e-06)};
\addplot[color=orange, mark=diamond, mark size=1.6pt, line width=0.6pt] coordinates {(7.313,0.00122154) (95.938,0.000122484) (6612.45,1.1198e-05)};
\legend{V1, V2, V3, V4}
\end{loglogaxis}\end{tikzpicture}\hfill
\begin{tikzpicture}\begin{loglogaxis}[width=0.335\textwidth, height=0.33\textwidth, xminorticks=false, yminorticks=false, xlabel={CPU time [s]}, ylabel={$L^2(v_x)$}, label style={font=\footnotesize}, tick label style={font=\scriptsize}, xmin=1e-1, xmax=1e5, xtick={1e-1,1e0,1e1,1e2,1e3,1e4,1e5}, xticklabels={$10^{-1}$,,$10^{1}$,,$10^{3}$,,$10^{5}$}, ymin=1e-9, ymax=1e-2, ytick={1e-9,1e-8,1e-7,1e-6,1e-5,1e-4,1e-3,1e-2}, yticklabels={$10^{-9}$,$10^{-8}$,$10^{-7}$,$10^{-6}$,$10^{-5}$,$10^{-4}$,$10^{-3}$,$10^{-2}$}, legend style={at={(0.03,0.03)}, anchor=south west, draw=none, fill=none, font=\scriptsize}, legend cell align=left]
\addplot[color=blue, mark=o, mark size=1.6pt, line width=0.6pt] coordinates {(7.609,0.000252659) (84.75,1.41895e-05) (1855.5,8.47626e-07)};
\addplot[color=red, mark=square, mark size=1.6pt, line width=0.6pt] coordinates {(8.359,1.71645e-05) (95.406,4.84494e-07) (2022,1.40128e-08)};
\addplot[color=ForestGreen, mark=triangle, mark size=1.6pt, line width=0.6pt] coordinates {(8.859,0.000268942) (102.641,1.63197e-05) (4781.61,9.71205e-07)};
\addplot[color=orange, mark=diamond, mark size=1.6pt, line width=0.6pt] coordinates {(9.469,0.000593739) (111.656,3.79468e-05) (5036.06,2.17529e-06)};
\legend{V1, V2, V3, V4}
\end{loglogaxis}\end{tikzpicture}\hfill
\begin{tikzpicture}\begin{loglogaxis}[width=0.335\textwidth, height=0.33\textwidth, xminorticks=false, yminorticks=false, xlabel={CPU time [s]}, ylabel={$L^2(\mathbf{B})$}, label style={font=\footnotesize}, tick label style={font=\scriptsize}, xmin=1e0, xmax=1e6, xtick={1e0,1e1,1e2,1e3,1e4,1e5,1e6}, xticklabels={$10^{0}$,,$10^{2}$,,$10^{4}$,,$10^{6}$}, ymin=1e-8, ymax=1e-2, ytick={1e-8,1e-7,1e-6,1e-5,1e-4,1e-3,1e-2}, yticklabels={$10^{-8}$,$10^{-7}$,$10^{-6}$,$10^{-5}$,$10^{-4}$,$10^{-3}$,$10^{-2}$}, legend style={at={(0.03,0.03)}, anchor=south west, draw=none, fill=none, font=\scriptsize}, legend cell align=left]
\addplot[color=blue, mark=o, mark size=1.6pt, line width=0.6pt] coordinates {(81.578,0.000618403) (986.531,9.57584e-05) (29557,1.58125e-05) (131340,5.431e-06)};
\addplot[color=red, mark=square, mark size=1.6pt, line width=0.6pt] coordinates {(120.047,0.000176853) (1251.42,9.06385e-06) (33990.3,5.44167e-07) (136824,1.0813e-07)};
\addplot[color=ForestGreen, mark=triangle, mark size=1.6pt, line width=0.6pt] coordinates {(116.109,0.000285103) (1567.05,1.69884e-05) (51414,1.03506e-06) (174569,2.00153e-07)};
\addplot[color=orange, mark=diamond, mark size=1.6pt, line width=0.6pt] coordinates {(104.156,0.000695254) (1333.14,5.11962e-05) (72596,4.24216e-06) (233551,1.5546e-06)};
\legend{V1, V2, V3, V4}
\end{loglogaxis}\end{tikzpicture}
\caption{Computational efficiency: $L^2$ error against the CPU time of the computations of the mesh sequences for $N = 2$ (top) and $N = 3$ (bottom) of the Taylor-Green vortex for the incompressible Euler equations (left, Table~\ref{tab.results.ho.tg.euler}) and for the incompressible Navier-Stokes equations (centre, Table~\ref{tab.results.ho.tg.ns}), error of $v_x$, and of the large-amplitude Alfv\'en wave (right, Table~\ref{tab.results.ho.alfven.B}), error of $\mathbf{B}$.}
\label{fig.results.ho.eff}
\end{figure}
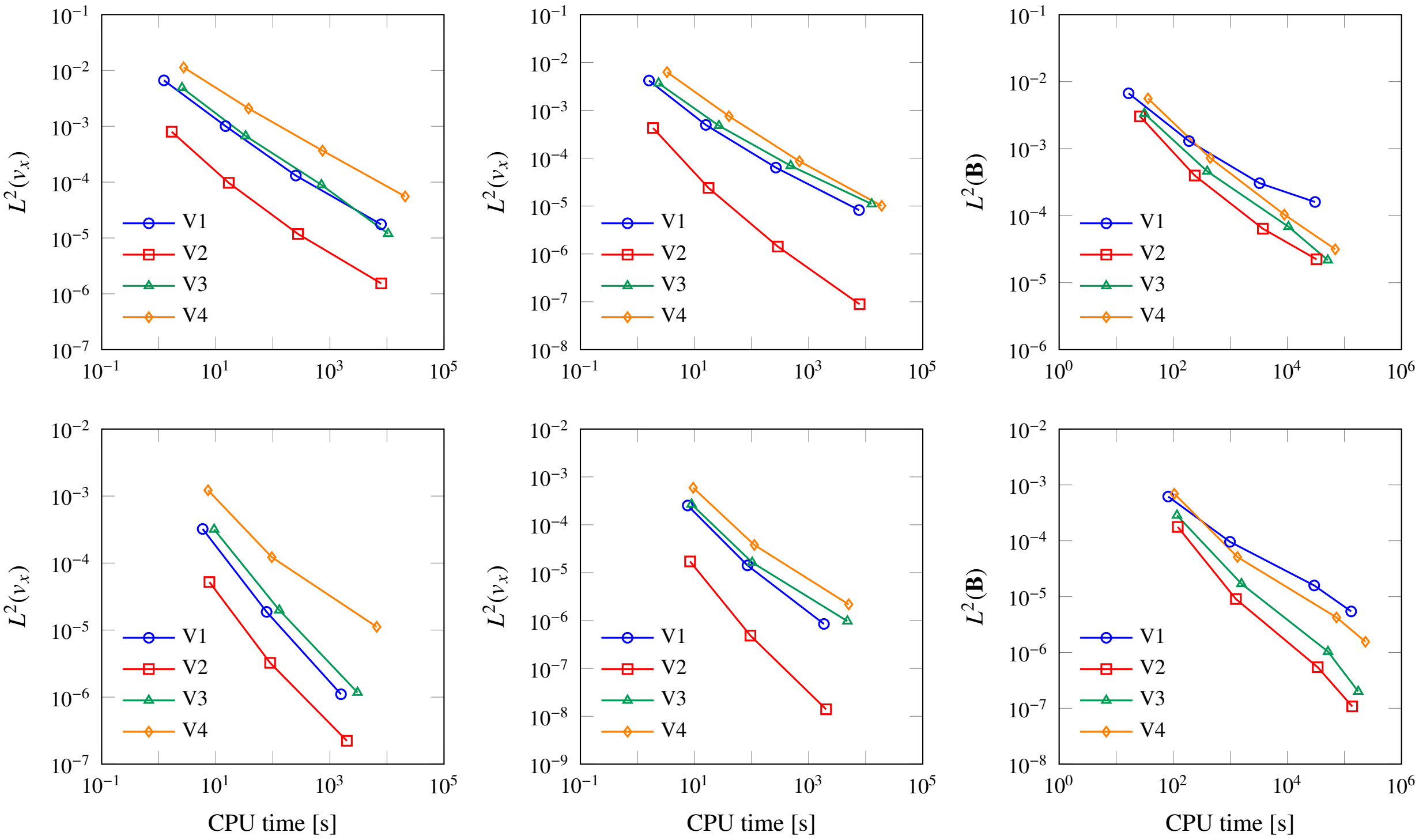

Figure~\ref{fig.results.ho.eff} shows the error against the CPU time for $N = 2$ and $N = 3$ for the Taylor-Green vortex of the incompressible Euler and Navier-Stokes equations and for the large-amplitude Alfv\'en wave of the incompressible MHD equations. In all these computations V2 reaches a given error with the least CPU time. In the Taylor-Green vortex it is followed by V1 and V3 and then by V4, and in the Alfv\'en wave by V3, while V4 is more efficient than V1 except on the coarsest mesh.

\begin{table}[!tb]
\centering
\caption{Accumulated CPU time in hours of every variant for the groups of test problems: for the problems with a sequence of meshes the computations of the convergence study, for the other problems the computations shown in the respective section. The fastest variant of each group is highlighted in bold face.}
\begin{tabular}{l|cccc}
\hline
test problems & V1 & V2 & V3 & V4 \\
\hline
Taylor-Green vortex, Euler (Table~\ref{tab.results.ho.tg.euler}) & \textbf{3.0} & 3.1 & 4.6 & 8.6 \\
Taylor-Green vortex, Navier-Stokes (Table~\ref{tab.results.ho.tg.ns}) & \textbf{3.0} & 3.1 & 5.5 & 7.7 \\
double shear layer & \textbf{0.5} & \textbf{0.5} & 0.6 & 0.7 \\
lid-driven cavity & \textbf{7.0} & 7.7 & 17.7 & 18.6 \\
annulus, isoparametric (Table~\ref{tab.results.ho.annulus}) & \textbf{4.9} & 5.2 & 14.0 & 19.9 \\
circular explosion & 2.5 & \textbf{0.4} & 2.7 & 3.6 \\
MHD vortex & \textbf{3.0} & 3.1 & 5.5 & 8.5 \\
Alfv\'en wave (Table~\ref{tab.results.ho.alfven.B}) & \textbf{55.5} & 59.2 & 82.7 & 109.6 \\
smooth solid rotor & \textbf{2.6} & 2.9 & 5.7 & 4.6 \\
GPR, fluid limit (Table~\ref{tab.results.ho.gpr.ns}) & \textbf{0.2} & 0.3 & 0.3 & 0.3 \\
\hline
\end{tabular}
\label{tab.results.ho.eff.groups}
\end{table}

\FloatBarrier
\section{Conclusions}
\label{sec.conclusions}

In this paper we have presented a systematic comparison of four different staggered semi-implicit CG-DG schemes of arbitrary order of accuracy in space on unstructured triangular meshes for the incompressible Euler and Navier-Stokes equations, the weakly compressible Euler equations, the incompressible MHD equations and the incompressible GPR model of continuum mechanics. The four schemes represent two different kinds of staggering: V1 and V2 are staggered in the ansatz spaces, since on the same triangles the pressure is a continuous finite element function of degree $N+1$ and the velocity a DG function of degree $N$, which in V2 is complemented by a continuous state velocity that carries the momentum and the kinetic energy, while V3 and V4 are staggered in the mesh, since the velocity is a DG function on the edge-based dual mesh, combined with a continuous pressure in V3 and with a DG pressure in V4. The variants V1, V2 and V3 are new for the PDE systems considered here, while V4, the staggered semi-implicit DG scheme of~\cite{TavelliDumbser2014,Tavelli2015,TavelliDumbser2017} for the incompressible and compressible Euler and Navier-Stokes equations, which serves as a reference for V1, V2 and V3, has been applied here for the first time to MHD and to the GPR model.

A key ingredient common to all four schemes is the derivation of the pressure system at the fully discrete level, which makes the new velocity exactly divergence-free in the discrete sense, also on curved isoparametric meshes, the pressure stage energy stable and the weakly compressible schemes asymptotic preserving (AP) in the low Mach number limit.
More precisely, in all four schemes presented in this paper the density deviation and the velocity divergence tend to zero with the square of the Mach number on a fixed mesh with a fixed time step.

Thanks to the compatible discrete nabla operators, the magnetic field is exactly divergence-free, the distortion field of the GPR model in the solid limit is exactly curl-free, and the work of the Lorentz force and of the elastic force cancels exactly with the energy exchange in the induction and in the distortion equation. For all four schemes we have proven discrete energy estimates: on periodic meshes the skew-symmetric convective operator of V2 conserves momentum and kinetic energy at the same time, while in V1, V3 and V4 the standard DG convective operator produces energy terms without sign, which, with the quadrature rules used for $N \leq 3$, disappear in the EMAC form, see Lemma~\ref{lemma.v1.conv}. Our computations show that this matters also in practice, since in the inviscid Taylor-Green vortex, in the potential vortex in the annulus, in the large-amplitude Alfv\'en wave and in the smooth solid rotor the energy of V3 does not always decrease with the standard form, while with the EMAC form it decreases in every time step up to round-off errors, in agreement with the analysis.

The numerical results confirm the theoretical properties on a large set of test problems ranging from genuinely incompressible flows over weakly compressible flows at low Mach number up to flows with shock and rarefaction waves.
In particular, we have numerically verified that the weakly compressible schemes are asymptotic preserving down to $M = 10^{-5}$, while in the circular explosion problem all four variants capture the rarefaction and the shock properly. The MHD and GPR schemes preserve the divergence and curl involutions up to round-off errors, as expected, and with strain relaxation the GPR schemes correctly reproduce the fluid limit of the model.

The detailed computational efficiency comparison, with all variants implemented in the same computer code and run on the same machine, shows that for a given mesh and polynomial degree V1 and V2 are in general the cheapest variants and V4 is the most expensive one. Per CPU time V2 is the most efficient variant in all computations of Figure~\ref{fig.results.ho.eff}, followed by V1 in the Taylor-Green vortex and by V3 in the Alfv\'en wave. However, no variant is the best in all respects. V1 is the simplest and the cheapest variant and V2 is the most accurate variant in several test problems with $N \geq 2$, dissipates in general the least energy and is the only one whose convective operator is provably energy stable without the EMAC form, but it requires time integrators whose explicit part is stable on the imaginary axis. V3 and V4 carry the largest number of velocity degrees of freedom, and their convective operator, as that of V1, is provably energy stable only in the EMAC form.

Future work will concern an efficient parallel implementation in three space dimensions as well as a space-time DG discretization of all four schemes, to achieve arbitrary order of accuracy also in time, see e.g. \cite{Tavelli2015,TavelliDumbser2017}. We also plan an extension to the full compressible Euler, MHD and GPR equations, in combination with the structure-preserving three- and four-split schemes of~\cite{ThreeSplitMHD,FourSplit,FourSplitUS}. Further research will also concern the generalization of the MHD and GPR schemes to general curvilinear meshes.

\section*{Acknowledgments}
This research was funded by the Fondazione Caritro with the project SOPHOS and by the European Research Council (ERC) under the
European Union's Horizon Europe research and innovation programme via the project SOPHOS, grant agreement no.
ERC-ADG-2025-101265878-SOPHOS.
Views and opinions expressed are however those of the author only and do not necessarily reflect those of the European Union or the European Research Council Executive Agency. Neither the European Union nor the granting authority can be held responsible for them.

M.D. is a member of the INdAM GNCS group.

\section*{Declaration of generative AI and AI-assisted technologies}

The author used the AI assistants Claude Opus 5.5 (Anthropic) and Codex Astra 6.2 (OpenAI) in order to draft parts of the text, to search the literature and to improve language, notation and consistency.
The Fortran code that produced the computational results was written by M.D. from scratch and  was extended with the help of the AI system Claude Code Opus 5.5 (Anthropic).
After using these AI tools, the author reviewed and edited the text and the code as needed and takes full responsibility for the content of the published article.

\appendix
\makeatletter%
\renewcommand\thesection{\@Alph\c@section}
\protected\def\@seccntformat#1{\def\@tempa{#1}\def\@tempb{section}\ifx\@tempa\@tempb\appendixname~\fi\csname the#1\endcsname\@seccntDot\hskip 0.5em}
\makeatother

\section{Analysis of V1}
\label{app.v1}

In the four appendices we prove the conservation and stability properties of the four variants for one time step of the schemes of Section~\ref{sec.ho}, i.e. with the explicit Euler discretization of the convective terms in the explicit stage of V1, V3 and V4, followed by the viscous stage and the pressure stage, and in the transport-diffusion stage of V2, followed by the pressure stage; the stages of the IMEX schemes of Section~\ref{sec.ho.imex} are discussed at the end of every appendix. We use the identities of Lemma~\ref{lemma.ho.compat} and the properties of the $L^2$ projections of Lemma~\ref{lemma.ho.proj}, and $( \cdot, \cdot )$ and $\| \cdot \|$ denote the scalar product and the norm of $L^2(\Omega)$. In this appendix the velocity is the DG velocity $\mathbf{v}_h \in \mathcal{U}_h^N$ of Section~\ref{sec.ho.euler.v1}, with the kinetic energy $\mathcal{E} = \frac{1}{2} \rho \, \| \mathbf{v}_h \|^2$.

\subsection{Incompressible Euler and Navier-Stokes equations}
\label{app.v1.euler}

\begin{lemma}[Explicit stage of V1]
\label{lemma.v1.conv}
Let $R^n = \frac{1}{\Delta t} \, \mathbf{v}_a^n \cdot \mathbf{r}_a^n$, where $\mathbf{r}_a^n$ is the right-hand side of~\eqref{eqn.v1.conv} for the basis function $\phi_a$, be the energy production of the convective operator, and let $\mathcal{G}^n = \frac{1}{2} \rho \, \| \mathbf{v}_h^* - \mathbf{v}_h^n \|^2$ be the energy gain of the explicit Euler method. On a periodic mesh the explicit stage~\eqref{eqn.v1.conv} conserves the total momentum, $\int_\Omega \rho \, \mathbf{v}_h^* \, d\mathbf{x} = \int_\Omega \rho \, \mathbf{v}_h^n \, d\mathbf{x}$, and satisfies
\begin{equation}
	\mathcal{E}^* = \mathcal{E}^n + \Delta t \, R^n + \mathcal{G}^n .
	\label{eqn.v1.conv.energy}
\end{equation}
If the volume integrals and the edge integrals of $(\mathbf{v}^{n,-} \cdot \mathbf{n}_T) |\mathbf{v}^{n,-}|^2$ with the outward unit normal vector $\mathbf{n}_T$ of $T$ are exact, as for the quadrature rules of Section~\ref{sec.ho.spaces} with $N \leq 3$, and the edge integrals in~\eqref{eqn.v1.R} are computed with the edge rule of the scheme, then, with a fixed unit normal vector $\mathbf{n}$ of every edge $\Gamma$ and the traces $\mathbf{v}^-$ and $\mathbf{v}^+$ on the sides from which and into which $\mathbf{n}$ points and the jump $[\mathbf{w}] = \mathbf{w}^+ - \mathbf{w}^-$, the energy production is
\begin{equation}
	R^n = - \sum_T \int\limits_T \frac{1}{2} \rho \left( \nabla \cdot \mathbf{v}_h^n \right) |\mathbf{v}_h^n|^2 \, d\mathbf{x} - \sum_\Gamma \int\limits_\Gamma \frac{1}{2} \rho \left( \mathbf{v}^{n,-} \cdot \mathbf{v}^{n,+} \right) [\mathbf{v}_h^n \cdot \mathbf{n}] \, dS - \sum_\Gamma \int\limits_\Gamma \frac{1}{2} \rho \, s \, \left| [\mathbf{v}_h^n] \right|^2 dS .
	\label{eqn.v1.R}
\end{equation}
In the EMAC form, under the same assumptions,
\begin{equation}
	R^n = - \sum_\Gamma \int\limits_\Gamma \frac{1}{2} \rho \left( s - \frac{1}{2} [\mathbf{v}_h^n \cdot \mathbf{n}] \right) \left| [\mathbf{v}_h^n] \right|^2 dS \leq 0 .
	\label{eqn.v1.R.emac}
\end{equation}
\end{lemma}
\begin{proof}
Let $1 = e_a \phi_a$ on the triangle $T$. The sum of~\eqref{eqn.v1.conv} multiplied by $e_a$ gives $\rho \int_T ( \mathbf{v}_h^* - \mathbf{v}_h^n ) \, d\mathbf{x} = - \Delta t \int_{\partial T} \hat{\mathbf{f}} \, dS$, since the volume term contains $\nabla 1 = 0$. The Rusanov flux~\eqref{eqn.v1.rusanov} is conservative, $\hat{\mathbf{f}}(\mathbf{v}^-, \mathbf{v}^+, \mathbf{n}) = - \hat{\mathbf{f}}(\mathbf{v}^+, \mathbf{v}^-, - \mathbf{n})$, so that the edge integrals cancel in the sum over all triangles of a periodic mesh. Testing~\eqref{eqn.v1.conv} with $\mathbf{v}_a^n$ gives $\rho \, ( \mathbf{v}_h^n, \mathbf{v}_h^* - \mathbf{v}_h^n ) = \Delta t \, R^n$, and~\eqref{eqn.v1.conv.energy} follows from $\frac{1}{2} \| \mathbf{b} \|^2 - \frac{1}{2} \| \mathbf{a} \|^2 = ( \mathbf{a}, \mathbf{b} - \mathbf{a} ) + \frac{1}{2} \| \mathbf{b} - \mathbf{a} \|^2$. For~\eqref{eqn.v1.R}, $\mathbf{v}_a^n \phi_a = \mathbf{v}_h^n$ and an integration by parts turn the volume term of $T$ into $\int_T \rho \, \mathbf{v}_h^n \cdot \nabla ( \frac{1}{2} |\mathbf{v}_h^n|^2 ) \, d\mathbf{x} = \int_{\partial T} \frac{1}{2} \rho \, ( \mathbf{v}^{n,-} \cdot \mathbf{n}_T ) \, |\mathbf{v}^{n,-}|^2 \, dS - \int_T \frac{1}{2} \rho \, ( \nabla \cdot \mathbf{v}_h^n ) \, |\mathbf{v}_h^n|^2 \, d\mathbf{x}$, with the outward unit normal vector $\mathbf{n}_T$ of $T$, and the edge term into $- \int_{\partial T} \mathbf{v}^{n,-} \cdot \hat{\mathbf{f}} \, dS$. On an edge $\Gamma$ the contributions of its two triangles add up to
\begin{equation}
	\int\limits_\Gamma \left( \frac{1}{2} \rho \left( \mathbf{v}^- \cdot \mathbf{n} \right) |\mathbf{v}^-|^2 - \frac{1}{2} \rho \left( \mathbf{v}^+ \cdot \mathbf{n} \right) |\mathbf{v}^+|^2 + \left( \mathbf{v}^+ - \mathbf{v}^- \right) \cdot \hat{\mathbf{f}}\left( \mathbf{v}^-, \mathbf{v}^+, \mathbf{n} \right) \right) dS = - \int\limits_\Gamma \left( \frac{1}{2} \rho \left( \mathbf{v}^- \cdot \mathbf{v}^+ \right) [\mathbf{v} \cdot \mathbf{n}] + \frac{1}{2} \rho \, s \left| [\mathbf{v}] \right|^2 \right) dS,
	\label{eqn.v1.conv.edgeproof}
\end{equation}
where the equality follows by inserting~\eqref{eqn.v1.rusanov}. In the EMAC form the additional volume term contributes $\int_T \rho \, k_h^n \, ( \nabla \cdot \mathbf{v}_h^n ) \, d\mathbf{x}$, so that the volume terms of $T$ add up to $\int_T \nabla \cdot ( \frac{1}{2} \rho \, |\mathbf{v}_h^n|^2 \, \mathbf{v}_h^n ) \, d\mathbf{x} = \int_{\partial T} \frac{1}{2} \rho \, ( \mathbf{v}^{n,-} \cdot \mathbf{n}_T ) \, |\mathbf{v}^{n,-}|^2 \, dS$, without a divergence term, and with the additional term $\frac{1}{2} \rho \, ( k^- + k^+ ) \, \mathbf{n}$ of the flux the contributions of the two triangles of an edge add up to $\int_\Gamma ( \frac{1}{4} \rho \, ( |\mathbf{v}^-|^2 + |\mathbf{v}^+|^2 - 2 \, \mathbf{v}^- \cdot \mathbf{v}^+ ) [\mathbf{v} \cdot \mathbf{n}] - \frac{1}{2} \rho \, s \, |[\mathbf{v}]|^2 ) \, dS$, which is~\eqref{eqn.v1.R.emac}; it is not positive, since $|[\mathbf{v} \cdot \mathbf{n}]| \leq |\mathbf{v}^-| + |\mathbf{v}^+| \leq s$.
\end{proof}

The last term of~\eqref{eqn.v1.R} is the dissipation of the Rusanov flux and is not positive. The first two terms vanish if $\mathbf{v}_h^n$ is divergence-free in every triangle and its normal component is continuous across the edges, i.e. for an exactly divergence-free velocity in $H(\textnormal{div})$, for which $\mathcal{E}^* \leq \mathcal{E}^n + \mathcal{G}^n$ would follow. However, the DG velocity of V1 satisfies the divergence-free condition only in the weak sense~\eqref{eqn.ho.divfree}, tested with the continuous functions of $\mathcal{W}_h^{N+1}$, so that these two terms do not vanish in general and have no sign: in the standard form, $R^n$ is the term of the energy balance of V1 for which no estimate is available. In the EMAC form these two terms are absent, $R^n \leq 0$ by~\eqref{eqn.v1.R.emac}, and the energy balances of V1, Theorems~\ref{theorem.v1.euler}, \ref{theorem.v1.mhd} and~\ref{theorem.v1.gpr}, become energy inequalities in which, as for V2, only the explicit Euler gain $\mathcal{G}^n$ can increase the energy. The computations of Section~\ref{sec.results.ho} use the standard form.

\begin{lemma}[Viscous stage of V1]
\label{lemma.v1.visc}
The viscous stage~\eqref{eqn.v1.visc} conserves the total momentum, $\int_\Omega \rho \, \mathbf{v}_h^{**} \, d\mathbf{x} = \int_\Omega \rho \, \mathbf{v}_h^* \, d\mathbf{x}$, and satisfies
\begin{equation}
	\int\limits_\Omega \frac{1}{2} \rho \, |\mathbf{v}_h^{**}|^2 \, d\mathbf{x} \leq \int\limits_\Omega \frac{1}{2} \rho \, |\mathbf{v}_h^*|^2 \, d\mathbf{x} - \Delta t \int\limits_\Omega \mu \, \nabla \tilde{\mathbf{u}}_h : \nabla \tilde{\mathbf{u}}_h \, d\mathbf{x} - \int\limits_\Omega \frac{1}{2} \rho \, |\tilde{\mathbf{u}}_h - \tilde{\mathbf{w}}_h|^2 \, d\mathbf{x} .
	\label{eqn.v1.visc.energy}
\end{equation}
\end{lemma}
\begin{proof}
Let $\tilde{\boldsymbol{\delta}}_h = \tilde{\mathbf{u}}_h - \tilde{\mathbf{w}}_h \in \mathcal{W}_h^{N+1}$. By~\eqref{eqn.ho.proj.cons} and $\sum_p \psi_p = 1$, $\int_\Omega \rho \, ( \mathbf{v}_h^{**} - \mathbf{v}_h^* ) \, d\mathbf{x} = \rho \int_\Omega \tilde{\boldsymbol{\delta}}_h \, d\mathbf{x} = \rho \sum_p M_{pq} ( \mathbf{u}_q - \mathbf{w}_q ) = - \Delta t \, \mu \sum_p K_{pq} \, \mathbf{u}_q = 0$, since $\sum_p \nabla \psi_p = 0$ gives $\sum_p K_{pq} = 0$. By the adjointness~\eqref{eqn.ho.proj.adj}, first of $\Pi_D$ with $\mathbf{v}_h^* \in \mathcal{U}_h^N$ and then of $\Pi_M$ with $\tilde{\boldsymbol{\delta}}_h \in \mathcal{W}_h^{N+1}$, $( \mathbf{v}_h^*, \Pi_D \tilde{\boldsymbol{\delta}}_h ) = ( \mathbf{v}_h^*, \tilde{\boldsymbol{\delta}}_h ) = ( \tilde{\mathbf{w}}_h, \tilde{\boldsymbol{\delta}}_h )$, and with~\eqref{eqn.ho.proj.bound}
\begin{equation}
	\| \mathbf{v}_h^{**} \|^2 \leq \| \mathbf{v}_h^* \|^2 + 2 \, ( \tilde{\mathbf{w}}_h, \tilde{\boldsymbol{\delta}}_h ) + \| \tilde{\boldsymbol{\delta}}_h \|^2 = \| \mathbf{v}_h^* \|^2 + \| \tilde{\mathbf{u}}_h \|^2 - \| \tilde{\mathbf{w}}_h \|^2 .
	\label{eqn.v1.visc.proof}
\end{equation}
The first equation of~\eqref{eqn.v1.visc} tested with $\mathbf{u}_p$ gives $\rho \, ( \tilde{\mathbf{u}}_h, \tilde{\mathbf{u}}_h - \tilde{\mathbf{w}}_h ) + \Delta t \, \mu \, \| \nabla \tilde{\mathbf{u}}_h \|^2 = 0$, i.e. $\frac{1}{2} \rho \, ( \| \tilde{\mathbf{u}}_h \|^2 - \| \tilde{\mathbf{w}}_h \|^2 ) = - \Delta t \, \mu \, \| \nabla \tilde{\mathbf{u}}_h \|^2 - \frac{1}{2} \rho \, \| \tilde{\mathbf{u}}_h - \tilde{\mathbf{w}}_h \|^2$ by $2 ( \mathbf{a}, \mathbf{a} - \mathbf{b} ) = \| \mathbf{a} \|^2 - \| \mathbf{b} \|^2 + \| \mathbf{a} - \mathbf{b} \|^2$, which together with the previous inequality gives~\eqref{eqn.v1.visc.energy}.
\end{proof}

\begin{lemma}[Pressure stage of V1]
\label{lemma.v1.pressure}
Let $\mathcal{U}_0 = \{ \mathbf{w}_h \in \mathcal{U}_h^N : ( \mathbf{w}_h, \nabla \psi_p ) = 0 \textnormal{ for all } p \}$ be the space of the discretely divergence-free DG velocities. The pressure stage~\eqref{eqn.v1.pressure} maps $\mathbf{v}_h^{**}$ to its $L^2$-orthogonal projection $\mathbf{v}_h^{n+1}$ onto $\mathcal{U}_0$, which does not depend on $\Delta t$; it conserves the total momentum on a periodic mesh and satisfies
\begin{equation}
	\mathcal{E}^{n+1} = \mathcal{E}^{**} - \frac{\Delta t^2}{2 \rho} \int\limits_\Omega \left| \nabla \tilde{p}_h^{n+1} \right|^2 d\mathbf{x} .
	\label{eqn.v1.pressure.energy}
\end{equation}
\end{lemma}
\begin{proof}
By~\eqref{eqn.ho.stiffness} the pressure system of~\eqref{eqn.v1.pressure} is the condition $\tilde{\nabla}_p^c \cdot \mathbf{v}_c^{n+1} = 0$ for all $p$, i.e. $\mathbf{v}_h^{n+1} \in \mathcal{U}_0$. By~\eqref{eqn.ho.exact} the gradients $\nabla \tilde{Z}_h$ of the functions of $\mathcal{W}_h^{N+1}$ belong to $\mathcal{U}_h^N$, and by its definition $\mathcal{U}_0$ is their orthogonal complement in $\mathcal{U}_h^N$. Hence $\mathbf{v}_h^{**} = \mathbf{v}_h^{n+1} + \frac{\Delta t}{\rho} \nabla \tilde{p}_h^{n+1}$ is the orthogonal decomposition of $\mathbf{v}_h^{**}$, which is unique and does not depend on $\Delta t$, and~\eqref{eqn.v1.pressure.energy} is the theorem of Pythagoras. The total momentum is conserved, since $\int_\Omega \nabla \tilde{p}_h^{n+1} \, d\mathbf{x} = 0$ on a periodic mesh.
\end{proof}

\begin{theorem}[Energy balance of V1]
\label{theorem.v1.euler}
On a periodic mesh the time step~\eqref{eqn.v1.conv}, \eqref{eqn.v1.visc}, \eqref{eqn.v1.pressure} of V1 for the incompressible Navier-Stokes equations, and for $\mu = 0$, with $\mathbf{v}_h^{**} = \mathbf{v}_h^*$, for the incompressible Euler equations, conserves the total momentum, the new velocity satisfies the discrete divergence-free condition~\eqref{eqn.ho.divfree} exactly, and, with $R^n$ and $\mathcal{G}^n$ of Lemma~\ref{lemma.v1.conv} and $\tilde{\mathbf{u}}_h$, $\tilde{\mathbf{w}}_h$ of the viscous stage,
\begin{equation}
	\mathcal{E}^{n+1} \leq \mathcal{E}^n + \Delta t \, R^n + \mathcal{G}^n - \Delta t \int\limits_\Omega \mu \, \nabla \tilde{\mathbf{u}}_h : \nabla \tilde{\mathbf{u}}_h \, d\mathbf{x} - \int\limits_\Omega \frac{1}{2} \rho \, |\tilde{\mathbf{u}}_h - \tilde{\mathbf{w}}_h|^2 \, d\mathbf{x} - \frac{\Delta t^2}{2 \rho} \int\limits_\Omega \left| \nabla \tilde{p}_h^{n+1} \right|^2 d\mathbf{x},
	\label{eqn.v1.euler.result}
\end{equation}
with equality for $\mu = 0$.
\end{theorem}
\begin{proof}
Combine Lemmas~\ref{lemma.v1.conv}, \ref{lemma.v1.visc} and~\ref{lemma.v1.pressure}. For $\mu = 0$ the viscous stage gives $\tilde{\mathbf{u}}_h = \tilde{\mathbf{w}}_h$ and $\mathbf{v}_h^{**} = \mathbf{v}_h^*$, and the relations of Lemmas~\ref{lemma.v1.conv} and~\ref{lemma.v1.pressure} are equalities.
\end{proof}

\subsection{Weakly compressible Euler equations}
\label{app.v1.wce}

In V1 the density $\tilde{\rho}_h \in \mathcal{W}_h^{N+1}$ and the momentum $\mathbf{m}_h \in \mathcal{U}_h^N$ are the states, and the pressure stage of Section~\ref{sec.ho.wce.v1} consists of $\mathbf{m}_c^{n+1} = \mathbf{m}_c^* - \Delta t \, \nabla_c^q p_q^{n+1}$, the continuity equation $M_{pq} ( \rho_q^{n+1} - \rho_q^n ) = - \Delta t \, \tilde{\nabla}_p^c \cdot \mathbf{m}_c^{n+1}$, the equation of state and the pressure system~\eqref{eqn.ho.wce.pressure}.

\begin{proposition}[Conservation and asymptotic-preserving property of V1]
\label{prop.v1.wce}
On a periodic mesh the scheme of Section~\ref{sec.ho.wce.v1} conserves the total mass $\int_\Omega \tilde{\rho}_h \, d\mathbf{x}$ and the total momentum $\int_\Omega \mathbf{m}_h \, d\mathbf{x}$. Consider the isothermal equation of state with $p = p_0 + p'$, $p_0 = c_0^2 \rho_0$, and well-prepared data at $t^n$, i.e. $\tilde{\rho}_h^n = \rho_0 + O(c_0^{-2})$ and $\mathbf{m}_h^n = \rho_0 \mathbf{v}_h^n + O(c_0^{-2})$ with $\tilde{\nabla}_p^c \cdot \mathbf{v}_c^n = 0$, and assume that the pressure deviations stay bounded for $c_0 \to \infty$. Then, in the limit $c_0 \to \infty$ at fixed mesh and time step, the time step of V1 reduces to the time step~\eqref{eqn.v1.conv}, \eqref{eqn.v1.pressure} of V1 for the incompressible Euler equations with the density $\rho_0$, and the new data are again well prepared.
\end{proposition}
\begin{proof}
Summation of the continuity equation over $p$ gives the conservation of mass, since $\sum_p \tilde{\nabla}_p^c \cdot \mathbf{m}_c = - \int_\Omega \nabla ( \sum_p \psi_p ) \cdot \mathbf{m}_h \, d\mathbf{x} = 0$. The explicit stage conserves the momentum as in Lemma~\ref{lemma.v1.conv}, and the pressure correction does so, since $\int_\Omega \nabla \tilde{p}_h^{n+1} \, d\mathbf{x} = 0$. With $\rho(p) = \rho_0 + p'/c_0^2$ and $K_{pq} \, p_0 = 0$ the pressure system~\eqref{eqn.ho.wce.pressure} reads $c_0^{-2} M_{pq} p_q'^{\,n+1} + \Delta t^2 K_{pq} p_q'^{\,n+1} = M_{pq} ( \rho_q^n - \rho_0 ) - \Delta t \, \tilde{\nabla}_p^c \cdot \mathbf{m}_c^*$; for $c_0 \to \infty$ the first term on each side vanishes, and the system tends to $\frac{\Delta t}{\rho_0} K_{pq} p_q'^{\,n+1} = - \tilde{\nabla}_p^c \cdot ( \mathbf{m}_c^* / \rho_0 )$, which is~\eqref{eqn.v1.pressure} with $\rho = \rho_0$ for the velocity $\mathbf{m}_h^* / \rho_0$, the new density is $\rho_0 + O(c_0^{-2})$, and hence $\tilde{\nabla}_p^c \cdot \mathbf{m}_c^{n+1} = - M_{pq} ( \rho_q^{n+1} - \rho_q^n ) / \Delta t = O(c_0^{-2})$; with the orthogonal decomposition $\mathbf{m}_h^{n+1} = \rho_0 \mathbf{v}_h^{n+1} + \nabla \tilde{Z}_h$, $\mathbf{v}_h^{n+1} \in \mathcal{U}_0$, of Lemma~\ref{lemma.v1.pressure}, $K_{pq} Z_q = - \tilde{\nabla}_p^c \cdot \mathbf{m}_c^{n+1}$ gives $\nabla \tilde{Z}_h = O(c_0^{-2})$ on the fixed mesh, so that the new data are again well prepared. In the explicit stage the velocity $\mathbf{m}_h / \tilde{\rho}_h$ tends to $\mathbf{m}_h / \rho_0$, so that the convective flux and the Rusanov flux of the momentum tend to $\rho_0$ times those of~\eqref{eqn.v1.conv} and~\eqref{eqn.v1.rusanov} for the velocity $\mathbf{m}_h / \rho_0$.
\end{proof}

\begin{lemma}[Stability of the acoustic subsystem of V1]
\label{lemma.v1.wce.acoustic}
For the isothermal equation of state, the pressure stage of V1, which maps $(\tilde{\rho}_h^n, \mathbf{m}_h^*)$ to $(\tilde{\rho}_h^{n+1}, \mathbf{m}_h^{n+1})$, satisfies on a periodic mesh, for every time step $\Delta t$ and with the acoustic energy~\eqref{eqn.ho.wce.acenergy},
\begin{equation}
	\mathcal{E}_{ac}(\tilde{\rho}_h^{n+1}, \mathbf{m}_h^{n+1}) = \mathcal{E}_{ac}(\tilde{\rho}_h^n, \mathbf{m}_h^*) - \frac{c_0^2}{2 \rho_0} \int\limits_\Omega \left( \tilde{\rho}_h^{n+1} - \tilde{\rho}_h^n \right)^2 d\mathbf{x} - \frac{\Delta t^2}{2 \rho_0} \int\limits_\Omega \left| \nabla \tilde{p}_h^{n+1} \right|^2 d\mathbf{x} \leq \mathcal{E}_{ac}(\tilde{\rho}_h^n, \mathbf{m}_h^*) .
	\label{eqn.v1.wce.acoustic}
\end{equation}
\end{lemma}
\begin{proof}
With $\mathbf{m}_h^* = \mathbf{m}_h^{n+1} + \Delta t \, \nabla \tilde{p}_h^{n+1}$ we have $\frac{1}{2 \rho_0} ( \| \mathbf{m}_h^{n+1} \|^2 - \| \mathbf{m}_h^* \|^2 ) = - \frac{\Delta t}{\rho_0} ( \mathbf{m}_h^{n+1}, \nabla \tilde{p}_h^{n+1} ) - \frac{\Delta t^2}{2 \rho_0} \| \nabla \tilde{p}_h^{n+1} \|^2$. Since $\nabla \tilde{p}_h = \nabla \tilde{p}_h'$ with $\tilde{p}_h' = c_0^2 ( \tilde{\rho}_h - \rho_0 )$, the first relation of~\eqref{eqn.ho.duality} and the continuity equation give $- \Delta t \, ( \mathbf{m}_h^{n+1}, \nabla \tilde{p}_h^{n+1} ) = \Delta t \, p_p'^{\,n+1} \tilde{\nabla}_p^c \cdot \mathbf{m}_c^{n+1} = - ( \tilde{p}_h'^{\,n+1}, \tilde{\rho}_h^{n+1} - \tilde{\rho}_h^n ) = - c_0^2 \, ( \tilde{\rho}_h^{n+1} - \rho_0, \tilde{\rho}_h^{n+1} - \tilde{\rho}_h^n )$, and $2 ( a, a - b ) = \| a \|^2 - \| b \|^2 + \| a - b \|^2$ with $a = \tilde{\rho}_h^{n+1} - \rho_0$ and $b = \tilde{\rho}_h^n - \rho_0$ gives~\eqref{eqn.v1.wce.acoustic}.
\end{proof}

\subsection{Incompressible MHD equations}
\label{app.v1.mhd}

The following two lemmas hold in all four variants, with the velocity $\mathbf{v}_h^n \in \mathcal{X}_h$ and the projection $\Pi_X$ of the variant defined in Section~\ref{sec.ho.mhd}.

\begin{lemma}[Divergence-free magnetic field]
\label{lemma.ho.mhd.div}
On a periodic mesh the induction equation~\eqref{eqn.ho.mhd.induction} satisfies $\tilde{\nabla}_p^c \cdot \mathbf{B}_c^{n+1} = \tilde{\nabla}_p^c \cdot \mathbf{B}_c^n$ for all $p$ and for any electric field in $\mathcal{W}_h^{N+1}$, and if $\mathbf{B}_h^0 = \overline{\mathbf{B}} + \nabla \times \tilde{\mathbf{a}}_h^0$ with a constant in-plane field $\overline{\mathbf{B}}$ and $\tilde{\mathbf{a}}_h^0 \in \mathcal{W}_h^{N+1}$, then with $\tilde{\mathbf{a}}_h^{n+1} = \tilde{\mathbf{a}}_h^n - \Delta t \, \tilde{\mathbf{E}}_h^n$ the relation $\mathbf{B}_h^n = \overline{\mathbf{B}} + \nabla \times \tilde{\mathbf{a}}_h^n$ and $\tilde{\nabla}_p^c \cdot \mathbf{B}_c^n = 0$ hold for all $n$. In particular, $\mathbf{B}_h^n$ is divergence-free in every triangle and its normal component is continuous across the edges.
\end{lemma}
\begin{proof}
The first statement follows from the first identity of~\eqref{eqn.ho.compat}, the second one from~\eqref{eqn.ho.exact} and from $\tilde{\nabla}_p^c \cdot \overline{\mathbf{B}} = - \overline{\mathbf{B}} \cdot \int_\Omega \nabla \psi_p \, d\mathbf{x} = 0$ on a periodic mesh, and the continuity of the normal component of the curl of a continuous finite element function is Proposition~2 of~\cite{abgrall2025simple}.
\end{proof}

\begin{lemma}[Exact energy exchange]
\label{lemma.ho.mhd.exchange}
In every variant the work of the discrete Lorentz force and the energy exchange of the discrete induction equation satisfy
\begin{equation}
	\int\limits_\Omega \mathbf{v}_h^n \cdot \mathbf{F}_h^n \, d\mathbf{x} - \int\limits_\Omega \mathbf{B}_h^n \cdot \nabla \times \tilde{\mathbf{E}}_h^n \, d\mathbf{x} = - \int\limits_\Omega \eta \, |\tilde{\mathbf{j}}_h^n|^2 \, d\mathbf{x} .
	\label{eqn.ho.mhd.exchange}
\end{equation}
\end{lemma}
\begin{proof}
By the second duality relation of~\eqref{eqn.ho.duality} and the definition of $\tilde{\mathbf{j}}_h^n$, $\int_\Omega \mathbf{B}_h^n \cdot \nabla \times \tilde{\mathbf{E}}_h^n \, d\mathbf{x} = \mathbf{E}_p^n \cdot M_{pq} \mathbf{j}_q^n = \int_\Omega \tilde{\mathbf{E}}_h^n \cdot \tilde{\mathbf{j}}_h^n \, d\mathbf{x}$, and by the adjointness of $\Pi_M$ with $\tilde{\mathbf{j}}_h^n \in \mathcal{W}_h^{N+1}$ and of $\Pi_X$ with $\mathbf{v}_h^n \in \mathcal{X}_h$, see~\eqref{eqn.ho.proj.adj}, the projections in~\eqref{eqn.ho.mhd.EF} can be dropped in both integrals of~\eqref{eqn.ho.mhd.exchange}. Since $\mathbf{v} \cdot ( \mathbf{j} \times \mathbf{B} ) = - \mathbf{j} \cdot ( \mathbf{v} \times \mathbf{B} )$, the work of the Lorentz force and the ideal part of the induction equation cancel exactly, and only the resistive term remains.
\end{proof}

\begin{theorem}[Energy balance of the MHD scheme of V1]
\label{theorem.v1.mhd}
Let $\mathcal{E}^n = \int_\Omega ( \frac{1}{2} \rho |\mathbf{v}_h^n|^2 + \frac{1}{2} |\mathbf{B}_h^n|^2 ) \, d\mathbf{x}$, let $R^n$ be the energy production of Lemma~\ref{lemma.v1.conv} of the convective operator without the Lorentz force, and let $\mathcal{G}^n = \int_\Omega ( \frac{1}{2} \rho |\mathbf{v}_h^* - \mathbf{v}_h^n|^2 + \frac{1}{2} |\mathbf{B}_h^{n+1} - \mathbf{B}_h^n|^2 ) \, d\mathbf{x}$. On a periodic mesh the scheme of Section~\ref{sec.ho.mhd.v1}, i.e. the explicit stage~\eqref{eqn.v1.conv} with the source $\Delta t \, D_{ac} \mathbf{F}_c^n$, the induction equation~\eqref{eqn.ho.mhd.induction}, the viscous stage~\eqref{eqn.v1.visc} and the pressure stage~\eqref{eqn.v1.pressure}, satisfies
\begin{equation}
	\mathcal{E}^{n+1} \leq \mathcal{E}^n + \Delta t \, R^n + \mathcal{G}^n - \Delta t \int\limits_\Omega \eta \, |\tilde{\mathbf{j}}_h^n|^2 \, d\mathbf{x} - \Delta t \int\limits_\Omega \mu \, \nabla \tilde{\mathbf{u}}_h : \nabla \tilde{\mathbf{u}}_h \, d\mathbf{x} - \int\limits_\Omega \frac{1}{2} \rho \, |\tilde{\mathbf{u}}_h - \tilde{\mathbf{w}}_h|^2 \, d\mathbf{x} - \frac{\Delta t^2}{2 \rho} \int\limits_\Omega \left| \nabla \tilde{p}_h^{n+1} \right|^2 d\mathbf{x},
	\label{eqn.v1.mhd.result}
\end{equation}
with equality for $\mu = 0$.
\end{theorem}
\begin{proof}
Testing the explicit stage with $\mathbf{v}_a^n$ gives $\rho \, ( \mathbf{v}_h^n, \mathbf{v}_h^* - \mathbf{v}_h^n ) = \Delta t \, R^n + \Delta t \, ( \mathbf{v}_h^n, \mathbf{F}_h^n )$, hence $\frac{1}{2} \rho \| \mathbf{v}_h^* \|^2 = \frac{1}{2} \rho \| \mathbf{v}_h^n \|^2 + \Delta t \, R^n + \Delta t \, ( \mathbf{v}_h^n, \mathbf{F}_h^n ) + \frac{1}{2} \rho \| \mathbf{v}_h^* - \mathbf{v}_h^n \|^2$, and by~\eqref{eqn.ho.mhd.induction} and~\eqref{eqn.ho.exact}, $\frac{1}{2} \| \mathbf{B}_h^{n+1} \|^2 = \frac{1}{2} \| \mathbf{B}_h^n \|^2 - \Delta t \, ( \mathbf{B}_h^n, \nabla \times \tilde{\mathbf{E}}_h^n ) + \frac{1}{2} \| \mathbf{B}_h^{n+1} - \mathbf{B}_h^n \|^2$. The sum of both relations and Lemma~\ref{lemma.ho.mhd.exchange} with $\mathcal{X}_h = \mathcal{U}_h^N$ give $\mathcal{E}^* = \mathcal{E}^n + \Delta t \, R^n + \mathcal{G}^n - \Delta t \int_\Omega \eta |\tilde{\mathbf{j}}_h^n|^2 \, d\mathbf{x}$ for the energy $\mathcal{E}^*$ of $\mathbf{v}_h^*$ and $\mathbf{B}_h^{n+1}$. The viscous and the pressure stage do not change the magnetic field, and Lemmas~\ref{lemma.v1.visc} and~\ref{lemma.v1.pressure} complete the proof.
\end{proof}

\subsection{Incompressible GPR model}
\label{app.v1.gpr}

As for the MHD equations, the following two lemmas hold in all four variants, with the velocity $\mathbf{v}_h^n \in \mathcal{X}_h$ and the projection $\Pi_X$ of the variant.

\begin{lemma}[Curl-free distortion field]
\label{lemma.ho.gpr.curl}
On a periodic mesh the distortion equation~\eqref{eqn.ho.gpr.distortion} satisfies $\tilde{\nabla}_p^c \times \mathbf{A}_c^{n+1} = \tilde{\nabla}_p^c \times \mathbf{A}_c^n$ row by row for all $p$ and for any $\tilde{\mathbf{z}}_h^n \in \mathcal{W}_h^{N+1}$, also in the presence of the dissipative term, and if $\mathbf{A}_h^0 = \overline{\mathbf{A}} + \nabla \tilde{\boldsymbol{\xi}}_h^0$ with a constant matrix $\overline{\mathbf{A}}$ and $\tilde{\boldsymbol{\xi}}_h^0 \in \mathcal{W}_h^{N+1}$, then with $\tilde{\boldsymbol{\xi}}_h^{n+1} = \tilde{\boldsymbol{\xi}}_h^n - \Delta t \, \tilde{\mathbf{z}}_h^n$ the relation $\mathbf{A}_h^n = \overline{\mathbf{A}} + \nabla \tilde{\boldsymbol{\xi}}_h^n$ holds for all $n$. In particular, every row of $\mathbf{A}_h^n$ is curl-free in every triangle and its tangential component is continuous across the edges.
\end{lemma}
\begin{proof}
The first statement follows from the third identity of~\eqref{eqn.ho.compat}, the second one from~\eqref{eqn.ho.exact}, and the continuity of the tangential derivatives of a continuous finite element function is Proposition~1 of~\cite{abgrall2025simple}.
\end{proof}

\begin{lemma}[Exact energy exchange]
\label{lemma.ho.gpr.exchange}
In every variant the work of the discrete elastic force and the energy exchange of the discrete distortion equation satisfy
\begin{equation}
	\int\limits_\Omega \mathbf{v}_h^n \cdot \mathbf{F}_h^n \, d\mathbf{x} - \int\limits_\Omega \boldsymbol{\alpha}_h^n : \nabla \tilde{\mathbf{z}}_h^n \, d\mathbf{x} = - \int\limits_\Omega \zeta \, |\tilde{\mathbf{d}}_h^n|^2 \, d\mathbf{x} .
	\label{eqn.ho.gpr.exchange}
\end{equation}
\end{lemma}
\begin{proof}
By the third duality relation of~\eqref{eqn.ho.duality} and the definition of $\tilde{\mathbf{d}}_h^n$, $\int_\Omega \boldsymbol{\alpha}_h^n : \nabla \tilde{\mathbf{z}}_h^n \, d\mathbf{x} = - \mathbf{z}_p^n \cdot M_{pq} \mathbf{d}_q^n = - \int_\Omega \tilde{\mathbf{z}}_h^n \cdot \tilde{\mathbf{d}}_h^n \, d\mathbf{x}$. With the adjointness~\eqref{eqn.ho.proj.adj} of $\Pi_M$ and of $\Pi_X$ the projections in~\eqref{eqn.ho.gpr.zF} can be dropped in both integrals, and since $( \mathbf{A} \mathbf{v} ) \cdot \mathbf{d} = \mathbf{v} \cdot \mathbf{A}^T \mathbf{d}$, the work of the elastic force cancels exactly with the transport part of $\tilde{\mathbf{z}}_h^n$, and only the dissipative term remains.
\end{proof}
\begin{theorem}[Energy balance of the GPR scheme of V1]
\label{theorem.v1.gpr}
Let $\mathcal{E}^n = \int_\Omega ( \frac{1}{2} \rho |\mathbf{v}_h^n|^2 + \mathcal{E}_s(\mathbf{A}_h^n) ) \, d\mathbf{x}$, let $R^n$ be the energy production of Lemma~\ref{lemma.v1.conv} of the convective operator without the elastic force, $\mathcal{G}^n = \frac{1}{2} \rho \, \| \mathbf{v}_h^* - \mathbf{v}_h^n \|^2$, and
\begin{equation}
	\mathcal{G}_s^n = \int\limits_\Omega \left( \mathcal{E}_s(\mathbf{A}_h^{n+1}) - \mathcal{E}_s(\mathbf{A}_h^n) - \boldsymbol{\alpha}(\mathbf{A}_h^n) : \left( \mathbf{A}_h^{n+1} - \mathbf{A}_h^n \right) \right) d\mathbf{x} .
	\label{eqn.ho.gpr.Gamma}
\end{equation}
On a periodic mesh the scheme of Section~\ref{sec.ho.gpr.v1}, i.e. the explicit stage~\eqref{eqn.v1.conv} with the source $\Delta t \, D_{ac} \mathbf{F}_c^n$, the distortion equation~\eqref{eqn.ho.gpr.distortion}, the viscous stage~\eqref{eqn.v1.visc} and the pressure stage~\eqref{eqn.v1.pressure}, satisfies
\begin{equation}
	\mathcal{E}^{n+1} \leq \mathcal{E}^n + \Delta t \, R^n + \mathcal{G}^n + \mathcal{G}_s^n - \Delta t \int\limits_\Omega \zeta \, |\tilde{\mathbf{d}}_h^n|^2 \, d\mathbf{x} - \Delta t \int\limits_\Omega \mu \, \nabla \tilde{\mathbf{u}}_h : \nabla \tilde{\mathbf{u}}_h \, d\mathbf{x} - \int\limits_\Omega \frac{1}{2} \rho \, |\tilde{\mathbf{u}}_h - \tilde{\mathbf{w}}_h|^2 \, d\mathbf{x} - \frac{\Delta t^2}{2 \rho} \int\limits_\Omega \left| \nabla \tilde{p}_h^{n+1} \right|^2 d\mathbf{x},
	\label{eqn.v1.gpr.result}
\end{equation}
with equality for $\mu = 0$.
\end{theorem}
\begin{proof}
Since $\mathbf{A}_h^{n+1} - \mathbf{A}_h^n \in \mathcal{U}_h^N$, the adjointness~\eqref{eqn.ho.proj.adj} of $\Pi_D$, \eqref{eqn.ho.gpr.distortion} and~\eqref{eqn.ho.exact} give $\int_\Omega \boldsymbol{\alpha}(\mathbf{A}_h^n) : ( \mathbf{A}_h^{n+1} - \mathbf{A}_h^n ) \, d\mathbf{x} = - \Delta t \int_\Omega \boldsymbol{\alpha}_h^n : \nabla \tilde{\mathbf{z}}_h^n \, d\mathbf{x}$, so that the elastic energy changes by $- \Delta t \int_\Omega \boldsymbol{\alpha}_h^n : \nabla \tilde{\mathbf{z}}_h^n \, d\mathbf{x} + \mathcal{G}_s^n$. The kinetic energy is treated as in the proof of Theorem~\ref{theorem.v1.mhd}, and Lemma~\ref{lemma.ho.gpr.exchange} with $\mathcal{X}_h = \mathcal{U}_h^N$ and Lemmas~\ref{lemma.v1.visc} and~\ref{lemma.v1.pressure} complete the proof.
\end{proof}

The term $\mathcal{G}_s^n$ is of second order in $\Delta t$ but has no sign, since $\mathcal{E}_s$ is not convex.

\paragraph{Strain relaxation} The following statements hold in all four variants, with the velocity $\mathbf{v}_h^n \in \mathcal{X}_h$ of the variant; the integrals of $\mathcal{E}_s(\mathbf{A}_h)$ and of $\boldsymbol{\alpha}(\mathbf{A}_h) \, \phi_c$ are evaluated with the quadrature rule of Section~\ref{sec.ho.gpr}, which integrates them exactly for $N \leq 3$.

\begin{lemma}[Implicit source stage]
\label{lemma.ho.gpr.source}
Let $\mathbf{A}_h^* \in \mathcal{U}_h^N$, $\kappa > 0$ and
\begin{equation}
	\Phi(\mathbf{B}_h) = \frac{1}{2} \| \mathbf{B}_h - \mathbf{A}_h^* \|^2 + \kappa \int\limits_\Omega \mathcal{E}_s(\mathbf{B}_h) \, d\mathbf{x}, \qquad \mathbf{B}_h \in \mathcal{U}_h^N .
	\label{eqn.ho.gpr.Phi}
\end{equation}
Then $\Phi$ has a minimizer in $\mathcal{U}_h^N$, the stationary points of $\Phi$ are the solutions of
\begin{equation}
	\mathbf{A}_h - \mathbf{A}_h^* + \kappa \, \Pi_D \boldsymbol{\alpha}(\mathbf{A}_h) = 0,
	\label{eqn.ho.gpr.source.stage}
\end{equation}
i.e. of the implicit stage~\eqref{eqn.ho.gpr.source} with $\kappa = a_{ii} \Delta t / \theta_1$ and the explicit part $\mathbf{A}_h^*$, and every solution with $\Phi(\mathbf{A}_h) \leq \Phi(\mathbf{A}_h^*)$, in particular every minimizer, satisfies
\begin{equation}
	\int\limits_\Omega \mathcal{E}_s(\mathbf{A}_h) \, d\mathbf{x} \leq \int\limits_\Omega \mathcal{E}_s(\mathbf{A}_h^*) \, d\mathbf{x} - \frac{1}{2 \kappa} \| \mathbf{A}_h - \mathbf{A}_h^* \|^2 = \int\limits_\Omega \mathcal{E}_s(\mathbf{A}_h^*) \, d\mathbf{x} - \frac{\kappa}{2} \| \Pi_D \boldsymbol{\alpha}(\mathbf{A}_h) \|^2 .
	\label{eqn.ho.gpr.source.energy}
\end{equation}
\end{lemma}
\begin{proof}
$\Phi$ is continuous on the finite-dimensional space $\mathcal{U}_h^N$, and $\Phi(\mathbf{B}_h) \geq \frac{1}{2} \| \mathbf{B}_h - \mathbf{A}_h^* \|^2$ since $\mathcal{E}_s \geq 0$, so that $\Phi$ has a minimizer. For $\delta \mathbf{B}_h \in \mathcal{U}_h^N$ the first variation of $\Phi$ is $( \mathbf{B}_h - \mathbf{A}_h^*, \delta \mathbf{B}_h ) + \kappa \, ( \boldsymbol{\alpha}(\mathbf{B}_h), \delta \mathbf{B}_h ) = ( \mathbf{B}_h - \mathbf{A}_h^* + \kappa \, \Pi_D \boldsymbol{\alpha}(\mathbf{B}_h), \delta \mathbf{B}_h )$ by the adjointness~\eqref{eqn.ho.proj.adj} of $\Pi_D$, and it vanishes for all $\delta \mathbf{B}_h$ if and only if~\eqref{eqn.ho.gpr.source.stage} holds. The inequality $\Phi(\mathbf{A}_h) \leq \Phi(\mathbf{A}_h^*) = \kappa \int_\Omega \mathcal{E}_s(\mathbf{A}_h^*) \, d\mathbf{x}$ is the inequality in~\eqref{eqn.ho.gpr.source.energy}, and the equality follows from~\eqref{eqn.ho.gpr.source.stage}.
\end{proof}

The implicit source stage is thus the minimizing movement step of the $L^2$ gradient flow $\theta_1 \, \partial_t \mathbf{A}_h = - \Pi_D \boldsymbol{\alpha}(\mathbf{A}_h)$ of the elastic energy in $\mathcal{U}_h^N$, and Lemma~\ref{lemma.ho.gpr.source} holds for every ratio $\Delta t / \theta_1$ and needs no convexity of $\mathcal{E}_s$, in contrast to the explicit term $\mathcal{G}_s^n$. Since $\mathcal{E}_s$ is not convex, $\Phi$ can have several stationary points for large $\kappa$; for small $\kappa$ the solution near $\mathbf{A}_h^*$ is unique, Newton's method started at $\mathbf{A}_h^*$ converges to it, and the condition $\Phi(\mathbf{A}_h) \leq \Phi(\mathbf{A}_h^*)$ can be checked for the computed solution.

\begin{proposition}[Energy balance with strain relaxation]
\label{prop.ho.gpr.relax}
Let one time step of the GPR scheme of a variant be completed by the terms~\eqref{eqn.ho.gpr.rot}, i.e. the force $\mathbf{F}_{w,h}^n$ is added to the explicit stage of the velocity and the distortion field is first advanced explicitly, $\mathbf{A}_h^* = \mathbf{A}_h^n - \Delta t \, \nabla \tilde{\mathbf{z}}_h^n + \Delta t \, \mathbf{r}_h^n$, and let the source be treated as the implicit stage $\mathbf{A}_h^{n+1} - \mathbf{A}_h^* + \frac{\Delta t}{\theta_1} \Pi_D \boldsymbol{\alpha}(\mathbf{A}_h^{n+1}) = 0$ with $\Phi(\mathbf{A}_h^{n+1}) \leq \Phi(\mathbf{A}_h^*)$ and $\kappa = \Delta t / \theta_1$ in~\eqref{eqn.ho.gpr.Phi}. Then the energy balance of the variant, Theorem~\ref{theorem.v1.gpr}, \ref{theorem.ho.gpr}, \ref{theorem.v3.gpr} or~\ref{theorem.v4.gpr}, holds with $\mathbf{A}_h^{n+1}$ replaced by $\mathbf{A}_h^*$ in $\mathcal{G}_s^n$ and with the additional term $- \frac{\Delta t}{2 \theta_1} \| \Pi_D \boldsymbol{\alpha}(\mathbf{A}_h^{n+1}) \|^2$ on the right-hand side.
\end{proposition}
\begin{proof}
For the kinetic energy and $\int_\Omega \mathcal{E}_s(\mathbf{A}_h^*) \, d\mathbf{x}$ the proof of the theorem of the variant applies, with $\mathbf{A}_h^*$ in place of $\mathbf{A}_h^{n+1}$; the additional force contributes the work $\Delta t \int_\Omega \mathbf{v}_h^n \cdot \mathbf{F}_{w,h}^n \, d\mathbf{x}$ and, by the adjointness of $\Pi_D$, the additional rate contributes $\Delta t \sum_i \int_\Omega \boldsymbol{\alpha}_{h,i}^n \cdot \mathbf{r}_{h,i}^n \, d\mathbf{x}$ to the change of the elastic energy, and the two cancel by~\eqref{eqn.ho.gpr.rot.exchange}. Lemma~\ref{lemma.ho.gpr.source} with $\kappa = \Delta t / \theta_1$ then gives $\int_\Omega \mathcal{E}_s(\mathbf{A}_h^{n+1}) \, d\mathbf{x} \leq \int_\Omega \mathcal{E}_s(\mathbf{A}_h^*) \, d\mathbf{x} - \frac{\Delta t}{2 \theta_1} \| \Pi_D \boldsymbol{\alpha}(\mathbf{A}_h^{n+1}) \|^2$.
\end{proof}

\begin{lemma}[Ideal fluid limit]
\label{lemma.ho.gpr.limit}
Let $\mathbf{A}_h$ be a solution of~\eqref{eqn.ho.gpr.source.stage} with $\Phi(\mathbf{A}_h) \leq \Phi(\mathbf{A}_h^*)$ and $\kappa = a_{ii} \Delta t / \theta_1$. Then
\begin{equation}
	\| \Pi_D \boldsymbol{\alpha}(\mathbf{A}_h) \|^2 \leq \frac{2 \theta_1}{a_{ii} \Delta t} \int\limits_\Omega \mathcal{E}_s(\mathbf{A}_h^*) \, d\mathbf{x} .
	\label{eqn.ho.gpr.limit}
\end{equation}
Hence, for $\theta_1 \to 0$ at fixed mesh, time step and $\mathbf{A}_h^*$, the projection $\boldsymbol{\alpha}_h = \Pi_D \boldsymbol{\alpha}(\mathbf{A}_h)$ of the stage tends to zero, and with it the elastic force $\mathbf{F}_h$ of~\eqref{eqn.ho.gpr.zF} and the force $\mathbf{F}_{w,h}$ of~\eqref{eqn.ho.gpr.rot}, which are linear in $\boldsymbol{\alpha}_h$ for given $\mathbf{A}_h$, as long as $\mathbf{A}_h$ remains bounded: in every stage with $a_{ii} > 0$ the velocity is advanced as by the scheme of the variant for the incompressible Euler equations.
\end{lemma}
\begin{proof}
By~\eqref{eqn.ho.gpr.source.energy}, $\frac{\kappa}{2} \| \Pi_D \boldsymbol{\alpha}(\mathbf{A}_h) \|^2 \leq \int_\Omega \mathcal{E}_s(\mathbf{A}_h^*) \, d\mathbf{x} - \int_\Omega \mathcal{E}_s(\mathbf{A}_h) \, d\mathbf{x} \leq \int_\Omega \mathcal{E}_s(\mathbf{A}_h^*) \, d\mathbf{x}$, since $\mathcal{E}_s \geq 0$. The weak divergence $\tilde{\mathbf{d}}_h$ in~\eqref{eqn.ho.gpr.zF} is linear in $\boldsymbol{\alpha}_h$, and so are $\mathbf{F}_h = - \Pi_X ( \mathbf{A}_h^T \tilde{\mathbf{d}}_h )$ and $\mathbf{F}_{w,h}$ for given $\mathbf{A}_h$ and $\tilde{c}_{h,i}$.
\end{proof}

\subsection{Implicit-explicit stages}
\label{app.v1.imex}

Every stage~\eqref{eqn.imex.stage} of the IMEX schemes consists of an explicit predictor, which is a linear combination of convective and viscous rates, of a viscous stage and of a pressure stage. For the Euler and Navier-Stokes equations every rate, the viscous stage and the pressure stage conserve the total momentum by Lemmas~\ref{lemma.v1.conv}, \ref{lemma.v1.visc} and~\ref{lemma.v1.pressure}, so that the total momentum is conserved in every stage; for these equations and for the MHD and GPR systems every pressure stage is the orthogonal projection onto $\mathcal{U}_0$, so that the discrete divergence-free condition holds exactly in every stage, and, since Lemmas~\ref{lemma.ho.mhd.div} and~\ref{lemma.ho.gpr.curl} hold for any electric field and any potential in $\mathcal{W}_h^{N+1}$, the stage fields~\eqref{eqn.imex.fields} remain exactly divergence-free, respectively curl-free; for the weakly compressible Euler equations the total mass and the total momentum are conserved in every stage, as in Proposition~\ref{prop.v1.wce}. The energy relations do not carry over to the complete IMEX step, since the predictor combines the rates of several stages.

\section{Analysis of V2}
\label{app.v2}

In this appendix we prove the properties of V2 of Sections~\ref{sec.ho.euler.v2}, \ref{sec.ho.wce.v2}, \ref{sec.ho.mhd.v2} and~\ref{sec.ho.gpr.v2}, with the notation of Appendix~\ref{app.v1}. The kinetic energy is the energy~\eqref{eqn.ho.energy} of the continuous state velocity $\tilde{\mathbf{v}}_h \in \mathcal{W}_h^{N+1}$, and the flux velocity $\mathbf{v}_h \in \mathcal{U}_h^N$ carries the mass fluxes.

\subsection{Incompressible Euler and Navier-Stokes equations}
\label{app.v2.euler}

\begin{lemma}[Algebraic structure of the convective operator]
\label{lemma.ho.bpq}
If the flux velocity satisfies~\eqref{eqn.ho.divfree}, the matrix~\eqref{eqn.ho.bpq} is antisymmetric, $b_{qp}^n = - b_{pq}^n$, and all its row sums and column sums vanish. Consequently, the convective operator can be written as a sum of antisymmetric fluxes between the degrees of freedom,
\begin{equation}
	\sum_q b_{pq}^n \, \mathbf{v}_q^n = \sum_q 2 \, b_{pq}^n \, \frac{1}{2} \left( \mathbf{v}_p^n + \mathbf{v}_q^n \right),
	\label{eqn.ho.graph}
\end{equation}
where for once the sums are written explicitly and no summation over $p$ is implied, and it satisfies
\begin{equation}
	\sum_p b_{pq}^n = 0, \qquad \mathbf{v}_p^n \cdot b_{pq}^n \, \mathbf{v}_q^n = 0 .
	\label{eqn.ho.bpq.prop}
\end{equation}
\end{lemma}
\begin{proof}
The antisymmetry is obvious from~\eqref{eqn.ho.bpq}. With $\sum_q \psi_q = 1$ the row sums are $\sum_q b_{pq}^n = \frac{1}{2} \int_\Omega \mathbf{m}_h^n \cdot \nabla \psi_p \, d\mathbf{x} = - \frac{1}{2} \rho \, \tilde{\nabla}_p^c \cdot \mathbf{v}_c^n = 0$ by~\eqref{eqn.ho.divfree}, and the column sums vanish by antisymmetry. Adding $\sum_q b_{pq}^n \mathbf{v}_p^n = 0$ to the left-hand side gives~\eqref{eqn.ho.graph}, and the second relation of~\eqref{eqn.ho.bpq.prop} is a consequence of the antisymmetry.
\end{proof}

The first relation of~\eqref{eqn.ho.bpq.prop} is the conservation of momentum and the second one the conservation of kinetic energy by the convective operator. In the conservative and in the convective form the energy relation would require that $\frac{1}{2} |\tilde{\mathbf{v}}_h|^2$, a continuous piecewise polynomial of degree $2N+2$, belongs to the test space $\mathcal{W}_h^{N+1}$, while in the skew-symmetric form the kinetic energy is conserved independently of the divergence-free condition, and the conservation of momentum follows from~\eqref{eqn.ho.divfree}, since every component of $\tilde{\mathbf{v}}_h$ belongs to the test space $\mathcal{W}_h^{N+1}$.

\begin{lemma}[Energy of the transport-diffusion stage]
\label{lemma.ho.conv}
Let $\delta \tilde{\mathbf{v}}_h = \psi_p \, \delta \mathbf{v}_p$ be the increment of the explicit Euler step of the convective operator, $\rho M_{pq} \delta \mathbf{v}_q = \Delta t \, b_{pq}^n \mathbf{v}_q^n$, and $\mathcal{G}^n = \int_\Omega \frac{1}{2} \rho \, |\delta \tilde{\mathbf{v}}_h|^2 \, d\mathbf{x}$ its energy gain. On a periodic mesh the transport-diffusion stage~\eqref{eqn.ho.conv} conserves the total momentum, $\int_\Omega \rho \, \tilde{\mathbf{v}}_h^* \, d\mathbf{x} = \int_\Omega \rho \, \tilde{\mathbf{v}}_h^n \, d\mathbf{x}$, and satisfies
\begin{equation}
	\mathcal{E}^* \leq \mathcal{E}^n + \mathcal{G}^n - \Delta t \int\limits_\Omega \mu \, \nabla \tilde{\mathbf{v}}_h^* : \nabla \tilde{\mathbf{v}}_h^* \, d\mathbf{x},
	\label{eqn.ho.conv.result}
\end{equation}
with equality for $\mu = 0$.
\end{lemma}
\begin{proof}
Summation of~\eqref{eqn.ho.conv} over $p$ gives the conservation of momentum, since $\sum_p M_{pq} = \int_\Omega \psi_q \, d\mathbf{x}$, $\sum_p K_{pq} = 0$ and $\sum_p b_{pq}^n = 0$. With $\mathbf{a} = \tilde{\mathbf{v}}_h^*$, $\mathbf{b} = \tilde{\mathbf{v}}_h^n$ and the $L^2$ scalar product $(\cdot, \cdot)$, the transport-diffusion stage tested with $\mathbf{v}_p^*$ reads $\rho ( \mathbf{a}, \mathbf{a} - \mathbf{b} ) + \Delta t \mu ( \nabla \mathbf{a}, \nabla \mathbf{a} ) = \rho ( \mathbf{a}, \delta \tilde{\mathbf{v}}_h )$. With $2 ( \mathbf{a}, \mathbf{a} - \mathbf{b} ) = \| \mathbf{a} \|^2 - \| \mathbf{b} \|^2 + \| \mathbf{a} - \mathbf{b} \|^2$, with $\rho ( \mathbf{b}, \delta \tilde{\mathbf{v}}_h ) = \Delta t \, \mathbf{v}_p^n \cdot b_{pq}^n \mathbf{v}_q^n = 0$ by~\eqref{eqn.ho.bpq.prop} and with $\rho ( \mathbf{a} - \mathbf{b}, \delta \tilde{\mathbf{v}}_h ) \leq \frac{1}{2} \rho \| \mathbf{a} - \mathbf{b} \|^2 + \mathcal{G}^n$ we obtain~\eqref{eqn.ho.conv.result}. For $\mu = 0$ we have $\mathbf{a} - \mathbf{b} = \delta \tilde{\mathbf{v}}_h$, and all inequalities become equalities.
\end{proof}

In the semi-discrete limit $\Delta t \to 0$ the gain $\mathcal{G}^n = O(\Delta t^2)$ disappears, and the transport-diffusion stage changes the kinetic energy only by the viscous dissipation, as in the continuous energy equation~\eqref{eqn.pde.ns.energy}.
\begin{proposition}[Conservation and discrete divergence]
\label{prop.ho.cons}
On a periodic mesh the scheme~\eqref{eqn.ho.conv}, \eqref{eqn.ho.proj.step}--\eqref{eqn.ho.nodal} conserves the total momentum $\int_\Omega \rho \, \tilde{\mathbf{v}}_h \, d\mathbf{x}$, and the flux velocity satisfies the discrete divergence-free condition $\tilde{\nabla}_p^c \cdot \mathbf{v}_c^{n+1} = 0$ exactly for all $p$.
\end{proposition}
\begin{proof}
The transport-diffusion stage conserves momentum by Lemma~\ref{lemma.ho.conv}, and by~\eqref{eqn.ho.proj.cons} $\int_\Omega \Pi_M \mathbf{g}_h \, d\mathbf{x} = \int_\Omega \nabla \tilde{p}_h^{n+1} \, d\mathbf{x} = 0$ on a periodic domain. The divergence-free condition holds by construction of~\eqref{eqn.ho.pressure}.
\end{proof}

\begin{lemma}[Energy of the pressure stage]
\label{lemma.ho.pressure}
The pressure stage~\eqref{eqn.ho.proj.step}--\eqref{eqn.ho.nodal} satisfies
\begin{equation}
	\mathcal{E}^{n+1} = \mathcal{E}^* - \frac{\Delta t^2}{\rho} \left( \int\limits_\Omega |\mathbf{g}_h|^2 \, d\mathbf{x} - \frac{1}{2} \int\limits_\Omega \left| \Pi_M \mathbf{g}_h \right|^2 d\mathbf{x} \right) \leq \mathcal{E}^* - \frac{\Delta t^2}{2 \rho} \int\limits_\Omega |\mathbf{g}_h|^2 \, d\mathbf{x} .
	\label{eqn.ho.pressure.result}
\end{equation}
\end{lemma}
\begin{proof}
From~\eqref{eqn.ho.nodal}, $\mathcal{E}^{n+1} - \mathcal{E}^* = - \Delta t \int_\Omega \tilde{\mathbf{v}}_h^* \cdot \Pi_M \mathbf{g}_h \, d\mathbf{x} + \frac{\Delta t^2}{2 \rho} \int_\Omega |\Pi_M \mathbf{g}_h|^2 \, d\mathbf{x}$. Applying the adjointness~\eqref{eqn.ho.proj.adj} first to $\Pi_M$, with $\tilde{\mathbf{v}}_h^* \in \mathcal{W}_h^{N+1}$, and then to $\Pi_D$, with $\mathbf{g}_h \in \mathcal{U}_h^N$, and using~\eqref{eqn.ho.proj.step}, we obtain
\begin{equation}
	\int\limits_\Omega \tilde{\mathbf{v}}_h^* \cdot \Pi_M \mathbf{g}_h \, d\mathbf{x} = \int\limits_\Omega \mathbf{v}_h^* \cdot \mathbf{g}_h \, d\mathbf{x} = \int\limits_\Omega \mathbf{v}_h^{n+1} \cdot \nabla \tilde{p}_h^{n+1} \, d\mathbf{x} + \frac{\Delta t}{\rho} \int\limits_\Omega |\mathbf{g}_h|^2 \, d\mathbf{x},
	\label{eqn.ho.pressure.proof}
\end{equation}
and the first integral on the right vanishes by the first duality relation of~\eqref{eqn.ho.duality} and the divergence-free condition of $\mathbf{v}_h^{n+1}$. This gives the identity in~\eqref{eqn.ho.pressure.result}, and the inequality follows from~\eqref{eqn.ho.proj.bound}.
\end{proof}

\begin{theorem}[Energy balance of the complete time step]
\label{theorem.ho.euler}
On a periodic mesh, the scheme~\eqref{eqn.ho.conv}, \eqref{eqn.ho.proj.step}--\eqref{eqn.ho.nodal} for the incompressible Navier-Stokes equations, and for $\mu = 0$ for the incompressible Euler equations, satisfies
\begin{equation}
	\mathcal{E}^{n+1} \leq \mathcal{E}^n + \mathcal{G}^n - \Delta t \int\limits_\Omega \mu \, \nabla \tilde{\mathbf{v}}_h^* : \nabla \tilde{\mathbf{v}}_h^* \, d\mathbf{x} - \frac{\Delta t^2}{2 \rho} \int\limits_\Omega \left| \nabla \tilde{p}_h^{n+1} \right|^2 d\mathbf{x} .
	\label{eqn.ho.euler.result}
\end{equation}
\end{theorem}
\begin{proof}
Combine Lemmas~\ref{lemma.ho.conv} and~\ref{lemma.ho.pressure}.
\end{proof}

The only term in~\eqref{eqn.ho.euler.result} that can increase the kinetic energy is the explicit Euler gain $\mathcal{G}^n$ of the central convective operator.

\subsection{Weakly compressible Euler equations}
\label{app.v2.wce}

\begin{proposition}[Conservation]
\label{prop.ho.wce.cons}
On a periodic mesh the scheme~\eqref{eqn.ho.wce.conv}--\eqref{eqn.ho.wce.nodal} conserves the total mass $\int_\Omega \tilde{\rho}_h \, d\mathbf{x}$ and the total momentum $\int_\Omega \tilde{\mathbf{m}}_h \, d\mathbf{x}$.
\end{proposition}
\begin{proof}
Summation of the continuity equation over $p$ gives the conservation of mass, since $\sum_p \tilde{\nabla}_p^c \cdot \mathbf{m}_c = - \int_\Omega \nabla ( \sum_p \psi_p ) \cdot \mathbf{m}_h \, d\mathbf{x} = 0$. For the momentum, the column sums of $b_{pq}^n$ are now $\sum_p b_{pq}^n = - \frac{1}{2} \int_\Omega \mathbf{m}_h^n \cdot \nabla \psi_q \, d\mathbf{x} = \frac{1}{2} \tilde{\nabla}_q^c \cdot \mathbf{m}_c^n = \frac{1}{2} M_{qr} ( \nabla_h \cdot \mathbf{m}_h^n )_r$, hence the summation of the right-hand side of~\eqref{eqn.ho.wce.conv} over $p$ gives $\frac{\Delta t}{2} \mathbf{v}_q^n M_{qr} ( \nabla_h \cdot \mathbf{m}_h^n )_r - \frac{\Delta t}{2} \int_\Omega \tilde{\mathbf{v}}_h^n \nabla_h \cdot \mathbf{m}_h^n \, d\mathbf{x} = 0$. The pressure stage conserves momentum as in Proposition~\ref{prop.ho.cons}.
\end{proof}

\begin{proposition}[Asymptotic-preserving property]
\label{prop.ho.wce.ap}
Consider the isothermal equation of state with $p = p_0 + p'$, $p_0 = c_0^2 \rho_0$, and well-prepared data at $t^n$, i.e. $\tilde{\rho}_h^n = \rho_0 + O(c_0^{-2})$, $\nabla_h \cdot \mathbf{m}_h^n = O(c_0^{-2})$ and $\mathbf{m}_h^n = \rho_0 \mathbf{v}_h^n + O(c_0^{-2})$ with $\tilde{\nabla}_p^c \cdot \mathbf{v}_c^n = 0$, and assume that the pressure deviations stay bounded for $c_0 \to \infty$. Then, in the limit $c_0 \to \infty$, the time step of the scheme~\eqref{eqn.ho.wce.conv}--\eqref{eqn.ho.wce.nodal} reduces to the time step~\eqref{eqn.ho.conv}, \eqref{eqn.ho.proj.step}--\eqref{eqn.ho.nodal} of the scheme for the incompressible Euler equations with the density $\rho_0$, and the transport-diffusion stage contains no acoustic terms.
\end{proposition}
\begin{proof}
With $\rho(p) = \rho_0 + p' / c_0^2$ and since the constants lie in the kernel of $\mathbb{K}$, the pressure system~\eqref{eqn.ho.wce.pressure} reads $c_0^{-2} M_{pq} p_q'^{\,n+1} + \Delta t^2 K_{pq} p_q'^{\,n+1} = M_{pq} ( \rho_q^n - \rho_0 ) - \Delta t \, \tilde{\nabla}_p^c \cdot \mathbf{m}_c^*$. For $c_0 \to \infty$ the first term on both sides vanishes, and the limit system is $\frac{\Delta t}{\rho_0} K_{pq} p_q'^{\,n+1} = - \tilde{\nabla}_p^c \cdot ( \mathbf{m}_c^* / \rho_0 )$, i.e.~\eqref{eqn.ho.pressure} with $\rho = \rho_0$. The new density is $\rho_0 + O(c_0^{-2})$, hence $\nabla_h \cdot \mathbf{m}_h^{n+1} = - ( \tilde{\rho}_h^{n+1} - \tilde{\rho}_h^n ) / \Delta t \to 0$ and the new data are again well prepared. In the limit the last term of~\eqref{eqn.ho.wce.conv} vanishes, $\mathbf{v}_q^n = \mathbf{m}_q^n / \rho_0$, and $b_{pq}^n$ is computed with the mass flux $\rho_0 \mathbf{v}_h^n$ of a divergence-free flux velocity, so that~\eqref{eqn.ho.wce.conv} coincides with~\eqref{eqn.ho.conv} for $\mu = 0$, and~\eqref{eqn.ho.wce.proj} and~\eqref{eqn.ho.wce.nodal} coincide with~\eqref{eqn.ho.proj.step} and~\eqref{eqn.ho.nodal}.
\end{proof}

\begin{lemma}[Stability of the acoustic subsystem]
\label{lemma.ho.wce.acoustic}
For the isothermal equation of state, the pressure stage~\eqref{eqn.ho.wce.proj}--\eqref{eqn.ho.wce.nodal}, which maps $(\tilde{\rho}_h^n, \tilde{\mathbf{m}}_h^*)$ to $(\tilde{\rho}_h^{n+1}, \tilde{\mathbf{m}}_h^{n+1})$, satisfies on a periodic mesh, for every time step $\Delta t$,
\begin{equation}
	\mathcal{E}_{ac}(\tilde{\rho}_h^{n+1}, \tilde{\mathbf{m}}_h^{n+1}) = \mathcal{E}_{ac}(\tilde{\rho}_h^n, \tilde{\mathbf{m}}_h^*) - \frac{c_0^2}{2 \rho_0} \int\limits_\Omega \left( \tilde{\rho}_h^{n+1} - \tilde{\rho}_h^n \right)^2 d\mathbf{x} - \frac{\Delta t^2}{\rho_0} \left( \int\limits_\Omega |\mathbf{g}_h|^2 \, d\mathbf{x} - \frac{1}{2} \int\limits_\Omega \left| \Pi_M \mathbf{g}_h \right|^2 d\mathbf{x} \right) \leq \mathcal{E}_{ac}(\tilde{\rho}_h^n, \tilde{\mathbf{m}}_h^*) .
	\label{eqn.ho.wce.acoustic}
\end{equation}
\end{lemma}
\begin{proof}
As in the proof of Lemma~\ref{lemma.ho.pressure}, with $\mathbf{m}_h^* = \mathbf{m}_h^{n+1} + \Delta t \, \mathbf{g}_h$,
\begin{equation}
	\int\limits_\Omega \frac{|\tilde{\mathbf{m}}_h^{n+1}|^2 - |\tilde{\mathbf{m}}_h^*|^2}{2 \rho_0} \, d\mathbf{x} = - \frac{\Delta t}{\rho_0} \int\limits_\Omega \mathbf{m}_h^{n+1} \cdot \nabla \tilde{p}_h^{n+1} \, d\mathbf{x} - \frac{\Delta t^2}{\rho_0} \left( \int\limits_\Omega |\mathbf{g}_h|^2 \, d\mathbf{x} - \frac{1}{2} \int\limits_\Omega \left| \Pi_M \mathbf{g}_h \right|^2 d\mathbf{x} \right).
	\label{eqn.ho.wce.proof}
\end{equation}
By the first relation of~\eqref{eqn.ho.duality} and the continuity equation in~\eqref{eqn.ho.wce.proj}, $- \Delta t \int_\Omega \mathbf{m}_h^{n+1} \cdot \nabla \tilde{p}_h^{n+1} \, d\mathbf{x} = \Delta t \, p_p^{n+1} \tilde{\nabla}_p^c \cdot \mathbf{m}_c^{n+1} = - \int_\Omega \tilde{p}_h^{n+1} ( \tilde{\rho}_h^{n+1} - \tilde{\rho}_h^n ) \, d\mathbf{x} = - c_0^2 \int_\Omega \tilde{\rho}_h^{n+1} ( \tilde{\rho}_h^{n+1} - \tilde{\rho}_h^n ) \, d\mathbf{x}$, and with $2 a ( a - b ) = a^2 - b^2 + ( a - b )^2$ and the conservation of mass, which allows to replace $\tilde{\rho}_h$ by $\tilde{\rho}_h - \rho_0$, we obtain~\eqref{eqn.ho.wce.acoustic}. The inequality follows from~\eqref{eqn.ho.proj.bound}.
\end{proof}

\begin{remark}
The kinetic energy density $\frac{1}{2} |\tilde{\mathbf{m}}_h|^2 / \tilde{\rho}_h$ is not a quadratic function of the degrees of freedom, and~\eqref{eqn.ho.wce.conv} is designed for the exact conservation of momentum and for the consistency with the incompressible scheme in the limit $c_0 \to \infty$, in which the kinetic energy relation of Lemma~\ref{lemma.ho.bpq} is recovered.
\end{remark}
\subsection{Incompressible MHD equations}
\label{app.v2.mhd}

Lemmas~\ref{lemma.ho.mhd.div} and~\ref{lemma.ho.mhd.exchange} of Appendix~\ref{app.v1.mhd} hold for V2 with $\mathcal{X}_h = \mathcal{W}_h^{N+1}$, the state velocity $\tilde{\mathbf{v}}_h^n$ and $\Pi_X = \Pi_M$.

\begin{theorem}[Energy balance of the MHD scheme]
\label{theorem.ho.mhd}
Let $\mathcal{E}^n = \int_\Omega ( \frac{1}{2} \rho |\tilde{\mathbf{v}}_h^n|^2 + \frac{1}{2} |\mathbf{B}_h^n|^2 ) \, d\mathbf{x}$, let $\delta \tilde{\mathbf{v}}_h = \psi_p \delta \mathbf{v}_p$ with $\rho M_{pq} \delta \mathbf{v}_q = \Delta t ( b_{pq}^n \mathbf{v}_q^n + M_{pq} \mathbf{F}_q^n )$ be the explicit Euler increment of the velocity and $\mathcal{G}^n = \int_\Omega ( \frac{1}{2} \rho |\delta \tilde{\mathbf{v}}_h|^2 + \frac{1}{2} |\mathbf{B}_h^{n+1} - \mathbf{B}_h^n|^2 ) \, d\mathbf{x}$ the energy gain of the explicit Euler discretization. On a periodic mesh the scheme~\eqref{eqn.ho.mhd.EF}, \eqref{eqn.ho.mhd.scheme}, \eqref{eqn.ho.proj.step}--\eqref{eqn.ho.nodal} satisfies
\begin{equation}
	\mathcal{E}^{n+1} \leq \mathcal{E}^n + \mathcal{G}^n - \Delta t \int\limits_\Omega \eta \, |\tilde{\mathbf{j}}_h^n|^2 \, d\mathbf{x} - \Delta t \int\limits_\Omega \mu \, \nabla \tilde{\mathbf{v}}_h^* : \nabla \tilde{\mathbf{v}}_h^* \, d\mathbf{x} - \frac{\Delta t^2}{2 \rho} \int\limits_\Omega \left| \nabla \tilde{p}_h^{n+1} \right|^2 d\mathbf{x} .
	\label{eqn.ho.mhd.result}
\end{equation}
\end{theorem}
\begin{proof}
As in the proof of Lemma~\ref{lemma.ho.conv}, the kinetic energy satisfies $\int_\Omega \frac{1}{2} \rho ( |\tilde{\mathbf{v}}_h^*|^2 - |\tilde{\mathbf{v}}_h^n|^2 ) \, d\mathbf{x} + \Delta t \int_\Omega \mu \nabla \tilde{\mathbf{v}}_h^* : \nabla \tilde{\mathbf{v}}_h^* \, d\mathbf{x} \leq \rho \int_\Omega \tilde{\mathbf{v}}_h^n \cdot \delta \tilde{\mathbf{v}}_h \, d\mathbf{x} + \int_\Omega \frac{1}{2} \rho |\delta \tilde{\mathbf{v}}_h|^2 \, d\mathbf{x}$, where now $\rho \int_\Omega \tilde{\mathbf{v}}_h^n \cdot \delta \tilde{\mathbf{v}}_h \, d\mathbf{x} = \Delta t \int_\Omega \tilde{\mathbf{v}}_h^n \cdot \tilde{\mathbf{F}}_h^n \, d\mathbf{x}$ by~\eqref{eqn.ho.bpq.prop}, while the magnetic energy satisfies $\int_\Omega \frac{1}{2} ( |\mathbf{B}_h^{n+1}|^2 - |\mathbf{B}_h^n|^2 ) \, d\mathbf{x} = - \Delta t \int_\Omega \mathbf{B}_h^n \cdot \nabla \times \tilde{\mathbf{E}}_h^n \, d\mathbf{x} + \int_\Omega \frac{1}{2} |\mathbf{B}_h^{n+1} - \mathbf{B}_h^n|^2 \, d\mathbf{x}$. The sum of both relations and Lemma~\ref{lemma.ho.mhd.exchange} give $\mathcal{E}^* \leq \mathcal{E}^n + \mathcal{G}^n - \Delta t \int_\Omega \eta |\tilde{\mathbf{j}}_h^n|^2 \, d\mathbf{x} - \Delta t \int_\Omega \mu \nabla \tilde{\mathbf{v}}_h^* : \nabla \tilde{\mathbf{v}}_h^* \, d\mathbf{x}$. The pressure stage does not change the magnetic field, and Lemma~\ref{lemma.ho.pressure} completes the proof.
\end{proof}
\subsection{Incompressible GPR model}
\label{app.v2.gpr}

Lemmas~\ref{lemma.ho.gpr.curl} and~\ref{lemma.ho.gpr.exchange} of Appendix~\ref{app.v1.gpr} hold for V2 with $\mathcal{X}_h = \mathcal{W}_h^{N+1}$, the state velocity $\tilde{\mathbf{v}}_h^n$ and $\Pi_X = \Pi_M$.

\begin{theorem}[Energy balance of the GPR scheme]
\label{theorem.ho.gpr}
Let $\mathcal{E}^n = \int_\Omega ( \frac{1}{2} \rho |\tilde{\mathbf{v}}_h^n|^2 + \mathcal{E}_s(\mathbf{A}_h^n) ) \, d\mathbf{x}$, let $\delta \tilde{\mathbf{v}}_h = \psi_p \delta \mathbf{v}_p$ with $\rho M_{pq} \delta \mathbf{v}_q = \Delta t ( b_{pq}^n \mathbf{v}_q^n + M_{pq} \mathbf{F}_q^n )$ be the explicit Euler increment of the velocity, $\mathcal{G}^n = \int_\Omega \frac{1}{2} \rho |\delta \tilde{\mathbf{v}}_h|^2 \, d\mathbf{x}$, and $\mathcal{G}_s^n$ the term~\eqref{eqn.ho.gpr.Gamma}. On a periodic mesh the scheme~\eqref{eqn.ho.gpr.zF}, \eqref{eqn.ho.gpr.scheme}, \eqref{eqn.ho.proj.step}--\eqref{eqn.ho.nodal} satisfies
\begin{equation}
	\mathcal{E}^{n+1} \leq \mathcal{E}^n + \mathcal{G}^n + \mathcal{G}_s^n - \Delta t \int\limits_\Omega \zeta \, |\tilde{\mathbf{d}}_h^n|^2 \, d\mathbf{x} - \Delta t \int\limits_\Omega \mu \, \nabla \tilde{\mathbf{v}}_h^* : \nabla \tilde{\mathbf{v}}_h^* \, d\mathbf{x} - \frac{\Delta t^2}{2 \rho} \int\limits_\Omega \left| \nabla \tilde{p}_h^{n+1} \right|^2 d\mathbf{x} .
	\label{eqn.ho.gpr.result}
\end{equation}
\end{theorem}
\begin{proof}
Since $\mathbf{A}_h^{n+1} - \mathbf{A}_h^n \in \mathcal{U}_h^N$, the adjointness~\eqref{eqn.ho.proj.adj} of $\Pi_D$ gives $\int_\Omega \boldsymbol{\alpha}(\mathbf{A}_h^n) : ( \mathbf{A}_h^{n+1} - \mathbf{A}_h^n ) \, d\mathbf{x} = - \Delta t \int_\Omega \boldsymbol{\alpha}_h^n : \nabla \tilde{\mathbf{z}}_h^n \, d\mathbf{x}$, so that the elastic energy changes by $- \Delta t \int_\Omega \boldsymbol{\alpha}_h^n : \nabla \tilde{\mathbf{z}}_h^n \, d\mathbf{x} + \mathcal{G}_s^n$. The kinetic energy is treated as in the proof of Theorem~\ref{theorem.ho.mhd}, and Lemma~\ref{lemma.ho.gpr.exchange} and Lemma~\ref{lemma.ho.pressure} complete the proof.
\end{proof}
\subsection{Implicit-explicit stages}
\label{app.v2.imex}

In every stage~\eqref{eqn.imex.stage} the transport velocity of $\mathbf{C}(\mathbf{v}^{(j)})$ is the discretely divergence-free flux velocity of stage $j$, so that by Lemma~\ref{lemma.ho.bpq} and Proposition~\ref{prop.ho.cons} the total momentum of the state velocity is conserved and the new flux velocity satisfies the discrete divergence-free condition in every stage; for the weakly compressible Euler equations the total mass and the total momentum are conserved in every stage, see Proposition~\ref{prop.ho.wce.cons}. The pressure stage acts on the state velocity as the linear map $\tilde{\mathbf{v}}_h \mapsto \tilde{\mathbf{v}}_h - \frac{\Delta t}{\rho} \Pi_M \nabla \tilde{p}_h$, with the pressure of~\eqref{eqn.ho.pressure} for $\mathbf{v}_h^* = \Pi_D \tilde{\mathbf{v}}_h$, which does not depend on $\Delta t$ and is not a projection, see Section~\ref{sec.ho.imex}. Lemma~\ref{lemma.ho.pressure} holds for every pressure stage.

\section{Analysis of V3}
\label{app.v3}

In this appendix we prove the properties of V3 of Sections~\ref{sec.ho.euler.v3}, \ref{sec.ho.wce.v3}, \ref{sec.ho.mhd.v3} and~\ref{sec.ho.gpr.v3}, with the notation of Appendix~\ref{app.v1}. The velocity is the dual velocity $\mathbf{v}_h \in \mathcal{V}_h^N$, with the kinetic energy $\mathcal{E} = \frac{1}{2} \rho \, \| \mathbf{v}_h \|^2$. The $L^2$ projection $\Pi_V$ onto $\mathcal{V}_h^N$ has the properties~\eqref{eqn.ho.proj.prop} of Lemma~\ref{lemma.ho.proj}, with the same proof, since $\mathcal{V}_h^N$ contains the constants. Several proofs coincide with those of Appendix~\ref{app.v1} up to the replacement of the triangles $T$ by the dual cells $R_j$, of $\Pi_D$ by $\Pi_V$ and of $\nabla \tilde{p}_h$ by $\Pi_V \nabla \tilde{p}_h$; for them we only state the differences.

\subsection{Incompressible Euler, Navier-Stokes, MHD and GPR equations}
\label{app.v3.euler}
\label{app.v3.mhd}
\label{app.v3.gpr}

\begin{lemma}[Explicit stage of V3]
\label{lemma.v3.conv}
Let $R^n = \frac{1}{\Delta t} \, \mathbf{v}_\gamma^n \cdot \mathbf{r}_\gamma^n$, where $\mathbf{r}_\gamma^n$ is the right-hand side of the explicit stage of V3 for the basis function $\hat{\phi}_\gamma$, and $\mathcal{G}^n = \frac{1}{2} \rho \, \| \mathbf{v}_h^* - \mathbf{v}_h^n \|^2$. On a periodic mesh the explicit stage conserves the total momentum and satisfies $\mathcal{E}^* = \mathcal{E}^n + \Delta t \, R^n + \mathcal{G}^n$, and, under the assumptions of Lemma~\ref{lemma.v1.conv} on the quadrature,
\begin{equation}
	R^n = - \sum_j \int\limits_{R_j} \frac{1}{2} \rho \left( \nabla \cdot \mathbf{v}_h^n \right) |\mathbf{v}_h^n|^2 \, d\mathbf{x} - \sum_\sigma \int\limits_\sigma \frac{1}{2} \rho \left( \mathbf{v}^{n,-} \cdot \mathbf{v}^{n,+} \right) [\mathbf{v}_h^n \cdot \mathbf{n}] \, dS - \sum_\sigma \int\limits_\sigma \frac{1}{2} \rho \, s \, \left| [\mathbf{v}_h^n] \right|^2 dS,
	\label{eqn.v3.R}
\end{equation}
where $\sigma$ runs over the faces of the dual cells, i.e. the segments between the vertices and the barycentres of the triangles, with the notation of Lemma~\ref{lemma.v1.conv}, and the divergence is evaluated in every sub-triangle. In the EMAC form, $R^n = - \sum_\sigma \int_\sigma \frac{1}{2} \rho \, ( s - \frac{1}{2} [\mathbf{v}_h^n \cdot \mathbf{n}] ) \, |[\mathbf{v}_h^n]|^2 \, dS \leq 0$.
\end{lemma}
\begin{proof}
As for Lemma~\ref{lemma.v1.conv}, with the dual cells $R_j$ in place of the triangles. Since $\mathbf{v}_h^n$ is continuous in $R_j$, the integration by parts over $R_j$ produces no term on the edge $\Gamma_j$ inside $R_j$, which carries no flux.
\end{proof}

As for V1, the first two terms of~\eqref{eqn.v3.R} do not vanish in general, since the divergence-free condition~\eqref{eqn.ho.divfree} is tested only with the functions of $\mathcal{W}_h^{N+1}$, so that in the standard form $R^n$ has no sign, while in the EMAC form $R^n \leq 0$ and the energy balances of V3 and of V4, which has the explicit stage of V3, become energy inequalities in which only the explicit Euler gain $\mathcal{G}^n$ can increase the energy, as for V1; the computations of Section~\ref{sec.results.ho} show that this is needed in practice.

\begin{lemma}[Viscous stage of V3]
\label{lemma.v3.visc}
The viscous stage of V3, i.e.~\eqref{eqn.v1.visc} with $\hat{\mathbb{K}}$ in place of $\mathbb{K}$ and $\Pi_V$ in place of $\Pi_D$, conserves the total momentum and satisfies
\begin{equation}
	\int\limits_\Omega \frac{1}{2} \rho \, |\mathbf{v}_h^{**}|^2 \, d\mathbf{x} \leq \int\limits_\Omega \frac{1}{2} \rho \, |\mathbf{v}_h^*|^2 \, d\mathbf{x} - \Delta t \int\limits_\Omega \mu \, \Pi_V \nabla \tilde{\mathbf{u}}_h : \Pi_V \nabla \tilde{\mathbf{u}}_h \, d\mathbf{x} - \int\limits_\Omega \frac{1}{2} \rho \, |\tilde{\mathbf{u}}_h - \tilde{\mathbf{w}}_h|^2 \, d\mathbf{x} .
	\label{eqn.v3.visc.energy}
\end{equation}
\end{lemma}
\begin{proof}
As for Lemma~\ref{lemma.v1.visc}, with $\mathbf{u}_p \cdot \hat{K}_{pq} \mathbf{u}_q = \int_\Omega \Pi_V \nabla \tilde{\mathbf{u}}_h : \Pi_V \nabla \tilde{\mathbf{u}}_h \, d\mathbf{x}$ by~\eqref{eqn.v3.matrices} and $\sum_p \hat{K}_{pq} = 0$, since $\sum_p \nabla \psi_p = 0$.
\end{proof}

\begin{lemma}[Pressure stage of V3]
\label{lemma.v3.pressure}
Let $\mathcal{V}_0 = \{ \mathbf{w}_h \in \mathcal{V}_h^N : ( \mathbf{w}_h, \nabla \psi_p ) = 0 \textnormal{ for all } p \}$. The pressure stage~\eqref{eqn.v3.pressure} maps $\mathbf{v}_h^{**}$ to its $L^2$-orthogonal projection $\mathbf{v}_h^{n+1}$ onto $\mathcal{V}_0$, which does not depend on $\Delta t$; it conserves the total momentum on a periodic mesh and satisfies
\begin{equation}
	\mathcal{E}^{n+1} = \mathcal{E}^{**} - \frac{\Delta t^2}{2 \rho} \int\limits_\Omega \left| \Pi_V \nabla \tilde{p}_h^{n+1} \right|^2 d\mathbf{x} .
	\label{eqn.v3.pressure.energy}
\end{equation}
\end{lemma}
\begin{proof}
For $\mathbf{w}_h \in \mathcal{V}_h^N$ we have $( \mathbf{w}_h, \nabla \psi_p ) = ( \mathbf{w}_h, \Pi_V \nabla \psi_p )$, so that $\mathcal{V}_0$ is the orthogonal complement in $\mathcal{V}_h^N$ of the projected gradients $\Pi_V \nabla \tilde{Z}_h$, $\tilde{Z}_h \in \mathcal{W}_h^{N+1}$, to which the correction $\frac{\Delta t}{\rho} \Pi_V \nabla \tilde{p}_h^{n+1}$ belongs, and by~\eqref{eqn.v3.matrices} the pressure system of~\eqref{eqn.v3.pressure} is the condition $\mathbf{v}_h^{n+1} \in \mathcal{V}_0$. The rest of the proof is that of Lemma~\ref{lemma.v1.pressure}, with $\int_\Omega \Pi_V \nabla \tilde{p}_h^{n+1} \, d\mathbf{x} = \int_\Omega \nabla \tilde{p}_h^{n+1} \, d\mathbf{x} = 0$ by~\eqref{eqn.ho.proj.cons}.
\end{proof}

\begin{theorem}[Energy balances of V3]
\label{theorem.v3.euler}
\label{theorem.v3.mhd}
\label{theorem.v3.gpr}
On a periodic mesh Theorems~\ref{theorem.v1.euler}, \ref{theorem.v1.mhd} and~\ref{theorem.v1.gpr} hold for the time steps of V3 of Sections~\ref{sec.ho.euler.v3}, \ref{sec.ho.mhd.v3} and~\ref{sec.ho.gpr.v3}, with the dual velocity $\mathbf{v}_h \in \mathcal{V}_h^N$, with $R^n$ and $\mathcal{G}^n$ of Lemma~\ref{lemma.v3.conv}, extended by the magnetic and the elastic energy as in Theorems~\ref{theorem.v1.mhd} and~\ref{theorem.v1.gpr}, and with $\Pi_V \nabla \tilde{\mathbf{u}}_h$ and $\Pi_V \nabla \tilde{p}_h^{n+1}$ in place of $\nabla \tilde{\mathbf{u}}_h$ and $\nabla \tilde{p}_h^{n+1}$ in the energy inequalities~\eqref{eqn.v1.euler.result}, \eqref{eqn.v1.mhd.result} and~\eqref{eqn.v1.gpr.result}.
\label{eqn.v3.euler.result}\label{eqn.v3.mhd.result}\label{eqn.v3.gpr.result}
\end{theorem}
\begin{proof}
As for Theorems~\ref{theorem.v1.euler}, \ref{theorem.v1.mhd} and~\ref{theorem.v1.gpr}, with Lemmas~\ref{lemma.v3.conv}, \ref{lemma.v3.visc} and~\ref{lemma.v3.pressure} in place of Lemmas~\ref{lemma.v1.conv}, \ref{lemma.v1.visc} and~\ref{lemma.v1.pressure}, and with Lemmas~\ref{lemma.ho.mhd.div}, \ref{lemma.ho.mhd.exchange}, \ref{lemma.ho.gpr.curl} and~\ref{lemma.ho.gpr.exchange}, which hold for V3 with $\mathcal{X}_h = \mathcal{V}_h^N$ and $\Pi_X = \Pi_V$.
\end{proof}

\subsection{Weakly compressible Euler equations}
\label{app.v3.wce}

In V3 the momentum $\mathbf{m}_h \in \mathcal{V}_h^N$ is corrected by $\mathbf{m}_h^{n+1} = \mathbf{m}_h^* - \Delta t \, \Pi_V \nabla \tilde{p}_h^{n+1}$, the density $\tilde{\rho}_h \in \mathcal{W}_h^{N+1}$ is updated by the continuity equation $M_{pq} ( \rho_q^{n+1} - \rho_q^n ) = - \Delta t \, \hat{\nabla}_p^\gamma \cdot \mathbf{m}_\gamma^{n+1}$, and the pressure system is~\eqref{eqn.ho.wce.pressure} with $\hat{\nabla}_p^\gamma \cdot \mathbf{m}_\gamma^*$ in place of $\tilde{\nabla}_p^c \cdot \mathbf{m}_c^*$ and $\hat{\mathbb{K}}$ in place of $\mathbb{K}$.

\begin{proposition}[Conservation and asymptotic-preserving property of V3]
\label{prop.v3.wce}
On a periodic mesh the scheme of Section~\ref{sec.ho.wce.v3} conserves the total mass $\int_\Omega \tilde{\rho}_h \, d\mathbf{x}$ and the total momentum $\int_\Omega \mathbf{m}_h \, d\mathbf{x}$, and under the assumptions of Proposition~\ref{prop.v1.wce}, with the dual velocity $\mathbf{v}_h^n \in \mathcal{V}_h^N$, its time step reduces in the limit $c_0 \to \infty$ to the time step of V3 for the incompressible Euler equations with the density $\rho_0$, and the new data are again well prepared.
\end{proposition}
\begin{proof}
As for Proposition~\ref{prop.v1.wce}, with the explicit stage of Lemma~\ref{lemma.v3.conv}, the pressure correction $\Pi_V \nabla \tilde{p}_h^{n+1}$, whose integral vanishes by~\eqref{eqn.ho.proj.cons}, and $\hat{\mathbb{K}}$ in place of $\mathbb{K}$, so that the limit of the pressure system is~\eqref{eqn.v3.pressure} with $\rho = \rho_0$.
\end{proof}

\begin{lemma}[Stability of the acoustic subsystem of V3]
\label{lemma.v3.wce.acoustic}
For the isothermal equation of state, the pressure stage of V3, which maps $(\tilde{\rho}_h^n, \mathbf{m}_h^*)$ to $(\tilde{\rho}_h^{n+1}, \mathbf{m}_h^{n+1})$, satisfies on a periodic mesh, for every time step $\Delta t$,
\begin{equation}
	\mathcal{E}_{ac}(\tilde{\rho}_h^{n+1}, \mathbf{m}_h^{n+1}) = \mathcal{E}_{ac}(\tilde{\rho}_h^n, \mathbf{m}_h^*) - \frac{c_0^2}{2 \rho_0} \int\limits_\Omega \left( \tilde{\rho}_h^{n+1} - \tilde{\rho}_h^n \right)^2 d\mathbf{x} - \frac{\Delta t^2}{2 \rho_0} \int\limits_\Omega \left| \Pi_V \nabla \tilde{p}_h^{n+1} \right|^2 d\mathbf{x} \leq \mathcal{E}_{ac}(\tilde{\rho}_h^n, \mathbf{m}_h^*) .
	\label{eqn.v3.wce.acoustic}
\end{equation}
\end{lemma}
\begin{proof}
As for Lemma~\ref{lemma.v1.wce.acoustic}, with $\Pi_V \nabla \tilde{p}_h^{n+1}$ in place of $\nabla \tilde{p}_h^{n+1}$ and the duality relation $( \mathbf{w}_h, \Pi_V \nabla \tilde{p}_h ) = - p_p \, \hat{\nabla}_p^\gamma \cdot \mathbf{w}_\gamma$ for $\mathbf{w}_h \in \mathcal{V}_h^N$ of Section~\ref{sec.ho.euler.v3} in place of the first relation of~\eqref{eqn.ho.duality}.
\end{proof}

\subsection{Implicit-explicit stages}
\label{app.v3.imex}

As in Appendix~\ref{app.v1.imex}, the total momentum of the Euler and Navier-Stokes equations, the total mass and the total momentum of the weakly compressible Euler equations and the discrete divergence-free condition are preserved in every stage of the IMEX schemes, and every pressure stage is the orthogonal projection onto $\mathcal{V}_0$ of Lemma~\ref{lemma.v3.pressure}.

\section{Analysis of V4}
\label{app.v4}

In this appendix we prove the properties of V4 of Sections~\ref{sec.ho.euler.v4}, \ref{sec.ho.wce.v4}, \ref{sec.ho.mhd.v4} and~\ref{sec.ho.gpr.v4}, with the notation of Appendices~\ref{app.v1} and~\ref{app.v3}. V4 has the velocity space, the explicit stage and the viscous stage of V3, so that Lemmas~\ref{lemma.v3.conv} and~\ref{lemma.v3.visc} hold for V4 without change. We write $\check{\nabla}_h p_h = \hat{\phi}_\gamma \, \check{\nabla}_\gamma^c p_c \in \mathcal{V}_h^N$ for the gradient~\eqref{eqn.v4.grad} of a DG pressure $p_h \in \mathcal{U}_h^N$, which satisfies the duality relation $( \mathbf{w}_h, \check{\nabla}_h p_h ) = - p_c \, \check{\nabla}_c^\gamma \cdot \mathbf{w}_\gamma$ for all $\mathbf{w}_h \in \mathcal{V}_h^N$.

\subsection{Incompressible Euler, Navier-Stokes, MHD and GPR equations}
\label{app.v4.euler}
\label{app.v4.mhd}
\label{app.v4.gpr}

\begin{lemma}[Pressure stage of V4]
\label{lemma.v4.pressure}
Let $\check{\mathcal{V}}_0 = \{ \mathbf{w}_h \in \mathcal{V}_h^N : \check{\nabla}_c^\gamma \cdot \mathbf{w}_\gamma = 0 \textnormal{ for all } c \}$ be the space of the velocities that satisfy~\eqref{eqn.v4.div}. The pressure stage~\eqref{eqn.v4.pressure} maps $\mathbf{v}_h^{**}$ to its $L^2$-orthogonal projection $\mathbf{v}_h^{n+1}$ onto $\check{\mathcal{V}}_0$, which does not depend on $\Delta t$; it conserves the total momentum on a periodic mesh and satisfies
\begin{equation}
	\mathcal{E}^{n+1} = \mathcal{E}^{**} - \frac{\Delta t^2}{2 \rho} \int\limits_\Omega \left| \check{\nabla}_h p_h^{n+1} \right|^2 d\mathbf{x} .
	\label{eqn.v4.pressure.energy}
\end{equation}
\end{lemma}
\begin{proof}
By the duality relation, $\check{\mathcal{V}}_0$ is the orthogonal complement in $\mathcal{V}_h^N$ of the gradients $\check{\nabla}_h q_h$, $q_h \in \mathcal{U}_h^N$, to which the correction $\frac{\Delta t}{\rho} \check{\nabla}_h p_h^{n+1}$ belongs, and the pressure system of~\eqref{eqn.v4.pressure} is the condition $\mathbf{v}_h^{n+1} \in \check{\mathcal{V}}_0$; the energy relation follows as in Lemma~\ref{lemma.v1.pressure}. For a constant vector $\mathbf{e}$, \eqref{eqn.v4.div} and the divergence theorem in $T$ give $\check{\nabla}_c^\gamma \cdot \mathbf{e}_\gamma = \int_{\partial T} \phi_c \, \mathbf{e} \cdot \mathbf{n}_T \, dS - \int_T \nabla \phi_c \cdot \mathbf{e} \, d\mathbf{x} = 0$ for all $c$, i.e. the constants belong to $\check{\mathcal{V}}_0$, so that $( \mathbf{e}, \check{\nabla}_h p_h^{n+1} ) = 0$ by the duality relation and the total momentum is conserved.
\end{proof}

\begin{theorem}[Energy balances of V4]
\label{theorem.v4.euler}
\label{theorem.v4.mhd}
\label{theorem.v4.gpr}
On a periodic mesh Theorem~\ref{theorem.v3.euler} holds for the time steps of V4 of Sections~\ref{sec.ho.euler.v4}, \ref{sec.ho.mhd.v4} and~\ref{sec.ho.gpr.v4}, with $\check{\nabla}_h p_h^{n+1}$ in place of $\Pi_V \nabla \tilde{p}_h^{n+1}$ and with the discrete divergence-free condition~\eqref{eqn.v4.div} in place of~\eqref{eqn.ho.divfree}.
\label{eqn.v4.euler.result}\label{eqn.v4.mhd.result}\label{eqn.v4.gpr.result}
\end{theorem}
\begin{proof}
As for Theorem~\ref{theorem.v3.euler}, with Lemma~\ref{lemma.v4.pressure} in place of Lemma~\ref{lemma.v3.pressure}.
\end{proof}

\subsection{Weakly compressible Euler equations}
\label{app.v4.wce}

In V4 the momentum $\mathbf{m}_h \in \mathcal{V}_h^N$ is corrected by $\mathbf{m}_h^{n+1} = \mathbf{m}_h^* - \Delta t \, \check{\nabla}_h p_h'^{\,n+1}$, with the momentum $\mathbf{m}_h^*$ of the explicit stage, the density deviation $\rho_h' \in \mathcal{U}_h^N$ is updated by the continuity equation $D_{cd} ( \rho_d'^{\,n+1} - \rho_d'^{\,n} ) = - \Delta t \, \check{\nabla}_c^\gamma \cdot \mathbf{m}_\gamma^{n+1}$, and the pressure system is~\eqref{eqn.v4.wce}.

\begin{proposition}[Conservation and asymptotic-preserving property of V4]
\label{prop.v4.wce}
On a periodic mesh the scheme of Section~\ref{sec.ho.wce.v4} conserves the total mass $\int_\Omega ( \rho_0 + \rho_h' ) \, d\mathbf{x}$ and the total momentum $\int_\Omega \mathbf{m}_h \, d\mathbf{x}$, and under the assumptions of Proposition~\ref{prop.v1.wce}, with $\rho_h'^{\,n} = O(c_0^{-2})$ and a velocity $\mathbf{v}_h^n \in \check{\mathcal{V}}_0$, its time step reduces in the limit $c_0 \to \infty$ to the time step of V4 for the incompressible Euler equations with the density $\rho_0$, and the new data are again well prepared.
\end{proposition}
\begin{proof}
The continuity equation, combined with the coefficients of the constant function on the triangle $T$, gives by~\eqref{eqn.v4.div} $\int_T ( \rho_h'^{\,n+1} - \rho_h'^{\,n} ) \, d\mathbf{x} = - \Delta t \int_{\partial T} \mathbf{m}_h^{n+1} \cdot \mathbf{n}_T \, dS$, and the sum over all triangles vanishes on a periodic mesh, since $\mathbf{m}_h^{n+1}$ is continuous across the edges. The momentum is conserved by Lemmas~\ref{lemma.v3.conv} and~\ref{lemma.v4.pressure}. For $c_0 \to \infty$ the pressure system~\eqref{eqn.v4.wce} tends to $\Delta t^2 \check{K}_{cd} \, p_d'^{\,n+1} = - \Delta t \, \check{\nabla}_c^\gamma \cdot \mathbf{m}_\gamma^*$, i.e.~\eqref{eqn.v4.pressure} with $\rho = \rho_0$ for the velocity $\mathbf{m}_h^* / \rho_0$, and the rest of the proof is that of Proposition~\ref{prop.v1.wce}.
\end{proof}

\begin{lemma}[Stability of the acoustic subsystem of V4]
\label{lemma.v4.wce.acoustic}
For the isothermal equation of state, $p_h' = c_0^2 \rho_h'$, the pressure stage of V4, which maps $(\rho_h'^{\,n}, \mathbf{m}_h^*)$ to $(\rho_h'^{\,n+1}, \mathbf{m}_h^{n+1})$, satisfies on a periodic mesh, for every time step $\Delta t$, with the acoustic energy~\eqref{eqn.ho.wce.acenergy} of the density $\rho_h = \rho_0 + \rho_h'$,
\begin{equation}
	\mathcal{E}_{ac}(\rho_0 + \rho_h'^{\,n+1}, \mathbf{m}_h^{n+1}) = \mathcal{E}_{ac}(\rho_0 + \rho_h'^{\,n}, \mathbf{m}_h^*) - \frac{c_0^2}{2 \rho_0} \int\limits_\Omega \left( \rho_h'^{\,n+1} - \rho_h'^{\,n} \right)^2 d\mathbf{x} - \frac{\Delta t^2}{2 \rho_0} \int\limits_\Omega \left| \check{\nabla}_h p_h'^{\,n+1} \right|^2 d\mathbf{x} \leq \mathcal{E}_{ac}(\rho_0 + \rho_h'^{\,n}, \mathbf{m}_h^*) .
	\label{eqn.v4.wce.acoustic}
\end{equation}
\end{lemma}
\begin{proof}
As for Lemma~\ref{lemma.v1.wce.acoustic}, with the duality relation of $\check{\nabla}_h$ and the continuity equation of V4,
\begin{equation}
	- \Delta t \, ( \mathbf{m}_h^{n+1}, \check{\nabla}_h p_h'^{\,n+1} ) = \Delta t \, p_c'^{\,n+1} \check{\nabla}_c^\gamma \cdot \mathbf{m}_\gamma^{n+1} = - c_0^2 \, ( \rho_h'^{\,n+1}, \rho_h'^{\,n+1} - \rho_h'^{\,n} ) .
	\label{eqn.v4.wce.acoustic.proof}
\end{equation}
\end{proof}

\subsection{Implicit-explicit stages}
\label{app.v4.imex}

As in Appendix~\ref{app.v1.imex}, the total momentum of the Euler and Navier-Stokes equations, the total mass and the total momentum of the weakly compressible Euler equations and the discrete divergence-free condition~\eqref{eqn.v4.div} are preserved in every stage of the IMEX schemes, and every pressure stage is the orthogonal projection onto $\check{\mathcal{V}}_0$ of Lemma~\ref{lemma.v4.pressure}.

\bibliographystyle{plain}
\bibliography{StaggeredCGDG}

\end{document}